\documentclass[reqno]{amsart}
\usepackage[left=2.5cm,right=2.5cm,top=3cm,bottom=3cm]{geometry}

\usepackage{amsmath,amssymb,amsthm,mathtools,mathrsfs}
\usepackage{enumitem}

\usepackage[sort,nocompress]{cite} 
\usepackage[colorlinks=true,linkcolor=blue,citecolor=blue,urlcolor=blue]{hyperref}

\newtheorem{theorem}{Theorem}[section]
\newtheorem{introtheorem}{Theorem}

\newtheorem{proposition}[theorem]{Proposition}
\newtheorem{lemma}[theorem]{Lemma}
\newtheorem{corollary}[theorem]{Corollary}
\theoremstyle{definition}
\newtheorem{definition}[theorem]{Definition}
\newtheorem{example}[theorem]{Example}
\theoremstyle{remark}
\newtheorem{remark}[theorem]{Remark}

\newcommand{\C}{\mathbb{C}}
\newcommand{\R}{\mathbb{R}}
\newcommand{\PP}{\mathbb{P}}
\newcommand{\OO}{\mathcal{O}}
\newcommand{\Q}{\mathcal{Q}}
\newcommand{\Z}{\mathcal{Z}}

\newcommand{\g}{\mathfrak{g}}
\newcommand{\kk}{\mathfrak{k}}
\newcommand{\tfr}{\mathfrak{t}}
\newcommand{\afr}{\mathfrak{a}}
\newcommand{\bfr}{\mathfrak{b}}
\newcommand{\ufr}{\mathfrak{u}}

\DeclareMathOperator{\Ad}{Ad}
\DeclareMathOperator{\ad}{ad}
\DeclareMathOperator{\pr}{pr}
\DeclareMathOperator{\Spec}{Spec}
\DeclareMathOperator{\Stab}{Stab}
\DeclareMathOperator{\Lie}{Lie}
\DeclareMathOperator{\rk}{rk}
\DeclareMathOperator{\tr}{tr}
\DeclareMathOperator{\Hom}{Hom}
\DeclareMathOperator{\ev}{ev}
\newcommand{\cc}{\mathfrak c}
\newcommand{\mm}{\mathfrak m}
\newcommand{\Lsc}{\mathsf L}
\newcommand{\reg}{\mathrm{reg}}
\newcommand{\slll}[1]{\mkern-4mu\mathbin{/\mkern-5mu/\mkern-5mu/}_{\mkern-4mu{#1}}}
\makeatletter
\@namedef{subjclassname@2020}{\textup{2020} Mathematics Subject Classification}
\makeatother

\title[Universal hyperk\"ahler implosion and $T^*(G/U)$]{Universal hyperk\"ahler implosion and the \\ cotangent bundle of the basic affine space}
\author[Peter Crooks]{Peter Crooks}
\author[Maxence Mayrand]{Maxence Mayrand}
\address[Peter Crooks]{Department of Mathematics and Statistics\\ Utah State University \\ 3900 Old Main Hill \\ Logan, UT 84322, USA}
\email{peter.crooks@usu.edu}
\address[Maxence Mayrand]{D\'epartement de Math\'ematiques \\ Universit\'e de Sherbrooke \\ 2500 BD de L'Universit\'e\ \\ Sherbrooke, QC, J1K 2R1, Canada}
\email{maxence.mayrand@usherbrooke.ca}


\begin{document}

\begin{abstract}
Let $G$ be a connected complex semisimple group, $K\subset G$ a maximal compact subgroup, and $U\subset G$ a maximal unipotent subgroup. Guillemin--Jeffrey--Sjamaar identify the affinization of the basic affine space $G/U$ with the universal symplectic implosion for $K$, and show that it carries a stratified K\"ahler structure. We prove that the symplectic leaves of the affinization of $T^*(G/U)$ give it the structure of a stratified hyperk\"ahler space. One of the associated holomorphic Poisson structures is induced by the canonical holomorphic symplectic structure on $T^*(G/U)$. The stratified hyperk\"ahler structure is invariant under $K\times(T_K\rtimes W)$, where $T_K\coloneqq K\cap N_G(U)$ is a maximal torus of $K$ and $W$ is the corresponding Weyl group. The action of $W$ is by Gelfand--Graev transformations, while that of $K\times T_K$ is the restriction of the natural $G\times(N_G(U)/U)$-action. Each symplectic leaf is a tri-Hamiltonian $K\times T_K$-space. The resulting stratified hyperk\"ahler space is the universal hyperk\"ahler implosion for $K$, as envisaged by Dancer--Kirwan--Swann. Its reductions by $T_K$ recover the hyperk\"ahler structures on the adjoint orbits of $G$. We use the universal hyperk\"ahler implosion to construct the hyperk\"ahler implosion of an arbitrary hyperk\"ahler manifold equipped with a tri-Hamiltonian $K$-action, and show that the Gelfand--Graev transformations induce an action of $W$ on this implosion by stratified hyperk\"ahler automorphisms. For $K=SU(n)$ and the trace pairing, our hyperk\"ahler structure agrees with that of Dancer--Kirwan--Swann on the open stratum of their universal hyperk\"ahler implosion. By a result of Gannon--Williams, we also obtain stratified hyperk\"ahler structures on a family of Coulomb branches in type~$A$. Such structures also arise on varieties conjectured by Dancer--Hanany--Kirwan and Bourget--Dancer--Grimminger--Hanany--Kirwan--Zhong to be Coulomb branches in the remaining classical Lie types.
\end{abstract}

	\maketitle

	\setcounter{tocdepth}{2}
	\tableofcontents

	\section{Introduction}
	\label{sec:introduction}

	Symplectic implosion replaces a Hamiltonian action of a compact, connected Lie group $K$ by a Hamiltonian action of a maximal torus $T_K\subset K$. Guillemin--Jeffrey--Sjamaar \cite{GJS} introduce this construction, and show that it is determined by a single space, called the universal symplectic implosion for $K$. If $K$ is semisimple with complexification $G$, then this space is the affinization of $G/U$, where $U\subset G$ is a maximal unipotent subgroup. Dancer--Kirwan--Swann \cite{DKS} initiate the study of a hyperk\"ahler analogue, and construct the universal hyperk\"ahler implosion for $SU(n)$.

	The purpose of this paper is to construct the universal hyperk\"ahler implosion for every compact, connected, semisimple Lie group $K$. As suggested in \cite{DKS}, we realize it as the affinization $\overline{T^*(G/U)}$ of the cotangent bundle of $G/U$. This affine Poisson variety has finitely many symplectic leaves \cite{Gannon,KaledinLeaves}. We equip each leaf with a hyperk\"ahler structure compatible with its holomorphic symplectic form, and prove that these structures make $\overline{T^*(G/U)}$ a stratified hyperk\"ahler space in the sense of \cite{MayrandThesis}. In particular, we obtain a hyperk\"ahler metric on all of $T^*(G/U)$. We then construct the hyperk\"ahler implosion of an arbitrary hyperk\"ahler manifold with a tri-Hamiltonian action of $K$, and describe a natural family of its hyperk\"ahler reductions by $T_K$.

	We motivate the problem in Sections~\ref{subsec:intro-implosion} and~\ref{subsec:intro-hyperkahler-implosion}. The precise statements of our main results are given in Section~\ref{subsec:intro-main-results}. We outline the proof in Section~\ref{subsec:intro-proof}, and discuss the relation of our results to other work in Section~\ref{subsec:intro-related}.

	\subsection{Symplectic implosion}
	\label{subsec:intro-implosion}

	The representation theory of a compact, connected Lie group $K$ and the geometry of Hamiltonian $K$-manifolds have long informed one another. On the side of representation theory, a finite-dimensional complex representation $V$ of $K$ is determined up to isomorphism by its restriction to a maximal torus $T_K\subset K$. The multiplicities of the irreducible summands of $V$ can themselves be realized as weight multiplicities for $T_K$. Let $G$ and $T$ be the complexifications of $K$ and $T_K$, respectively, and choose a Borel subgroup $B\subset G$ containing $T$. Write $U$ for the unipotent radical of $B$. The action of $K$ on $V$ extends to an algebraic action of $G$, and $V^U$ is a $T$-submodule of $V$. For each dominant weight $\lambda$, the multiplicity of the irreducible $K$-module of highest weight $\lambda$ in $V$ is the dimension of the $\lambda$-weight space of $V^U$.

	The passage from $V$ to $V^U$ has a counterpart in Hamiltonian geometry. Given a Hamiltonian $K$-manifold $M$, one seeks a Hamiltonian $T_K$-space whose symplectic reductions by $T_K$ are the symplectic reductions of $M$ by $K$. This is the problem of \emph{abelianization}. Let $\kk$ and $\tfr_K$ denote the Lie algebras of $K$ and $T_K$, respectively, and let $\mu:M\longrightarrow\kk^*$ be the moment map. Regard $\tfr_K^*$ as the $T_K$-fixed subspace of $\kk^*$ and write $\tfr_{K,+}^*$ for the closed positive Weyl chamber. Restricting the action from $K$ to $T_K$ does not solve this problem. Indeed, the moment map for the restricted action is the composition of $\mu$ with the projection $\kk^*\longrightarrow\tfr_K^*$. Its fibre over $\lambda\in\tfr_{K,+}^*$ generally contains $\mu^{-1}(\lambda)$ as a proper subset.

	We first consider this problem over the interior of $\tfr_{K,+}^*$. By the symplectic cross-section theorem of Guillemin and Sternberg \cite{GS}, with refinements due to Lerman, Meinrenken, Tolman, and Woodward \cite{LMTW}, the inverse image of this interior under $\mu$ is a symplectic submanifold of $M$ whenever it is non-empty. The action of $T_K$ on this cross-section is Hamiltonian with moment map given by restriction of $\mu$. For each $\lambda$ in the interior, the coadjoint stabilizer $K_\lambda$ is $T_K$. The symplectic reduction of this cross-section by $T_K$ at $\lambda$ is therefore $\mu^{-1}(\lambda)/K_\lambda$. On the walls of $\tfr_{K,+}^*$, the stabilizer $K_\lambda$ is larger than $T_K$.

	Guillemin--Jeffrey--Sjamaar \cite{GJS} solve the problem of abelianization over the entire closed Weyl chamber $\tfr_{K,+}^*$. For each $\lambda\in\tfr_{K,+}^*$, they collapse the $[K_\lambda,K_\lambda]$-orbits in $\mu^{-1}(\lambda)$. The resulting quotient of $\mu^{-1}(\tfr_{K,+}^*)$ is the \emph{symplectic implosion} $M_{\mathrm{impl}}$ of $M$. It is a stratified space whose strata are symplectic manifolds, and it carries a Hamiltonian action of $T_K$ with moment map induced by $\mu$. Over the interior of the chamber, one recovers the symplectic cross-section, as $[T_K,T_K]=\{1\}$. Since $K_\lambda=T_K[K_\lambda,K_\lambda]$, the quotient map induces a bijection
	\[
		M\mathbin{/\mkern-5mu/}_{\lambda}K
		\coloneqq\mu^{-1}(\lambda)/K_\lambda
		\longrightarrow M_{\mathrm{impl}}\mathbin{/\mkern-5mu/}_{\lambda}T_K
	\]
	for all $\lambda\in\tfr_{K,+}^*$. This bijection is a homeomorphism, and maps strata symplectically onto strata \cite{GJS,SL}. For compact prequantized $M$, the analogy with representation theory can be made precise. Using the work of Meinrenken--Sjamaar \cite{MS} on singular reduction and quantization, Guillemin--Jeffrey--Sjamaar \cite{GJS} identify the quantization of $M_{\mathrm{impl}}$ with the virtual $T_K$-module of $U$-invariants in the quantization of $M$.

	The symplectic implosion of $T^*K$ with respect to the cotangent lift of right translation is a Hamiltonian $K\times T_K$-space $(T^*K)_{\mathrm{impl}}$, where $K$ acts by left translation. Guillemin--Jeffrey--Sjamaar \cite{GJS} establish a canonical isomorphism of Hamiltonian $T_K$-spaces
	\[
		M_{\mathrm{impl}}\cong\bigl(M\times(T^*K)_{\mathrm{impl}}\bigr)\mathbin{/\mkern-5mu/}_0K
	\]
	for the diagonal action of $K$. One therefore calls $(T^*K)_{\mathrm{impl}}$ the \emph{universal symplectic implosion} for $K$.

	Guillemin--Jeffrey--Sjamaar \cite{GJS} identify the universal symplectic implosion $(T^*K)_{\mathrm{impl}}$ with the affinization
	\[
		\overline{G/U}\coloneqq\Spec\C[G/U]
	\]
	of the \emph{basic affine space} $G/U$.
	They first treat the case in which $K$ is the product of a torus and a simply connected semisimple group. The general case follows by taking the same finite central quotient on both sides of the identification. In this way, $\overline{G/U}$ acquires the structure of a stratified K\"ahler Hamiltonian $K\times T_K$-space. Its strata are the $G$-orbits, of which $G/U$ is the unique open, dense one.

	The description of $M_{\mathrm{impl}}$ as a symplectic reduction of $M\times(T^*K)_{\mathrm{impl}}$ has a counterpart in representation theory. Consider the commuting actions on $G/U$ of $G$ by left translation and $T$ by right translation. Taking invariants for right translation by $U$ in the algebraic Peter--Weyl decomposition of $\C[G]$ gives an isomorphism of $G\times T$-modules \cite{HMM}
	\[
		\C[G/U]=\C[G]^U\cong\bigoplus_{\lambda}V_\lambda^*\otimes V_\lambda^U,
	\]
	where $\lambda$ ranges over the dominant weights of $G$, $V_\lambda$ is the irreducible $G$-module of highest weight $\lambda$, and $V_\lambda^U$ is its highest weight line. It follows that $V^U$ is isomorphic to $\bigl(V\otimes\C[G/U]\bigr)^G$ as a $T$-module, where the invariants are taken for the diagonal action of $G$.

	\subsection{Hyperk\"ahler implosion}
	\label{subsec:intro-hyperkahler-implosion}

	It is natural to seek a hyperk\"ahler counterpart of symplectic implosion. Dancer--Kirwan--Swann \cite{DKS,DKSTwistor} approach this problem by analogy with the realization of $M_{\mathrm{impl}}$ as a symplectic reduction of $M\times(T^*K)_{\mathrm{impl}}$. One first seeks a \emph{universal hyperk\"ahler implosion} for $K$, i.e., a stratified hyperk\"ahler space equipped with a tri-Hamiltonian action of $K\times T_K$. Given a tri-Hamiltonian $K$-manifold $M$, one should take the product of $M$ with this space and form the hyperk\"ahler reduction at zero with respect to the diagonal action of $K$. This reduction, equipped with the residual action of $T_K$, is to be the \emph{hyperk\"ahler implosion} of $M$. Dancer--Kirwan--Swann \cite{DKSTwistor} observe that it suffices to construct the universal hyperk\"ahler implosion for simply connected semisimple groups.

	Suppose that $K$ is semisimple, with no assumption on its fundamental group. To find a candidate for the universal hyperk\"ahler implosion, one replaces $T^*K$ by $T^*G$. The former is identified with $G$ by means of the polar decomposition, and thereby carries a K\"ahler structure. The latter is hyperk\"ahler. More precisely, Kronheimer \cite{KronheimerCotangent} equips $T^*G$ with a hyperk\"ahler structure that induces its canonical holomorphic symplectic form, and for which the action of $K\times K$ by left and right translations is tri-Hamiltonian. On the other hand, the realization of $(T^*K)_{\mathrm{impl}}$ as $\overline{G/U}$ shows that the symplectic implosion of $T^*K\cong G$ amounts to taking the quotient of $G$ by $U$ and passing to the affinization. The corresponding operation on $T^*G$ is holomorphic symplectic reduction by the right action of $U$ at level zero. The result of this reduction is $T^*(G/U)$. Following Dancer--Kirwan--Swann \cite{DKS}, one is led to consider the affinization
	\[
		\overline{T^*(G/U)}\coloneqq\Spec\C[T^*(G/U)]
	\]
	of the cotangent bundle of the basic affine space. The Killing form of $\Lie(G)$ identifies the annihilator of $\Lie(U)$ with $\Lie(B)$, giving an isomorphism $T^*(G/U)\cong G\times_U\Lie(B)$ \cite{DKS,GinzburgKazhdan}. It follows that
	\[
		\overline{G/U}=\Spec\C[G]^U
		\qquad\text{and}\qquad
		\overline{T^*(G/U)}=\Spec\C[G\times\Lie(B)]^U,
	\]
	where $U$ acts on $G\times\Lie(B)$ by $(g,y)\cdot u=(gu,\Ad_{u^{-1}}y)$. Dancer--Hanany--Kirwan \cite{DHK} define the universal hyperk\"ahler implosion for a general group $K$ to be this complex algebraic variety. Dancer--Doran--Kirwan--Swann \cite{DDKS} expect it to carry a stratified hyperk\"ahler structure; see also \cite{DGMZ,DKM}. To our knowledge, the existence of such a structure has only been established for $K=SU(n)$.

	For $K=SU(n)$, Dancer--Kirwan--Swann \cite{DKS} construct the universal hyperk\"ahler implosion as a hyperk\"ahler quotient of a space of quiver representations. In one of its complex structures, they identify this quotient with $\overline{T^*(SL_n/U)}$. The fixed point set of the $\C^\times$-action scaling the cotangent fibres is the universal symplectic implosion for $SU(n)$.

	The case of $SU(n)$ also indicates which structure to expect for arbitrary $K$. Dancer--Doran--Kirwan--Swann \cite{DDKS} expect the universal hyperk\"ahler implosion to be a stratified hyperk\"ahler space with a tri-Hamiltonian action of $K\times T_K$ and a commuting action of $SU(2)$ rotating the complex structures. To describe the strata, we return to $SU(n)$. A hyperk\"ahler quotient by a compact group can be singular, but it decomposes into hyperk\"ahler manifolds \cite{DS,MayStrat}. In particular, each piece inherits a holomorphic symplectic form. In the case of $SU(n)$, these forms are compatible with the Poisson structure on the quotient, implying that the connected components of the pieces are its symplectic leaves. For arbitrary $K$, no description of $\overline{T^*(G/U)}$ as a hyperk\"ahler quotient is known to us. We can nevertheless identify what the pieces and their holomorphic symplectic forms should be.

	By a result of Ginzburg--Riche \cite{GinzburgRiche}, the algebra $\C[T^*(G/U)]$ is finitely generated. As $T^*(G/U)$ is quasi-affine, it follows that $\overline{T^*(G/U)}$ is an affine variety containing $T^*(G/U)$ as a Zariski-open, dense subset. The canonical holomorphic symplectic form on $T^*(G/U)$ induces a Poisson structure on this variety. By results of Gannon \cite{Gannon} and Kaledin \cite{KaledinLeaves}, $\overline{T^*(G/U)}$ is a disjoint union of finitely many symplectic leaves. Each leaf is a holomorphic symplectic manifold, and $T^*(G/U)$ is contained in the open leaf. These leaves play the role of the hyperk\"ahler pieces in the case of $SU(n)$. The Weyl group $W\coloneqq N_G(T)/T$ acts on $\overline{T^*(G/U)}$ by Poisson automorphisms called \emph{Gelfand--Graev transformations} \cite{GinzburgRiche,GinzburgKazhdan}. These transformations permute the symplectic leaves.

	What is missing is a hyperk\"ahler metric on each leaf that induces the given complex structure and holomorphic symplectic form. These metrics should be compatible with one another, in the sense that $\overline{T^*(G/U)}$ becomes a \emph{stratified hyperk\"ahler space} whose strata are the symplectic leaves. We recall the precise definition in Section~\ref{subsec:intro-main-results}. The action of $K\times T_K$ should also be tri-Hamiltonian on each leaf, and the Gelfand--Graev transformations should restrict to hyperk\"ahler isometries between leaves. The former is the hyperk\"ahler counterpart of the fact that $\overline{G/U}$ is a stratified K\"ahler Hamiltonian $K\times T_K$-space.

	Two known constructions indicate why these metrics are not immediate. The regular semisimple coadjoint orbits of $G$ arise as holomorphic symplectic reductions of $T^*(G/U)$ by $T$ \cite{DKS,GinzburgKazhdan}. Kronheimer \cite{KronheimerOrbits} equips these orbits with hyperk\"ahler metrics by fixing the limits at infinity of solutions of Nahm's equations on $[0,\infty)$. At the same time, hyperk\"ahler reduction by $T_K$ removes the directions tangent to the $T_K$-orbits and their quaternionic translates. The metrics on the reductions therefore do not determine a metric in these directions.

	To recover the missing directions, one can allow the limits at infinity to vary. Bielawski \cite[Section~4]{BielawskiGM} does so for regular limits, and obtains a space with an action of $K\times T_K$ whose reductions by $T_K$ are the regular semisimple orbits with Kronheimer's metrics. Dancer--Kirwan--R\"oser \cite{DKR} allow arbitrary limits, following an approach outlined in \cite{DKSHypertoric}. They obtain a candidate for the universal hyperk\"ahler implosion for a general group $K$, and show that its reductions by $T_K$ carry the expected metrics. Two problems remain. First, variations with non-zero limits are not square-integrable. In place of the $L^2$-metric, a renormalized pairing is used in \cite{DKR}, following Bielawski \cite{BielawskiGM}. This pairing is indefinite on the space of all Nahm data, and is not known to be positive definite on the candidate. Secondly, the relation of this candidate to $\overline{T^*(G/U)}$ is unclear. For $K=SU(n)$, it differs from the construction of \cite{DKS}, although a modified version can be identified with the latter for $K=SU(2)$ \cite[Remark~8.1]{DKR}. In general, its structure as an algebraic variety is not understood \cite[Remark~7.2]{DKM}.

	In this paper, we overcome these problems by working directly on $\overline{T^*(G/U)}$. We also use solutions of Nahm's equations whose limits vary, but construct the metric by means of twistor theory instead of a pairing on tangent vectors. We prove that the resulting metric is positive definite, including in the directions lost under reduction by $T_K$, and obtain a hyperk\"ahler structure on every symplectic leaf. Theorem~\ref{intro:global} thereby provides a stratified hyperk\"ahler structure with the above properties for every compact, connected, semisimple Lie group $K$. The action of $SU(2)$ is explained after that theorem.

	\subsection{Main results}
	\label{subsec:intro-main-results}

	We now state our main results. The first two concern the universal hyperk\"ahler implosion for $K$ and the hyperk\"ahler implosion of an arbitrary tri-Hamiltonian $K$-manifold. The next two describe their torus reductions. Our last main result concerns the metric on $T^*(G/U)$.

	Let $G$ be a connected complex semisimple group with Lie algebra $\g$. We do not assume that $G$ is simply connected. Fix a Borel subgroup $B=TU$ of $G$ with maximal torus $T$ and unipotent radical $U$. Choose a maximal compact subgroup $K\subset G$ for which $T_K\coloneqq K\cap T$ is a maximal torus of $K$. Write $\tfr$, $\kk$, and $\tfr_K$ for the Lie algebras of $T$, $K$, and $T_K$, respectively, and $W\coloneqq N_G(T)/T$ for the Weyl group. Let $B_{\g}$ be a $G$-invariant, non-degenerate complex bilinear form on $\g$ whose restriction to $\kk$ is negative definite. We use $B_{\g}$ to identify $\g$, $\tfr$, $\kk$, and $\tfr_K$ with their respective duals.

	The left action of $G$ and the right action of $T$ on $G/U$ lift to commuting Hamiltonian actions on $T^*(G/U)$. The two actions extend to the affinization, as do their moment maps \cite{GinzburgKazhdan}. We denote the resulting moment maps by
	\[
		\mu_G:\overline{T^*(G/U)}\longrightarrow\g
		\qquad\text{and}\qquad
		\mu_T:\overline{T^*(G/U)}\longrightarrow\tfr.
	\]
	For all $w\in W$, the Gelfand--Graev transformation $\gamma_w$ commutes with the action of $G$ and satisfies
	\[
		\gamma_w(x\cdot t)=\gamma_w(x)\cdot w(t)
	\]
	for all $x\in\overline{T^*(G/U)}$ and $t\in T$. We thus obtain an action of $K\times(T_K\rtimes W)$ on the affinization. In Section~\ref{subsec:gelfand-graev}, we define $\gamma_w$ using a pinning compatible with $K$ in the sense of Section~\ref{subsec:cotangent-basic}. If $G$ is not simply connected, then $\gamma_w$ is induced by the corresponding transformation for the simply connected cover of $G$.

	\subsubsection*{The universal hyperk\"ahler implosion}

	Our first result is formulated in terms of the following notion \cite[Definition~3.1.9]{MayrandThesis}. A \emph{stratified hyperk\"ahler space} consists of a stratified space whose strata are hyperk\"ahler manifolds, a complex-analytic structure on the whole space for each unit vector $u\in\R^3$, and a Poisson bracket on the corresponding structure sheaf for each positively oriented orthonormal frame $(u,v,w)$ of $\R^3$. These data are subject to two compatibility conditions. For each $u$, the strata are required to form a complex-analytic Whitney stratification. For each frame, the inclusion of a stratum is required to be a holomorphic Poisson map, where the stratum carries the complex structure and the holomorphic symplectic form that its hyperk\"ahler structure associates to the frame.

	\begin{introtheorem}[Sections~\ref{sec:completion}--\ref{sec:leaf-twistors}]\label{intro:global}
		The symplectic leaves of $\overline{T^*(G/U)}$ give it the structure of a $K\times(T_K\rtimes W)$-equivariant stratified hyperk\"ahler space. The complex-analytic Poisson space associated to the standard frame of $\R^3$ is the analytification of $\overline{T^*(G/U)}$ with its cotangent Poisson bracket. The action of $K\times T_K$ is tri-Hamiltonian on each leaf, and the three moment maps are continuous on the affinization.
	\end{introtheorem}

	Let $L$ be a symplectic leaf with hyperk\"ahler structure $(g_L,I_{1,L},I_{2,L},I_{3,L})$ and K\"ahler forms $\omega_{1,L}$, $\omega_{2,L}$, and $\omega_{3,L}$. The complex structure $I_{1,L}$ is that of $L\subset\overline{T^*(G/U)}$, and $\omega_{2,L}+i\omega_{3,L}$ is the holomorphic symplectic form of $L$. We call $I_{1,L}$ the \emph{distinguished complex structure}. The group $K\times T_K$ preserves each leaf, as it is connected. The example of $G=SL_4$ in Section~\ref{subsec:closed-orbits} shows that the Weyl group need not preserve each leaf. Each $\gamma_w$ restricts to a hyperk\"ahler isometry from $L$ onto the leaf $\gamma_w(L)$. As expected in \cite{DDKS}, there is also a continuous action of $SU(2)$ on $\overline{T^*(G/U)}$ that preserves each leaf and rotates its three K\"ahler forms; see Theorem~\ref{thm:global-implosion} and Corollary~\ref{cor:central-implosion}.

	The open leaf is the smooth locus of $\overline{T^*(G/U)}$ and contains $T^*(G/U)$. It follows that Theorem~\ref{intro:global} gives a hyperk\"ahler metric on all of $T^*(G/U)$ with its canonical holomorphic symplectic form. We discuss the consequences for Coulomb branches in Section~\ref{subsec:intro-related}.

	\subsubsection*{The hyperk\"ahler implosion of a tri-Hamiltonian $K$-manifold}

	Denote the moment maps of Theorem~\ref{intro:global} by
	\[
		\boldsymbol\mu_K:\overline{T^*(G/U)}\longrightarrow\kk^3
		\qquad\text{and}\qquad
		\boldsymbol\mu_{T_K}:\overline{T^*(G/U)}\longrightarrow\tfr_K^3.
	\]
	We normalize these maps to vanish at the vertex $o$ of $\overline{T^*(G/U)}$, i.e., the unique fixed point of the conical $\C^\times$-action $\delta$ defined in \eqref{eq:twistor-conical-action}. With this normalization, the second and third components of $\boldsymbol\mu_K$ combine to give $\mu_G$, and those of $\boldsymbol\mu_{T_K}$ combine to give $\mu_T$. Let $M$ be a hyperk\"ahler manifold equipped with a tri-Hamiltonian $K$-action and equivariant moment map $\boldsymbol\mu_M:M\longrightarrow\kk^3$. Following Dancer--Kirwan--Swann \cite{DKSTwistor}, we define the \emph{hyperk\"ahler implosion} of $M$ to be
	\[
		\begin{aligned}
			M_{\mathrm{hkimpl}}&\coloneqq\bigl(M\times\overline{T^*(G/U)}\bigr)\slll{0}K\\
			&=\bigl\{(m,x)\in M\times\overline{T^*(G/U)}:\boldsymbol\mu_M(m)+\boldsymbol\mu_K(x)=0\bigr\}/K.
		\end{aligned}
	\]
	The actions of $T_K$ and $W$ on $\overline{T^*(G/U)}$ induce actions of these groups on $M_{\mathrm{hkimpl}}$, as they commute with the action of $K$ and preserve $\boldsymbol\mu_K$. If $L$ is a symplectic leaf of the affinization, then $M\times L$ is a hyperk\"ahler manifold. A result of Dancer and Swann on singular hyperk\"ahler reduction implies that the orbit-type pieces of $(M\times L)\slll{0}K$ are hyperk\"ahler manifolds \cite{DS,MayStrat}. It remains to relate their complex-analytic structures and Poisson brackets as $L$ varies.

	\begin{introtheorem}[Section~\ref{subsec:diagonal}]\label{intro:implosion}
		The connected components of the orbit-type pieces of the quotients $(M\times L)\slll{0}K$, as $L$ ranges over the symplectic leaves of $\overline{T^*(G/U)}$, give $M_{\mathrm{hkimpl}}$ the structure of a $T_K\rtimes W$-equivariant stratified hyperk\"ahler space. The action of $T_K$ is tri-Hamiltonian on each stratum, with moment map given by restriction of the continuous map
		\[
			\boldsymbol\mu_{M_{\mathrm{hkimpl}}}:M_{\mathrm{hkimpl}}\longrightarrow\tfr_K^3,\qquad
			[m,x]\longmapsto\boldsymbol\mu_{T_K}(x).
		\]
		The action of $W$ is given by
		\[
			\gamma_w^M([m,x])\coloneqq[m,\gamma_w(x)]
		\]
		for all $w\in W$ and $[m,x]\in M_{\mathrm{hkimpl}}$. The map $\boldsymbol\mu_{M_{\mathrm{hkimpl}}}$ is $W$-equivariant for the diagonal action of $W$ on $\tfr_K^3$.
	\end{introtheorem}

	The Gelfand--Graev action on $\overline{T^*(G/U)}$ thus induces a Weyl group action on the hyperk\"ahler implosion of every tri-Hamiltonian $K$-manifold $M$. Each $\gamma_w^M$ restricts to a hyperk\"ahler isometry between the corresponding strata and preserves the holomorphic Poisson bracket associated to every frame. The action of $K$ on $M$ need not extend to a holomorphic action of $G$. In Section~\ref{subsec:weyl-reductions}, we show that each non-empty fibre of the natural map
	\[
		M_{\mathrm{hkimpl}}/T_K\longrightarrow M/K,\qquad [[m,x]]\longmapsto[m]
	\]
	is a single $W$-orbit.

	\subsubsection*{Torus reductions and abelianization}

	The coadjoint orbits of $K$ arise as symplectic reductions of the universal symplectic implosion by $T_K$ \cite{GJS}. A similar relation is expected between the reductions of the universal hyperk\"ahler implosion by $T_K$ and the adjoint orbits of $G$ \cite{DKS,DDKS}. Let $\chi:\g\longrightarrow\tfr/W$ be the adjoint quotient. Given $a\in\tfr$, the fibre $\chi^{-1}(\chi(a))$ is called a \emph{Kostant variety}. It is a finite union of adjoint orbits of $G$ \cite{Kostant}. If $a$ is regular, i.e., if $\alpha(a)\neq0$ for every root $\alpha$, then $\chi^{-1}(\chi(a))$ is the single orbit $\Ad_G(a)$. If $a=0$, then it is the nilpotent cone. On the level of complex algebraic varieties, the Kostant varieties are the reductions of $\overline{T^*(G/U)}$ by $T$ \cite{DKS,DHK}.

	Write $a=a_2+ia_3$ with $a_2,a_3\in\tfr_K$, and set $(0,a)\coloneqq(0,a_2,a_3)\in\tfr_K^3$. Consider the hyperk\"ahler reduction
	\[
		\overline{T^*(G/U)}\slll{(0,a)}T_K\coloneqq\boldsymbol\mu_{T_K}^{-1}(0,a)/T_K.
	\]
	It follows from Section~\ref{sec:product} that this reduction is a stratified hyperk\"ahler space. Its strata are the connected components of the orbit-type pieces of the quotients $L\slll{(0,a)}T_K$, where $L$ ranges over the symplectic leaves of $\overline{T^*(G/U)}$. By \eqref{eq:simultaneous-moment-map}, one has $\chi\circ\mu_G=(\chi|_{\tfr})\circ\mu_T$. It follows that $\mu_G$ restricts to a $T_K$-invariant map from $\boldsymbol\mu_{T_K}^{-1}(0,a)$ to $\chi^{-1}(\chi(a))$. At the same time, each adjoint orbit in $\chi^{-1}(\chi(a))$ carries a hyperk\"ahler structure constructed by Biquard \cite{Biquard96,Biquard98} (see also \cite{Kovalev,KronheimerNilpotent}), for the inner product $-B_{\g}|_{\kk\times\kk}$ and the limiting triple $(0,-a_2,-a_3)$. The choice of residue is given in Section~\ref{subsec:metric-comparison}.

	\begin{introtheorem}[Sections~\ref{subsec:comparison-kostant} and~\ref{subsec:metric-comparison}]\label{intro:torus}
		Let $a\in\tfr$, and consider the map
		\[
			\overline{T^*(G/U)}\slll{(0,a)}T_K\longrightarrow\chi^{-1}(\chi(a)),\qquad [x]\longmapsto\mu_G(x).
		\]
		\begin{itemize}
			\item[\textup{(i)}] This map is a $K$-equivariant homeomorphism and an isomorphism of complex-analytic Poisson spaces in the distinguished complex structure. It identifies the hyperk\"ahler strata of the domain with the adjoint orbits in the codomain.
			\item[\textup{(ii)}] The map restricts to a hyperk\"ahler isometry from each stratum of $\overline{T^*(G/U)}\slll{(0,a)}T_K$ onto the corresponding adjoint orbit in $\chi^{-1}(\chi(a))$, equipped with Biquard's hyperk\"ahler structure.
		\end{itemize}
	\end{introtheorem}

	If $a$ is regular, Theorem~\ref{intro:torus} and the comparison in Section~\ref{subsec:metric-comparison} give a hyperk\"ahler isometry from $\overline{T^*(G/U)}\slll{(0,a)}T_K$ onto $\Ad_G(a)$ with Kronheimer's hyperk\"ahler structure \cite{KronheimerOrbits}. At $a=0$, one obtains all nilpotent orbits, with their hyperk\"ahler structures, as strata of a single torus reduction. For $K=SU(n)$, Dancer--Kirwan--Swann \cite{DKS} obtain the Kostant varieties as torus reductions of their universal implosion. For general $K$, Dancer--Kirwan--R\"oser \cite{DKR} obtain the Kostant varieties, with positive definite hyperk\"ahler metrics on their strata, as torus reductions of their candidate for the universal hyperk\"ahler implosion. In the algebraic setting, Bellamy--Gannon \cite{BellamyGannon} realize the nilpotent cone and all of its crepant projective partial resolutions as Hamiltonian reductions of $\overline{T^*(G/U)}$ by $T$ if $G$ is simply connected.

	Recall from Section~\ref{subsec:intro-implosion} that the symplectic reductions of $M_{\mathrm{impl}}$ by $T_K$ are the symplectic reductions of $M$ by $K$. In the hyperk\"ahler counterpart of this result, the Kostant varieties play the role of the coadjoint orbits of $K$. To formulate it, equip $\chi^{-1}(\chi(a))$ with the stratified hyperk\"ahler structure given by Theorem~\ref{intro:torus}. Its $K$-moment map sends $\mu_G(x)$ to $\boldsymbol\mu_K(x)$ for all $x\in\boldsymbol\mu_{T_K}^{-1}(0,a)$. We equip both sides of the map below with the stratified hyperk\"ahler structures obtained by reduction, as described in Proposition~\ref{prop:stages}.

	\begin{introtheorem}[Section~\ref{subsec:abelian}]\label{intro:abelian}
		Let $M$ be as in Theorem~\ref{intro:implosion}. For all $a\in\tfr$, the map
		\[
			M_{\mathrm{hkimpl}}\slll{(0,a)}T_K
			\longrightarrow
			\bigl(M\times\chi^{-1}(\chi(a))\bigr)\slll{0}K,\qquad
			[[m,x]]\longmapsto[m,\mu_G(x)]
		\]
		is an isomorphism of stratified hyperk\"ahler spaces.
	\end{introtheorem}

	If $a$ is regular, then the structure on the right-hand side is the usual one on the hyperk\"ahler reduction of the manifold $M\times\Ad_G(a)$. If $a=0$, then the right-hand side contains $M\slll{0}K$ as the closed subspace corresponding to the zero orbit in the nilpotent cone. Dancer--Kirwan--Swann \cite{DKS} observe both facts in the case of $K=SU(n)$. For regular $a$, Safronov \cite{Safronov} proves an analogue of Theorem~\ref{intro:abelian} in derived symplectic geometry. In Section~\ref{subsec:weyl-reductions}, we show that the Gelfand--Graev transformations identify the torus reductions of $M_{\mathrm{hkimpl}}$ at Weyl-conjugate values of the moment map.

	Theorems~\ref{intro:global} and~\ref{intro:implosion} give the universal hyperk\"ahler implosion and the hyperk\"ahler implosion of $M$ proposed by Dancer--Kirwan--Swann \cite{DKSTwistor}. Theorems~\ref{intro:torus} and~\ref{intro:abelian} describe their respective torus reductions. These four results hold for every compact, connected, semisimple Lie group $K$.

	\subsubsection*{The metric on $T^*(G/U)$}

	Suppose that $G$ is simply connected. The smallest $W$-invariant subset of $\overline{T^*(G/U)}$ containing $T^*(G/U)$ is the union of the Gelfand--Graev translates of $T^*(G/U)$. By a result of Gannon \cite{Gannon}, this union is the \emph{free-torus locus}
	\[
		\Q\coloneqq\bigl\{x\in\overline{T^*(G/U)}:\Stab_T(x)=\{1\}\bigr\}
		=\bigcup_{w\in W}\gamma_w(T^*(G/U)).
	\]
	As explained in Section~\ref{subsec:free-torus}, $\Q$ is a smooth, connected, Zariski-open, dense subset of $\overline{T^*(G/U)}$. The inclusions $T^*(G/U)\subset\Q\subset\overline{T^*(G/U)}_{\mathrm{sm}}$ can both be strict. In the case $G=SL_2$ of Section~\ref{subsec:rank-one-basic}, one has $T^*(G/U)=(\C^2\setminus\{0\})\times(\C^2)^*$, $\Q=\C^4\setminus\{0\}$, and $\overline{T^*(G/U)}=\C^4$. Write $g$ for the restriction to $\Q$ of the metric on the open leaf.

	The metric on the open leaf admits an explicit description along the zero section of $T^*(G/U)$. To formulate it, set $\afr\coloneqq i\tfr_K$ and $B_{\afr}\coloneqq B_{\g}|_{\afr\times\afr}$. Let $\Phi^+$ be the set of positive roots determined by $B$, and write $\rho^\vee$ for half the sum of the positive coroots. Let $\afr_+\subset\afr$ be the open positive Weyl chamber, and set $L_\alpha(r)\coloneqq B_{\g}(\alpha^\vee,r)$ for all $\alpha\in\Phi^+$ and $r\in\afr_+$, where $\alpha^\vee$ is the coroot of $\alpha$. It follows from Section~\ref{subsec:iwasawa} that for each $h\in\afr$, there is a unique element $r(h)\in\afr_+$ satisfying
	\[
		\frac12\sum_{\alpha\in\Phi^+}\alpha^\vee\log L_\alpha(r(h))=h.
	\]

	For $G=SL_n$, the isomorphism from $\overline{T^*(SL_n/U)}$ to the quiver variety of Dancer--Kirwan--Swann \cite{DKS} maps $\Q$ onto the open stratum of this variety. Gannon \cite{Gannon} expects this identification, and we prove it in Section~\ref{subsec:quiver-open}. Our last result includes a comparison of the two metrics on this stratum.

	\begin{introtheorem}[Sections~\ref{sec:DKS-comparison}--\ref{sec:completion} and~\ref{sec:leaf-twistors}]\label{intro:metric-properties}
		Suppose that $G$ is simply connected.
		\begin{itemize}
			\item[\textup{(i)}] The inclusion of $\Q$ in $\overline{T^*(G/U)}$ extends to a homeomorphism from the metric completion of $(\Q,g)$ onto the affinization. Let $d$ denote the completed distance. The function $F\coloneqq\tfrac12d(o,\cdot)^2$ is continuous and plurisubharmonic on the affinization, and restricts to a smooth K\"ahler potential for the distinguished complex structure on each symplectic leaf.
			\item[\textup{(ii)}] The restriction of $F$ to the zero section $G/U$ is given by
			\[
				F(k\exp(h)U)=B_{\afr}(\rho^\vee,r(h))
			\]
			for all $k\in K$ and $h\in\afr$. It is a K\"ahler potential for the metric induced by $g$ on $G/U$.
			\item[\textup{(iii)}] Suppose that $G=SL_n$ and that $B_{\g}$ is the trace pairing. Choose coordinates in which $B$ is upper triangular, $T$ is diagonal, and $K=SU(n)$. The identification of $\Q$ with the open stratum of the universal hyperk\"ahler implosion of Dancer--Kirwan--Swann \cite{DKS} given in Section~\ref{subsec:quiver-open} is an isometry.
		\end{itemize}
	\end{introtheorem}

	Part~\textup{(i)} relates the hyperk\"ahler structures on the different leaves, as their K\"ahler potentials are restrictions of a single continuous function. On $\Q$, one has $F=\tfrac12g(E,E)$, where $E$ generates $s\mapsto\delta_{e^s}$, and $\delta_t^*g=t^2g$ for all $t>0$. In Section~\ref{sec:main-theorem}, we also show that the circle action rotating the cotangent fibres is isometric. It follows from the uniqueness in the Feix--Kaledin construction \cite{Feix,FeixCircle,Kaledin} that the Feix--Kaledin metric associated to the K\"ahler metric in \textup{(ii)} extends to all of $T^*(G/U)$.

	The K\"ahler metric in \textup{(ii)} need not coincide with the one induced on $G/U$ by the universal symplectic implosion. For instance, let $G=SL_3$ with $B$ upper triangular, $K=SU(3)$, and $B_{\g}$ the trace pairing. Given $bU\in G/U$, write $v\coloneqq be_1$ and $w\coloneqq be_1\wedge be_2$. The calculation in Section~\ref{subsec:base-positivity} gives $\sqrt{\|v\|^2+\|w\|^2}$ for the potential in \textup{(ii)}, while the K\"ahler structure of Guillemin--Jeffrey--Sjamaar \cite{GJS} has potential $\tfrac12(\|v\|^2+\|w\|^2)$.

	By \textup{(iii)}, our construction recovers the metric of Dancer--Kirwan--Swann on the open stratum of the universal hyperk\"ahler implosion for $SU(n)$. Their work on hypertoric geometry and twistor spaces \cite{DKSHypertoric,DKSTwistor} relates this implosion to the arrangement of root hyperplanes of $SL_n$. The analogous arrangement for $G$ enters our construction of the twistor space.

	\subsection{Idea of the proof}
	\label{subsec:intro-proof}

	The proof of Theorem~\ref{intro:global} has three steps, which we outline for simply connected $G$.

	The first step is to construct the metric on a dense open subset of $\Q$ by means of twistor theory \cite{HKLR,MayrandTwistor}. The conical action and the Gelfand--Graev transformation associated to the longest element of $W$ allow us to glue two copies of $\Q\times\C$. The resulting complex manifold fibres holomorphically over $\PP^1$. A hyperk\"ahler metric is then obtained from real sections of this fibration, i.e., sections invariant under an antiholomorphic involution covering the antipodal map, whose normal bundles are direct sums of copies of $\OO(1)$. We construct real sections from solutions of Nahm's equations on $[0,\infty)$ whose limits $\tau_1,\tau_2,\tau_3$ at infinity lie in $\tfr_K$, and for which $\tau_2+i\tau_3$ lies on no root hyperplane. The hyperk\"ahler geometry of adjoint orbits \cite{KronheimerOrbits,Biquard98} determines their normal bundles up to an extension of $\tfr^*\otimes\OO(2)$ by $\tfr\otimes\OO$. The two bundles in this extension account for the torus directions lost in passing to the adjoint orbits. We show that the extension class is represented by the difference $R_G(q)-\mathsf L$ of two symmetric operators on $\afr$. The first is given by an explicit formula in terms of the positive roots and the triple $q\coloneqq(i\tau_1,i\tau_2,i\tau_3)$. The second is a Dirichlet scattering operator for the linearized Nahm equations, which compares the asymptotics at infinity of solutions vanishing at the endpoint. The normal bundle has the required form if this difference is invertible. In Section~\ref{subsec:sharp-scattering}, we prove the stronger statement that
	\[
		R_G(q)-\mathsf L>0.
	\]
	The estimate is sharp. For a solution with a pole at the endpoint, the corresponding scattering operator $\mathsf L_0$ satisfies $\mathsf L_0\leq R_G(q)$, with equality if the residue is principal. For $K=U(n)$, this equality corresponds to Bielawski's description of the Gibbons--Manton metric in terms of Nahm's equations \cite{BielawskiGM}. The sections then determine a metric, and its positivity follows from that of the K\"ahler metric on the zero section.

	The second step is to extend the metric to the smooth locus of $\overline{T^*(G/U)}$. The estimate above applies to the sections through points $x\in\Q$ for which $\mu_T(x)$ lies on no root hyperplane. To extend the metric across the root hyperplanes, we use the function $F$, which is a K\"ahler potential where the metric has been constructed. The main estimate of Section~\ref{subsec:radius} bounds $F$ above and below by positive multiples of a homogeneous function on the affinization, uniformly up to the root hyperplanes. This estimate allows us to construct a singular K\"ahler--Einstein metric on a projective variety associated to $\overline{T^*(G/U)}$, and the regularity theorem of Berman, Boucksom, Eyssidieux, Guedj, and Zeriahi \cite{BBEGZ} allows us to extend the hyperk\"ahler metric.

	The third step is to equip the symplectic leaves in the singular locus of $\overline{T^*(G/U)}$ with hyperk\"ahler structures. On the dense open subset considered in the first step, there is an isometric action of $SU(2)$ rotating the three K\"ahler forms. We identify the affinization with the metric completion of $\Q$ and extend the action of $SU(2)$ to this completion. The main difficulty is to show that this action preserves each symplectic leaf. Its orbits then provide real sections of the twistor space of each leaf, and thereby a hyperk\"ahler structure on the leaf. Its positivity follows from the fact that $F$ restricts to a K\"ahler potential.

	\subsection{Relation to other work}
	\label{subsec:intro-related}

	We now compare our results with earlier work on the affinization $\overline{T^*(G/U)}$, on Coulomb branches, and on hyperk\"ahler metrics on cotangent bundles.

	\subsubsection*{Symplectic singularities}
	The Ginzburg--Kazhdan conjecture \cite{GinzburgKazhdan} asserts that $\overline{T^*(G/U)}$ has symplectic singularities in the sense of Beauville \cite{Beauville}. Jia \cite{Jia} proves this conjecture for $G=SL_n$, while Gannon \cite{Gannon} establishes the stronger result that $\overline{T^*(G/U)}$ has conical symplectic singularities for every connected complex semisimple group $G$. Fu--Liu \cite{FuLiu} give a geometric proof of the Ginzburg--Kazhdan conjecture and show more generally that $\overline{T^*(G/H)}$ has symplectic singularities for every quasi-affine horospherical homogeneous space $G/H$. By results of Kaledin \cite{KaledinLeaves}, the symplectic leaves of $\overline{T^*(G/U)}$ are smooth, locally closed algebraic subvarieties.

	The canonical holomorphic symplectic form on $T^*(G/U)$ has weight two with respect to the conical $\C^\times$-action $\delta$ on $\overline{T^*(G/U)}$, which is considered by Gannon \cite{Gannon}. This suggests that the subgroup $\R_{>0}\subset\C^\times$ should act by homotheties of a compatible hyperk\"ahler metric. For simply connected $G$, this holds for the metric on $\Q$, as noted after Theorem~\ref{intro:metric-properties}. One would then like to recover $\overline{T^*(G/U)}$ as a metric completion, and to relate the metrics on the different leaves. Both are achieved in Theorem~\ref{intro:metric-properties}\textup{(i)}, where the metrics on the leaves have K\"ahler potentials given by restrictions of a single continuous function.

	\subsubsection*{The Gelfand--Graev action}
	S.~Gelfand and M.~Graev construct an action of $W$ on the algebra of differential operators on $G/U$ \cite{BBP,GinzburgKazhdan}. The Gelfand--Graev action on $\overline{T^*(G/U)}$ is its quasi-classical counterpart. The Gelfand--Graev transformations need not preserve $T^*(G/U)$. For $G=SL_n$, Wang \cite{Wang} identifies the Weyl group transformations on the quiver variety of Dancer--Kirwan--Swann with the Gelfand--Graev transformations. In arbitrary Lie type, Theorem~\ref{intro:global} shows that each Gelfand--Graev transformation restricts to a hyperk\"ahler isometry between the corresponding leaves.

	\subsubsection*{Coulomb branches}
	For $G=SL_n$, the Gelfand--Graev action also admits a description in terms of Coulomb branches. Dancer--Hanany--Kirwan \cite{DHK} propose that the universal hyperk\"ahler implosion for $SU(n)$ is the Coulomb branch of a quiver $Q_n$ in the sense of Braverman--Finkelberg--Nakajima \cite{BFN}. The quiver has a chain of vertices of dimensions $1,2,\ldots,n-1$ and $n$ additional one-dimensional vertices, each joined to the last vertex of the chain. Gannon--Williams \cite{GW} identify the Rees algebra of differential operators on $SL_n/U$ with the quantized Coulomb-branch algebra of $Q_n$. Specialization at $\hbar=0$ gives a Poisson isomorphism
	\[
		\overline{T^*(SL_n/U)}\cong\mathcal M_C(Q_n),
	\]
	where $\mathcal M_C(Q_n)$ is the Coulomb branch of $Q_n$ described in Section~\ref{subsec:coulomb-branches}. Under this isomorphism, the Gelfand--Graev action of $S_n$ is given by permutations of the $n$ additional vertices \cite{GW}.

	Coulomb branches are expected to carry hyperk\"ahler metrics on their smooth loci, although the algebraic construction of Braverman--Finkelberg--Nakajima \cite{BFN} does not provide such metrics. Weekes \cite{Weekes} proves that Coulomb branches of quivers without loops or multiple edges have symplectic singularities, and Bellamy \cite{Bellamy} establishes this for all Coulomb branches of cotangent type. By Theorem~\ref{intro:global}, the Poisson isomorphism of Gannon--Williams endows $\mathcal M_C(Q_n)$ with a stratified hyperk\"ahler structure for which permutations of the $n$ additional vertices act by automorphisms. Coulomb-branch descriptions of the universal hyperk\"ahler implosions in the remaining classical Lie types are proposed by Dancer--Hanany--Kirwan \cite{DHK} in type~$D$, and by Bourget--Dancer--Grimminger--Hanany--Kirwan--Zhong \cite{Orthosymplectic} in types~$B$, $C$, and~$D$. Theorem~\ref{intro:global} gives the universal hyperk\"ahler implosions in these types independently of the conjectural descriptions.

	Partial implosions associated to parabolic subgroups also occur in this context \cite{PartialImplosions}. If $P\subset G$ is a parabolic subgroup with unipotent radical $U_P$, Gannon--Webster \cite{GannonWebster} realize $\overline{T^*(G/U_P)}$ as a Coulomb branch for $G=GL_n$ and $G=SL_n$. The case of $SL_n$ was conjectured in \cite{PartialImplosions}. Dancer--Grimminger--Martens--Zhong \cite{DGMZ} propose magnetic quivers for complex-symplectic contraction spaces. Dancer--Kirwan--Martens \cite{DKM} interpret implosion and contraction in terms of composition in the category of Moore--Tachikawa \cite{MooreTachikawa}. In \cite{CLM}, Loizides and the authors relate a Zariski-open, dense subset of $T^*(G/U_P)$ to equivariant Slodowy slices. If $P$ belongs to a certain class of parabolic subgroups, then this subset inherits a compatible hyperk\"ahler structure from Bielawski's metric on such a slice. The present paper concerns the case in which $P$ is a Borel subgroup.

	\subsubsection*{Hyperk\"ahler metrics on cotangent bundles}
	Feix and Kaledin \cite{Feix,Kaledin} independently construct a hyperk\"ahler metric on a neighbourhood of the zero section in the cotangent bundle of a real-analytic K\"ahler manifold. Dancer--Kirwan--Swann \cite{DKS} apply Feix's theorem to the K\"ahler structure on $G/U$ given by symplectic implosion, and obtain a hyperk\"ahler metric near the zero section of $T^*(G/U)$. Global metrics are known for cotangent bundles of complex projective spaces \cite{Calabi}, Hermitian symmetric spaces of compact type \cite{BiquardGauduchon}, flag varieties \cite{Biquard96}, and complex semisimple groups \cite{KronheimerCotangent}. Abasheva \cite[Theorem~3.4]{Abasheva} shows that the Feix--Kaledin metric is defined on the whole cotangent bundle of the open stratum of a K\"ahler quotient of a unitary representation, if the action is generically free. If the quotient is smooth, then the metric completion is a stratified hyperk\"ahler space \cite[Theorem~3.10]{Abasheva}. For the basic affine space, the problem is to find a $K\times T_K$-invariant real-analytic K\"ahler metric on $G/U$ for which the Feix--Kaledin metric extends to all of $T^*(G/U)$. If $G$ is simply connected, then the K\"ahler metric in Theorem~\ref{intro:metric-properties}\textup{(ii)} has this property, as explained after that theorem. The extension is the restriction to $T^*(G/U)$ of the hyperk\"ahler metric on the open leaf of $\overline{T^*(G/U)}$.

	\subsection{Organization}
	\label{subsec:intro-organization}

	Section~\ref{sec:preliminaries} recalls the necessary facts about $\overline{T^*(G/U)}$ and the Gelfand--Graev action. In Section~\ref{sec:kahler-base}, we construct the K\"ahler metric on $G/U$. Sections~\ref{sec:twistor}--\ref{sec:global-reconstruction} are devoted to the first step of the proof of Theorem~\ref{intro:global}. We construct the twistor space in Section~\ref{sec:twistor} and its real sections in Section~\ref{sec:global-real-lines}. Section~\ref{sec:normal-bundles} determines their normal bundles. This allows us to construct the metric on a dense open subset of $\Q$ in Section~\ref{sec:global-reconstruction} and to compare it with that of Dancer--Kirwan--Swann in Section~\ref{sec:DKS-comparison}. The second step is the subject of Section~\ref{sec:main-theorem}. Sections~\ref{sec:completion}--\ref{sec:leaf-twistors} are devoted to the third step, and complete the proofs of Theorems~\ref{intro:global} and~\ref{intro:metric-properties}. We assume that $G$ is simply connected from Section~\ref{sec:preliminaries} up to Section~\ref{subsec:central-quotients}, where this assumption is removed. Section~\ref{subsec:coulomb-branches} concerns Coulomb branches in type $A$.

	Our attention then turns to reduction. Section~\ref{sec:product} treats the product of a hyperk\"ahler manifold and $\overline{T^*(G/U)}$. This leads to the proof of Theorem~\ref{intro:torus} in Sections~\ref{sec:torus} and~\ref{sec:orbit-metrics}. We prove Theorems~\ref{intro:implosion} and~\ref{intro:abelian} in Section~\ref{sec:implosion}.

    \subsection*{Acknowledgements} We thank Yiannis Loizides for fruitful discussions and his interest in this work. P.C. was supported by the National Science Foundation (NSF) Grant DMS-2454103 and Simons Foundation Grant MP-TSM-00002292. M.M. acknowledges support from a Discovery Grant (RGPIN-2023-04587) from the Natural Sciences and Engineering Research Council of Canada (NSERC).
    
	\section{Lie-theoretic preliminaries}
	\label{sec:preliminaries}

	In this section, we describe the open subset of the affinization of the cotangent bundle of the basic affine space on which we construct our hyperk\"ahler metric. Sections~\ref{subsec:cotangent-basic} and~\ref{subsec:affinization} introduce the cotangent bundle, its affinization, and the two moment maps on these varieties. In Section~\ref{subsec:free-torus}, the Gelfand--Graev action of Section~\ref{subsec:gelfand-graev} is used to cover the free-torus locus by translates of the cotangent bundle. Section~\ref{subsec:regular-chart} gives coordinates over regular Cartan values. The case $G=SL_2$ in Section~\ref{subsec:rank-one-basic} illustrates the distinction between the cotangent bundle, the free-torus locus, and the affinization.

	\subsection{The cotangent bundle of the basic affine space}
	\label{subsec:cotangent-basic}

	Let $G$ be a connected, simply connected, complex semisimple Lie group. The assumption that $G$ is simply connected remains in force until Section~\ref{subsec:central-quotients}, where it is removed. If $G$ is trivial, then $\Q=\overline{T^*(G/U)}$ is a point, and Theorems~\ref{thm:main-introduction} and~\ref{thm:global-implosion} hold with zero potential and trivial actions. We therefore assume that $G$ has positive rank. Fix a Borel subgroup $B\subset G$ and a maximal torus $T\subset B$. We have $B=TU$, where $U$ is the unipotent radical of $B$. Write $\g\coloneqq\Lie(G)$, $\bfr\coloneqq\Lie(B)$, $\tfr\coloneqq\Lie(T)$, and $\ufr\coloneqq\Lie(U)$. Let $\Phi\subset\tfr^*$ be the root system of $(G,T)$, $\Phi^+$ the set of positive roots determined by $B$, and $W\coloneqq N_G(T)/T$ the Weyl group. We write $\Phi^-\coloneqq-\Phi^+$ and use $\alpha>0$ and $\alpha<0$ to indicate that $\alpha\in\Phi^+$ and $\alpha\in\Phi^-$, respectively. Each $\alpha\in\Phi$ determines a root space $\g_\alpha\subset\g$, a coroot $\alpha^\vee\in\tfr$, and a reflection $s_\alpha\in W$.

	Choose a maximal compact subgroup $K\subset G$ such that $T_K\coloneqq T\cap K$ is a maximal torus of $K$. Set $\kk\coloneqq\Lie(K)$ and $\afr\coloneqq i\Lie(T_K)\subset\tfr$, so that $\tfr=\afr\otimes_{\R}\C$. Fix a $G$-invariant, non-degenerate complex bilinear form $B_{\g}$ on $\g$ whose restriction to $\kk$ is negative definite. Its restriction to $\afr$ is then positive definite. We use $B_{\g}$ to identify $\g$ with $\g^*$ and $\tfr$ with $\tfr^*$. Given a subset $S\subset\g$, we denote its centralizers in $G$ and $\g$ by $Z_G(S)$ and $Z_{\g}(S)$, respectively. We employ analogous notation for $K$ and $\kk$, and write $Z(\mathfrak h)$ for the centre of a Lie algebra $\mathfrak h$.

	Let $\theta$ denote the conjugation of $G$ with respect to $K$ and the induced conjugation of $\g$. For each $\alpha\in\Phi^+$, choose $e_\alpha\in\g_\alpha$ and $f_\alpha\in\g_{-\alpha}$ satisfying
	\[
	\theta(e_\alpha)=-f_\alpha\quad\text{and}\quad [e_\alpha,f_\alpha]=\alpha^\vee.
	\]
	Such a choice exists because $[e,-\theta(e)]$ is a positive real multiple of $\alpha^\vee$ for each $0\ne e\in\g_\alpha$. The choices for the simple roots constitute a \emph{pinning compatible with $K$}, i.e., for each simple root $\alpha$, the homomorphism $\iota_\alpha:SL_2\longrightarrow G$ determined by the triple $(e_\alpha,\alpha^\vee,f_\alpha)$ maps $SU(2)$ into $K$.

	The \emph{basic affine space} of $G$ is the smooth quasi-affine variety $G/U$. The natural projection $G/U\longrightarrow G/B$ endows $G/U$ with the structure of a principal $T$-bundle. The annihilator of $\ufr$ in $\g^*$ identifies with $\bfr$ under $B_{\g}$. This gives an isomorphism of vector bundles over $G/U$
	\begin{equation}\label{eq:cotangent-description}
		T^*(G/U)\cong G\times_U\bfr,
	\end{equation}
	where the right action of $U$ on $G\times\bfr$ is given by $(g,y)\cdot u=(gu,\Ad_{u^{-1}}y)$. We write $[g,y]$ for the class of $(g,y)$ in $G\times_U\bfr$. If $x=gU\in G/U$, we also write $[x,0]$ for the zero covector $[g,0]$ at $x$.

	Under \eqref{eq:cotangent-description}, the one-form $B_{\g}(y,g^{-1}dg)$ on $G\times\bfr$ induces the tautological holomorphic one-form $\lambda$ on $T^*(G/U)$. Our convention for the canonical holomorphic symplectic form is
	\begin{equation}\label{eq:canonical-symplectic}
		\Omega_{T^*(G/U)}=-d\lambda.
	\end{equation}
	The left $G$-action and the right $T$-action on $G/U$ lift to commuting Hamiltonian actions on $T^*(G/U)$. In terms of \eqref{eq:cotangent-description}, these actions are given by
	\[
		h\cdot[g,y]=[hg,y]\quad\text{and}\quad [g,y]\cdot t=[gt,\Ad_{t^{-1}}y],
	\]
	for all $h\in G$, $t\in T$, and $[g,y]\in G\times_U\bfr$. For an action of a Lie group $H$ on a manifold $M$ and an element $\xi\in\Lie(H)$, we denote the corresponding fundamental vector field on $M$ by $\xi_M$. Its value at $x\in M$ is
	\[
	\left.\frac{d}{dt}\right|_{t=0}\exp(t\xi)\cdot x\quad\text{or}\quad
	\left.\frac{d}{dt}\right|_{t=0}x\cdot\exp(t\xi),
	\]
	according to whether $H$ acts on the left or on the right, respectively. On a symplectic manifold $(M,\Omega_M)$, we use the conventions $\iota_{X_f}\Omega_M=df$, $\{f,g\}=X_f(g)$, and $d\langle\mu,\xi\rangle=\iota_{\xi_M}\Omega_M$ for a moment map $\mu$. In particular, $\{p_i,q_j\}=\delta_{ij}$ in the cotangent coordinates of Section~\ref{subsec:coulomb-branches}. Our Poisson bracket is the negative of that used by the second author in the proof of \cite[Lemma~3.4.16]{MayrandThesis}. The moment maps for the left $G$-action and the right $T$-action on $T^*(G/U)$ are given by
	\begin{equation}\label{eq:moment-maps}
		\mu_G([g,y])=\Ad_g y\quad\text{and}\quad \mu_T([g,y])=\pr_{\tfr}(y),
	\end{equation}
	respectively, where $\pr_{\tfr}:\bfr=\tfr\oplus\ufr\longrightarrow\tfr$ denotes projection along $\ufr$. The right $T$-action on $T^*(G/U)$ is free, as it is free on $G/U$. Note also that $\dim_{\C}T^*(G/U)=2(|\Phi^+|+\rk G)=\dim_{\C}G+\rk G$.

	\subsection{The affinization}
	\label{subsec:affinization}

	Let $\C[X]\coloneqq\Gamma(X,\OO_X)$ denote the ring of regular functions on a complex algebraic variety $X$. The affinizations of $G/U$ and $T^*(G/U)$ are
	\[
		\overline{G/U}\coloneqq\Spec\C[G/U]\quad\text{and}\quad \overline{T^*(G/U)}\coloneqq\Spec\C[T^*(G/U)].
	\]
	We have $\C[G/U]=\C[G]^U$ and $\C[T^*(G/U)]=(\C[G]\otimes\C[\bfr])^U$. Let $P_+$ denote the set of dominant integral weights and $V_\lambda$ the irreducible $G$-module of highest weight $\lambda\in P_+$. We denote the representation of $G$ on $V_\lambda$ by $\rho_\lambda$ and use the same notation for the induced representation of $\g$. By the algebraic Peter--Weyl theorem, $\C[G/U]\cong\bigoplus_{\lambda\in P_+}V_\lambda^*$ as a $G$-module, and this ring is finitely generated.
	The algebra $\C[T^*(G/U)]$ is finitely generated \cite[Section~3.6]{GinzburgRiche}, \cite[Lemma~2.2]{Gannon}. Since $G/U$ and $T^*(G/U)$ are quasi-affine, the affinization morphisms $G/U\hookrightarrow\overline{G/U}$ and $T^*(G/U)\hookrightarrow\overline{T^*(G/U)}$ are open embeddings, so that $\overline{T^*(G/U)}$ is an irreducible affine variety of dimension $\dim_{\C}G+\rk G$.

	The cotangent projection $T^*(G/U)\longrightarrow G/U$ induces a morphism
	\begin{equation}\label{eq:affine-projection}
		\overline\pi:\overline{T^*(G/U)}\longrightarrow\overline{G/U}.
	\end{equation}
	Gannon \cite[Proposition~4.3]{Gannon} identifies the inverse image of the smooth locus of $\overline{G/U}$ under $\overline\pi$ with the cotangent bundle of that locus. Restricting this canonical identification to $G/U$ gives
	\begin{equation}\label{eq:preimage-basic-affine}
		\overline\pi^{-1}(G/U)=T^*(G/U).
	\end{equation}

	The canonical holomorphic symplectic form on $T^*(G/U)$ endows $\C[T^*(G/U)]$ with a Poisson bracket, making $\overline{T^*(G/U)}$ an affine Poisson variety. The left $G$-action and right $T$-action extend to Hamiltonian Poisson actions on $\overline{T^*(G/U)}$, whose moment maps we still denote by $\mu_G$ and $\mu_T$.
	The two moment maps are related through the adjoint quotient, which we write as $\chi:\g\longrightarrow\tfr/W$ by means of the Chevalley isomorphism. Every $y\in\bfr$ has the same image under $\chi$ as $\pr_{\tfr}(y)$, so \eqref{eq:moment-maps} gives $\chi\circ\mu_G=(\chi|_{\tfr})\circ\mu_T$ on $T^*(G/U)$ and hence on its affinization. We obtain a morphism
	\begin{equation}\label{eq:simultaneous-moment-map}
		(\mu_G,\mu_T):\overline{T^*(G/U)}\longrightarrow\g\times_{\tfr/W}\tfr.
	\end{equation}
	Pullback along \eqref{eq:simultaneous-moment-map} gives a surjection
	\[
	\C[\g\times_{\tfr/W}\tfr]\longrightarrow\C[T^*(G/U)]^T,
	\]
	where the invariants are taken with respect to the right $T$-action. Surjectivity is the weight-zero case of \cite[Lemma~2.2]{Gannon}. In particular, the components of the two moment maps generate the invariant ring and separate the closed $T$-orbits, as each fibre of an affine quotient by a reductive group contains a unique closed orbit \cite[Section~2.4.1]{MayStrat}.

	Gannon \cite[Theorems~1.1 and~1.2]{Gannon} proves that $\overline{T^*(G/U)}$ has conical symplectic singularities, is $\mathbb Q$-factorial, and has terminal singularities. In particular, it is normal.

	\subsection{The Gelfand--Graev action}
	\label{subsec:gelfand-graev}

	Let $X$ be an affine Poisson variety and $\operatorname{Aut}_{\mathrm{Pois}}(X)$ the group of algebraic automorphisms of $X$ whose pullbacks preserve the Poisson bracket on $\C[X]$. Ginzburg--Riche \cite[Sections~3.2, 3.6, and~5.5]{GinzburgRiche} and Ginzburg--Kazhdan \cite[Sections~1.3 and~5.4]{GinzburgKazhdan} construct an algebraic action of $W$ on $\overline{T^*(G/U)}$,
	\[
		\gamma:W\longrightarrow\operatorname{Aut}_{\mathrm{Pois}}(\overline{T^*(G/U)}),\qquad w\longmapsto\gamma_w,
	\]
	called the \emph{quasi-classical Gelfand--Graev action}. To specify this action on the affinization of $T^*(G/U)$, we use the pinning of Section~\ref{subsec:cotangent-basic} and the standard determinant form on the copy of $\C^2$ associated with each $\iota_\alpha$ \cite[Example~B.2.1]{GinzburgRiche}. In Section~\ref{subsec:conical}, we use these choices to describe the action of the simple reflections.
	The Gelfand--Graev action commutes with the left $G$-action and combines with the right $T$-action to give an action of $T\rtimes W$. More explicitly, let $r_t$ denote right translation by $t\in T$. Each $w\in W$ satisfies
	\begin{equation}\label{eq:weyl-torus}
		\gamma_w\circ r_t\circ\gamma_w^{-1}=r_{w(t)}.
	\end{equation}
	The effect of $\gamma_w$ on the two moment maps is given by
	\begin{equation}\label{eq:weyl-moment}
		\mu_G\circ\gamma_w=\mu_G\quad\text{and}\quad \mu_T\circ\gamma_w=w\circ\mu_T.
	\end{equation}
	In general, the transformations $\gamma_w$ do not preserve $T^*(G/U)\subset\overline{T^*(G/U)}$, and they need not arise from automorphisms of $G/U$.

	\subsection{The free-torus locus}
	\label{subsec:free-torus}

	The right $T$-action is free on $T^*(G/U)$ and hence, by \eqref{eq:weyl-torus}, on each translate $\gamma_w(T^*(G/U))$.

	\begin{definition}\label{def:free-locus}
		Let $\Stab_T(x)\coloneqq\{t\in T:x\cdot t=x\}$ denote the stabilizer of $x\in\overline{T^*(G/U)}$ in $T$. The \emph{free-torus locus} is the subset of $\overline{T^*(G/U)}$ on which the right $T$-action is free, i.e.,
		\[
			\Q\coloneqq\{x\in\overline{T^*(G/U)}:\Stab_T(x)=\{1\}\}.
		\]
	\end{definition}

	\begin{proposition}\label{prop:free-locus}
		The free-torus locus $\Q$ has the following properties.
		\begin{enumerate}[label=\textup{(\roman*)}]
			\item It is a smooth, connected, Zariski-open, dense subset of $\overline{T^*(G/U)}$ containing $T^*(G/U)$.
			\item The Weyl translates of $T^*(G/U)$ cover $\Q$, i.e.,
			\begin{equation}\label{eq:weyl-cover}
				\Q=\bigcup_{w\in W}\gamma_w(T^*(G/U)).
			\end{equation}
			\item The canonical holomorphic symplectic form on $T^*(G/U)$ extends uniquely to a holomorphic symplectic form $\Omega_{\Q}$ on $\Q$. Every $\gamma_w$ restricts to a holomorphic symplectomorphism of $\Q$.
		\end{enumerate}
	\end{proposition}

	\begin{proof}
		Part~\textup{(ii)} is \cite[Proposition~5.19]{Gannon} combined with \eqref{eq:preimage-basic-affine}. As $\overline{T^*(G/U)}$ is irreducible, \textup{(i)} follows. The $\gamma_w$ preserve the Poisson bracket, so the symplectic forms transported from $T^*(G/U)$ to its Weyl translates agree on the overlaps in \eqref{eq:weyl-cover}, which gives~\textup{(iii)}.
	\end{proof}

	We regard $T^*(G/U)$ and all its Weyl translates as open holomorphic symplectic submanifolds of $(\Q,\Omega_{\Q})$. Our first aim is to find a hyperk\"ahler metric on $\Q$ whose holomorphic symplectic form in the given complex structure is $\Omega_{\Q}$. Its restriction to $T^*(G/U)$ then has holomorphic symplectic form $\Omega_{T^*(G/U)}$.

	\subsection{The regular-semisimple chart}
	\label{subsec:regular-chart}

	Real twistor sections over regular Cartan values will be constructed in the following coordinates. Set
	\[
	\tfr^{\reg}\coloneqq\{a\in\tfr:\alpha(a)\neq 0\text{ for every }\alpha\in\Phi\}.
	\]
	For each $a\in\tfr^{\reg}$, conjugation induces an isomorphism $U\longrightarrow a+\ufr$, $u\mapsto\Ad_u a$. Every $y\in\bfr$ with $\pr_{\tfr}(y)\in\tfr^{\reg}$ is therefore $U$-conjugate to a unique element of $\tfr^{\reg}$, namely $\pr_{\tfr}(y)$. Setting
	\[
	T^*(G/U)_{\reg}\coloneqq\bigl(\mu_T|_{T^*(G/U)}\bigr)^{-1}(\tfr^{\reg}),
	\]
	we obtain from \eqref{eq:cotangent-description} an isomorphism
	\begin{equation}\label{eq:regular-chart}
		G\times\tfr^{\reg}\xrightarrow{\ \sim\ }T^*(G/U)_{\reg},\qquad (g,a)\longmapsto[g,a].
	\end{equation}
	In these coordinates, $\mu_G(g,a)=\Ad_g a$, $\mu_T(g,a)=a$, and $(g,a)\cdot t=(gt,a)$ for all $t\in T$. The open subset in \eqref{eq:regular-chart} omits the points of $\Q$ over singular Cartan values, that is, the points whose images under $\mu_T$ lie on root hyperplanes. The metric is extended across these points in Section~\ref{sec:main-theorem}.

	For $a\in\tfr$, we write $G_a\coloneqq Z_G(a)$ and $\g_a\coloneqq Z_{\g}(a)$.

	\subsection{The case \texorpdfstring{$G=SL_2$}{G=SL2}}
	\label{subsec:rank-one-basic}

	Suppose that $G=SL_2$. We have $G/U\cong\C^2\setminus\{0\}$, whence $T^*(G/U)\cong(\C^2\setminus\{0\})\times(\C^2)^*$ and $\overline{T^*(G/U)}\cong\C^2\times(\C^2)^*$. The torus $T\cong\C^\times$ acts with weight $1$ on the first factor of $\C^2\times(\C^2)^*$ and weight $-1$ on the second. Only the origin has a non-trivial stabilizer, so that
	\[
	\Q=\C^4\setminus\{0\}.
	\]
	The points of $\Q$ outside $T^*(G/U)$ are precisely the pairs with zero base coordinate and non-zero cotangent coordinate. The canonical holomorphic symplectic form on $T^*(G/U)$ extends to all of $\C^4$, while the construction of Sections~\ref{sec:twistor}--\ref{sec:global-reconstruction} takes place on $\Q$. In type $A$, the hyperk\"ahler implosion of Dancer--Kirwan--Swann \cite{DKS} gives another description of the affinization.

	\section{A K\"ahler metric on the basic affine space}
	\label{sec:kahler-base}

	The zero section $G/U\subset T^*(G/U)$ is complex Lagrangian with respect to $\Omega_{T^*(G/U)}$. A compatible hyperk\"ahler metric on a neighbourhood of the zero section restricts to a K\"ahler metric on $G/U$. Conversely, the Feix--Kaledin theorem \cite{Feix,Kaledin} associates a canonical hyperk\"ahler germ along the zero section to each real-analytic K\"ahler metric on $G/U$. The goal of this section is to determine the K\"ahler metric on $G/U$ that arises in our construction.
	Its potential is the Legendre transform of a strictly convex function on the open positive Weyl chamber, defined in Section~\ref{subsec:iwasawa} in terms of the positive roots of $G$. In Section~\ref{subsec:base-positivity}, we prove that this Legendre transform is indeed a K\"ahler potential, and Remark~\ref{rem:GJS-comparison} compares the resulting metric with that obtained by symplectic implosion \cite{GJS}. We recover the same K\"ahler form from the real twistor lines through the zero section in Section~\ref{subsec:zero-section-lines}. In type $A$, Section~\ref{sec:DKS-comparison} identifies it with the restriction of the Dancer--Kirwan--Swann K\"ahler form \cite{DKS}.

	\subsection{Iwasawa coordinates and a convex function}
	\label{subsec:iwasawa}

	The Iwasawa decomposition $G=K\exp(\afr)U$ gives a real-analytic identification
	\begin{equation}\label{eq:iw-coordinates}
		K\times\afr\xrightarrow{\ \sim\ }G/U,\qquad (k,h)\longmapsto k\exp(h)U.
	\end{equation}
	The potential will be a function of $h$ alone.

	Set $B_{\afr}\coloneqq B_{\g}|_{\afr\times\afr}$ and let $\afr_+$ be the open positive Weyl chamber in $\afr$. For each $\alpha\in\Phi$, let $\alpha^\sharp\in\afr$ be the $B_{\afr}$-dual of $\alpha$, so that $\alpha^\vee=c_\alpha\alpha^\sharp$ with $c_\alpha=2/B_{\afr}(\alpha^\sharp,\alpha^\sharp)>0$. The factor $c_\alpha$ accounts for the different root lengths in the non-simply-laced cases. Write $L_\alpha(z)\coloneqq B_{\g}(\alpha^\vee,z)=c_\alpha\alpha(z)$ for all $z\in\tfr$, and set $\rho^\vee\coloneqq\frac12\sum_{\alpha\in\Phi^+}\alpha^\vee$. As $L_\alpha>0$ on $\afr_+$ for each $\alpha\in\Phi^+$, we may define
	\begin{equation}\label{eq:root-entropy}
		\Psi(r)\coloneqq\frac12\sum_{\alpha\in\Phi^+}\bigl(L_\alpha(r)\log L_\alpha(r)-L_\alpha(r)\bigr),\qquad r\in\afr_+.
	\end{equation}
	The gradient of $\Psi$ with respect to $B_{\afr}$ and the Hessian of $\Psi$ are given by
	\begin{align}
		\nabla_{B_{\afr}}\Psi(r)&=\frac12\sum_{\alpha\in\Phi^+}\alpha^\vee\log L_\alpha(r)\quad\text{and}\label{eq:root-entropy-gradient}\\
		\operatorname{Hess}\Psi(r)(v,v)&=\frac12\sum_{\alpha\in\Phi^+}\frac{L_\alpha(v)^2}{L_\alpha(r)}=\frac12\sum_{\alpha\in\Phi^+}\frac{c_\alpha\alpha(v)^2}{\alpha(r)}.\label{eq:root-entropy-hessian}
	\end{align}
	The positive roots span $\afr^*$, so the Hessian is positive definite at each $r\in\afr_+$ and $\Psi$ is strictly convex. The choice of $\Psi$ is dictated by the twistor space of Section~\ref{sec:twistor}. After exponentiation, the equation $\nabla_{B_{\afr}}\Psi(r)=h$ reads $\exp(2h)=\prod_{\alpha\in\Phi^+}\alpha^\vee(L_\alpha(r))$, and Proposition~\ref{prop:zero-section-lines} shows that the curve $\zeta\mapsto[k\exp(h),-\zeta r]$ is then a real twistor section through $k\exp(h)U$. To use the gradient in the coordinates \eqref{eq:iw-coordinates}, we need to solve $\nabla_{B_{\afr}}\Psi(r)=h$ for every $h\in\afr$.

	\begin{lemma}\label{lem:root-gradient}
		The map $\nabla_{B_{\afr}}\Psi:\afr_+\longrightarrow\afr$ is a real-analytic diffeomorphism.
	\end{lemma}

	\begin{proof}
		For $h\in\afr$, the strictly convex function $r\mapsto\Psi(r)-B_{\afr}(h,r)$ extends continuously to the closed positive Weyl chamber and tends to $+\infty$ at infinity. It attains its minimum in $\afr_+$, since at a boundary point the terms $L_\alpha\log L_\alpha$ with $L_\alpha$ vanishing there have derivative $-\infty$ in every direction pointing into $\afr_+$. This proves that $\nabla_{B_{\afr}}\Psi$ is bijective, and its inverse is real analytic by the inverse function theorem.
	\end{proof}

	We write $r(h)\coloneqq(\nabla_{B_{\afr}}\Psi)^{-1}(h)\in\afr_+$ for each $h\in\afr$. By \eqref{eq:root-entropy-gradient}, $r(h)$ is the unique solution of
	\begin{equation}\label{eq:rh-definition}
		h=\frac12\sum_{\alpha\in\Phi^+}\alpha^\vee\log L_\alpha(r(h)).
	\end{equation}
	In particular, the Legendre transform $\Psi^*$ of $\Psi$ is defined on all of $\afr$. We use \eqref{eq:iw-coordinates} to define a real-analytic function $\varphi$ on $G/U$ by
	\begin{equation}\label{eq:root-potential}
		\varphi(k\exp(h)U)\coloneqq\Psi^*(h)=B_{\afr}\bigl(\rho^\vee,r(h)\bigr).
	\end{equation}
	The second equality follows from \eqref{eq:root-entropy-gradient}, as $\Psi^*(h)=B_{\afr}(h,r(h))-\Psi(r(h))$. The derivatives of $\Psi^*$ and $r$ are
	\begin{equation}\label{eq:potential-derivatives}
		d\Psi^*(h)[H]=B_{\afr}(r(h),H)\quad\text{and}\quad Dr(h)=\bigl(D(\nabla_{B_{\afr}}\Psi)_{r(h)}\bigr)^{-1}>0.
	\end{equation}
	Moreover, $\varphi$ is $K\times T_K$-invariant, since the left $K$-action and the right $T_K$-action preserve the coordinate $h$ in \eqref{eq:iw-coordinates}.

	\subsection{The K\"ahler form and its positivity}
	\label{subsec:base-positivity}

	Let $I$ denote the complex structure on $G/U$. We adopt the convention $d^c\coloneqq i(\bar\partial-\partial)$, under which $d^cf=-df\circ I$ and $dd^cf=2i\partial\bar\partial f$ for each real-valued function $f$.

	Chuah \cite[Theorem~II]{Chuah} describes the $K\times T_K$-invariant K\"ahler forms on $G/U$ in terms of functions on $\afr$; see also Chuah--Guillemin \cite{ChuahGuillemin}. Such a function is a K\"ahler potential if and only if it is strictly convex and its gradient takes values in $\afr_+$. This criterion applies to $\Psi^*$, whose gradient at $h$ is $r(h)$. We include a direct proof, which also gives the formula for the K\"ahler form used below.

	\begin{proposition}\label{prop:base-kahler}
		Let $\varphi$ be the function on $G/U$ defined in \eqref{eq:root-potential}.
		\begin{enumerate}[label=\textup{(\roman*)}]
			\item The function $\varphi$ is strictly plurisubharmonic. In particular,
			\[
				\omega_0\coloneqq i\partial\bar\partial\varphi
			\]
			defines a real-analytic, $K\times T_K$-invariant K\"ahler form on $G/U$.
			\item In the Iwasawa coordinates \eqref{eq:iw-coordinates}, we have
			\begin{equation}\label{eq:omega-base-maurer}
				\omega_0=-\frac{i}{2}\,dB_{\g}\bigl(r(h),k^{-1}dk\bigr).
			\end{equation}
		\end{enumerate}
	\end{proposition}

	\begin{proof}
		We claim that $d^c\varphi=-iB_{\g}\bigl(r(h),k^{-1}dk\bigr)$, which proves~\textup{(ii)} since $\omega_0=\frac12dd^c\varphi$. By $K$-invariance, it suffices to compare the two one-forms at $\exp(h)U$. They agree on $\afr\oplus\Lie(T_K)$ by \eqref{eq:potential-derivatives}. The remaining directions are spanned by the vectors $X_\alpha\coloneqq e_\alpha-f_\alpha$ and $Z_\alpha\coloneqq i(e_\alpha+f_\alpha)=-IX_\alpha$ for $\alpha\in\Phi^+$, on which both one-forms vanish.

		For~\textup{(i)}, put $g_0\coloneqq\omega_0(\cdot,I\cdot)$. At $\exp(h)U$, \eqref{eq:potential-derivatives}, \eqref{eq:omega-base-maurer}, and the Maurer--Cartan equation give
		\[
			g_0(H,H)=g_0(iH,iH)=\frac12B_{\afr}(Dr(h)H,H)\quad\text{and}\quad
			g_0(X_\alpha,X_\alpha)=g_0(Z_\alpha,Z_\alpha)=L_\alpha(r(h))
		\]
		for all $H\in\afr$ and $\alpha\in\Phi^+$. These values are positive for $H\ne0$. The root planes are $g_0$-orthogonal to one another and to the Cartan directions, since the corresponding brackets have no Cartan component, and $\afr$ is orthogonal to $i\afr$ because $\omega_0$ vanishes on $\exp(\afr)U$.
	\end{proof}

	\begin{remark}\label{rem:GJS-comparison}
		Guillemin--Jeffrey--Sjamaar \cite{GJS} identify the symplectic implosion of $T^*K$ with the affine closure $\overline{G/U}=\Spec\C[G]^U$, endowed with a stratified K\"ahler structure. On $G/U$, this structure is induced by the embedding $gU\mapsto(gv_{\varpi_1},\ldots,gv_{\varpi_{\rk G}})$ into $\bigoplus_jV_{\varpi_j}$, where $\varpi_1,\ldots,\varpi_{\rk G}$ are the fundamental weights and $v_{\varpi_j}$ is a unit highest-weight vector for a $K$-invariant Hermitian inner product. The resulting K\"ahler potential is $\varphi_{\mathrm{GJS}}(gU)=\frac12\sum_j\|gv_{\varpi_j}\|^2$, and its K\"ahler form generally differs from $\omega_0$. For instance, if $G=SL_3$, $B$ is upper triangular, $K=SU(3)$, and $(v,w)\coloneqq(ge_1,ge_1\wedge ge_2)$, then $\varphi(v,w)=\sqrt{\|v\|^2+\|w\|^2}$, while $\varphi_{\mathrm{GJS}}(v,w)=\frac12\bigl(\|v\|^2+\|w\|^2\bigr)$. Both metrics determine hyperk\"ahler germs along $G/U$ by the Feix--Kaledin theorem. The K\"ahler form on $G/U$ obtained from the twistor space of Section~\ref{sec:twistor} is $\omega_0$, as we show in Lemma~\ref{lem:zero-line-omega}, and this is the K\"ahler form of the metric induced on the zero section by the hyperk\"ahler metric of Theorem~\ref{thm:main-introduction}.
	\end{remark}

	\section{The root-theoretic twistor space}
	\label{sec:twistor}

	In this section, we construct a twistor space with distinguished fibre $(\Q,\Omega_{\Q})$. The construction is independent of the K\"ahler potential in Section~\ref{sec:kahler-base}. After fixing our conventions in Section~\ref{subsec:twistor-conventions}, we describe the conical action and the longest Gelfand--Graev transformation in Section~\ref{subsec:conical} and relate them to compact conjugation in Section~\ref{subsec:conjugation}. These automorphisms of $\Q$ provide the transition function and the real structure of the twistor space in Section~\ref{subsec:twistor-gluing}. In Section~\ref{subsec:zero-section-lines}, we exhibit real twistor lines through the zero section and recover the K\"ahler form $\omega_0$ from the holomorphic symplectic form along these lines.

	\subsection{Hyperk\"ahler manifolds and twistor spaces}
	\label{subsec:twistor-conventions}

	Let $M$ be a smooth manifold equipped with a Riemannian metric $g$ and three $g$-orthogonal complex structures $I$, $J$, and $K$ satisfying the quaternionic relations
	\[
	I^2=J^2=K^2=IJK=-\operatorname{id}_{TM}.
	\]
	One calls $(M,g,I,J,K)$ a \emph{hyperk\"ahler manifold} if $I$, $J$, and $K$ are parallel with respect to the Levi-Civita connection of $g$. Allowing $g$ to be pseudo-Riemannian gives the notion of a \emph{pseudo-hyperk\"ahler manifold}. In either case, the K\"ahler forms associated to $I$, $J$, and $K$ are given by
	\[
	\omega_I=g(I\cdot,\cdot),\qquad \omega_J=g(J\cdot,\cdot),\quad\text{and}\quad \omega_K=g(K\cdot,\cdot),
	\]
	respectively. We regard $I$ as the distinguished complex structure on $M$. The complex two-form $\Omega_I\coloneqq\omega_J+i\omega_K$ is holomorphic symplectic with respect to $I$. A hyperk\"ahler structure on a holomorphic symplectic manifold $(M,I,\Omega)$ is said to be \emph{compatible} with the given holomorphic symplectic structure if its distinguished complex structure is $I$ and $\Omega_I=\Omega$.

	A diffeomorphism of $M$ is a \emph{hyperk\"ahler isometry} if it preserves $g$, $I$, $J$, and $K$. An action of a Lie group $H$ on $M$ by hyperk\"ahler isometries is said to be \emph{tri-Hamiltonian} if it is Hamiltonian with respect to each of $\omega_I$, $\omega_J$, and $\omega_K$. Given corresponding moment maps $\mu_I,\mu_J,\mu_K:M\longrightarrow\Lie(H)^*$, we refer to $\mu_J+i\mu_K$ as the \emph{complex moment map} for the $H$-action in complex structure $I$.

	We recall the notion of a hyperk\"ahler twistor space \cite{HKLR}, \cite[Section~2]{MayrandTwistor}. We write $\OO(k)$ for the holomorphic line bundle of degree $k$ on $\PP^1$ and set $\OO\coloneqq\OO(0)$. Let $p:\Z\longrightarrow\PP^1$ be a surjective holomorphic submersion from a complex manifold of dimension $2d+1$. Denote its vertical tangent bundle by $T_{\Z/\PP^1}\coloneqq\ker(dp)$ and the dual bundle by $T^*_{\Z/\PP^1}$. In the terminology of \cite[Definition~2.1]{MayrandTwistor}, a \emph{hyperk\"ahler twistor space} consists of $p$ together with a section
	\begin{equation}\label{eq:twistor-form-definition}
		\boldsymbol\Omega\in H^0\bigl(\Z,\Lambda^2T^*_{\Z/\PP^1}\otimes p^*\OO(2)\bigr)
	\end{equation}
	that is closed and non-degenerate on each fibre, and an antiholomorphic involution $\tau:\Z\longrightarrow\Z$ covering the antipodal map $a(\zeta)\coloneqq-1/\bar\zeta$ on $\PP^1$. We require that $\tau^*\boldsymbol\Omega=-\overline{\boldsymbol\Omega}$, where we identify $\OO(2)$ with $T\PP^1$ and lift the antipodal map by its differential.
	Let $s:\PP^1\longrightarrow\Z$ be a holomorphic section of $p$. We call $s$ \emph{real} if $\tau\circ s=s\circ a$. The normal bundle $N_{s/\Z}$ of $s(\PP^1)$ in $\Z$ is canonically isomorphic to $s^*T_{\Z/\PP^1}$, as $dp\circ ds=\operatorname{id}_{T\PP^1}$. The twistor reconstruction theorem requires real sections with prescribed normal bundles and yields a pseudo-hyperk\"ahler metric.

	We normalize the twistor polynomial associated to a hyperk\"ahler triple $(\omega_I,\omega_J,\omega_K)$ by
	\begin{equation}\label{eq:twistor-polynomial}
		\Omega_\zeta=\bigl(\omega_J+i\omega_K\bigr)+2i\zeta\omega_I+\zeta^2\bigl(\omega_J-i\omega_K\bigr).
	\end{equation}
	The constant term is the holomorphic symplectic form in complex structure $I$.

	\subsection{The conical action and the longest Weyl element}
	\label{subsec:conical}

	The sum $2\rho^\vee=\sum_{\alpha\in\Phi^+}\alpha^\vee$ is an integral cocharacter, giving rise to the one-parameter subgroup
	\begin{equation}\label{eq:twistor-principal-cocharacter}
		2\rho^\vee:\C^\times\longrightarrow T,\qquad\lambda\longmapsto (2\rho^\vee)(\lambda).
	\end{equation}
	The cotangent lift of right translation by $(2\rho^\vee)(\lambda)$ commutes with multiplication by $\lambda^2$ in the cotangent fibres. Their composition gives an algebraic $\C^\times$-action on $T^*(G/U)$ defined by
	\begin{equation}\label{eq:twistor-conical-action}
		\delta_\lambda[g,y]=\bigl[g(2\rho^\vee)(\lambda),\lambda^2\Ad_{(2\rho^\vee)(\lambda^{-1})}y\bigr].
	\end{equation}
	This action extends uniquely to $\overline{T^*(G/U)}$. On $T^*(G/U)$, we have
	\begin{equation}\label{eq:twistor-conical-moments}
		\mu_G\circ\delta_\lambda=\lambda^2\mu_G,\qquad \mu_T\circ\delta_\lambda=\lambda^2\mu_T,\quad\text{and}\quad \delta_\lambda^*\Omega_{T^*(G/U)}=\lambda^2\Omega_{T^*(G/U)}.
	\end{equation}
	The first two identities follow from \eqref{eq:moment-maps}. The third follows from \eqref{eq:canonical-symplectic}, as the cotangent lift preserves the tautological one-form and fibrewise dilation multiplies it by $\lambda^2$.

	\begin{lemma}\label{lem:twistor-conical}
		The conical action $\delta$ preserves $\Q$. For all $\lambda\in\C^\times$ and $w\in W$, we have
		\begin{equation}\label{eq:twistor-conical-compatibility}
			\delta_\lambda\gamma_w=\gamma_w\delta_\lambda\quad\text{and}\quad \delta_\lambda^*\Omega_\Q=\lambda^2\Omega_\Q.
		\end{equation}
	\end{lemma}

	\begin{proof}
		The $c$-grading of $\C[T^*(G/U)]$ is defined in \cite[Section~3.2]{Gannon} by the $\C^\times$-action \eqref{eq:twistor-conical-action}, with the same cocharacter $2\rho^\vee$ and the same factor $\lambda^2$ on the fibres, and the Gelfand--Graev action preserves it by \cite[Proposition~3.6(3)]{Gannon}. This gives the first identity in \eqref{eq:twistor-conical-compatibility}. The invariance of $\Q$ and the second identity follow from \eqref{eq:weyl-cover} and \eqref{eq:twistor-conical-moments}.
	\end{proof}

	Let $w_0\in W$ be the longest element, characterized by $w_0(\Phi^+)=\Phi^-$. The corresponding Gelfand--Graev transformation restricts to an automorphism
	\[
		\gamma_{w_0}|_\Q:\Q\longrightarrow\Q.
	\]
	The Weyl group relations, \textup{(iii)} of Proposition~\ref{prop:free-locus}, and Lemma~\ref{lem:twistor-conical} give
	\begin{equation}\label{eq:twistor-longest-properties}
		\gamma_{w_0}^2=\operatorname{id},\qquad \gamma_{w_0}^*\Omega_\Q=\Omega_\Q,\quad\text{and}\quad \gamma_{w_0}\delta_\lambda=\delta_\lambda\gamma_{w_0}.
	\end{equation}

	We shall compute $\gamma_{w_0}$ from the action of the simple reflections. Let $\alpha$ be a simple root and $P_\alpha$ the corresponding minimal parabolic subgroup. The basic affine space $G/U$ is the complement of the zero section in a rank-two vector bundle over $G/[P_\alpha,P_\alpha]$. The map sending the first column of $A\in SL_2$ to $\iota_\alpha(A)U$ identifies $\C^2\setminus\{0\}$ with the punctured fibre over the identity coset. The determinant form on $\C^2$ is invariant under $[P_\alpha,P_\alpha]$, which acts on this fibre through its $SL_2$-quotient, and thus defines a fibrewise symplectic form on the vector bundle. The associated symplectic Fourier transformation on its cotangent bundle induces the action of $s_\alpha$ on $\C[T^*(G/U)]$. These transformations satisfy the Coxeter relations \cite{GinzburgRiche,GinzburgKazhdan}. With respect to the standard basis and its dual, we write the transformation in fibre coordinates $(x_1,x_2;y_1,y_2)$ as
	\begin{equation}\label{eq:twistor-simple-Fourier}
		(x_1,x_2;y_1,y_2)\longmapsto(y_2,-y_1;-x_2,x_1).
	\end{equation}
	A reduced expression for $w_0$ realizes $\gamma_{w_0}$ as a composition of these transformations. The invariant pairing enters the Fourier transformation over a regular Cartan value $a$ through the scalar $L_\alpha(a)=B_{\g}(a,\alpha^\vee)$. The resulting formula for $\gamma_{w_0}$ is given in Lemma~\ref{lem:longest-diagonal}.

	\subsection{Compact conjugation and the real fibre map}
	\label{subsec:conjugation}

	Recall the compact conjugation $\theta$ of Section~\ref{subsec:cotangent-basic}. We have $\theta(T)=T$ and $\theta(B)=B^-$, where $B^-$ is the Borel subgroup opposite to $B$ with respect to $T$.
	For each simple root $\alpha$, set $\dot s_\alpha\coloneqq\iota_\alpha\bigl(\begin{smallmatrix}0&-1\\1&0\end{smallmatrix}\bigr)$. The compatibility of our pinning with $K$ gives $\dot s_\alpha\in K\cap N_G(T)$ and hence $\theta(\dot s_\alpha)=\dot s_\alpha$. Let $\dot w_0$ be the product of these representatives along a reduced expression for $w_0$. We have
	\begin{equation}\label{eq:twistor-Tits-square}
		\dot w_0^2=(2\rho^\vee)(-1).
	\end{equation}
	Indeed, $\dot s_\alpha^2=\alpha^\vee(-1)$, and the multiplication rule for Tits representatives gives $\dot w_0^2=\prod_{\beta\in\Phi^+}\beta^\vee(-1)$. In particular, $(2\rho^\vee)(-1)$ is central in $G$ and has order at most two.

	The invariant bilinear form $B_{\g}$ of Section~\ref{subsec:cotangent-basic} satisfies
	\[
	B_{\g}(\theta(x),\theta(y))=\overline{B_{\g}(x,y)}
	\]
	for all $x,y\in\g$, as its restriction to $\kk$ is real-valued. Since $\theta(U)$ is the unipotent radical of $B^-$, the conjugation $\theta$ does not descend to $G/U$, but its composition with right multiplication by $\dot w_0$ does. Using $B_{\g}$ to identify $T^*(G/U)$ with $G\times_U\bfr$ as in \eqref{eq:cotangent-description}, consider the map
	\begin{equation}\label{eq:twistor-jmap}
		\jmath[g,y]\coloneqq[\theta(g)\dot w_0,\Ad_{\dot w_0^{-1}}\theta(y)].
	\end{equation}
	Since $\dot w_0^{-1}\theta(U)\dot w_0=U$, this formula defines an antiholomorphic automorphism of $T^*(G/U)$. It extends to an antiholomorphic automorphism of $\overline{T^*(G/U)}$ by means of the conjugate-linear algebra automorphism $f\mapsto\overline{f\circ\jmath}$ of $\C[T^*(G/U)]$. This extension normalizes the right $T$-action and so preserves $\Q$.

	\begin{lemma}\label{lem:twistor-real-fibre}
		For all $\lambda\in\C^\times$, the restriction of $\jmath$ to $\Q$ satisfies
		\begin{align}
			\jmath^2&=\delta_{-1},\label{eq:twistor-j-square}\\
			\jmath\delta_\lambda&=\delta_{\bar\lambda}\jmath,\label{eq:twistor-j-conical}\\
			\jmath^*\Omega_\Q&=\overline{\Omega_\Q},\quad\text{and}\label{eq:twistor-j-form}\\
			\jmath\gamma_{w_0}&=\gamma_{w_0}\jmath.\label{eq:twistor-j-Gamma}
		\end{align}
	\end{lemma}

	\begin{proof}
		Equations~\eqref{eq:twistor-j-square} and~\eqref{eq:twistor-j-conical} follow from \eqref{eq:twistor-jmap}, \eqref{eq:twistor-Tits-square}, and the identities $\theta\bigl((2\rho^\vee)(\lambda)\bigr)=(2\rho^\vee)(\bar\lambda^{-1})$ and $w_0(\rho^\vee)=-\rho^\vee$. Under the identification induced by $B_{\g}$, the map $\jmath$ is the cotangent lift of the antiholomorphic map $gU\mapsto\theta(g)\dot w_0U$, which gives \eqref{eq:twistor-j-form}.

		For \eqref{eq:twistor-j-Gamma}, we show that $\gamma_{w_0}\circ\jmath$ commutes with the simple reflections. We work in the coordinates \eqref{eq:regular-chart} and use Lemma~\ref{lem:longest-diagonal} and the formula for $\gamma_{s_\alpha}$ in its proof, which are independent of the present lemma. Set
		\[
		P_{\Phi^+}(a)\coloneqq\prod_{\alpha>0}\alpha^\vee(L_\alpha(a))
		\]
		and write $\bar a$ for the complex conjugate of $a$ with respect to $\afr$. By \eqref{eq:longest-diagonal}, we have
		\[
		(\gamma_{w_0}\circ\jmath)[g,a]=[\theta(g)P_{\Phi^+}(\bar a),-\bar a].
		\]
		As $s_\alpha$ permutes the positive roots other than $\alpha$, one checks that $(\gamma_{w_0}\circ\jmath)\gamma_{s_\alpha}[g,a]$ and $\gamma_{s_\alpha}(\gamma_{w_0}\circ\jmath)[g,a]$ both equal $[\theta(g)\dot s_\alpha^{-1}s_\alpha(P_{\Phi^+}(\bar a))\alpha^\vee(-L_\alpha(\bar a)),-s_\alpha\bar a]$. By density, $\gamma_{w_0}\circ\jmath$ commutes with $W$ on $\Q$, i.e.,
		\begin{equation}\label{eq:twistor-j-Weyl}
			\jmath\gamma_w\jmath^{-1}=\gamma_{w_0ww_0}.
		\end{equation}
		Taking $w=w_0$ gives \eqref{eq:twistor-j-Gamma}.
	\end{proof}

	\subsection{Gluing the twistor space}
	\label{subsec:twistor-gluing}

	Let $\mathcal U_0\coloneqq\{[1:\zeta]\}$ and $\mathcal U_\infty\coloneqq\{[\eta:1]\}$ be the standard affine charts on $\PP^1$, with $\eta=\zeta^{-1}$ on $\mathcal U_0\cap \mathcal U_\infty$. We glue the trivial fibrations $\Q\times \mathcal U_0$ and $\Q\times \mathcal U_\infty$ over $\mathcal U_0\cap \mathcal U_\infty$ by the identification
	\begin{equation}\label{eq:twistor-gluing}
		(x,\zeta)_0\ \sim\ \bigl(\delta_{\zeta^{-1}}\gamma_{w_0}(x),\eta=\zeta^{-1}\bigr)_\infty.
	\end{equation}
	By \eqref{eq:twistor-longest-properties}, the transition map is a biholomorphism with inverse $(y,\eta)_\infty\mapsto(\delta_{\eta^{-1}}\gamma_{w_0}(y),\eta^{-1})_0$. We call $\Q\times\mathcal U_0$ and $\Q\times\mathcal U_\infty$ the \emph{north} and \emph{south charts}, respectively. The projections onto the second factors define a holomorphic submersion
	\begin{equation}\label{eq:twistor-Z}
		p:\Z=(\Q\times \mathcal U_0)\cup(\Q\times \mathcal U_\infty)\longrightarrow\PP^1.
	\end{equation}
	Each fibre of $p$ is biholomorphic to $\Q$, and $p^{-1}(0)=\Q$ contains $T^*(G/U)$ as an open holomorphic symplectic submanifold.

	\begin{theorem}\label{thm:root-twistor}
		The holomorphic submersion $p$ in \eqref{eq:twistor-Z} has the following properties.
		\begin{enumerate}[label=\textup{(\roman*)}]
			\item It admits a canonical non-degenerate relative holomorphic symplectic form $\boldsymbol\Omega$ with values in $p^*\OO(2)$. In the distinguished trivialization of $\OO(2)$ at zero, the restriction of $\boldsymbol\Omega$ to $p^{-1}(0)=\Q$ is $\Omega_\Q$.
			\item It admits an antiholomorphic involution $\tau:\Z\longrightarrow\Z$ covering the antipodal map of $\PP^1$ and satisfying
			\begin{equation}\label{eq:twistor-reality-property}
				\tau^*\boldsymbol\Omega=-\overline{\boldsymbol\Omega}.
			\end{equation}
		\end{enumerate}
		In particular, $(\Z,p,\boldsymbol\Omega,\tau)$ is a hyperk\"ahler twistor space.
	\end{theorem}

	\begin{proof}
		Identify $\OO(2)$ with $T\PP^1$ and choose the respective frames over $\mathcal U_0$ and $\mathcal U_\infty$ given by
		\begin{equation}\label{eq:twistor-O2-frames}
			e_0=\frac{i}{2}\frac{\partial}{\partial\zeta}\quad\text{and}\quad e_\infty=-\frac{i}{2}\frac{\partial}{\partial\eta},
		\end{equation}
		so that $e_\infty=\zeta^2e_0$. By Lemma~\ref{lem:twistor-conical} and \eqref{eq:twistor-longest-properties}, we have $(\delta_{\zeta^{-1}}\gamma_{w_0})^*\Omega_\Q=\zeta^{-2}\Omega_\Q$. The relative two-forms $\Omega_\Q\otimes e_0$ on $\Q\times \mathcal U_0$ and $\Omega_\Q\otimes e_\infty$ on $\Q\times \mathcal U_\infty$ therefore agree under \eqref{eq:twistor-gluing} and define the section $\boldsymbol\Omega$ in~\textup{(i)}.

		For~\textup{(ii)}, consider the local antiholomorphic maps covering the antipodal map given by
		\begin{align}
			\tau(x,\zeta)_0&=(\jmath x,-\bar\zeta)_\infty\quad\text{and}\label{eq:twistor-tau-0}\\
			\tau(y,\eta)_\infty&=(\jmath^{-1}y,-\bar\eta)_0.\label{eq:twistor-tau-infty}
		\end{align}
		These maps are inverses of one another, and they agree under \eqref{eq:twistor-gluing} because
		\[
			\delta_{-\bar\zeta}\gamma_{w_0}\jmath^{-1}\delta_{\zeta^{-1}}\gamma_{w_0}(x)=\delta_{-1}\jmath^{-1}(x)=\jmath(x)\qquad\text{for }\zeta\ne0,
		\]
		by Lemma~\ref{lem:twistor-real-fibre} and \eqref{eq:twistor-longest-properties}. The differential of the antipodal map sends $e_0$ to $-\overline{e_\infty}$ and $e_\infty$ to $-\overline{e_0}$, and \eqref{eq:twistor-reality-property} follows from \eqref{eq:twistor-j-form}.
	\end{proof}

	\emph{Untwisted charts.} Applying $\gamma_{w_0}$ to the fibre coordinate over $\mathcal U_\infty$ replaces the transition function in \eqref{eq:twistor-gluing} by $\delta_{\zeta^{-1}}$ and the real fibre map by $\gamma_{w_0}\circ\jmath$. We call the resulting pair of charts the \emph{untwisted charts}. Both maps are defined on all of $\overline{T^*(G/U)}$, so the same formulae define a fibration over $\PP^1$ with fibre $\overline{T^*(G/U)}$ and a real structure. We call it the \emph{affine twistor fibration}. It contains $\Z$ as an open subset. These charts have two uses. If $f$ is a regular function on $\overline{T^*(G/U)}$ that is homogeneous of degree $d$ for the conical action and $s$ is a holomorphic section of the affine twistor fibration, then $f\circ s$ is a polynomial of degree at most $d$ in the coordinate $\zeta$ of the north chart. Moreover, the conical action realizes both fibrations as bundles associated to the frame bundle of $\OO(1)$, and the standard action of $SU(2)$ on $\PP^1$ lifts to them compatibly with the real structure, as $\gamma_{w_0}\circ\jmath\circ\delta_\lambda=\delta_{\bar\lambda}\circ\gamma_{w_0}\circ\jmath$ and $(\gamma_{w_0}\circ\jmath)^2=\delta_{-1}$.

	\subsection{Real twistor lines through the zero section}
	\label{subsec:zero-section-lines}

	We construct a family of real sections of $p$ through the zero section in terms of $r(h)$. These sections relate the twistor space of Theorem~\ref{thm:root-twistor} to the K\"ahler metric of Section~\ref{sec:kahler-base}. Compatibility with \eqref{eq:twistor-gluing} requires the action of $\gamma_{w_0}$ in the coordinates \eqref{eq:regular-chart}.
	Fix $a\in\tfr^{\reg}$ and set
	\begin{equation}\label{eq:longest-multiplier}
		C_{w_0}(a)\coloneqq\prod_{\alpha\in\Phi^+}(-w_0\alpha^\vee)\bigl(L_\alpha(a)\bigr)\in T,
	\end{equation}
	where $\nu(z)$ denotes the value of a cocharacter $\nu$ at $z\in\C^\times$. In terms of the product $P_{\Phi^+}$ in the proof of Lemma~\ref{lem:twistor-real-fibre}, we have $C_{w_0}(a)=w_0(P_{\Phi^+}(a))^{-1}$. As $\alpha$ runs through $\Phi^+$, so does $-w_0\alpha$, and \eqref{eq:twistor-principal-cocharacter} gives
	\begin{equation}\label{eq:multiplier-scaling}
		C_{w_0}(za)=(2\rho^\vee)(z)C_{w_0}(a),\qquad a\in\tfr^{\reg}\quad\text{and}\quad z\in\C^\times.
	\end{equation}

	\begin{lemma}\label{lem:longest-diagonal}
		The longest Gelfand--Graev transformation satisfies
		\begin{equation}\label{eq:longest-diagonal}
			\gamma_{w_0}[g,a]=[g\dot w_0^{-1}C_{w_0}(a),w_0a]
		\end{equation}
		for all $g\in G$ and $a\in\tfr^{\reg}$.
	\end{lemma}

	\begin{proof}
		Consider first a simple root $\alpha$. By left $G$-equivariance, it suffices to compute $\gamma_{s_\alpha}[1,a]$. In the fibre coordinates determined by $\iota_\alpha$ in Section~\ref{subsec:conical}, the point $[1,a]$ is $(1,0;L_\alpha(a),0)$. By \eqref{eq:twistor-simple-Fourier}, the base component of its image is $(0,-L_\alpha(a))$, the first column of $\dot s_\alpha^{-1}\alpha^\vee(L_\alpha(a))$. Together with \eqref{eq:weyl-moment}, this gives $\gamma_{s_\alpha}[g,a]=[g\dot s_\alpha^{-1}\alpha^\vee(L_\alpha(a)),s_\alpha a]$.

		Now apply this formula along a reduced expression for $w_0$ and move the torus factors to the right. The positive roots inverted by the successive reflections run through $\Phi^+$, and we obtain \eqref{eq:longest-diagonal}.
	\end{proof}

	For $h\in\afr$, let $r(h)\in\afr_+$ be the unique solution of \eqref{eq:rh-definition}. Exponentiating \eqref{eq:rh-definition} and using \eqref{eq:longest-multiplier} gives
	\begin{equation}\label{eq:marking-exponential}
		\exp(2h)=\prod_{\alpha\in\Phi^+}\alpha^\vee\bigl(L_\alpha(r(h))\bigr)\quad\text{and}\quad w_0(C_{w_0}(r(h)))=\exp(-2h).
	\end{equation}

	\begin{proposition}\label{prop:zero-section-lines}
		Let $x=k\exp(h)U\in G/U$. The maps
		\begin{align}
			s_{x,0}(\zeta)&=[k\exp(h),-\zeta r(h)]\quad\text{and}\label{eq:zero-line-north}\\
			s_{x,\infty}(\eta)&=[k\exp(-h)\dot w_0,-\eta w_0r(h)]\label{eq:zero-line-south}
		\end{align}
		take values in $T^*(G/U)\subset\Q$ and define a real holomorphic section $s_x:\PP^1\longrightarrow\Z$ of $p$ satisfying $s_x(0)=[x,0]$.
	\end{proposition}

	\begin{proof}
		For $\zeta\ne0$, Lemma~\ref{lem:longest-diagonal} and \eqref{eq:multiplier-scaling} give
		\begin{align*}
			\delta_{\zeta^{-1}}\gamma_{w_0}[k\exp(h),-\zeta r(h)]
			&=\bigl[k\exp(h)\dot w_0^{-1}(2\rho^\vee)(-1)C_{w_0}(r(h)),-\zeta^{-1}w_0r(h)\bigr]\\
			&=[k\exp(-h)\dot w_0,-\zeta^{-1}w_0r(h)],
		\end{align*}
		where the last equality follows from \eqref{eq:twistor-Tits-square} and \eqref{eq:marking-exponential}. The two maps define a holomorphic section $s_x$ of $p$. Since \eqref{eq:twistor-jmap} gives $\jmath(s_{x,0}(-\bar\eta))=s_{x,\infty}(\eta)$, this section is real by \eqref{eq:twistor-tau-0}.
	\end{proof}

	Evaluating the sections $s_x$ at a fixed $\zeta\in\C$ in the north chart defines a map from $G/U$ to $T^*(G/U)$. We compute the pullback of the canonical holomorphic symplectic form under this map. In Section~\ref{sec:global-evaluation}, this will identify the restriction of the reconstructed metric to $G/U$ with the K\"ahler metric of Proposition~\ref{prop:base-kahler}.

	\begin{lemma}\label{lem:zero-line-omega}
		For $\zeta\in\C$, define $j_\zeta:G/U\longrightarrow T^*(G/U)$ by $j_\zeta(x)\coloneqq s_{x,0}(\zeta)$. Then
		\begin{equation}\label{eq:zero-line-omega}
			j_\zeta^*\Omega_{T^*(G/U)}=2i\zeta\,\omega_0.
		\end{equation}
	\end{lemma}

	\begin{proof}
		By \eqref{eq:zero-line-north} and the identity $d^c\varphi=-iB_{\g}(r(h),k^{-1}dk)$ from the proof of Proposition~\ref{prop:base-kahler}, we have
		\[
			j_\zeta^*\lambda=-\zeta(i\,d^c\varphi+d\varphi)=-2\zeta\,\partial\varphi,
		\]
		and \eqref{eq:zero-line-omega} follows from \eqref{eq:canonical-symplectic}.
	\end{proof}

	Twistor reconstruction requires that the normal bundle of a section be a direct sum of copies of $\OO(1)$. For the sections $s_x$, this follows from Lemma~\ref{lem:zero-line-omega} and the positivity of $\omega_0$.

	\begin{lemma}\label{lem:zero-lines-balanced}
		For every $x\in G/U$, the normal bundle of the section $s_x$ of Proposition~\ref{prop:zero-section-lines} is isomorphic to $\OO(1)^{\oplus\dim_{\C}\Q}$.
	\end{lemma}

	\begin{proof}
		Put $n\coloneqq\dim_{\C}(G/U)$ and $N\coloneqq s_x^*T_{\Z/\PP^1}$, a bundle of rank $2n$. Differentiating $y\mapsto s_y$ at $y=x$ in the direction of $v\in T_x(G/U)$ gives a real holomorphic section $p_v$ of $N$ with $p_v(0)=v$. Let $I$ denote the complex structure of $G/U$ and put
		\[
		A_v\coloneqq p_{Iv}-ip_v\quad\text{and}\quad B_v\coloneqq p_{Iv}+ip_v.
		\]
		The zero section is a complex submanifold of $\Q$, so that $A_v(0)=0$. The real structure takes $A_v$ to $B_v$, which gives $B_v(\infty)=0$.

		In the frame $e_0$ of \eqref{eq:twistor-O2-frames}, Lemma~\ref{lem:zero-line-omega} gives $\boldsymbol\Omega(p_v,p_w)=2i\zeta\,\omega_0(v,w)\,e_0$ on the north chart. Let $h_0\coloneqq\omega_0(\cdot,I\cdot)+i\omega_0$ be the Hermitian form of the K\"ahler metric of Proposition~\ref{prop:base-kahler}. As $\omega_0$ has type $(1,1)$, we obtain
		\[
		\boldsymbol\Omega(A_v,A_w)=\boldsymbol\Omega(B_v,B_w)=0\quad\text{and}\quad
		\boldsymbol\Omega(A_v,B_w)=4\zeta\,h_0(v,w)\,e_0
		\]
		for all $v,w\in T_x(G/U)$. Let $\sigma_0$ and $\sigma_\infty$ be sections of $\OO(1)$ vanishing at zero and at infinity, respectively, normalized so that $\sigma_0\sigma_\infty=\zeta e_0$. For a complex basis $v_1,\ldots,v_n$ of $T_x(G/U)$, the $2n$ holomorphic sections $A_{v_a}/\sigma_0$ and $B_{v_a}/\sigma_\infty$ of $N\otimes\OO(-1)$ have a constant matrix of pairings under $\boldsymbol\Omega$. This matrix is invertible because $h_0$ is positive definite, and the sections trivialize $N\otimes\OO(-1)$.
	\end{proof}

	\begin{remark}
		By Lemma~\ref{lem:zero-lines-balanced}, the real sections near the $s_x$ form a family of real dimension $4\dim_\C(G/U)$, and the construction of \cite{HKLR} yields a pseudo-hyperk\"ahler metric on a neighbourhood of the zero section. The restriction of its K\"ahler form to $G/U$ is $\omega_0$ by Lemma~\ref{lem:zero-line-omega}. As $G/U$ is complex Lagrangian and $\omega_0$ is positive, the metric is positive definite along $G/U$, and hence on a possibly smaller neighbourhood of $G/U$.
	\end{remark}

	\begin{remark}
		Suppose that $G=SL_2$, so that $\overline{T^*(G/U)}\cong\C^4$ and $\Q\cong\C^4\setminus\{0\}$ (Section~\ref{subsec:rank-one-basic}). In the symplectic coordinates of \eqref{eq:twistor-simple-Fourier}, $\delta_\lambda$ is multiplication by $\lambda$ and $\gamma_{w_0}$ is the linear map \eqref{eq:twistor-simple-Fourier}. Changing the trivialization over $\mathcal U_\infty$ by the constant symplectomorphism $\gamma_{w_0}$ puts the transition \eqref{eq:twistor-gluing} in the form $(v,\zeta)_0\sim(\zeta^{-1}v,\zeta^{-1})_\infty$. Hence $\Z$ is the total space of $\OO(1)^{\oplus4}$ minus its zero section, i.e., the complement of the zero section in the standard flat twistor fibration.
	\end{remark}

	To reconstruct a metric away from the zero section, we need further real sections and control of their normal bundles. These are the subjects of Sections~\ref{sec:global-real-lines} and~\ref{sec:normal-bundles}, over the regular Cartan values.

	\section{Real sections through the free locus}
	\label{sec:global-real-lines}

	Section~\ref{sec:twistor} gives real sections of $p:\Z\longrightarrow\PP^1$ through the zero section of $T^*(G/U)$. In this section, we construct real sections through all points $x\in T^*(G/U)$ for which $\mu_T(x)$ is regular. We begin in Section~\ref{subsec:marked-nahm} with a solution of Nahm's equations on $[0,\infty)$. Its Lax pair determines a curve in $T^*(G/U)$, defined away from finitely many points of $\PP^1$. This curve is not real in general. We correct it by a $T$-valued factor, called the positive-root marking. In Section~\ref{subsec:root-crossings}, we show that the corrected curve extends to a real section of $p$. Section~\ref{subsec:regular-coverage} determines the values of these sections at $\zeta=0$, and shows that they exhaust the points $x$ above. Section~\ref{subsec:singular-coverage} is concerned with bounds that remain valid as $\mu_T(x)$ approaches a root hyperplane, and with limits of solutions of Nahm's equations.

	\subsection{Nahm data and the positive-root marking}
	\label{subsec:marked-nahm}

	Let $\theta$ denote the compact conjugation of Section~\ref{subsec:cotangent-basic}, and set $z^*\coloneqq-\theta(z)$ for all $z\in\g$ and $g^*\coloneqq\theta(g)^{-1}$ for all $g\in G$. We equip $\kk$ with the positive-definite inner product $-B_{\g}$ and transport this inner product to $i\kk$ by multiplication by $i$. The resulting inner product on $i\kk$ will be denoted by $B_{i\kk}$. Its restriction to $\afr$ is the form $B_{\afr}$ of Section~\ref{sec:kahler-base}.

	Consider a quadruple $(T_0,T_1,T_2,T_3)$ of smooth $\kk$-valued functions on $[0,\infty)$ satisfying Nahm's equations
	\begin{equation}\label{eq:global-nahm}
		T_i'+[T_0,T_i]=[T_j,T_k],\qquad (i,j,k)\text{ cyclic in }(1,2,3),
	\end{equation}
	with commuting limits $T_i(t)\longrightarrow\tau_i\in\operatorname{Lie}(T_K)$ as $t\longrightarrow\infty$ for $i=1,2,3$. A solution of \eqref{eq:global-nahm} is said to be in \emph{temporal gauge} if $T_0=0$, in which case we record only the triple $(T_1,T_2,T_3)$. We first consider solutions for which this convergence is exponential, $T_0$ decays exponentially at infinity, and the complex Cartan parameter $a\coloneqq-\tau_2-i\tau_3\in\tfr$ is regular. Put $r\coloneqq-2i\tau_1\in\afr$. To write \eqref{eq:global-nahm} in Lax form, set
	\begin{equation}\label{eq:global-lax-data}
		\mathcal A\coloneqq T_0-iT_1,\qquad \beta\coloneqq T_2+iT_3,\qquad A_\zeta\coloneqq \mathcal A-\beta^*\zeta,\quad\text{and}\quad B_\zeta\coloneqq \beta+(\mathcal A+\mathcal A^*)\zeta-\beta^*\zeta^2.
	\end{equation}
	Nahm's equations imply that $B_\zeta'=[B_\zeta,A_\zeta]$. In keeping with the sign convention for the left moment map in \eqref{eq:moment-maps}, we write
	\begin{equation}\label{eq:global-cartan-pencil}
		a_\zeta\coloneqq -B_\zeta(\infty)=a-r\zeta+\theta(a)\zeta^2\quad\text{and}\quad s_\zeta\coloneqq A_\zeta(\infty)=\tfrac12r+a^*\zeta.
	\end{equation}
	We fix a faithful representation of $G$ in order to write the following equations in matrix form. For each $\zeta$ such that $a_\zeta$ is regular, let $U_\zeta(t)\in G$ denote the normalized simultaneous frame determined by
	\begin{equation}\label{eq:global-normalized-frame}
		U_\zeta'=U_\zeta s_\zeta-A_\zeta U_\zeta,\qquad B_\zeta U_\zeta=-U_\zeta a_\zeta,\quad\text{and}\quad U_\zeta(\infty)=1.
	\end{equation}
	The connection equation normalized at infinity can have several solutions, so we first construct a solution of both equations near infinity. By the Lax equation, $B_\zeta(t)$ lies in the regular semisimple orbit of its limit $-a_\zeta$. For $t$ sufficiently large, the holomorphic inverse function theorem therefore gives a unique $v(t)$ in the exponential of a small neighbourhood of zero in $\bigoplus_{\alpha\in\Phi}\g_\alpha$ such that $\Ad_{v^{-1}}B_\zeta=-a_\zeta$. The Lax equation then shows that $A_1\coloneqq v^{-1}A_\zeta v+v^{-1}v'$ commutes with $a_\zeta$ and hence takes values in $\tfr$, and we have
	\[
	U_\zeta(t)=v(t)\exp\left(\int_t^\infty(A_1(u)-s_\zeta)\,du\right)
	\]
	for all sufficiently large $t$. The connection equation extends this frame to $[0,\infty)$, and the intertwining equation persists by the Lax equation. If $V_\zeta$ is a second such frame, then $U_\zeta^{-1}V_\zeta$ centralizes $a_\zeta$ and hence belongs to $T$. It is constant by the connection equation and equal to $1$ at infinity, so $V_\zeta=U_\zeta$. The frame depends holomorphically on $\zeta$ wherever $a_\zeta$ is regular and smoothly on the Nahm data in the exponentially weighted charts of Sections~\ref{subsec:regular-coverage} and~\ref{subsec:gluing-scattering}. In such a chart, $v-1$ and $A_1-s_\zeta$ decay exponentially, locally uniformly in $\zeta$ on the set where $a_\zeta$ is regular, as $B_\zeta+a_\zeta$, $B_\zeta'$, and $A_\zeta-s_\zeta$ are polynomials in $\zeta$ with exponentially decaying coefficients and the inverse function theorem applies uniformly on compact subsets of this set. Hence $U_\zeta-1$, its parameter derivatives, and $\partial_\zeta U_\zeta$ also decay exponentially, locally uniformly in $\zeta$ on this set.

	The curve $\zeta\mapsto[U_\zeta(0),a_\zeta]$ is defined where $a_\zeta$ is regular, that is, away from the zeros of the quadratic polynomials $L_\alpha(a_\zeta)$, $\alpha\in\Phi^+$. We call these polynomials the \emph{root polynomials} and their zeros the \emph{root crossings}. In general, this curve does not satisfy the reality condition for the twistor space of Section~\ref{sec:twistor}. Indeed, this condition involves $\gamma_{w_0}$, which by Lemma~\ref{lem:longest-diagonal} multiplies the torus coordinate by the values of the coroots at the numbers $L_\alpha(a_\zeta)$. To compensate, we write each root polynomial as a product of two linear factors, exchanged by the antipodal map up to the factor $-\zeta$, and we multiply the torus coordinate by the value of each positive coroot at one of the two factors. For $K=U(n)$, Bielawski \cite[Section~6]{BielawskiGM} uses the same factorization to describe the real twistor sections for the Gibbons--Manton metric. Fix $\alpha\in\Phi$ and put
	\begin{equation}\label{eq:global-hopf-parameters}
		\Delta_\alpha(a,r)\coloneqq \bigl(L_\alpha(r)^2+4|L_\alpha(a)|^2\bigr)^{1/2}\quad\text{and}\quad d_\alpha(a,r)\coloneqq \frac{\Delta_\alpha(a,r)+L_\alpha(r)}{2}.
	\end{equation}
	Since $a$ is regular, we have $L_\alpha(a)\ne0$ and $d_\alpha(a,r)>0$. Define two affine-linear polynomials by
	\begin{equation}\label{eq:global-hopf-factors}
		z_\alpha(\zeta)\coloneqq \sqrt{d_\alpha(a,r)}+\frac{\overline{L_\alpha(a)}}{\sqrt{d_\alpha(a,r)}}\zeta\quad\text{and}\quad \widehat z_\alpha(\zeta)\coloneqq \frac{L_\alpha(a)}{\sqrt{d_\alpha(a,r)}}-\sqrt{d_\alpha(a,r)}\zeta.
	\end{equation}
	The identities $d_\alpha(a,r)-|L_\alpha(a)|^2/d_\alpha(a,r)=L_\alpha(r)$ and $L_\alpha(\theta(a))=-\overline{L_\alpha(a)}$ give
	\begin{equation}\label{eq:global-hopf-identity}
		z_\alpha(\zeta)\widehat z_\alpha(\zeta)=L_\alpha(a_\zeta)\quad\text{and}\quad \widehat z_\alpha(\zeta)=-\zeta\overline{z_\alpha(-1/\bar\zeta)}.
	\end{equation}
	We define the \emph{positive-root marking} to be the meromorphic $T$-valued function
	\begin{equation}\label{eq:global-positive-marking}
		m_\zeta\coloneqq \prod_{\alpha\in\Phi^+}\alpha^\vee\bigl(z_\alpha(\zeta)\bigr).
	\end{equation}
	The factors in \eqref{eq:global-positive-marking} commute, and the product is initially defined away from the zeros of the $z_\alpha$. Fix $k\in T_K$ and consider the marked curve defined on the locus of regular $a_\zeta$ by
	\begin{equation}\label{eq:global-marked-section}
		q_0(\zeta)\coloneqq \bigl[U_\zeta(0)m_\zeta k,a_\zeta\bigr]\in T^*(G/U)\subset\Q.
	\end{equation}
	By the choice of the factors $z_\alpha$ in \eqref{eq:global-positive-marking}, the marked curve satisfies the reality condition, as we now verify. In Section~\ref{subsec:root-crossings}, the same choice determines the chart in which the marked curve extends across a root crossing.

	\begin{lemma}\label{lem:global-marked-reality}
		On its domain of definition, the curve \eqref{eq:global-marked-section} satisfies the reality condition for the twistor space of Section~\ref{sec:twistor}. In particular, any holomorphic extension of this curve to a section of $p:\Z\longrightarrow\PP^1$ is real.
	\end{lemma}

	\begin{proof}
		Fix $\zeta\ne0$ with $a_\zeta$ regular and put $\zeta'\coloneqq-1/\bar\zeta$. From \eqref{eq:global-lax-data} one obtains
		\[
		A_\zeta+A_{\zeta'}^*=B_\zeta/\zeta
		\quad\text{and}\quad B_{\zeta'}^*=-B_\zeta/\zeta^2,
		\]
		and the same identities for $s_\zeta$ and $B_\zeta(\infty)=-a_\zeta$. By the second identity and \eqref{eq:global-normalized-frame}, $U_{\zeta'}^*U_\zeta$ commutes with the regular element $B_\zeta(\infty)$ and hence takes values in $T$. By the first identity and the connection equations, it is then constant. The normalization at infinity gives $U_{\zeta'}=\theta(U_\zeta)$.

		We now compare the markings. In the untwisted charts of Section~\ref{subsec:twistor-gluing}, the formula for $\gamma_{w_0}\circ\jmath$ in the proof of Lemma~\ref{lem:twistor-real-fibre}, in which $\bar a=-\theta(a)$, reads
		\[
		(\gamma_{w_0}\circ\jmath)[g,a]=[\theta(g)(2\rho^\vee)(-1)P_{\Phi^+}(\theta(a)),\theta(a)],
		\]
		and the transition from the south chart to the north chart is given by $\delta_{-1/\bar\zeta}$. For each positive root $\gamma$, the factors $\theta(m_\zeta)$, $(2\rho^\vee)(-1)P_{\Phi^+}(\theta(a_\zeta))$, and the conical rescaling contribute $1/\overline{z_\gamma}$, $\overline{z_\gamma\widehat z_\gamma}$, and $-1/\bar\zeta$, respectively, to the argument of $\gamma^\vee$. Their product is $z_\gamma(\zeta')$ by \eqref{eq:global-hopf-identity}. As $\bar\zeta^{-2}\theta(a_\zeta)=a_{\zeta'}$ and $\theta$ fixes $k$, this is the reality condition for \eqref{eq:global-marked-section}.
	\end{proof}

	For use in Section~\ref{sec:leaf-invariance}, we record the effect of a rotation on the Lax pair. Let $\zeta=(uz+v)/d(z)$, where $d(z)\coloneqq-\bar vz+\bar u$, be the change of coordinate given by an element of $SU(2)$, where $|u|^2+|v|^2=1$. Write $(A^{\rm rot}_z,B^{\rm rot}_z)$ for the Lax pair \eqref{eq:global-lax-data} of the correspondingly rotated triple, with $T_0$ unchanged. Since $A_\zeta=T_0+\tfrac12\partial_\zeta B_\zeta$ and $d\zeta/dz=d(z)^{-2}$, we have $B^{\rm rot}_z=d(z)^2B_\zeta$ and $A^{\rm rot}_z=A_\zeta+d(z)d'(z)B_\zeta$.

	\subsection{Extension across root crossings}
	\label{subsec:root-crossings}

	A zero of $L_\alpha(a_\zeta)$ need not give a pole of \eqref{eq:global-marked-section} as a section of $\Z$. Near such a zero, we shall find a Weyl translate of $T^*(G/U)$ into which the marked curve extends holomorphically. For $K=U(n)$, a similar argument is due to Bielawski \cite[Propositions~5.3 and~6.2]{BielawskiGM}, where the limit of the solution at a crossing determines a chart into which the section extends. The first step is to isolate the factor of the normalized frame that can be singular there.

	\subsubsection{The normalized frame near a root crossing}

	Let $z$ be a holomorphic parameter on a disc about a point $p$. The exponential convergence in the following lemma concerns a fixed Nahm solution, and the rate of convergence may depend on its asymptotic triple.

	\begin{lemma}\label{cross-lem:normal}
		Let $A(t,z),B(t,z)$ be holomorphic in $z$ on a disc about $p$ and smooth in $t\ge0$. Suppose that $B'=[B,A]$ and that $A$ and $B$ converge exponentially to $s(z),b(z)\in\mathfrak t$, respectively, locally uniformly in $z$. Put
		\[
		G_{b(p)}\coloneqq Z_G(b(p)),\qquad \g_{b(p)}\coloneqq Z_\g(b(p)),\quad\text{and}\quad
		\Phi(G_{b(p)},T)=\{\gamma\in\Phi:\gamma(b(p))=0\}.
		\]
		Suppose that $\operatorname{Re}\gamma(s(p))\ne0$ for every $\gamma\in\Phi(G_{b(p)},T)$, and set
		\[
		\Phi^+_{s(p)}(G_{b(p)},T)\coloneqq \{\gamma\in\Phi(G_{b(p)},T):
		\operatorname{Re}\gamma(s(p))>0\}\quad\text{and}\quad
		\mathfrak n_{b(p),s(p)}^+\coloneqq \bigoplus_{\gamma\in\Phi^+_{s(p)}(G_{b(p)},T)}\g_\gamma.
		\]
		Write $N_{b(p),s(p)}^+\coloneqq\exp\mathfrak n_{b(p),s(p)}^+$. After shrinking the disc, the following statements hold.
		\begin{itemize}
		\item[\textup{(i)}] There exists a $G$-valued function $g(t,z)$, holomorphic in $z$ and smooth in $t$, with $g(\infty,z)=1$, such that
		\[
		g^{-1}Ag+g^{-1}g'=s(z),
		\]
		and
		\[
		g(0,z)^{-1}B(0,z)g(0,z)=b(z)+N(z)
		\quad\text{and}\quad N(z)\in\mathfrak n_{b(p),s(p)}^+.
		\]
		\item[\textup{(ii)}] If $b(z)$ is regular on a punctured open subset, the unique normalized simultaneous frame on this subset has the form
		\[
		U(t,z)=g(t,z)n(t,z),\qquad n(t,z)\in N_{b(p),s(p)}^+,
		\quad\text{and}\quad n(\infty,z)=1.
		\]
		\end{itemize}
		In particular, $g(0,z)$ is holomorphic and invertible at the crossing. Only the unipotent factor in \textup{(ii)} can be singular there.
	\end{lemma}

	\begin{proof}
		Let $\g_{b(p)}^\perp\coloneqq\bigoplus_{\gamma\notin\Phi(G_{b(p)},T)}\g_\gamma$. As $\ad b(p)$ is invertible on $\g_{b(p)}^\perp$, the holomorphic implicit function theorem gives, for $z$ near $p$ and $t\ge t_0$ with $t_0$ sufficiently large, a unique small $\xi(t,z)\in\g_{b(p)}^\perp$ such that $v\coloneqq\exp\xi$ satisfies $B_1\coloneqq v^{-1}Bv\in\g_{b(p)}$. The functions $v-1$ and $v'$ decay exponentially. By the $\g_{b(p)}^\perp$-component of the Lax equation, $A_1\coloneqq v^{-1}Av+v^{-1}v'$ also takes values in $\g_{b(p)}$, and we have $A_1=s+O(e^{-\kappa t})$ for some $\kappa>0$.

		Next we gauge $A_1$ to $s$ inside $G_{b(p)}$, adapting the proof of \cite[Proposition~4.1, pp.~268--270]{Biquard96} and keeping track of the dependence on $z$. For $l=\exp\eta$ with $\eta$ near zero in $\g_{b(p)}$, the equation $l'=ls-A_1l$ is equivalent to
		\[
		(\partial_t+\ad s)\eta=-\mathcal J(\eta)^{-1}(A_1-s),\qquad
		\mathcal J(\eta)\coloneqq\sum_{k\ge0}\frac{(\ad\eta)^k}{(k+1)!}.
		\]
		After shrinking the disc, choose $b_*>0$ such that $|\operatorname{Re}\gamma(s(z))|\ge b_*$ for all $\gamma\in\Phi(G_{b(p)},T)$. Fix $0<\nu<\min\{\kappa,b_*\}$. For $\sigma\ge0$, write
		\[
		\|u\|_{\sigma,t_0}\coloneqq\sup_{t\ge t_0}e^{\sigma(t-t_0)}|u(t)|,
		\]
		where the norm on $\g$ is the Hermitian norm induced by the inner product on $\kk$. We invert $\partial_t+\ad s$ by integrating the Cartan components and the root components with $\operatorname{Re}\gamma(s)<0$ from infinity, and the remaining root components from $t_0$ with zero initial value. The resulting operator is bounded in the norm $\|\cdot\|_{\nu,t_0}$, uniformly in $z$ and $t_0$, while $\|A_1-s\|_{\nu,t_0}$ tends to zero uniformly in $z$ as $t_0$ tends to infinity. For $t_0$ sufficiently large, the integral equation for $\eta$ is a contraction on a small closed ball in this norm. Its solution is holomorphic in $z$ and smooth in $t$, and $l(\infty,z)=1$.

		Set $g\coloneqq vl$ and extend this function to $[0,t_0]$ by $g'=gs-Ag$. Then $B_2\coloneqq g^{-1}Bg$ takes values in $\g_{b(p)}$ and satisfies $B_2'=[B_2,s]$ and $B_2(\infty,z)=b(z)$. Its Cartan component is $b(z)$, and its $\gamma$-component is a constant multiple of $e^{-t\gamma(s(z))}$, which must vanish when $\operatorname{Re}\gamma(s(z))<0$ because $B_2$ is bounded. This proves \textup{(i)}.

		If $b(z)$ is regular, there is a unique $n_0(z)\in N_{b(p),s(p)}^+$ with $b(z)+N(z)=\Ad_{n_0(z)}b(z)$, and the normalized simultaneous frame is $gn$ with $n(t,z)\coloneqq e^{-ts(z)}n_0(z)e^{ts(z)}$. This proves \textup{(ii)}.
	\end{proof}

	For the frame in \eqref{eq:global-normalized-frame}, the choice of a Weyl translate must account for both the unipotent factor in \textup{(ii)} of Lemma~\ref{cross-lem:normal} and the zeros of the marking in \eqref{eq:global-positive-marking}.

	\begin{lemma}\label{lem:global-crossings}
		Let $(T_0,T_1,T_2,T_3)$ be an exponentially convergent Nahm solution with regular $a$. The marked curve \eqref{eq:global-marked-section} extends uniquely to a real holomorphic section $q:\PP^1\longrightarrow\Z$, even when several positive-root factors vanish at the same parameter.
	\end{lemma}

	\begin{proof}
		By Lemma~\ref{lem:global-marked-reality}, it suffices to extend the curve across each finite root crossing. Fix a crossing $p$, possibly common to several roots, and put $G_{a_p}\coloneqq Z_G(a_p)=Z_G(B_p(\infty))$. Since $a$ is regular, $a_\zeta$ is regular for $\zeta\ne p$ near $p$. For each positive $\gamma\in\Phi(G_{a_p},T)$, exactly one of $z_\gamma(p)$ and $\widehat z_\gamma(p)$ vanishes, and by \eqref{eq:global-hopf-factors} we have
		\[
		\widehat z_\gamma(p)=0\ \Longrightarrow\ L_\gamma(s_p)=\tfrac12\Delta_\gamma(a,r)>0
		\quad\text{and}\quad
		z_\gamma(p)=0\ \Longrightarrow\ L_\gamma(s_p)=-\tfrac12\Delta_\gamma(a,r)<0.
		\]
		The numbers $\gamma(s_p)$ for $\gamma\in\Phi(G_{a_p},T)$ are therefore real and non-zero, as Lemma~\ref{cross-lem:normal} requires, and their signs determine its stable positive system $\Phi^+_{s_p}(G_{a_p},T)$. Since $G_{a_p}$ is a Levi subgroup, we may choose $w\in W$ such that $w\Phi^+_{s_p}(G_{a_p},T)\subset\Phi^+$. In terms of the inversion set $I(w)\coloneqq\{\gamma>0:w\gamma<0\}$, we have, for each $\gamma\in\Phi^+$,
		\[
		z_\gamma(p)=0\ \Longrightarrow\ \gamma\in I(w)\quad\text{and}\quad
		\widehat z_\gamma(p)=0\ \Longrightarrow\ \gamma\notin I(w).
		\]

		Let $n_w\in N_K(T_K)$ be a representative of $w$. Applying the formula for $\gamma_{s_\alpha}$ in the proof of Lemma~\ref{lem:longest-diagonal} along a reduced expression for $w$, exactly as in that proof, gives $\gamma_w[g,a]=[gn_w^{-1}\prod_{\gamma\in I(w)}(-w\gamma^\vee)(L_\gamma(a)),wa]$ for $a\in\tfr^{\reg}$, up to a constant element of $T_K$ depending on $n_w$. We call this the \emph{diagonal Fourier formula}. It describes the effect of $w$ on the marking. Suppressing the constant compact torus phase, we obtain
		\[
		\gamma_w[U_\zeta(0)m_\zeta,a_\zeta]
		=[U_\zeta(0)n_w^{-1}M_w(\zeta),w a_\zeta],
		\]
		where, up to fixed compact torus factors determined by the Weyl lifts,
		\[
		M_w(\zeta)\coloneqq
		\prod_{\gamma\in\Phi^+\setminus I(w)}(w\gamma^\vee)(z_\gamma(\zeta))
		\prod_{\gamma\in I(w)}(w\gamma^\vee)
		(1/\widehat z_\gamma(\zeta)).
		\]
		By the choice of $w$, the function $M_w$ is holomorphic and $T$-valued near $p$.

		Conjugating the Lax pair by $n_w$ gives the simultaneous frame $U^w=n_wUn_w^{-1}$. By Lemma~\ref{cross-lem:normal}, $U^w_\zeta(0)=g(\zeta)n(\zeta)$, where $g$ is holomorphic and invertible at $p$ and $n$ takes values in $U$, as $w\Phi^+_{s_p}(G_{a_p},T)\subset\Phi^+$. Set $Y(\zeta)\coloneqq\Ad_{n(\zeta)}(wa_\zeta)$, which takes values in $\bfr$. The equation $B_\zeta U_\zeta=-U_\zeta a_\zeta$ in \eqref{eq:global-normalized-frame} gives
		\[
		Y(\zeta)=-\Ad_{g(\zeta)^{-1}}\Ad_{n_w}B_\zeta(0).
		\]
		The right-hand side is holomorphic at $p$. It follows that $Y$ extends holomorphically across $p$, with values in $\bfr$. By \eqref{eq:cotangent-description},
		\[
		[U_\zeta(0)n_w^{-1}M_w,w a_\zeta]=[n_w^{-1}g n M_w,w a_\zeta]=[n_w^{-1}g M_w,\Ad_{M_w^{-1}}Y(\zeta)],
		\]
		where both entries on the right are holomorphic at $p$. This extends the curve at $p$, with values in $\gamma_w^{-1}(T^*(G/U))\subset\Q$, and the extension is unique by the identity theorem.
	\end{proof}

	The section in Lemma~\ref{lem:global-crossings} depends smoothly on $k$ and on the Nahm data in an exponentially weighted chart with regular $a$. To verify this, let $f$ be one of a fixed set of homogeneous generators of $\C[\overline{T^*(G/U)}]$, and let $d$ be its conical degree. As the transition in the untwisted chart is $\delta_{\zeta^{-1}}$, the north representative of $f\circ q$ is a polynomial of degree at most $d$. It is determined by its values at $d+1$ distinct finite points at which the given pencil is regular. By the construction of $U_\zeta$, these values depend smoothly on the parameters, and so do the coefficients, even when a multiple crossing separates into several crossings.

	\subsection{Evaluation over regular Cartan values}
	\label{subsec:regular-coverage}

	We now determine which points of the open subset $T^*(G/U)_{\reg}$ of Section~\ref{subsec:regular-chart} occur as values at zero of the sections in Lemma~\ref{lem:global-crossings}. To this end, we parametrize Nahm solutions by $(a,r,gT)$, and choose representatives that depend smoothly on these parameters. The value of the section at zero is then described by a map $F_g(a,\cdot):\afr\longrightarrow\afr$, defined in \eqref{eq:global-evaluation}. It remains to prove that this map is surjective. We deduce this from a convexity estimate for the normalized frame.

	Fix $a\in\tfr^{\reg}$ and $gT\in G/T$, and choose a representative $g$ of $gT$. For each $r\in\afr$, the \emph{fixed-asymptote correspondence} between gauge classes of Nahm solutions with given limits and points of the orbit $\Ad_G(a)$, which goes back to Kronheimer \cite{KronheimerOrbits}, gives a unique gauge class of solutions of \eqref{eq:global-nahm} with asymptote determined by $(a,r)$ and $-\beta(0)=\Ad_g a$ \cite[Sections~4 and~6, especially (4.2) and (6.6)]{AB}. Here we replace $T_1$ in \cite[(2.1)]{AB} by $-T_1$. The compact gauge transformations $p$ are based at zero and have a limit $d\in T_K$ at infinity, with $p-d$ and $p^\prime$ decaying exponentially. They act by
	\[
	T_0^p=\Ad_p T_0-p'p^{-1}\quad\text{and}\quad T_i^p=\Ad_p T_i,\qquad i=1,2,3.
	\]
	By \eqref{eq:global-normalized-frame}, $U_\zeta^p=pU_\zeta d^{-1}$. Replacing $k$ by $dk$ in \eqref{eq:global-marked-section} compensates for this and leaves the marked section unchanged.

	Each gauge class has a representative for which $T_0$ vanishes near infinity, obtained by cutting off the solution of $h'=hT_0$ with $h(\infty)=1$. The spatial components of this representative converge exponentially with all their derivatives. Gauge transformations between solutions for which $T_0$ decays exponentially with its first derivative have exponentially decaying second derivatives. We may therefore use the exponentially weighted spaces of Section~\ref{subsec:gluing-scattering} with $\tau_0=0$ and gauge transformations that have a limit in $T_K$ at infinity. Only the half-line charts of that section are needed, that is, the three paragraphs of the proof of Proposition~\ref{pole-hyp:pole} beginning with ``We turn to charts on the half-line''. They involve no pole and rest only on the estimate $|Y_j(t)-\tau_j|\le C_4/t$ from the proof of Lemma~\ref{lev-lem:shadow} and on the argument of Lemma~\ref{nil-lem:asymptote}, which use nothing from Section~\ref{sec:normal-bundles} and, from the present subsection, only the identities preceding Lemma~\ref{lem:frame-convexity}. The forward reference is therefore not circular. Every class in these spaces has a smooth representative, as an admissible gauge transformation makes $T_0$ smooth and compactly supported.

	Locally, the representatives can be chosen to depend smoothly on $(a,r,gT)$. The reason is that the gauge classes with varying asymptotes form a smooth family over the space of parameters $(a,r)$, and that the orbit point $gT$ is a coordinate on each fibre. In detail, consider the family of fixed-asymptote quotients over $\tfr^{\reg}\times\afr$ and the map
	\[
	[\mathbf T]\longmapsto(a,r,U_0(0)T)\in\tfr^{\reg}\times\afr\times G/T,
	\]
	which is well defined by the transformation law for $U_0$. For the spaces of \cite[Propositions~4.1--4.2 and Theorem~4.3]{BielawskiGM}, we use the charts constructed in Section~\ref{subsec:gluing-scattering}. There the asymptotic triple varies independently of the negative spectral component of the decaying solution, so the projection to $\tfr^{\reg}\times\afr$ is a submersion. The normalized frame depends smoothly on the chart parameters. As in Section~\ref{subsec:gluing-scattering}, we choose the weight locally below the numbers $\bigl(\sum_i|\alpha(\tau_i)|^2\bigr)^{1/2}$, $\alpha\in\Phi^+$, and decrease it when differentiating changes of gauge. On the fibre over $(a,r)$, the last coordinate of the displayed map corresponds to $-\beta(0)$ under the isomorphism $G/T\longrightarrow\Ad_G(a)$, $gT\longmapsto\Ad_g a$. The fixed-asymptote correspondence is biholomorphic on this fibre, and the displayed map covers the identity on $(a,r)$. It is therefore a local diffeomorphism, and local sections of the $T_K$-bundle give the desired smooth local representatives.

	Let $U_{0,r}$ denote the normalized frame at $\zeta=0$ for such a representative, and write $U_{0,r}(0)=g\,t_g(a,r)$ with $t_g(a,r)\in T$. Each $t\in T$ has a positive part $|t|\in\exp(\afr)$ with $t|t|^{-1}\in T_K$, and we write $\log:\exp(\afr)\longrightarrow\afr$ for the inverse of the exponential map. A change of representative replaces $t_g$ by $t_gd^{-1}$ and does not affect $|t_g|$. Absorbing the compact torus component of $t_g(a,r)$ into $k$, we obtain
	\begin{equation}\label{eq:global-evaluation}
		q(0)=\bigl[g\exp F_g(a,r)\,k,a\bigr]\quad\text{and}\quad F_g(a,r)\coloneqq \log|t_g(a,r)|+\frac12\sum_{\alpha\in\Phi^+}\alpha^\vee\log d_\alpha(a,r).
	\end{equation}
	We call $F_g(a,\cdot):\afr\longrightarrow\afr$ the \emph{logarithmic torus map}. Since $k$ varies freely in $T_K$, every point $[g\exp(H)k,a]$ with $H\in\afr$ is the value at zero of such a section as soon as this map is surjective. We first bound $r$ when the marked evaluation belongs to a compact set. The bound will also apply as $a$ approaches a root hyperplane, a case needed in Section~\ref{subsec:singular-coverage}.

	\subsubsection{A convexity estimate for the normalized frame}

	For any solution in temporal gauge, \eqref{eq:global-nahm} and invariance of the inner product give
	\[
	\frac12\frac{d}{dt}|T_i|^2=\langle T_1,[T_2,T_3]\rangle
	\quad\text{and}\quad
	\frac12\frac{d^2}{dt^2}|T_i|^2=\sum_{k<l}|[T_k,T_l]|^2
	\qquad (i=1,2,3).
	\]
	Each squared norm is therefore non-increasing on a bounded forward solution, and the differences of the squared norms are constant.

	\begin{lemma}\label{lem:frame-convexity}
		Let $(T_0,T_1,T_2,T_3)$ be an exponentially convergent Nahm solution with regular $a$, and let $U_0$ be its normalized simultaneous frame at $\zeta=0$. Let $\rho$ be a holomorphic representation of $G$ on a finite-dimensional Hermitian vector space on which $K$ acts unitarily, and let $v_\mu$ be a unit weight vector of weight $\mu$. Then the function $t\longmapsto\log\|\rho(U_0(t))v_\mu\|^2$ is convex and non-increasing on $[0,\infty)$. In particular,
		\[
		\|\rho(U_0(0))v_\mu\|\ge1.
		\]
	\end{lemma}

	\begin{proof}
		Write $\dagger$ for the Hermitian adjoint, so that $\rho(z^*)=\rho(z)^\dagger$, and put
		\[
		f\coloneqq\rho(U_0)v_\mu,\qquad \varphi\coloneqq\|f\|^2,\qquad M\coloneqq\rho(iT_1),\qquad N\coloneqq\rho(T_0),\quad\text{and}\quad P\coloneqq\rho(\beta).
		\]
		At $\zeta=0$, \eqref{eq:global-normalized-frame} applied to $v_\mu$ gives
		\[
		f'=(c+M-N)f\quad\text{and}\quad Pf=-\mu(a)f,\qquad c\coloneqq\tfrac12\mu(r)\in\R.
		\]
		The first equation in \eqref{eq:global-nahm} gives $M'=\tfrac12[P,P^\dagger]-[N,M]$. Differentiating the logarithm of the squared norm twice and cancelling the terms involving $[N,M]$, we obtain
		\begin{equation}\label{eq:frame-log-convexity}
		(\log\varphi)''=\frac{\langle[P,P^\dagger]f,f\rangle}{\varphi}
		+\frac{4\bigl(\|Mf\|^2\varphi-\langle Mf,f\rangle^2\bigr)}{\varphi^2}.
		\end{equation}
		The second term is non-negative by the Cauchy--Schwarz inequality. The first equals $(\|P^\dagger f\|^2-\|Pf\|^2)/\varphi$. Since $f$ is an eigenvector of $P$, we have $\|Pf\|\le\|P^\dagger f\|$, and the first term is non-negative as well. The convex function $\log\varphi$ tends to $0$ at infinity and is therefore non-increasing and non-negative.
	\end{proof}

	Fix a Nahm solution $T$ as in Section~\ref{subsec:marked-nahm} and $k\in T_K$, so that the marked section $q$ satisfies $q(0)=[U_0(0)m_0 k,a]$. For a dominant integral weight $\lambda$, fix a unit highest-weight vector $v_\lambda$ in a $K$-unitary representation $(V_\lambda,\rho_\lambda)$. We shall estimate $q(0)$ through the vectors $P_\lambda([g,y])\coloneqq g v_\lambda$, whose components are regular functions on $G/U$ and hence, by \eqref{eq:affine-projection}, on $\overline{T^*(G/U)}$.

	\begin{lemma}[Coercivity of marked evaluation]\label{lem:global-coercivity}
		Consider the marked sections of Lemma~\ref{lem:global-crossings} and their evaluations at zero.
		\begin{itemize}
		\item[\textup{(i)}] If the marked evaluations $q(0)$ belong to a compact subset of $\overline{T^*(G/U)}$, the real Cartan parameters $r$ are bounded. This bound holds even when the complex Cartan parameters approach root hyperplanes.
		\item[\textup{(ii)}] For fixed $a\in\tfr^{\reg}$ and $gT\in G/T$ with chosen representative $g$, the map $F_g(a,\cdot):\afr\longrightarrow\afr$ is proper and surjective.
		\end{itemize}
	\end{lemma}

	\begin{proof}
		Fix a marked section $q$ with Cartan parameters $(a,r)$. Let $w\in W$ have representative $n_w\in N_K(T_K)$, and let $\lambda$ be a dominant integral weight. By \eqref{eq:weyl-torus} and the diagonal Fourier formula in the proof of Lemma~\ref{lem:global-crossings} at $\zeta=0$, we have $\gamma_w(q(0))=[U_0(0)n_w^{-1}M_w(0)c,\,wa]$ for some $c\in T_K$. Applying Lemma~\ref{lem:frame-convexity} to the unit weight vector $n_w^{-1}v_\lambda$ and using the identities $|z_\gamma(0)|^2=d_\gamma(a,r)$ and $|\widehat z_\gamma(0)|^2=d_{-\gamma}(a,r)$ for $\gamma\in\Phi^+$, we obtain
		\[
		\|P_\lambda(\gamma_w(q(0)))\|^2\ge|\lambda(M_w(0))|^2=\prod_{\beta\in\Phi^+}d_{w^{-1}\beta}(a,r)^{\lambda(\beta^\vee)},\qquad d_{w^{-1}\beta}(a,r)\ge L_{w^{-1}\beta}(r)=L_\beta(wr).
		\]
		Suppose that the evaluations $q_j(0)$ lie in a compact set $C$ and that $|r_j|\longrightarrow\infty$. After passing to a subsequence, we may fix $w$ with $wr_j$ dominant and a simple root $\alpha_i$ with $\alpha_i(wr_j)\ge c_0|r_j|$ for a constant $c_0>0$. For $\lambda=\varpi_i$, every factor with $\varpi_i(\beta^\vee)>0$ is at least $c_1|r_j|$, and the left-hand side is unbounded, contradicting the compactness of $\gamma_w(C)$. No bound on $a_j$ was used, and \textup{(i)} follows.

		For \textup{(ii)}, fix $a\in\tfr^{\reg}$. By \eqref{eq:global-evaluation} and \textup{(i)}, $F_{g'}(a,\cdot)$ is proper, uniformly for $g'$ in a compact set of orbit representatives. A path of representatives from $1$ to $g$ gives a proper homotopy between $F_1(a,\cdot)$ and $F_g(a,\cdot)$, and it suffices to show that $F_1(a,\cdot)$ has degree one. The term $\log|t_1(a,r)|$ vanishes for the constant Nahm solution, and $F_1(a,r)=\frac12\sum_{\alpha>0}\alpha^\vee\log d_\alpha(a,r)$ is the gradient of the function $\frac12\sum_{\alpha>0}\phi_\alpha(L_\alpha(r))$, where $\phi_\alpha(x)\coloneqq x\log((\sqrt{x^2+4c^2}+x)/2)-\sqrt{x^2+4c^2}$ with $c=|L_\alpha(a)|$. Each $\phi_\alpha$ is strictly convex and superlinear. As the roots span $\afr^*$, the same holds for the sum, and its gradient is a diffeomorphism of $\afr$.
	\end{proof}

	\begin{proposition}\label{prop:global-regular-sections}
		Every point of $T^*(G/U)_{\reg}$ is the value at zero of a real holomorphic section of $p:\Z\longrightarrow\PP^1$ obtained from the positive-root marking \eqref{eq:global-marked-section}.
	\end{proposition}

	\begin{proof}
		By \eqref{eq:regular-chart}, a point of $T^*(G/U)_{\reg}$ has the form $[g\exp(H)k,a]$ with $a\in\tfr^{\reg}$, $H\in\afr$, and $k\in T_K$. Part~\textup{(ii)} of Lemma~\ref{lem:global-coercivity} gives $r\in\afr$ with $F_g(a,r)=H$, and by \eqref{eq:global-evaluation} the corresponding section of Lemma~\ref{lem:global-crossings} takes the given value at zero.
	\end{proof}

	\subsection{Uniform bounds and limits of Nahm data}
	\label{subsec:singular-coverage}

	We shall not construct sections through the points of $\Q$ over the root hyperplanes directly. Section~\ref{sec:main-theorem} extends the metric across these points by another method, which requires bounds on the marked sections that remain valid as the complex Cartan parameter approaches a root hyperplane. We establish these bounds here, together with three results on limits of solutions of Nahm's equations. These results are applied in Section~\ref{sec:leaf-invariance}, and parts of their proofs are used in Sections~\ref{sec:normal-bundles} and~\ref{sec:main-theorem}.

	Let $V$ be a finite-dimensional Hermitian vector space. Given a polynomial $p(\zeta)=\sum_{j=0}^d v_j\zeta^j$ with coefficients in $V$, set
	\[
	\|p\|_{\mathrm{coeff}}\coloneqq\left(\sum_{j=0}^d\|v_j\|^2\right)^{1/2}.
	\]
	By a \emph{real affine section}, we mean a real holomorphic section of the affine twistor fibration of Section~\ref{subsec:twistor-gluing}.

	\begin{lemma}[Coefficient estimate]\label{lem:global-coefficient-bound}
		Let $f$ be a regular function on $\overline{T^*(G/U)}$ that is homogeneous of positive conical degree $d$ and semi-invariant under the right action of $T$. There is a constant $C_f$ such that, in the untwisted chart,
		\[
			\|f\circ q\|_{\mathrm{coeff}}\le C_f\| (\mu_G(q),\mu_T(q))\|_{\mathrm{coeff}}^{d/2}
		\]
		for every real affine section $q$.
	\end{lemma}

	\begin{proof}
		Let $\lambda$ be the right $T$-weight of $f$. Put $J\coloneqq\gamma_{w_0}\circ\jmath$ and $f^\dagger(x)\coloneqq\overline{f(J(x))}$. By \eqref{eq:weyl-torus} and \eqref{eq:twistor-jmap}, $f^\dagger$ has right $T$-weight $-\lambda$ and conical degree $d$. The product $ff^\dagger$ has weight zero, and \cite[Lemma~2.2]{Gannon}, recalled in Section~\ref{subsec:affinization}, gives $ff^\dagger=P_f(\mu_G,\mu_T)$ for some polynomial $P_f$. Since the moment components have conical degree two, we may take $P_f$ homogeneous of ordinary degree $d$.
		In the untwisted chart, $f\circ q$ is a polynomial of degree at most $d$, and the reality of $q$ gives
		\[
			(f\circ q)(\zeta)(-\zeta)^d\overline{(f\circ q)(-1/\bar\zeta)}=P_f\bigl(\mu_G(q(\zeta)),\mu_T(q(\zeta))\bigr).
		\]
		On the unit sphere of binary forms of degree $d$, the norm of the product of a form with its antipodal conjugate has a positive minimum. The norm of the left-hand side is bounded below by a positive multiple of $\|f\circ q\|_{\mathrm{coeff}}^2$, while that of the right-hand side is at most a multiple of $\|(\mu_G(q),\mu_T(q))\|_{\mathrm{coeff}}^d$.
	\end{proof}

	\begin{lemma}[Moment bound]\label{lem:global-moment-bound}
		Let $C$ be a compact subset of $\overline{T^*(G/U)}$. The coefficients of the joint moment polynomials $(\mu_G(q),\mu_T(q))$ are bounded uniformly over all marked sections $q$ of Lemma~\ref{lem:global-crossings} with $q(0)\in C$.
	\end{lemma}

	\begin{proof}
		Let $q$ be such a section, with Cartan parameters $(a,r)$ and Nahm data $(T_0,T_1,T_2,T_3)$. By \eqref{eq:global-marked-section}, \eqref{eq:global-normalized-frame}, and \eqref{eq:moment-maps}, its joint moment polynomial is $(-B_\zeta(0),a_\zeta)$, and we need only bound $a$, $r$, and the three elements $T_i(0)$. The pair $(-\beta(0),a)=(\mu_G,\mu_T)(q(0))$ is bounded on $C$, and so is $r$ by \textup{(i)} of Lemma~\ref{lem:global-coercivity}. In the temporal gauge based at zero, the conserved differences of Section~\ref{subsec:regular-coverage} give
		\[
			|T_1(0)|^2=|T_2(0)|^2+|\tau_1|^2-|\tau_2|^2,
		\]
		which bounds $T_1(0)$.
	\end{proof}

	\subsubsection{Decay and the nilpotent asymptote}

	The first of the three results on limits describes a bounded temporal solution $(T_1,T_2,T_3)$ on $[0,\infty)$ whose Lax matrices $B_\zeta(t)$, defined by \eqref{eq:global-lax-data} with $T_0=0$, are nilpotent for all $t\ge0$ and $\zeta\in\C$.

	\begin{lemma}\label{nil-lem:asymptote}
		A bounded temporal Nahm solution on $[0,\infty)$ with nilpotent Lax matrices either vanishes identically or admits an expansion
		\[
		T_i(t)=\frac{\Sigma_i}{t}+O(t^{-1-\varepsilon})\quad\text{and}\quad
		[\Sigma_j,\Sigma_k]=-\Sigma_i,
		\]
		for some $\varepsilon>0$, where $\Sigma=(\Sigma_1,\Sigma_2,\Sigma_3)$ is the image of a compact $\mathfrak{su}_2$-triple and may vanish in some simple factors.
	\end{lemma}

	\begin{proof}
		We give a direct proof of this nilpotent case of \cite[Proposition~3.1, p.~264]{Biquard96}. Put $f(t)\coloneqq\sum_i|T_i(t)|^2$ and $Q(T)\coloneqq\sum_{i<j}|[T_i,T_j]|^2$. A commuting triple with nilpotent Lax pencil vanishes, so compactness and homogeneity give $Q(T)\ge c|T|^4$. By the identities preceding Lemma~\ref{lem:frame-convexity}, we have $f''=6Q(T)\ge6cf^2$. Integrating this inequality for a bounded $f\not\equiv0$ gives $f=O(t^{-2})$. The rescaled solution $S\coloneqq tT$ is therefore bounded, and it satisfies
		\begin{equation}\label{nil-eq:W}
			\frac{dS_i}{d\log t}=S_i+[S_j,S_k]=\nabla_i\mathcal W(S)
			\quad\text{and}\quad \mathcal W(S)=\tfrac12\sum_i|S_i|^2+\langle S_1,[S_2,S_3]\rangle.
		\end{equation}
		Since $\mathcal W(S)$ increases to a finite limit, the limit set of $S$ is a connected set of critical points of $\mathcal W$, that is, of compact residue triples. These triples form finitely many orbits, each of which is Morse--Bott by Whitehead's lemma, and $S$ approaches a single orbit. Near this orbit, the Morse--Bott property gives $|\nabla\mathcal W|^2\ge c_1|\mathcal W-c_0|$, where $c_0$ is the critical value. Integrating in $\log t$, we find that $c_0-\mathcal W(S)$ and the remaining length of the trajectory decay exponentially. The trajectory converges exponentially to a point $\Sigma$ of the orbit. Since zero is a strict local minimum of $\mathcal W$ and $\mathcal W(S)$ is non-decreasing, $\Sigma=0$ only for the zero solution.
	\end{proof}

	To show that the triples $\Sigma$ arising in Lemma~\ref{nil-lem:asymptote} fall into finitely many conjugacy classes under $K$, set $E\coloneqq\Sigma_2+i\Sigma_3$, $H\coloneqq-2i\Sigma_1$, and $F\coloneqq E^*$. Then $(E,H,F)$ is an $\mathfrak{sl}_2$-triple on the simple factors in which $\Sigma$ is non-zero, and its complex orbit is determined by the nilpotent orbit of $E$. The finiteness of the set of nilpotent orbits follows from their classification by weighted Dynkin diagrams \cite[Section~1]{EJK}. Two compact triples conjugate under $G$ are conjugate under $K$, by the polar decomposition.

	\subsubsection{Limits of Nahm data and Levi shadows}

	The second result concerns the solutions underlying a sequence $s_j$ of marked sections. The points $s_j(0)$ need not converge.

	\begin{lemma}\label{lem:limit-nahm-data}
		Let $s_j$ be marked sections for which the coefficients of the moment polynomials $\mu_G\circ s_j$ and $\mu_T\circ s_j$ converge in the untwisted charts. Let $Y_j$ be the triple in temporal gauge obtained from the Nahm solution of $s_j$ by a compact gauge transformation equal to $1$ at infinity, so that $Y_j(\infty)=\tau_j$ is the Cartan triple of $s_j$. After passage to a subsequence, there exist $\tau\in\Lie(T_K)^3$, a bounded temporal solution $Y$ on $[0,\infty)$, and elements $c_j\in K$ converging to $c\in K$ such that $\tau_j\longrightarrow\tau$, $Y_j\longrightarrow Y$ on compact time intervals, and
		\[
		\mu_G\circ s_j=-\Ad_{c_j}B_\zeta^{Y_j}(0),
		\]
		where the superscript indicates the triple used in \eqref{eq:global-lax-data}.
	\end{lemma}

	\begin{proof}
		Let $X_j$ be the temporal triple in the gauge based at zero. By \eqref{eq:global-cartan-pencil}, \eqref{eq:global-normalized-frame}, and \eqref{eq:global-marked-section}, the moment polynomials of $s_j$ are $-B_\zeta^{X_j}(0)$ and $-B_\zeta^{Y_j}(\infty)$, so that $X_j(0)$ and $\tau_j$ converge. The squared norms of the components of $X_j$ are non-increasing by Section~\ref{subsec:regular-coverage}, and the $X_j$ converge on compact time intervals to a bounded solution. We have $X_j=\Ad_{c_j}Y_j$ with $c_j\in K$, and it suffices to pass to a subsequence along which $c_j$ converges.
	\end{proof}

	The third result compares a convergent sequence of solutions, such as the one in Lemma~\ref{lem:limit-nahm-data}, with solutions in a Levi subalgebra. Let $Y_j$ be temporal Nahm solutions on $[0,\infty)$ with limits $\tau_j\in\Lie(T_K)^3$ at infinity. Suppose that $\tau_j\longrightarrow\tau$ and that the $Y_j$ converge on compact time intervals to a solution $Y$. Neither the $\tau_j$ nor $\tau$ is assumed to be regular. Set $G_\tau\coloneqq Z_G(\tau_1,\tau_2,\tau_3)$ and $\g_\tau\coloneqq\Lie(G_\tau)$. We call a $\g_\tau$-valued solution a \emph{shadow} of a given Nahm solution if it approximates the given solution in the sense of the following lemma.

	\begin{lemma}\label{lev-lem:shadow}
		After passage to a subsequence, there are compact gauges on a fixed interval $[t_0,\infty)$ and exact $\g_\tau$-valued temporal Nahm solutions $S_j\coloneqq(S_{1,j},S_{2,j},S_{3,j})$ on this interval with Cartan asymptotes $\tau_j$. Write $(T_{0,j},T_j)$ for the Nahm data obtained from $Y_j$ by these gauges. The following statements hold.
		\begin{itemize}
			\item[\textup{(i)}] There are constants $C,\delta>0$ independent of $j$ such that
				\[
				|T_{0,j}(t)|+\sum_i|T_{i,j}(t)-S_{i,j}(t)|
				\le C e^{-\delta(t-t_0)}.
				\]
			The same estimates hold for the derivatives required in the Lax pairs. The compact gauges are normalized to have limit $1$ and differ from $1$ by an exponentially decaying term.
			\item[\textup{(ii)}] The shadows and gauges converge on compact time intervals. The limiting shadow has constant central part $\tau$ and bounded derived part with zero asymptotic invariants. For each $\epsilon>0$ there are $J$ and $t_1\ge t_0$ such that $|S_j(t)-\tau|<\epsilon$ for all $j\ge J$ and $t\ge t_1$.
		\end{itemize}
	\end{lemma}

	\begin{proof}
		We first prove a uniform estimate for temporal solutions. Put
		\[
		f(V)\coloneqq\langle V_1,[V_2,V_3]\rangle\quad\text{and}\quad F(V)\coloneqq\nabla f(V)=([V_2,V_3],[V_3,V_1],[V_1,V_2]).
		\]
		We claim that
		\begin{equation}\label{eq:cubic-gradient}
			|f(V)|\le C|F(V)|^{3/2}\qquad\text{for all }V\in\kk^3.
		\end{equation}
		We may assume that $b\coloneqq|F(V)|^{1/2}>0$ and that $V_1\in\Lie(T_K)$, as the inequality is immediate for a commuting triple and both sides are invariant under simultaneous conjugation. Let $H$ be the orthogonal projection of $V_1$ onto the common kernel of the roots $\gamma$ satisfying $|\gamma(V_1)|\le b$. We have $|V_1-H|=O(b)$, since there are only finitely many subsets of $\Phi$ and the roots in each subset separate points on the orthogonal complement of their common kernel.
		Denote by $V_i^\perp$ the orthogonal projection of $V_i$ onto $Z_\kk(H)^\perp$. Each root $\gamma$ with $\gamma(H)\ne0$ satisfies $|\gamma(V_1)|>b$, so that $b|V_i^\perp|\le |[V_1,V_i]|\le b^2$ for $i=2,3$. Since $V_1$ commutes with $H$, we obtain
		\[
		[H,V_2]=[V_1,V_2]^\perp-[V_1-H,V_2^\perp],\qquad
		|[H,V_2]|\le |[V_1,V_2]|+C|V_1-H||V_2^\perp|=O(b^2).
		\]
		Both terms in
		\[
		f(V)=\langle V_1-H,[V_2,V_3]\rangle+\langle[H,V_2],V_3^\perp\rangle
		\]
		are therefore $O(b^3)$.

		For the temporal solutions, set $u_j\coloneqq-f(Y_j)$. Then $u_j'=-|Y_j'|^2$, and $u_j(t)\longrightarrow0$ as $t\longrightarrow\infty$. If $u_j$ vanishes at some finite time, then $Y_j$ is constant from that time onwards, and $Y_j=\tau_j$ by uniqueness. Otherwise $u_j>0$, and \eqref{eq:cubic-gradient} gives
		\[
		(u_j^{-1/3})'\ge C_1\qquad\text{and}\qquad
		-(u_j^{1/3})'\ge C_2|Y_j'|
		\]
		for positive constants $C_1,C_2$ independent of $j$. Integrating the first inequality from $0$ to $t$ and the second from $t$ to infinity, we obtain in both cases
		\[
		|Y_j(t)-\tau_j|\le\int_t^\infty |Y_j'(s)|\,ds\le C_3 u_j(t)^{1/3}\le C_4/t,\qquad t>0.
		\]
		For every $\epsilon>0$, there exist $J$ and $t_0$ such that $|Y_j(t)-\tau|<\epsilon$ for $j\ge J$ and $t\ge t_0$.

		If $\tau=0$, then $G_\tau=G$, and both assertions hold with trivial gauges and $S_j=Y_j$. Suppose that $\tau\ne0$, fix a small tubular radius $\epsilon$, and discard the terms with $j<J$. Set $\kk_\tau\coloneqq\Lie(G_\tau\cap K)$ and $\mm\coloneqq\kk_\tau^\perp$. Project $Y_j$ to the nearest point of $K\cdot\tau$ and lift this curve horizontally to a curve $h$ in $K$. Suppressing the index $j$, we write $Q$ and $T_0$ for the transformed triple and time component in the gauge $h^{-1}$. They satisfy
		\[
		T_0=h^{-1}h'\in\mm,\qquad Q=\tau+Z+W,\qquad
		Q'=F(Q)-[T_0,Q],
		\]
		with $Z\in\kk_\tau^3$, $|Z|^2+|W|^2<\epsilon^2$, and $W\in\mm^3$ orthogonal to the orbit. Projection onto $T_\tau(K\cdot\tau)$ determines $T_0$ smoothly in terms of $(Z,W)$. The projection of $F(Q)$ vanishes for $W=0$ and has zero differential at $(Z,W)=(0,0)$, as the Hessian of $f$ at $\tau$ annihilates the orbit directions. This gives $|T_0|\le C\epsilon|W|$. The linearization $L_\tau$ of $F$ at $\tau$ on the normal slice has eigenvalues
		\[
		\pm\left(\sum_i|\gamma(\tau_i)|^2\right)^{1/2},
		\qquad \gamma\notin\Phi(G_\tau,T),
		\]
		on the corresponding root spaces. Let $m>0$ be the smallest of their absolute values and put $\delta\coloneqq m/2$. The nonlinear remainder in the equation for $W$ vanishes for $W=0$ and has zero differential at the origin, so that
		\[
		W'=(L_\tau+E(t))W,\qquad \|E\|_\infty\le C\epsilon.
		\]

		We estimate $W$ by means of the exponential dichotomy of $L_\tau$ \cite[Lecture~4, (9) on p.~32 and Proposition~1 on p.~34]{Coppel}. As $W$ is bounded, variation of constants gives an integral equation for $W$ in which the negative spectral component is integrated from $t_0$ and the positive one from infinity. In the norm $\|\cdot\|_{\sigma,t_0}$ of the proof of Lemma~\ref{cross-lem:normal} with $0\le\sigma<m$, the integral operator has norm at most $\|E\|_\infty\bigl((m-\sigma)^{-1}+(m+\sigma)^{-1}\bigr)$. For $\epsilon$ sufficiently small, this is at most $1/2$ for both $\sigma=0$ and $\sigma=\delta$. The solution in weight $\delta$ is equal to $W$ by uniqueness in weight zero, and $\|W\|_{\delta,t_0}\le2\epsilon$.

		The estimate for $T_0$ now gives a limit $h(\infty)$, which lies in $K\cap G_\tau$ because the nearest point of $K\cdot\tau$ to $\tau_j$ is $\tau$. After right multiplication by $h(\infty)^{-1}$, we have $h-1=O(\epsilon^2e^{-\delta(t-t_0)})$.

		The next step is to replace $V_j\coloneqq\tau+Z_j$ by exact solutions. Since $[\kk_\tau,\mm]\subset\mm$, we have $V_j'=F(V_j)+e_j$, where $e_j$ is the orthogonal projection of $F(W_j)-[T_{0,j},W_j]$ onto $\kk_\tau^3$. This error satisfies $\|e_j\|_{2\delta,t_0}\le C_1\epsilon^2$. Put $R\coloneqq C_1\epsilon^2/\delta$ and consider the integral equation
		\[
		z_j(t)=-\int_t^\infty
		\bigl(F(V_j+z_j)-F(V_j)-e_j\bigr)(u)\,du
		\]
		in the norm $\|\cdot\|_{\delta,t_0}$. The right-hand side has norm at most $R/2$ at $z_j=0$, and on the closed ball of radius $R$ its Lipschitz constant is at most $C(\epsilon+R)/\delta$, as $\tau$ is central in $\g_\tau$. For $\epsilon$ sufficiently small, it is a contraction of this ball with constant at most $1/2$. The fixed point gives an exact real temporal solution $S_j\coloneqq V_j+z_j$ with limit $\tau_j$. The equations for $Q$ and $z_j$ give the same decay estimates for $W_j'$, $z_j'$, and $T_{0,j}'$, which proves \textup{(i)}.

		For \textup{(ii)}, pass to a subsequence on which $h_j(t_0)$ converges. The gauges, the $V_j$, and the errors $e_j$ then converge on compact time intervals. By dominated convergence, so does each iterate of the integral equation starting at $z_j=0$, and hence so do the fixed points $z_j$ and the $S_j$, as the contraction is uniform in $j$. The central part of $S_j$ is the constant central projection of $\tau_j$. The derived part has the invariants of the derived projection of $\tau_j$, which tend to zero. The last assertion follows from the uniform estimate for the temporal solutions and the inequality $|S_j(t)-\tau|\le \operatorname{dist}(Y_j(t),K\cdot\tau)+R e^{-\delta(t-t_0)}$.
	\end{proof}

	\begin{corollary}\label{cor:limit-expansion}
		Let $Y$ and $\tau$ be as in Lemma~\ref{lem:limit-nahm-data}. There exist $\varepsilon>0$ and $\Sigma=(\Sigma_1,\Sigma_2,\Sigma_3)\in(\kk\cap\g_\tau)^3$ such that
		\begin{equation}\label{eq:limiting-residue}
			Y_i(t)=\tau_i+\frac{\Sigma_i}{t}+O(t^{-1-\varepsilon})\quad\text{and}\quad[\Sigma_j,\Sigma_k]=-\Sigma_i
		\end{equation}
		for cyclic $(i,j,k)$. The component of $Y$ orthogonal to $\g_\tau$ decays exponentially. Here $\Sigma=0$ is allowed.
	\end{corollary}

	\begin{proof}
		Let $S$ be the limiting shadow of Lemma~\ref{lev-lem:shadow}. Its central part is $\tau$, and its derived part is bounded with nilpotent Lax matrices, as their invariants are constant in time and vanish at infinity. After a translation of the initial time, Lemma~\ref{nil-lem:asymptote} gives the expansion of $S$. The estimates in \textup{(i)} of Lemma~\ref{lev-lem:shadow} are uniform in $j$ and the gauges tend exponentially to $1$, so $Y-S$ decays exponentially. Both assertions follow, as $S$ takes values in $\g_\tau$.
	\end{proof}

	\section{Normal bundles of the marked real sections}
	\label{sec:normal-bundles}

	We determine the normal bundles of the real sections of $p:\Z\longrightarrow\PP^1$ constructed in Section~\ref{sec:global-real-lines}. The outcome is Corollary~\ref{cor:normal-regular-balanced}: at a regular complex Cartan value, each of these sections has normal bundle $\OO(1)^{\oplus\dim_{\C}\Q}$.

	The hyperk\"ahler geometry of coadjoint orbits accounts for the deformations with fixed asymptote and leaves an extension of $\tfr^*\otimes\OO(2)$ by $\tfr\otimes\OO$. Its class is represented by twice the derivative $D_rF_g(a,r)$ of the logarithmic torus map (Section~\ref{subsec:torus-filtration}), and the normal bundle is balanced exactly when this derivative is invertible. Section~\ref{subsec:dirichlet-scattering} writes the derivative as $\frac12(R_G(q)-\mathsf L)$, where $R_G(q)$ is an explicit positive operator determined by the roots and $\mathsf L\ge0$ is a Dirichlet scattering operator for the linearized Nahm equations. We need a strict upper bound for $\mathsf L$.

	To find it, we follow the solution backward in time until it reaches a pole. Up to sign, the scattering operator $\mathsf L_0$ at the pole, defined in Section~\ref{subsec:backward-poles}, is the inverse Gram matrix of a torus action on a moduli space of Nahm solutions, and we prove $\mathsf L_0\le R_G(q)$ by the maximum principle. As the endpoint moves forward from the pole, the difference between $R_G(q)$ and the scattering operator cannot decrease, and the inequality becomes strict at every smooth endpoint.

	In more detail, the proof is by induction on the semisimple rank of $G$. In a given rank, we first prove the inequality $\mathsf L_0\le R_G(q)$ at a pole. Equality holds if the residue is principal. The other residues are treated by a second induction, on the finitely many critical values attached to the residues. We then deduce the strict inequality at a smooth endpoint by following the solution back to its pole.

	Sections~\ref{subsec:backward-poles}--\ref{subsec:gluing-scattering} describe the pole, its boundary condition, and the moduli space $\mathcal M_\rho$ of solutions with a pole of residue $\rho$, and the spaces $B_\rho(q)$ of such solutions with fixed asymptotic triple $q$. The comparison is carried out in Section~\ref{subsec:sharp-scattering}. On a first reading, one may read the definitions and statements in Sections~\ref{subsec:backward-poles}--\ref{subsec:gluing-scattering}, accept Proposition~\ref{pole-hyp:pole} and Lemma~\ref{lem:normal-pole-compatibility}, and pass to Section~\ref{subsec:sharp-scattering}. Positivity of $D_rF_g(a,r)$, which is stronger than invertibility, is used again in Section~\ref{sec:global-evaluation}.

	Recall from Section~\ref{subsec:twistor-conventions} that the normal bundle $N_{s/\Z}$ of a real section $s$ of $p$ identifies canonically with $s^*T_{\Z/\PP^1}$. A holomorphic vector bundle on $\PP^1$ is said to be \emph{balanced} if it is a direct sum of copies of $\OO(1)$. We call $s$ \emph{balanced} if its normal bundle is balanced, i.e., if $N_{s/\Z}\cong\OO(1)^{\oplus\dim_{\C}\Q}$.

	We record a criterion for balancedness, which applies here to the deformations with fixed asymptote and in Section~\ref{sec:leaf-twistors} to the symplectic leaves. A \emph{real structure} on a holomorphic vector bundle over $\PP^1$ is an antiholomorphic involution of its total space that covers the antipodal map and is antilinear on the fibres.

	\begin{lemma}\label{lem:balanced-criterion}
		Let $N\longrightarrow\PP^1$ be a holomorphic vector bundle of rank $r$ and degree $r$ with a real structure. If every vector of the fibre $N_0$ is the value at zero of a real holomorphic section, then $N\cong\OO(1)^{\oplus r}$.
	\end{lemma}

	\begin{proof}
		Let $\tau_0:N_0\longrightarrow N_\infty$ be the antilinear isomorphism given by the real structure. For $v\in N_0$, choose real sections $p_1,p_2$ with values $v$ and $iv$ at zero. Then $p_1+ip_2$ vanishes at zero and takes the value $2\tau_0(v)$ at infinity. Letting $v$ run through a basis of $N_0$, we obtain a morphism $\OO(1)^{\oplus r}\longrightarrow N$ that is invertible at infinity. The two bundles have the same degree, so its determinant is a non-zero constant and the morphism is an isomorphism.
	\end{proof}

	\subsection{The torus filtration and its extension class}
	\label{subsec:torus-filtration}

	Let $s$ be a marked section with regular complex Cartan asymptote $a$. We call a Nahm solution \emph{smooth-endpoint} if it is smooth on $[0,\infty)$, as in Section~\ref{subsec:marked-nahm}, in contrast with the solutions having a pole at zero that appear from Section~\ref{subsec:backward-poles} onwards. Recall from \eqref{eq:global-evaluation} that $F_g(a,r)$ describes the dependence of the positive torus factor of $s(0)$ on the real Cartan parameter $r$ at fixed $a$ and $gT$. Its derivative $D_rF_g(a,r):\afr\longrightarrow\afr$ with respect to $r$ determines the splitting type of $N_{s/\Z}$.

	\begin{proposition}\label{prop:normal-euler}
		Let $s$ be a marked section obtained from a smooth-endpoint Nahm solution with regular complex Cartan asymptote $a$. The following statements hold.
		\begin{itemize}
			\item[\textup{(i)}] With respect to the relative $\OO(2)$-valued symplectic form, $N_{s/\Z}$ is the orthogonal direct sum of a balanced bundle of rank $2|\Phi^+|$ and a bundle $N_{s/\Z}^{\mathrm{tor}}$ of rank $2\rk G$ fitting into an exact sequence
		\begin{equation}\label{eq:normal-euler-sequence}
			0\longrightarrow\tfr\otimes\OO\longrightarrow N_{s/\Z}^{\mathrm{tor}}\longrightarrow\tfr^*\otimes\OO(2)\longrightarrow0.
		\end{equation}
			\item[\textup{(ii)}] In the fixed torus and moment-map frames, $2D_rF_g(a,r)$ represents the extension class of \eqref{eq:normal-euler-sequence}.
			\item[\textup{(iii)}] If $k\coloneqq\dim_{\R}\ker D_rF_g(a,r)$, then
		\[
			N_{s/\Z}\cong\OO^{\oplus k}\oplus\OO(1)^{\oplus(\dim_{\C}\Q-2k)}\oplus\OO(2)^{\oplus k}.
		\]
			In particular, $N_{s/\Z}$ is balanced if and only if $D_rF_g(a,r)$ is invertible.
		\end{itemize}
	\end{proposition}

	\begin{proof}
		Let $\tfr_s\subset N_{s/\Z}$ denote the image of the infinitesimal right $T$-action along $s$, a trivial subbundle canonically isomorphic to $\tfr\otimes\OO$, and write $\xi^\#$ for the section induced by $\xi\in\tfr$. As the action of $T$ on $\Q$ is free and Hamiltonian, the differential of its moment map is a surjection $N_{s/\Z}\longrightarrow\tfr^*\otimes\OO(2)$ whose kernel is the symplectic orthogonal $\tfr_s^\perp\supset\tfr_s$. This gives the torus filtration
		\[
	0\subset \tfr_s\subset \tfr_s^\perp\subset N_{s/\Z}\quad\text{with}\quad N_{s/\Z}/\tfr_s^\perp\cong\tfr^*\otimes\OO(2),
		\]
		and $\tfr_s^\perp/\tfr_s$, with the induced non-degenerate $\OO(2)$-valued form, has rank and degree $2|\Phi^+|$.

		The quotient $\tfr_s^\perp/\tfr_s$ records the deformations with fixed asymptote. Vary the orbit parameter $gT$ while keeping the asymptotic triple fixed, as in Section~\ref{subsec:regular-coverage}. Each tangent vector $v$ at $gT$ gives rise to a real section $b_v$ of $\tfr_s^\perp/\tfr_s$, and $v\mapsto b_v(0)$ identifies $T_{gT}(G/T)$ with the fibre at zero. By Lemma~\ref{lem:balanced-criterion}, $\tfr_s^\perp/\tfr_s\cong\OO(1)^{\oplus 2|\Phi^+|}$.

		The extension of $\tfr_s^\perp/\tfr_s\cong\OO(1)^{\oplus2|\Phi^+|}$ by $\tfr_s\cong\tfr\otimes\OO$ splits uniquely, since $\OO(-1)$ has no cohomology. The resulting lift $\widetilde{(\tfr_s^\perp/\tfr_s)}\subset\tfr_s^\perp$ is symplectic, and its symplectic complement $N_{s/\Z}^{\mathrm{tor}}$ satisfies \eqref{eq:normal-euler-sequence}. This proves \textup{(i)}.

		To prove \textup{(ii)}, we construct a section $w_v$ of $N_{s/\Z}^{\mathrm{tor}}$ for each $v\in\afr$ and use it to compare the lifts of $v$ at the two poles. Fix $\Ad_g a$ and vary $r$ in the direction of $v$. After an adjustment of the compact torus phase, the resulting real deformation section $w_v$ has Cartan moment variation $-\zeta v$ and logarithmic torus variations $D_rF_g(a,r)v$ and $-D_rF_g(a,r)v$ at the north and south poles, respectively. The value at the north pole is read from \eqref{eq:global-evaluation}. The value at the south pole follows by reality, as the real structure acts on $\tfr_s\cong\tfr\otimes\OO$ through $\theta$, which is $-1$ on $\afr$. Its projection to $\widetilde{(\tfr_s^\perp/\tfr_s)}\cong\OO(1)^{\oplus 2|\Phi^+|}$ vanishes at both poles and hence identically, so $w_v$ is a section of $N_{s/\Z}^{\mathrm{tor}}$.

		Now twist \eqref{eq:normal-euler-sequence} by $\OO(-2)$. The northern and southern lifts of $v$ are $-(w_v-(D_rF_g(a,r)v)^\#)/\zeta$ and $-(w_v+(D_rF_g(a,r)v)^\#)/\eta$, respectively. Their difference, the northern lift minus the southern one, is the \v{C}ech coboundary, equal to $2(D_rF_g(a,r)v)^\#/\zeta$ in the northern frame. Identifying $H^1(\PP^1,\OO(-2))$ with $\C$ by sending the \v{C}ech class of $\zeta^{-1}$ to $1$, we obtain \textup{(ii)}.

		The operator $D_rF_g(a,r)$ is symmetric by Lemma~\ref{lem:normal-dirichlet}, whose proof does not use the present proposition, and can be diagonalized. Each non-zero eigenvalue gives a non-split extension of $\OO(2)$ by $\OO$, isomorphic to $\OO(1)\oplus\OO(1)$, and each zero eigenvalue gives $\OO\oplus\OO(2)$. Together with \textup{(i)}, this proves \textup{(iii)}.
	\end{proof}

	\subsection{Dirichlet scattering and the Euler operator}
	\label{subsec:dirichlet-scattering}

	We compute $D_rF_g(a,r)$ by differentiating the two summands of $F_g(a,r)$ in \eqref{eq:global-evaluation}. The marking contributes an operator determined by the roots of $G$. The contribution of $\log|t_g(a,r)|$ comes from the linearized Nahm equations.

	Retain the notation $\mathcal A,\beta,a,r$ of Section~\ref{subsec:marked-nahm} and write $q\coloneqq(i\tau_1,i\tau_2,i\tau_3)\in\afr^3$ for the real asymptotic triple. From now on, the letter $q$ denotes this triple and no longer a marked section. If $q$ is regular, i.e., if $\alpha(q)\ne0$ for all $\alpha\in\Phi^+$, we define the root operator $R_G(q)$ by its quadratic form
	\begin{equation}\label{eq:normal-root-operator}
		B_{\afr}(R_G(q)v,v)=\sum_{\alpha\in\Phi^+}\frac{\alpha(v)^2}{|\alpha|_{B_{\afr}}^2\,|\alpha(q)|},\qquad v\in\afr,
	\end{equation}
	where $|\alpha|_{B_{\afr}}^2\coloneqq B_{\afr}(\alpha^\sharp,\alpha^\sharp)$ and $|\alpha(q)|$ is the Euclidean length of the three real root values. For symmetric operators $A_1,A_2$ on $\afr$, we write $A_1\leq A_2$ if $B_{\afr}((A_2-A_1)v,v)\geq0$ for all $v\in\afr$. If the complex parameter $a$ is regular, then so is $q$. Conversely, a regular triple acquires a regular complex parameter after a generic rotation of $\R^3$. With the conventions of Section~\ref{sec:global-real-lines}, the quantities in \eqref{eq:global-lax-data} and \eqref{eq:global-hopf-parameters} satisfy $\Delta_\alpha(a,r)=4|\alpha(q)|/|\alpha|_{B_{\afr}}^2$, so $R_G(q)=2H_{\mathrm{Hopf}}(a,r)$, where
	\[
		H_{\mathrm{Hopf}}(a,r)=\frac12\sum_{\alpha\in\Phi^+}\frac{\alpha^\vee\otimes L_\alpha}{\Delta_\alpha(a,r)},
	\]
	and $\alpha^\vee\otimes L_\alpha$ denotes the map $v\mapsto\alpha^\vee L_\alpha(v)$.

	\begin{lemma}[Dirichlet identity]\label{lem:normal-dirichlet}
		Let $T$ be a smooth-endpoint Nahm solution in temporal gauge with regular complex Cartan value. Put $V_T(t)\coloneqq-\sum_{i=1}^3\ad(T_i(t))^2\ge0$ on $i\kk$.
		\begin{itemize}
			\item[\textup{(i)}] For each $v\in\afr$, there are a unique element $\mathsf Lv\in\afr$ and a unique Jacobi field $u_v$ satisfying, for some $N\ge0$ and $\sigma>0$,
		\begin{equation}\label{eq:normal-jacobi}
			u_v''=V_Tu_v,\qquad u_v(0)=0,\quad\text{and}\quad u_v(t)=tv-\mathsf L v+O(t^Ne^{-\sigma t})\quad(t\longrightarrow\infty).
		\end{equation}
			\item[\textup{(ii)}] The Dirichlet scattering operator $\mathsf L:\afr\longrightarrow\afr$ determined by \eqref{eq:normal-jacobi} is symmetric and non-negative. One has
		\begin{align}
			B_{\afr}(\mathsf L v,v)&=\int_0^\infty\left(|u_v'-v|^2+\sum_{i=1}^3|[T_i,u_v]|^2\right)dt\quad\text{and}\label{eq:normal-energy}\\
			D_rF_g(a,r)&=H_{\mathrm{Hopf}}(a,r)-\frac12\mathsf L=\frac12(R_G(q)-\mathsf L).\label{eq:normal-scattering-H}
		\end{align}
		\end{itemize}
	\end{lemma}

	\begin{proof}
		An infinitesimal complex gauge transformation with parameter $\xi$ induces the variation $(\delta\mathcal A,\delta\beta)=(-\xi'-[\mathcal A,\xi],[\xi,\beta])$. The linearized real equation then takes the form $\mathcal L_Th=0$ for $h\coloneqq(\xi+\xi^*)/2$, where
		\[
		\mathcal L_T=-\bigl(\partial_t+\ad T_0\bigr)^2-\sum_{i=1}^3\ad(T_i)^2
		\]
		is the Nahm gauge Laplacian \cite[proof of Proposition~3.2, pp.~265--266]{Biquard96}. In temporal gauge, this is the equation $h''=V_Th$. We shall obtain $u_v$ from the field $h$ that arises when $r$ varies. A compact gauge transformation of the whole family, tending to $1$ at infinity, puts the background solution in temporal gauge. It left-translates $g$ by a fixed element of $K$ and leaves $D_r\log|t_g(a,r)|$ unchanged.

		The normalized frame at $\zeta=0$ satisfies $U'=\tfrac12Ur-\mathcal A U$, $\beta U=-Ua$, and $U(\infty)=1$. Fix $a$ and $g$ and let $r'$ vary in a neighbourhood of $r$. We first change the representatives so that the compact part of $t_g(a,r')$ does not vary with $r'$. We then differentiate the frame equations. Put $d(r')\coloneqq t_g(a,r')|t_g(a,r')|^{-1}\in T_K$ and use the logarithm of $d(r')d(r)^{-1}$ with values in $\Lie(T_K)$ that vanishes at $r'=r$. For a smooth function $\psi:[0,\infty)\longrightarrow[0,1]$ equal to zero near zero and to one near infinity, consider the family of compact gauge transformations
		\[
			p_{r'}(t)\coloneqq\exp\bigl(\psi(t)\log(d(r')d(r)^{-1})\bigr).
		\]
		Each $p_{r'}$ is based at zero and has limit $d(r')d(r)^{-1}$ at infinity. Since $p_r=1$, the background solution remains in temporal gauge. By Section~\ref{subsec:regular-coverage}, the new torus coordinate is $t_g(a,r')d(r)d(r')^{-1}=|t_g(a,r')|d(r)$. Denoting the new representatives and their frames as before, we obtain $(\delta t_g)t_g^{-1}=(D_r\log|t_g(a,r)|)v$ upon differentiating at $r$ in the direction of $v\in\afr$. Since $\Ad_U(v/2)$ is $\mathcal A$-parallel and commutes with $\beta$, differentiation of the frame equations shows that $\xi\coloneqq(\delta U)U^{-1}-t\Ad_U(v/2)$ is the parameter of a complex gauge variation. The corresponding solution $h$ of $\mathcal L_Th=0$ has initial value the real part of $\Ad_g((D_r\log|t_g(a,r)|)v)$, and $h=-tv/2+O(t^Ne^{-\sigma t})$, as $U-1$ decays exponentially.

		We correct the initial value by means of bounded solutions. For each $w\in\afr$, the real part $S_w$ of $\Ad_Uw$ solves the same equation, with $S_w(0)$ equal to the real part of $\Ad_gw$ and $S_w(\infty)=w$. Hence $u_v\coloneqq-2(h-S_{(D_r\log|t_g(a,r)|)v})$ satisfies \eqref{eq:normal-jacobi} with $\mathsf L=-2D_r\log|t_g(a,r)|$. The difference of two such fields has zero Jacobi energy, which gives uniqueness and proves \textup{(i)}.

		The operator $\mathsf L$ is symmetric because the Wronskian of $u_v$ and $u_w$ is constant. Integration by parts on $[0,R]$ gives
		\[
		\int_0^R (|u_v'|^2+B_{i\kk}(u_v,V_Tu_v))\,dt=R|v|^2-B_{\afr}(\mathsf L v,v)+o(1),
		\]
		and \eqref{eq:normal-energy} follows by expanding the square. In particular, $\mathsf L\ge0$. The same computation shows that $u_v$ minimizes the energy on the right-hand side of \eqref{eq:normal-energy} among fields of zero trace and slope $v$. We refer to this fact as the minimizing property.
		Finally, the derivative of the marking term in \eqref{eq:global-evaluation} is $H_{\mathrm{Hopf}}(a,r)$, which together with $\mathsf L=-2D_r\log|t_g(a,r)|$ gives \eqref{eq:normal-scattering-H}.
	\end{proof}

	We refer to $D_rF_g(a,r)$ as the \emph{Euler operator}. Note the minus sign in \eqref{eq:normal-scattering-H}: the non-negativity of $\mathsf L$ bounds $D_rF_g(a,r)$ from above, whereas positivity requires that $\mathsf L<R_G(q)$ at a smooth endpoint.

	\subsection{Backward poles and their boundary condition}
	\label{subsec:backward-poles}

	We first locate the pole of a non-constant solution that is bounded in forward time. We then expand the solution at the pole, and finally specify the boundary condition for Jacobi fields there.

	Every non-constant temporal solution that is bounded in forward time has a pole in its past. Let $T$ be such a solution and put $|T(t)|^2\coloneqq\sum_i|T_i(t)|^2$ and $Q(T)\coloneqq\sum_{i<j}|[T_i,T_j]|^2$. Since $\frac{d}{dt}|T(t)|^2\le0$ and $\frac{d^2}{dt^2}|T(t)|^2=6Q(T(t))$, a bounded extension to the whole line would be constant. On a fixed level of the Lax invariants one has $c|T|^4\le Q(T)\le C|T|^4$ for $|T|$ sufficiently large, as a non-zero commuting compact triple cannot have a nilpotent Lax pencil. Integrating twice in reversed time, we find that $T$ blows up at a finite time $t_*$, with $|T(t)|^2\asymp(t-t_*)^{-2}$.

	Put $x\coloneqq t-t_*$ and $S\coloneqq xT$. In the time variable $-\log x$, $S$ is a negative gradient trajectory of $\mathcal W$ in \eqref{nil-eq:W}, bounded and bounded away from zero. As in the proof of Lemma~\ref{nil-lem:asymptote}, the critical locus of $\mathcal W$ consists of finitely many compact Morse--Bott orbits of residue triples, and $S$ approaches a single non-zero orbit. Multiply the vector field by a smooth function of compact support equal to one near this orbit and extend it by zero to the one-point compactification of $\kk^3$. By the Morse--Bott condition, the orbit is a normally hyperbolic manifold of fixed points of the time-one map, and the local stable foliation theorem \cite[Theorem~4.1]{HPS} gives exponential convergence to a point $\sigma$ of the orbit.

	We refine this to an expansion of $T$ in powers of $x$. Write $Z_{\kk}(\sigma)$ for the common centralizer of $\sigma_1$, $\sigma_2$, and $\sigma_3$ in $\kk$. We show that every positive exponent occurring in the expansion of $S-\sigma$ in $x$ is at least one and that
	\begin{equation}\label{pole-eq:pole}
		T_i(x)=\sigma_i/x+z_i+O(x^\epsilon),\qquad
		[\sigma_j,\sigma_k]=-\sigma_i,\quad\text{and}\quad
		z_i\in Z_{\kk}(\sigma).
	\end{equation}
	Half-integral powers of $x$ can occur, so we put $x=s^2$ and seek a solution of the form $Z\coloneqq S-\sigma=\sum_{k\ge1}Z_ks^k$. Let $A$ be the linearization at $\sigma$ of the map with components $S_i+[S_j,S_k]$. Decompose $\g$ under the image of $\mathfrak{su}_2$ spanned by $\sigma$, and say that an irreducible summand of dimension $2m+1$ has \emph{residue spin} $m$. On the triples with entries in such a summand, the eigenvalues of $A$ are $m+1,0,-m$ on the respective summands of total spin $m+1,m,m-1$ that occur. Nahm's equations give the recursion
	\[
	(k-2A)Z_k=2\sum_{a+b=k}Q_{\mathrm{Nahm}}(Z_a,Z_b),
	\]
	where $Q_{\mathrm{Nahm}}$ denotes the symmetric bilinear map associated to the quadratic term. For each $k\ge1$, put $E_k\coloneqq\ker(k-2A)$ and $p_k\coloneqq\pr_{E_k}Z_k$. We claim that the $p_k$ may be prescribed arbitrarily and that $Z_k$ has residue spin at most $k/2-1$. Suppose that the bound on spins holds in all lower degrees. Since the bracket of terms of spins $m$ and $n$ has spin at most $m+n$, the right-hand side of the recursion has spin at most $k/2-2$ and is orthogonal to $E_k$, which lies in residue spin $k/2-1$. The recursion then determines $Z_k-p_k$ uniquely, in spins at most $k/2-2$, and the claim follows by induction. In particular, $Z_1=0$ and $Z_2$ takes values in $Z_\kk(\sigma)$ in each component.

	Only finitely many $E_k$ are non-zero. The inverse of $k-2A$ on $E_k^\perp$ has norm at most one, as $2A$ is symmetric with integral spectrum. Choose $M_k\ge|p_k|$, with $M_k=0$ if $E_k=0$. The solution of
	\[
	b(s)=\sum_{k\ge1}M_ks^k+2\|Q_{\mathrm{Nahm}}\|b(s)^2,\qquad b(0)=0,
	\]
	is then a majorant of the series. We obtain convergence near zero, uniformly for bounded parameters $(p_k)$, and analytic dependence on these parameters.

	Every trajectory converging to $\sigma$ is of this form. For sufficiently small parameters, evaluation of $S$ at $x=1$ takes values in the local strong stable leaf at $\sigma$. Its differential at the zero parameter is $(p_k)\mapsto\sum_kp_k$, an isomorphism onto the positive spectral subspace of $A$, which is the tangent space of the leaf at $\sigma$. The inverse function theorem thus gives a chart on the leaf, and any trajectory converging to $\sigma$ lies in this chart for $x$ sufficiently small. As the series for $S(x_0x)$ has parameters $x_0^{k/2}p_k$, we may apply the chart at a small $x_0>0$ and undo the rescaling. This gives the expansion
	\begin{equation}\label{pole-eq:series}
		T(x)=\sigma/x+\sum_{k\ge2}Z_kx^{k/2-1},
	\end{equation}
	and with it \eqref{pole-eq:pole}. We call the residue \emph{principal} if $\sigma_2+i\sigma_3$ is a regular nilpotent element of $\g$. All spins are then integral.

	We now specify the Jacobi boundary condition at this pole. Suppose that the forward asymptotic triple lies in the Cartan subalgebra and is regular. In the coordinate $x$ we impose \emph{full zero trace}, i.e., $u_{0,v}(0)=0$ even in the centralizer of the residue, where finiteness of the energy alone would not force it. The matching argument in Section~\ref{subsec:gluing-scattering} gives existence and uniqueness for each slope $v\in\afr$ at infinity. We write $\Lsc_0$ for the scattering operator at the pole and $\Lsc_s$ for the operator obtained by imposing zero trace at the smooth cut $s>0$, with time measured from $s$.

	The energy identity, the symmetry of the scattering operator, and the minimizing property from Lemma~\ref{lem:normal-dirichlet} and its proof remain valid at the pole, provided that the boundary terms at zero vanish. Write $u\coloneqq u_{0,v}$ and $f\coloneqq|u|^2$. We have
	\[
	f''=2|u'|^2+2B_{i\kk}(u,V_Tu)\ge0
	\]
	and $f(0)=0$, so $f'$ is non-negative and non-decreasing and hence bounded near zero. The zero trace condition alone thus implies that the Jacobi energy is finite near zero, and the Cauchy--Schwarz inequality gives
	\begin{equation}\label{pole-eq:trace}
		|u(x)|^2\le x\int_0^x|u'|^2\,dt=o(x)\qquad(x\downarrow0).
	\end{equation}
	By convexity and \eqref{pole-eq:trace}, $f'(y)\longrightarrow0$ as $y\downarrow0$. The boundary term $B_{i\kk}(u,u')=f'/2$ therefore vanishes at zero, and \eqref{eq:normal-energy} holds at the pole. In particular, $\Lsc_0v=0$ if and only if $u_{0,v}(t)=tv$ and $[T_i(t),v]=0$ for all $t>0$. In the proofs of the other two properties, the boundary terms pair $u$ with a second field $w$ satisfying $|w(x)|^2=o(x)$. As $|u'|^2+|w'|^2$ is integrable near zero, these terms tend to zero along a sequence $x_k\downarrow0$.

	\subsection{The framed pole moduli space}
	\label{subsec:framed-poles}

	To vary the solution, and to interpret $\Lsc_0$ geometrically, we need a moduli space of Nahm solutions with a pole. We assemble it from a finite interval adjacent to the pole and a half-line. In this subsection, we recall the first piece. Fix a residue $\rho=(\sigma_1,\sigma_2,\sigma_3)$ and let $a>0$ denote a cut time. Write $N_\rho(a)$ for the moduli space of Nahm solutions on $(0,a]$ with residue $\rho$ at zero and gauge transformations framed at both ends. As in Section~\ref{subsec:singular-coverage}, we associate to $\rho$ the $\mathfrak{sl}_2$-triple $(e_\rho,h_\rho,f_\rho)$ given by
	\[
	e_\rho\coloneqq\sigma_2+i\sigma_3,\qquad h_\rho\coloneqq-2i\sigma_1,\quad\text{and}\quad f_\rho\coloneqq e_\rho^*.
	\]
	The corresponding Slodowy slice is $S_\rho\coloneqq e_\rho+\ker(\ad f_\rho)$. Bielawski \cite[Section~3, Proposition~3.1]{BielawskiGroup} identifies $N_\rho(1)$ with $G\times S_\rho$ as a complex-symplectic manifold. His slice in \cite[(1.2)]{BielawskiGroup} is $y+\ker(\ad x)$, with $y=e_\rho$ and $x=f_\rho$ in our notation. Rescaling the interval by $T_i(t)\mapsto aT_i(at)$ preserves the residue and gives the corresponding biholomorphism for $N_\rho(a)$ \cite[Section~1, p.~18]{BielawskiSlices}. We write $(y,g)\in S_\rho\times G$ for the point $(g^{-1},y)$ of Bielawski's product, and we use the finite-energy realization of $N_\rho(a)$ in \cite[Appendix~A, pp.~34--35, proof of Theorem~A.1]{BielawskiSlices}. After rescaling the interval, the data belong to $(0,\rho/t)+L^2$ and the gauge algebra is $H^1_0((0,a),\kk)$. The quotient carries the positive $L^2$ metric.
	This gauge algebra imposes zero trace at the pole even in the residue centralizer, in accordance with the boundary condition of Section~\ref{subsec:backward-poles}. By Hardy's inequality, $\|u/t\|_2\le 2\|u'\|_2$ for $u\in H^1$ with $u(0)=0$, so in temporal gauge the Jacobi form $\int_0^a(|u'|^2+\sum_i|[T_i,u]|^2)\,dt$ is bounded and coercive on the gauge algebra. In particular, the vanishing branch $t^{3/2}$ in spin $1/2$ is admissible. For the same reason, passing to temporal gauge preserves the $L^2$ condition on the remainders, which are then analytic in $\sqrt t$ \cite[Appendix~A]{BielawskiSlices}. As the majorant for \eqref{pole-eq:series} is uniform for bounded free coefficients, convergence of these coefficients, of the solutions away from the pole, and of the endpoint parallel transports gives convergence in the finite-energy quotient.

	The three moment equations take values in the dual of $H^1_0$, by Hardy's inequality and $L^1\subset(H^1_0)^*$. The adjoint of their differential is given by the three quaternionic translates of the infinitesimal gauge action, whose images are mutually orthogonal. By coercivity, the differential is surjective. The tangent space is therefore the space of weak solutions of the linearized equations modulo based infinitesimal gauge transformations.

	\subsection{Gluing and smooth Dirichlet scattering}
	\label{subsec:gluing-scattering}

	We now glue the finite interval $(0,a]$ to the half-line $[a,\infty)$. The resulting moduli space $\mathcal M_\rho$ carries a torus action, and its quotients $B_\rho(q)$ consist of the solutions with residue $\rho$ and asymptotic triple $q$. These spaces are considered by Atiyah--Bielawski \cite[Sections~3 and~6]{AB}, who denote them by $M(\rho)$ and $N(\rho,\tau)$. The space $\mathcal M_\rho$ is auxiliary. It is not a model of $\Q$, and it enters only through the operator $\Lsc_0$. Since variations of the asymptotic triple are not square-integrable, its metric is induced by the renormalized pairing \eqref{pole-eq:gluedmetric}, which follows \cite{BielawskiGM}, and is defined where $\Lsc_0>0$. It is positive on the quotients $B_\rho(q)$ and negative on the torus orbits where $\Lsc_0>0$, and there $-\Lsc_0$ is the inverse Gram matrix of the torus action.

	Recall that $q=(i\tau_1,i\tau_2,i\tau_3)\in\afr^3$ denotes the real asymptotic triple, and write $(\afr^3)^{\reg}$ for the set of regular triples, i.e., the complement in $\afr^3$ of the union of the subspaces $(\ker\alpha)^3$, $\alpha\in\Phi^+$. Here $\ker\alpha$ denotes the kernel of $\alpha|_{\afr}$, so that $(\ker\alpha)^3$ has real codimension three.
	We specify the framing at infinity in the original time coordinate $t$. For $\lambda>0$, write $C^k_\lambda$ for the space of $C^k$ functions on $[a,\infty)$ with finite norm
	\[
	\|f\|_{C^k_\lambda}\coloneqq\sum_{\ell=0}^k\sup_{t\ge a} e^{\lambda(t-a)}|f^{(\ell)}(t)|.
	\]
	We allow all four components $T_j$, including $T_0$, to have limits $\tau_j\in\Lie(T_K)$, with $T_j-\tau_j\in C^1_\lambda$ for some $\lambda>0$. At the pole we use the domain of Section~\ref{subsec:framed-poles}. A gauge transformation consists of an $H^1$ map $(0,a]\longrightarrow K$ based at zero and a $C^2$ map $g:[a,\infty)\longrightarrow K$ with the same value at $a$. We require that $g(t)\exp(-tb)$ tend to $1$ with remainder in $C^2_\lambda$ for some $b\in\Lie(T_K)$ and some $\lambda>0$. Let $\mathcal M_\rho$ denote the resulting moduli space with $q$ varying in $(\afr^3)^{\reg}$. Allowing $g(t)\exp(-tb)$ to tend to any element of $T_K$ gives the residual torus action on $\mathcal M_\rho$. We denote by $B_\rho(q)$ the quotient of the level $q$ by this action.

	Use the identification $\kk\longrightarrow i\kk$, $\xi\longmapsto i\xi$, of Section~\ref{subsec:marked-nahm} to write the infinitesimal gauge action at $T$ in the form
	\[
	d_Tu\coloneqq\bigl(-D\xi,[\xi,T_1],[\xi,T_2],[\xi,T_3]\bigr),\qquad
	D\coloneqq\partial_t+\ad T_0,\quad \xi\coloneqq-iu.
	\]
	Here $u$ is $H^1$ on $(0,a]$, with $u(0)=0$, and its trace at $a$ agrees with that of its restriction to $[a,\infty)$. On the half-line, $u(t)=tv+h+f(t)$, where $v,h\in\afr$ and $f\in C^2_\lambda$ for some $\lambda>0$. We call $h$ the infinitesimal torus phase. The gauge algebra defining $\mathcal M_\rho$ consists of the parameters for which $h=0$. Write $K_h$ for the fundamental vector field of the residual torus action associated to $-ih\in\Lie(T_K)$.

	The following proposition collects the properties of these spaces used in Section~\ref{subsec:sharp-scattering}. The description in~\textup{(i)} and the Weyl symmetry in~\textup{(iv)} go back to Bielawski and Atiyah--Bielawski \cite{BielawskiGM,AB}. We include the details needed for the operator $\Lsc_0$. We shall need the description of $B_\rho(q)$ as an affine variety in~\textup{(i)}, the continuity of $\Lsc_0$ in~\textup{(ii)}, the formula for the Gram matrix in~\textup{(iii)}, and the Weyl symmetry and homogeneity in~\textup{(iv)}.

	\begin{proposition}[Pole moduli and Dirichlet compatibility]
		\label{pole-hyp:pole}
		Fix a residue $\rho$ and a regular triple $q\in(\afr^3)^{\reg}$. After rotation to a regular complex asymptote $\beta$, let $\mathcal O_\beta$ denote the adjoint orbit of $\beta$.
		\begin{itemize}
			\item[\textup{(i)}] The space $B_\rho(q)$ is a smooth positive hyperk\"ahler manifold, biholomorphic to $S_\rho\cap\mathcal O_\beta$ in the chosen complex structure. It is a point if $\rho$ is principal. The torus extension $\mathcal M_\rho$ is smooth and carries three closed two-forms $\omega_\mu$, induced by the renormalized pairing \eqref{pole-eq:gluedmetric}, with torus moment map $q$.
			\item[\textup{(ii)}] The full zero-trace operator $\Lsc_0$ varies smoothly in fixed-residue charts, including at points where $\ker\Lsc_0\ne0$. In temporal coordinates, suppose that the pole coefficients and endpoint parallel transports converge and that the asymptotic triples converge to a regular triple. Convergence of the solutions on compact subintervals of $(0,\infty)$ and of the tail remainders in a common exponential norm then gives convergence in $\mathcal M_\rho$.
			\item[\textup{(iii)}] On the locus where $\Lsc_0>0$, $\mathcal M_\rho$ carries a non-degenerate pseudo-hyperk\"ahler metric. The horizontal gauge field $X_v\coloneqq d_Tu_{0,v}$ has phase $-\Lsc_0v$ and satisfies $g(X_v,X_w)=-B_{\afr}(\Lsc_0v,w)$. The torus Gram matrix is $-\Lsc_0^{-1}$, and the hyperk\"ahler quotient of this locus by the torus at $q$ is the corresponding open subset of $B_\rho(q)$ with its positive metric.
			\item[\textup{(iv)}] The normalizer $N_K(T_K)$ acts on $\mathcal M_\rho$ by changes of asymptotic frame, inducing an action of $W$ on the family of quotients $B_\rho(q)$. The operator $\Lsc_0$ on this family is $W$-equivariant and homogeneous of degree $-1$ under the scaling $T(t)\mapsto cT(ct)$, $c>0$.
		\end{itemize}
	\end{proposition}

	\begin{proof}
		We first glue the two pieces and identify the complex structure of the quotient. We then construct charts on the half-line, solve the Dirichlet problem on either side of the cut, and match the solutions at the cut. Throughout, we follow Atiyah--Bielawski \cite[(3.5) and Section~6]{AB} in describing the torus bundle over the family of positive fixed-asymptote quotients. We also verify that the identification in \cite[(4.2)]{AB} gives the full intersection $S_\rho\cap\mathcal O_\beta$. Their quadruple corresponds to our $(T_0,-T_1,T_2,T_3)$ \cite[(2.1), (6.4), and (6.5)]{AB}, \cite[(2.2)]{BielawskiGM}, so that the complex fields are $T_0-iT_1$ and $T_2+iT_3$. One may choose the rotation in the statement to avoid the finitely many root directions and compensate for the rotation of the residue by the image of $SU(2)$ at the pole.

		We glue $N_\rho(a)$ to Bielawski's smooth-endpoint space $M_K(-a)$ \cite[Propositions~4.1--4.2 and Theorem~4.3]{BielawskiGM}. The parameter $-a$ gives the affine term $tv$ of the infinitesimal gauge transformations: in the tail coordinate $s=t-a$, the gauge transformations of \cite{BielawskiGM} with parameter $c$ are asymptotic to $\exp(hs-ch)$, which is $\exp(ht)$ for $c=-a$. The common value of a gauge transformation at $a$ gives rise to the diagonal $K$-action on the two framed factors. Its moment map is the difference of the spatial triples at $a$.

		For fixed $q$, consider the product of $N_\rho(a)$ with the positive hyperk\"ahler manifold obtained by fixing the asymptotic triple in $M_K(-a)$ to be $q$ and dividing by $T_K$. Tangent vectors to this quotient are represented by decaying fields, on which the renormalized pairing of \cite[(3.2)]{BielawskiGM} is the $L^2$ pairing, hence positive. The diagonal $K$-action is free, since a parallel gauge transformation on $(0,a]$ based at zero is trivial. At a point of the zero fibre of the matching moment map, the three quaternionic translates of the tangent space to the $K$-orbit are mutually orthogonal by equivariance. Freeness and positivity imply that the differential of the moment map is surjective. The same holds on the level $q$ of the torus extension, where the matching moment map is the pullback of this map along the principal $T_K$-bundle.

		Equality of the spatial triples at $a$ suffices for gluing. Near $a$ the components of a weak solution on the finite interval are $L^2$, so \eqref{eq:global-nahm} gives $T_i'\in L^1$ for $i=1,2,3$ and the spatial components have traces at $a$. Solve $p'=pT_0$ on either side of $a$ with $p(a)=1$ and interpolate to the identity away from $a$. In this gauge, both triples satisfy \eqref{eq:global-nahm} with $T_0=0$ near $a$, and they fit together to a smooth triple by uniqueness for the initial value problem. Taking the quotient by the diagonal $K$-action gives the desired smooth moduli space. Allowing $q$ to vary and retaining the torus phase, we obtain
		\[
		\dim_\R\mathcal M_\rho=\dim_\R B_\rho(q)+4\rk G.
		\]

		To identify the complex structure, work at fixed $q$ with $a=1$. This is no restriction, as the cut does not affect the glued space. The two factors are $S_\rho\times G$ and $\mathcal O_\beta$. In the coordinates of Section~\ref{subsec:framed-poles}, the moment map in \cite[(4.1)]{BielawskiGroup} is $(y,g)\mapsto-\Ad_g y$. The boundary terms at the upper endpoint of the finite interval and the lower endpoint of the half-line have opposite signs, so the complex matching equation is
		\[
		\Ad_g y=x,\qquad (y,g,x)\in S_\rho\times G\times\mathcal O_\beta,
		\]
		where $x$ is the initial value of $T_2+iT_3$ on the half-line. Setting $g=1$ identifies the complex quotient with $S_\rho\cap\mathcal O_\beta$ \cite[Section~6, p.~173]{AB}. We must still show that each complex orbit in the complex matching level meets the real level in exactly one $K$-orbit. Theorem~1.2 of \cite{BielawskiSlices} requires a global K\"ahler potential bounded below on each complex orbit. For non-zero first component of the asymptotic triple, the orbit factor need not admit one \cite[p.~18, footnote~1]{BielawskiSlices}, and we use an estimate on the finite interval instead.

		Let $m$ denote the real matching moment map and fix a point $p$ of the complex matching level. The infinitesimal endpoint action of $\xi\in\kk$ on the first factor is represented by gauge parameters $\eta$ satisfying $\eta(0)=0$ and $\eta(1)=\xi$. In a parallel frame, the Cauchy--Schwarz inequality gives $|\xi^\#|^2\ge\inf_\eta\int_0^1|D\eta|^2\,dt\ge|\xi|^2$. The second factor can only increase the norm of the fundamental vector field, so the moment map identity gives
		\[
			\frac{d}{ds}\langle m(\exp(is\xi)p),\xi\rangle\ge|\xi|^2,\qquad
			\langle m(\exp(i\xi)p),\xi\rangle\ge|\xi|^2-|m(p)|\,|\xi|.
		\]
		The straight-line homotopy from $\xi\mapsto m(\exp(i\xi)p)$ to the identity thus avoids zero on every sphere of radius greater than $|m(p)|$. The former map has degree one and hence has a zero. Strict monotonicity for $\xi\ne0$ and polar decomposition give uniqueness up to $K$. Comparison of tangent spaces shows that the resulting bijection from the hyperk\"ahler quotient to the complex quotient is a biholomorphism. If $\rho$ is principal, the slice meets the orbit in one point.

		We turn to charts on the half-line. Solve $U'=UT_0$ with $U(a)=1$. The limit $k\coloneqq\lim_{t\to\infty}U(t)\exp(-t\tau_0)$ exists and is unchanged by gauge transformations based at the cut with trivial phase. The temporal triple has limit $\Ad_k\tau$, where $\tau\coloneqq(\tau_1,\tau_2,\tau_3)$. To return to the Cartan frame, choose a smooth path in $K$ that is equal to $1$ near $a$ and to $k^{-1}$ near infinity and that depends smoothly on $k$, as is possible locally in $k$. The product of this path with $U$ is a gauge transformation based at the cut with trivial phase. For the background solution, we may thus take $T_0=0$ near infinity, although the component $x_0$ of a tangent field may still have a non-zero limit.

		In temporal gauge, write the triple as $b+Z$ on $[A,\infty)$, where $b\coloneqq\Ad_k\tau$ and $A>a$. We then have $Z'=dF_b Z+F(Z)$ in the notation of Lemma~\ref{lev-lem:shadow}. The non-zero eigenvalues of $dF_b$ are $\pm|\alpha(q)|$. Fix $0<\lambda<m_0$, where $m_0$ is smaller than the absolute values of these eigenvalues near the given regular triple. Prescribe the negative spectral component of $Z(A)$ and integrate the other components backward from infinity. For $A$ sufficiently large and sufficiently small data, this gives a contraction in weight $\lambda$. The weight can be chosen uniformly for these temporal representatives. Indeed, the bound $|Y_j(t)-\tau_j|\le C_4/t$ in the proof of Lemma~\ref{lev-lem:shadow} gives $|Z(t)|\le C/(t-a)$, and the regular commuting triples near $b$ form a manifold of critical points of $f$ with tangent space $\ker dF_b$. We thus have $|F|^2\ge c|f|$ on a common neighbourhood, giving a common exponential rate as in the proof of Lemma~\ref{nil-lem:asymptote}. Choose $\lambda$ smaller than this rate. By the implicit function theorem and evolution back to $a$, we obtain smooth representatives depending on $(k,\tau)$ and the negative spectral data, and these data determine the solution up to gauge transformations of trivial phase.

		Some care is needed with changes of gauge. The adjoint action of $\exp(tb')$, $b'\in\Lie(T_K)$, on a remainder need not depend continuously on $b'$ in a fixed weighted norm. We differentiate it instead in a strictly smaller weight $0<\delta<\lambda$. A derivative of order $l$ introduces a factor $(1+t)^l$, which $e^{-(\lambda-\delta)(t-a)}$ absorbs. Together with the finite-energy charts of Section~\ref{subsec:framed-poles}, this proves the convergence assertion in \textup{(ii)}.

		The same description applies to the linearized equations on the half-line, with the common weight just chosen for derivatives of the local representatives. Given an arbitrary representative $x$ of a tangent vector, choose $\delta$ also smaller than the rate of decay of $x-x(\infty)$. At a representative with $T_0=0$ near infinity, $\eta\coloneqq(\delta U)U^{-1}$ satisfies $\eta'=\Ad_Ux_0$, $\eta(a)=0$, and $\eta(t)=t\Ad_kx_{0,\infty}+(\delta k)k^{-1}+O(e^{-\delta t})$. The variations $\Ad_Ux_i+[\eta,\Ad_UT_i]$ of the temporal triple, after subtraction of the variation of $b$, solve the linearized integral equations in a smaller weight for which the contraction estimate still holds. The space of linearized solutions modulo gauge transformations based at the cut with zero phase thus identifies with the tangent space in these coordinates.

		Adding the finite-interval pairing to the tail pairing, which subtracts the limiting integrand and $a\langle x_\infty,y_\infty\rangle$, gives
		\begin{equation}\label{pole-eq:gluedmetric}
			\widehat g(x,y)=\lim_{R\longrightarrow\infty}
			\left(\int_0^R\langle x,y\rangle\,dt-
			R\langle x_\infty,y_\infty\rangle\right).
		\end{equation}
		Put $I_1x\coloneqq(x_1,-x_0,-x_3,x_2)$ and define $I_2$ and $I_3$ by cyclic permutation. The forms $\omega_\mu\coloneqq\widehat g(I_\mu\cdot,\cdot)$ are constant and gauge invariant. For a weak solution $x$ of the linearized equations, we have $\langle I_\mu d_Tu,x\rangle=\frac{d}{dt}\langle\xi,x_\mu\rangle$ on either side of the cut in the sense of distributions, so $\langle\xi,x_\mu\rangle$ has a trace at zero. By Hardy's inequality, $\xi/t\in L^2$, so $\langle\xi,x_\mu\rangle/t$ is integrable near zero and this trace vanishes. The boundary terms at the cut cancel because the spatial components agree there, and the subtraction at infinity leaves $\omega_\mu(d_Tu,x)=B_{\afr}(h,\delta q_\mu)$. Hence the three forms descend to closed forms on $\mathcal M_\rho$ with torus moment map $q$. This proves \textup{(i)}.

		The remaining assertions rest on the solution of $\mathcal L_Tu=d_T^*x$ on each side of the cut, where
		\[
		d_T^*x=i\Bigl(Dx_0+\sum_{j=1}^3[T_j,x_j]\Bigr)
		\quad\text{and}\quad
	d_T^*d_T=\mathcal L_T=-D^2+V_T.
	\]
	For $x=0$, the solutions are the Jacobi fields that define $\Lsc_0$. In \textup{(iii)}, the forcing term determined by $x$ serves to put tangent fields in Coulomb gauge.

	On $(0,a]$, with $u(0)=0$ and $u(a)=z\in i\kk$, the weak problem is coercive by Section~\ref{subsec:framed-poles}. The Lax--Milgram theorem gives a unique solution depending smoothly on the remainders of $T$, on $x$, and on $z$. By the weak equation, $D(Du+ix_0)=V_Tu-i\sum_{j=1}^3[T_j,x_j]$ is integrable on $[\epsilon,a]$ for $0<\epsilon<a$. The field $Du+ix_0$ has a trace at $a$, which we write as $\Lambda_-z+b_-(x)$. For $\eta\in H^1((0,a),i\kk)$ with $\eta(0)=0$, the weak equation and integration by parts give
	\[
	B_{i\kk}(\Lambda_-z+b_-(x),\eta(a))=\int_0^a\langle d_Tu-x,d_T\eta\rangle\,dt.
	\]
	Taking $\eta=u$ for $x=0$, we obtain $B_{i\kk}(\Lambda_-z,z)=\int_0^a|d_Tu|^2\,dt\ge|z|^2/a$.

		On $[a,\infty)$, take $T$ in temporal gauge near infinity and choose $\delta>0$ smaller than the common decay rate of the local representatives and than each of the numbers $|\alpha(q)|$. We show that the map
		\[
		\afr\oplus C^2_\delta
		\longrightarrow C^0_\delta\times i\kk,\qquad
		h+f\longmapsto\bigl(\mathcal L_T(h+f),(h+f)(a)\bigr),
		\]
		is an isomorphism depending smoothly on $T$. Consider first the operator obtained by replacing $\mathcal L_T$ with $-\partial_t^2+V_T(\infty)$. On $\afr$, its inverse is obtained by integrating twice from infinity and adjusting the constant to the boundary value at $a$. On the real root plane associated to $\alpha\in\Phi^+$, put $m_\alpha\coloneqq|\alpha(q)|$. There the inverse is the sum of $e^{-m_\alpha(t-a)}$ times the boundary value and the integral of the forcing term against the Dirichlet kernel
		\[
		\frac{e^{-m_\alpha|t-s|}-e^{-m_\alpha(t+s-2a)}}{2m_\alpha}.
		\]
		Since $0<\delta<m_\alpha$, the resulting solution belongs to $\afr\oplus C^2_\delta$.

		The coefficients of $\mathcal L_T$ differ from those of this model by exponentially decaying terms. The two maps therefore differ by a compact operator, and the original map has index zero. Its kernel is trivial by integration by parts, so it is an isomorphism. Smooth dependence on $T$ follows from smoothness of inversion on the open set of bounded isomorphisms.

		For a given $x$, decrease $\delta$ if necessary. The solutions obtained with any two admissible weights coincide by uniqueness for the smaller weight. Since $d_T^*x$ and $\mathcal L_T(tv)$ belong to $C^0_\delta$, we may prescribe the slope $v$. For the zero-slope solution with $u(a)=z$, write $(Du+ix_0)(a)=\Lambda_+z+b_+(x)$. When $x=0$, we have $B_{i\kk}(\Lambda_+z,z)=-\int_a^\infty|d_Tu|^2\,dt\le0$. Both operators $\Lambda_\pm$ are self-adjoint.

		Let $y_v$ be the homogeneous tail solution vanishing at $a$ with slope $v$, so that $Dy_v(a)=y_v'(a)$ in any gauge. Matching the covariant derivatives of the two homogeneous solutions with common value $z$ gives
		\begin{equation}\label{pole-eq:matchinginverse}
			(\Lambda_- -\Lambda_+)z=y_v'(a)\quad\text{and}\quad \Lambda_- -\Lambda_+\ge a^{-1}\operatorname{id}_{i\kk}.
		\end{equation}
		The inverse of $\Lambda_- -\Lambda_+$ has norm at most $a$. The matched field $u_{0,v}$ is therefore unique and depends smoothly on $T$, even at points where $\ker\Lsc_0\ne0$. Its intercept is $-\Lsc_0v$, and \textup{(ii)} follows.

		Suppose now that $\Lsc_0>0$. We first put a given tangent field $x$ in Coulomb gauge. By \eqref{pole-eq:matchinginverse}, there is a unique $z$ with $(\Lambda_- -\Lambda_+)z=b_+(x)-b_-(x)$, for which the traces of $Du+ix_0$ at $a$ agree. Let $u$ denote the resulting zero-slope solution and $h$ its intercept. Replacing $u$ by $u+u_{0,\Lsc_0^{-1}h}$ makes the intercept zero. As a homogeneous solution with zero intercept has slope in $\ker\Lsc_0=0$, we obtain a unique Coulomb representative depending smoothly on the data. The Coulomb and linearized Nahm equations, $d_T^*x=0$ and $d_T^*I_\mu x=0$, together with the boundary conditions, are preserved by $I_1,I_2,I_3$. The Coulomb representatives form a quaternionic space. The restriction $g$ of \eqref{pole-eq:gluedmetric} to this space and the three endomorphisms descend to the quotient and are invariant under the residual torus action.

		For a Coulomb representative $x$, we have $\frac{d}{dt}\langle\xi,x_0\rangle=-\langle d_Tu,x\rangle$, and the boundary term at the pole vanishes as in~\textup{(i)}. Coulomb representatives are orthogonal to infinitesimal gauge transformations of zero intercept. In particular, $X_v=d_Tu_{0,v}$ is horizontal and represents $K_{-\Lsc_0v}$, and the same boundary computation gives
		\begin{equation}\label{pole-eq:polepairing}
			g(X_v,X_w)=\lim_{R\longrightarrow\infty}
			\left(B_{i\kk}(u_{0,v}'(R),u_{0,w}(R))-R B_{\afr}(v,w)\right)
			=-B_{\afr}(\Lsc_0v,w),
		\end{equation}
		where the full zero-trace condition ensures that the term at the pole vanishes even in spin zero. The decaying Coulomb representatives form a positive quaternionic subspace $\mathcal H$. This is the horizontal space of the fixed-asymptote quotient. It is orthogonal to the $X_v$ and their quaternionic translates: for decaying $x$ the boundary term $\langle\xi,x_0\rangle$ at infinity vanishes whatever the intercept of $u$. Since the torus orbits are isotropic for the three forms, \eqref{pole-eq:polepairing} gives the Gram matrix $-\Lsc_0\otimes\operatorname{id}_{\R^4}$ of the vectors $X_v,I_\mu X_v$. These vectors span a complement of $\mathcal H$, as $dq_\nu(I_\mu X_v)=\delta_{\mu\nu}v$. Hence $g$ is non-degenerate, the torus Gram matrix is $-\Lsc_0^{-1}$, and reduction at fixed $q$ leaves $\mathcal H$ with its positive $L^2$ metric. This is the metric of $B_\rho(q)$ in \textup{(i)}, as \eqref{pole-eq:gluedmetric} restricts on decaying fields to the sum of the $L^2$ pairings of the two factors glued there. The distribution $T^{0,1}_{I_1}$ is involutive, being the kernel of the closed complex two-form $\omega_2+i\omega_3$, and similarly for $I_2$ and $I_3$. As the fundamental forms are closed, the complex structures are parallel. This proves \textup{(iii)}.

		For \textup{(iv)}, let a representative $n\in N_K(T_K)$ of $w\in W$ act by a gauge transformation equal to $1$ near the pole and to $n$ near infinity, which is well defined up to the gauge group defining $\mathcal M_\rho$. The action on $\mathcal M_\rho$ depends on the choice of $n$, but two representatives of $w$ differ by a torus phase, and the induced map $B_\rho(q)\longrightarrow B_\rho(wq)$ depends only on $w$. The gauge transformation preserves zero trace and carries $u_{0,v}$ to the Jacobi field of slope $wv$ and intercept $-w\Lsc_0(T)v$. This gives
		\[
		\Lsc_0(n\cdot T)=w\Lsc_0(T)w^{-1}.
		\]
		Let $c>0$. The rescaling $T(t)\mapsto cT(ct)$ takes a solution with cut $a$ to one with cut $a/c$, residue $\rho$, and asymptotic triple $cq$. The two cuts define the same quotient, as every class has a representative in temporal gauge on a neighbourhood of the closed interval with endpoints $a$ and $a/c$, and a gauge transformation between two such representatives is constant there. The Jacobi field of slope $v$ for the rescaled solution is $c^{-1}u_{0,v}(ct)$, with intercept $-c^{-1}\Lsc_0(T)v$. This proves the asserted homogeneity.
	\end{proof}

	We next fix the Nahm solution in temporal gauge with regular asymptotic triple $q$ and vary the cut $s$. The potential $V_T$ and the operator $R_G(q)$ are unchanged under rotation of the triple $(T_1,T_2,T_3)$, and a generic rotation makes the complex Cartan value regular. The assertions of Lemma~\ref{lem:normal-dirichlet} that do not involve $F_g$ therefore hold for every regular $q$. Write $u_{s,v}$ for the Jacobi field of slope $v$ vanishing at $s$. In accordance with \eqref{eq:normal-scattering-H}, the Euler operator at this cut is $H_s\coloneqq\tfrac12(R_G(q)-\Lsc_s)$. The next lemma shows that $H_s$ is non-decreasing in $s$ and extends continuously to a pole. A lower bound at the pole therefore propagates to every later cut.

	\begin{lemma}[Cut variation]\label{lem:normal-pole-compatibility}
		Let $s>0$ be a smooth cut. Write $u_{s,v}(t)=(t-s)v-\mathsf L_s v+o(1)$ and $D_s v\coloneqq u_{s,v}'(s)$. We take adjoints with respect to $B_{\afr}$ and $B_{i\kk}$.
		\begin{itemize}
			\item[\textup{(i)}] The derivatives with respect to $s$ satisfy
		\begin{equation}\label{eq:normal-cut-evolution}
			\mathsf L_s'=D_s^*D_s-\operatorname{id}_{\afr},\qquad \|D_s\|\le1,\quad\text{and}\quad
			H_s'=\tfrac12(\operatorname{id}_{\afr}-D_s^*D_s)\ge0.
		\end{equation}
			If $|D_sv|=|v|$, then $u_{s,v}(t)=(t-s)v$ and $[T_i(t),v]=0$ for all $t\ge s$.
			\item[\textup{(ii)}] If there is a pole at zero, then
		\begin{equation}\label{eq:normal-pole-cut-limit}
			\mathsf L_s\longrightarrow\mathsf L_0\quad\text{as }s\downarrow0.
		\end{equation}
		\end{itemize}
	\end{lemma}
	\begin{proof}
		Let $v\ne0$ and write $u\coloneqq u_{s,v}$. The function $|u|^2$ is convex and vanishes at $s$, so $u$ has no zero on $(s,\infty)$. On this interval,
		\[
		|u|''=\frac{|u'|^2-(|u|')^2+B_{i\kk}(u,V_Tu)}{|u|}\ge0,
		\]
		by the Cauchy--Schwarz inequality. Thus $|u|$ is convex with limiting slope $|v|$, and $|D_sv|\le|v|$. If equality holds, then $|u|$ is linear and the two non-negative terms $|u'|^2-(|u|')^2$ and $B_{i\kk}(u,V_Tu)$ vanish. The first gives $u_{s,v}(t)=(t-s)v$, and the second $[T_i(t),v]=0$. By the inverse constructed on the half-line in the proof of Proposition~\ref{pole-hyp:pole}, the field and its intercept depend smoothly on $s$. The derivative $\dot u_{s,v}$ in $s$ satisfies $\dot u_{s,v}(s)=-D_sv$ and $\dot u_{s,v}(\infty)=-v-\mathsf L_s'v$. Evaluating the Wronskian of $\dot u_{s,v}$ and $u_{s,w}$ at both endpoints, we obtain \eqref{eq:normal-cut-evolution}.

		For \textup{(ii)}, we use the minimizing property at the cut and at the pole. The extension of $u_{s,v}$ by zero to $[0,s]$ is a trial field at the pole, so $B_{\afr}(\mathsf L_0v,v)\le s|v|^2+B_{\afr}(\mathsf L_sv,v)$. Conversely, for $0<s\le1/2$, put $u\coloneqq u_{0,v}$ and $\chi_s(t)\coloneqq\max(0,2-t/s)$. The field $u-\chi_su(s)$ on $[s,\infty)$ is a trial field at the cut. By \eqref{pole-eq:pole}, there exists a constant $C$ such that $\sum_i|[T_i(t),y]|^2\le Ct^{-2}|y|^2$ for $0<t\le1$. For each $\varepsilon>0$, we thus obtain
		\[
		B_{\afr}(\mathsf L_sv,v)
		\le(1+\varepsilon)B_{\afr}(\mathsf L_0v,v)
		+(1+\varepsilon^{-1})(1+C)|u(s)|^2/s.
		\]
		The last term tends to zero by \eqref{pole-eq:trace}. Hence $B_{\afr}(\mathsf L_sv,v)\longrightarrow B_{\afr}(\mathsf L_0v,v)$, and polarization gives \eqref{eq:normal-pole-cut-limit}.
	\end{proof}

	\subsection{The sharp scattering comparison}
	\label{subsec:sharp-scattering}

	We first compare $\mathsf L_0$ with $R_G(q)$ at a pole, where the moduli spaces of Section~\ref{subsec:gluing-scattering} are available. For principal residues, $B_\rho(q)$ is a point, and the hyperk\"ahler metric on $\mathcal M_\rho$ is rigid enough to determine $\mathsf L_0$ completely. For other residues, we regard $\mathsf L_0$ as a function on $B_\rho(q)$. Its quadratic form is subharmonic where $\mathsf L_0>0$, and a sequence with no convergent subsequence in $B_\rho(q)$ has a subsequence converging away from zero to a solution with larger residue, as measured by a critical value of $\mathcal W$. The maximum principle and an induction on residues, starting from the principal one, then give the inequality. Lemma~\ref{lem:normal-pole-compatibility} takes us from the pole to a strict inequality at each smooth cut.

	\begin{theorem}[Sharp scattering estimate]\label{thm:normal-sharp-bound}
		Let $q\in(\afr^3)^{\reg}$, and consider a Nahm solution in temporal gauge on $(0,\infty)$ with asymptotic triple $q$. The following statements hold.
		\begin{itemize}
			\item[\textup{(i)}] If the solution has a pole at zero with non-zero residue $\rho$, then $0\le\mathsf L_0\le R_G(q)$. If $\rho$ is principal, then $\mathsf L_0=R_G(q)$.
			\item[\textup{(ii)}] For every smooth cut $s>0$, one has
			\[
				H_s=\frac12(R_G(q)-\mathsf L_s)>0.
			\]
			In particular, the strict inequality holds for every smooth-endpoint Nahm solution with asymptote $q$.
		\end{itemize}
	\end{theorem}

	\subsubsection{Principal residues and harmonic rigidity}
	We first prove the equality in \textup{(i)}. Suppose that $\rho$ is principal and write $\Lsc_0(q)$ for the scattering operator at the pole with asymptote $q$. By \eqref{eq:normal-energy}, the kernel of $\Lsc_0(q)$ centralizes the principal residue and is therefore zero, i.e., $\Lsc_0(q)>0$. Since $B_\rho(q)$ is a point, the vectors $X_v$ and their quaternionic translates span the tangent space of $\mathcal M_\rho$. By \textup{(iii)} of Proposition~\ref{pole-hyp:pole}, the metric $g$ is negative definite and $-g$ is hyperk\"ahler. This is the setting of the generalized Gibbons--Hawking ansatz, in which the metric is encoded by a matrix of harmonic functions, here $\Lsc_0(q)$. For $K=U(n)$, moduli spaces of this kind with $\rho$ principal are studied by Bielawski \cite{BielawskiGM}. By means of twistor theory, he identifies their metrics with the Gibbons--Manton metric \cite{GibbonsManton}, whose coefficients are given by the functions $1/|x_i-x_j|$ and a mass term \cite[Theorem~6.4]{BielawskiGM}. The equality $\Lsc_0(q)=R_G(q)$ is the analogue for general $K$, without mass term. We give a direct proof.

	Fix a $B_{\afr}$-orthonormal basis $e_1,\ldots,e_{\rk G}$ of $\afr$. With respect to $-g$, the torus action has moment map $-q$ and inverse Gram matrix $\Lsc_0(q)$. For $a\in\afr$ and $\mu\in\{1,2,3\}$, let $\partial_{a\mu}$ denote differentiation in the direction of $a$ in the $\mu$-th factor of $\afr^3$, and abbreviate $\partial_{e_i\mu}$ to $\partial_{i\mu}$. The equations of Pedersen--Poon \cite[(1.2)--(1.3)]{PedersenPoon} give
	\begin{equation}\label{sharp-eq:GH}
		\partial_{i\mu}(\Lsc_0)_{jk}=\partial_{j\mu}(\Lsc_0)_{ik}\quad\text{and}\quad
		\sum_{\mu=1}^3\partial_{a\mu}^2(\Lsc_0)_{jk}=0
		\quad(a\in\afr).
	\end{equation}
	In our normalization, put $x_{i\mu}\coloneqq B_{\afr}(e_i,q_\mu)$ and let $\Theta^i$ denote the orthogonal torus connection. The fundamental forms of $-g$ are $-\sum_i\Theta^i\wedge dx_{i\mu}+\frac12\sum\epsilon_{\mu\nu\lambda}(\Lsc_0)_{ij}\,dx_{i\nu}\wedge dx_{j\lambda}$. For cyclic $(\mu,\nu,\lambda)$, the coefficient of $dx_{i\nu}\wedge dx_{j\nu}\wedge dx_{k\lambda}$ in the exterior derivative of the $\mu$-th form gives the first identity in \eqref{sharp-eq:GH} for the index $\nu$. To obtain the second, restrict the curvature forms to the affine three-plane $q=b+a\otimes y$, where $b\in\afr^3$, $0\ne a=\sum_i a_i e_i\in\afr$, and $y\in\R^3$. On the part of this plane consisting of regular triples, the closedness of the three forms gives
	\[
		\sum_i a_i\,d\Theta^i
		= *_y d_y B_{\afr}\bigl(\Lsc_0(b+a\otimes y)a,a\bigr).
	\]
	The Bianchi identity for the torus connection now gives
	\[
		0=\Delta_y B_{\afr}\bigl(\Lsc_0(b+a\otimes y)a,a\bigr)
		=\sum_{i,j,k,l}a_i a_j a_k a_l
		\sum_{\mu=1}^3\partial_{i\mu}\partial_{j\mu}(\Lsc_0)_{kl}(b+a\otimes y).
	\]
	For each $\mu$, the tensor $\partial_{i\mu}\partial_{j\mu}(\Lsc_0)_{kl}$ is symmetric in all four indices by the first identity in \eqref{sharp-eq:GH}, the symmetry of $\Lsc_0$, and commutation of the partial derivatives. Setting $y=0$ and polarizing in $a$ proves the second identity at every regular $b$. Part~\textup{(iv)} of Proposition~\ref{pole-hyp:pole} also gives $\Lsc_0(cq)=c^{-1}\Lsc_0(q)$ for $c>0$.

	These properties determine $\Lsc_0(q)$ up to finitely many constants. Fix $a\in\afr$ with $\alpha(a)\ne0$ for all roots $\alpha$. For generic $b\in\afr^3$, the affine three-plane $q=b+a\otimes y$, $y\in\R^3$, meets the subspaces $(\ker\alpha)^3$, $\alpha\in\Phi^+$, in distinct points with coordinates $y_\alpha=-\alpha(b)/\alpha(a)$. For each $v\in\afr$, the function $y\mapsto B_{\afr}(\Lsc_0(b+a\otimes y)v,v)$ is non-negative and harmonic away from these points. It tends to zero at infinity by homogeneity, as $\Lsc_0$ is continuous by \textup{(ii)} of Proposition~\ref{pole-hyp:pole} and hence bounded near the compact set of regular triples $a\otimes y$ with $|y|=1$. By B\^ocher's and Liouville's theorems and polarization,
	\[
	B_{\afr}(\Lsc_0(b+a\otimes y)\,\cdot,\cdot)=\sum_{\alpha>0}
	\frac{C_\alpha(b,a)}{|y-y_\alpha|}\quad\text{and}\quad
	C_\alpha(b,a)\ge0,
	\]
	where $C_\alpha(b,a)$ depends smoothly on generic $b$, being a flux integral over a small sphere about $y_\alpha$. We show that $C_\alpha(b,a)$ is a multiple of $\alpha\otimes\alpha$. Let $w\in\ker\alpha$ and write $\partial_{b_{w\mu}}$ for differentiation with respect to $b$ in the direction of $w$ in the $\mu$-th factor. The first identity in \eqref{sharp-eq:GH} reads
	\[
	\partial_{b_{w\mu}}B_{\afr}(\Lsc_0(q)a,v)=\partial_{y^\mu}B_{\afr}(\Lsc_0(q)w,v).
	\]
	Since this variation of $b$ fixes $y_\alpha$, the left-hand side has at most a $1/|y-y_\alpha|$ singularity at $y_\alpha$. The right-hand side would have a singularity of order two unless $C_\alpha(b,a)(w,v)=0$. Hence $C_\alpha(b,a)=\varkappa_\alpha(b,a)\alpha\otimes\alpha$ with $\varkappa_\alpha(b,a)\ge0$.

	For $v=a$, comparison of the singular terms of order one shows that $\varkappa_\alpha(b,a)$ is constant as $b$ varies in the $\ker\alpha$ directions. It is also unchanged when $b$ is translated by $a\otimes z$. These directions span $\afr^3$, and the set of generic $b$ is connected, as the excluded sets have codimension three. The coefficient $k_\alpha\coloneqq|\alpha(a)|\varkappa_\alpha(b,a)$ is therefore independent of $b$. Since $|\alpha(q)|=|\alpha(a)|\,|y-y_\alpha|$, we obtain by continuity for all regular $q$
	\begin{equation}\label{sharp-eq:rigidity}
		B_{\afr}(\Lsc_0(q)\,\cdot,\cdot)=\sum_{\alpha>0}k_\alpha
		\frac{\alpha\otimes\alpha}{|\alpha(q)|}\quad\text{and}\quad
		k_\alpha\ge0.
	\end{equation}
	The Weyl action in~\textup{(iv)} of Proposition~\ref{pole-hyp:pole} gives $\Lsc_0(wq)=w\Lsc_0(q)w^{-1}$ for all $w\in W$. By \eqref{sharp-eq:rigidity}, $k_\alpha$ is then constant on Weyl orbits, where we put $k_{-\alpha}\coloneqq k_\alpha$.

	One explicit solution now suffices to find the $k_\alpha$. As both $\Lsc_0$ and $R_G$ decompose over products, we may suppose that $G$ is simple. The Weyl group then acts transitively on the roots of a given length, and $k_\alpha$ depends only on $|\alpha|_{B_{\afr}}$. Choose the principal residue with $i\sigma_1=-\rho^\vee$. For $\kappa>0$, the axis solution for $q=(-\kappa\rho^\vee,0,0)$ is $T_1=\kappa\coth(\kappa t)\sigma_1$ and $T_j=\kappa\operatorname{csch}(\kappa t)\sigma_j$ for $j=2,3$. The Jacobi potential in the direction $\rho^\vee$ is $2\kappa^2\operatorname{csch}^2(\kappa t)$, and the corresponding Jacobi field is
	\[
	u_{0,\rho^\vee}(t)=\left(t\coth(\kappa t)-1/\kappa\right)\rho^\vee,
	\]
	so that $\Lsc_0(q)\rho^\vee=\rho^\vee/\kappa$. Since $|\alpha(q)|=\kappa\alpha(\rho^\vee)$ for $\alpha>0$, evaluating \eqref{sharp-eq:rigidity} on $\rho^\vee$ gives
	\[
	\sum_{\alpha>0}k_\alpha\alpha^\sharp=\rho^\vee=\sum_{\alpha>0}\frac{\alpha^\sharp}{|\alpha|_{B_{\afr}}^2}.
	\]
	Let $\beta$ be a simple root. The reflection $s_\beta$ permutes the positive roots other than $\beta$ and preserves their lengths, so $\beta$ vanishes on the sum of the elements $\alpha^\sharp$ over all positive roots $\alpha\ne\beta$ of any given length. Applying $\beta$ to the displayed identity thus leaves only the terms with $\alpha=\beta$, and $k_\beta=|\beta|_{B_{\afr}}^{-2}$. As every root is conjugate to a simple root, $k_\alpha=|\alpha|_{B_{\afr}}^{-2}$ for all $\alpha$, i.e., $\Lsc_0(q)=R_G(q)$.

	\subsubsection{The inverse torus Gram matrix on the quotient}

	For non-principal residues, $B_\rho(q)$ has positive dimension. By Proposition~\ref{pole-hyp:pole}, $-\Lsc_0$ is the inverse of a torus Gram matrix where $\Lsc_0>0$, so we compute the Laplacian of each entry of such an inverse on a general hyperk\"ahler quotient. The sign of the result makes the quadratic form of $\Lsc_0$ subharmonic.

	Let a torus act by tri-Hamiltonian isometries on a pseudo-hyperk\"ahler manifold with metric $g$ and complex structures $I,J,K$. Write $K_a$ for the fundamental vector fields associated to a basis of the Lie algebra of the torus, and let $\mu_A^a$ denote the corresponding moment map components for $A=I,J,K$. Fix a common moment level preserved by the torus. The torus orbits in this level are isotropic for all three forms, as $\omega_A(K_a,K_b)=d\mu_A^a(K_b)=0$.
	Suppose that on this level the Gram matrix $\operatorname{Gram}_g(K_\bullet)$ with entries $g(K_a,K_b)$ is non-degenerate and that $g$ is positive definite on the horizontal space $\mathcal H$ orthogonal to all the $K_a,IK_a,JK_a,KK_a$. Write $P_{\mathcal H}$ for the orthogonal projection onto $\mathcal H$ and set $z_{ab}\coloneqq P_{\mathcal H}\nabla_{K_b}K_a=z_{ba}$. The matrices $\operatorname{Gram}_g(K_\bullet)$ and $\operatorname{Gram}_g(K_\bullet)^{-1}$ descend to the quotient $B$ of this level by the torus. As non-degeneracy of the Gram matrix implies local freeness, we work in orbifold charts if necessary.

	\begin{proposition}\label{curv-prop:inverse}
		Put $\Delta_B\coloneqq\operatorname{div}\operatorname{grad}$. With the above hypotheses and notation, one has
		\begin{equation}\label{curv-eq:curv}
			\Delta_B (\operatorname{Gram}_g(K_\bullet)^{-1})^{ab}
			=-2(\operatorname{Gram}_g(K_\bullet)^{-1})^{ac}(\operatorname{Gram}_g(K_\bullet)^{-1})^{bd}\langle P_{\mathcal H}\nabla K_c|_{\mathcal H},P_{\mathcal H}\nabla K_d|_{\mathcal H}\rangle_{\rm HS},
		\end{equation}
		where $\langle\cdot,\cdot\rangle_{\rm HS}$ denotes the Hilbert--Schmidt inner product on $\operatorname{End}(\mathcal H)$ induced by $g|_{\mathcal H}$. Repeated indices $c$ and $d$ are summed.
	\end{proposition}

	\begin{proof}
		Let $e$ range over the horizontal lifts of a geodesic orthonormal frame on $B$. The quotient Laplacian of an invariant function is the trace of its ambient Hessian over $\mathcal H$, since $\sum_e\nabla_ee$ is orthogonal to $\mathcal H$, to the $K_a$, and to the $IK_a,JK_a,KK_a$. The last orthogonality holds because $\nabla K_a$ and $P_{\mathcal H}$ commute with $I,J,K$, so that $\operatorname{tr}_{\mathcal H}(IP_{\mathcal H}\nabla K_a|_{\mathcal H})$ vanishes upon conjugation by $J$.

		The trace of the Hessian of $g(K_a,K_b)$ involves the partial Ricci term $\sum_eR(e,X,Y,e)$, which we claim is zero. The first Bianchi identity for $X,IY,e$, paired with $Ie$, and the K\"ahler curvature identities give, after summation over $e$,
		\[
		0=\sum_eR(X,IY,e,Ie)+2\sum_eR(e,X,Y,e).
		\]
		Replacing the orthonormal frame $(e)$ of $\mathcal H$ by $(Je)$ changes the sign of the first sum, as $IJ=-JI$ and $R(X,IY,Je,JIe)=R(X,IY,e,Ie)$. Both sums vanish. The Hessian identity for Killing fields then gives
		\[
		\begin{aligned}
		\operatorname{grad}_B g(K_a,K_b)&=-2z_{ab}\quad\text{and}\\
		\Delta_B g(K_a,K_b)
		&=2\langle P_{\mathcal H}\nabla K_a|_{\mathcal H},P_{\mathcal H}\nabla K_b|_{\mathcal H}\rangle_{\rm HS}
		+8(\operatorname{Gram}_g(K_\bullet)^{-1})^{cd}\langle z_{ac},z_{bd}\rangle,
		\end{aligned}
		\]
		where the second identity follows from $g(\nabla_e K_a,J_\mu K_c)=-g(e,J_\mu z_{ac})$ for $J_\mu=1,I,J,K$ and the fact that the vectors $J_\mu K_c$ have Gram matrix $\operatorname{Gram}_g(K_\bullet)\otimes\operatorname{id}_{\R^4}$. When we differentiate $\operatorname{Gram}_g(K_\bullet)^{-1}$ twice, the terms quadratic in $z$ cancel, and \eqref{curv-eq:curv} follows.
	\end{proof}

	\subsubsection{Uniform compactness away from the pole}

	Since $B_\rho(q)$ need not be compact, the maximum principle requires some control of sequences. We consider Nahm solutions in temporal gauge with compact endpoint frames, whose regular asymptotic triples belong to a fixed compact conjugacy class. The Lax pencils of these solutions have the same invariant polynomials. With the notation $|T(t)|^2$ and $Q(T)$ of Section~\ref{subsec:backward-poles}, recall that $\frac{d}{dt}|T(t)|^2\le0$ and $\frac{d^2}{dt^2}|T(t)|^2=6Q(T(t))$.

	\begin{lemma}\label{compact-lem:uniform}
		Fix the compact conjugacy class of the regular asymptotic triple corresponding to $q$. Consider the Nahm solutions defined for all $t>0$ whose asymptotes belong to this class.
		\begin{itemize}
			\item[\textup{(i)}] There exists a constant $C_q$ such that every such solution satisfies
			\begin{equation}\label{compact-eq:uniform}
				|T(t)|\le C_q(1+t^{-1}).
			\end{equation}
			\item[\textup{(ii)}] After a common positive time, the solutions converge exponentially to their respective commuting asymptotes with uniform estimates.
			\item[\textup{(iii)}] Every sequence of such solutions has a subsequence converging smoothly on compact subintervals of $(0,\infty)$. One may choose convergent compact asymptotic frames. After aligning the asymptotes, one also has convergence in a fixed exponentially weighted norm on the tail.
		\end{itemize}
	\end{lemma}

	\begin{proof}
		By Section~\ref{subsec:backward-poles}, there exist $c,R>0$, depending only on the level of the Lax invariants, such that $Q(T)\ge c|T|^4$ whenever $|T|^2\ge R$. If $|T(t)|^2\ge R$, the function $F(s)\coloneqq|T(t-s)|^2$ satisfies $F'(0)\ge0$ and $F''\ge c_1F^2$ and therefore blows up before $s=C/\sqrt{F(0)}$. As the solution exists on $(0,t]$, we obtain $|T(t)|\le C/t$, which gives \eqref{compact-eq:uniform}. The equation then bounds all derivatives away from $t=0$.

		For \textup{(ii)}, choose a common bound $M$ for $|T(t)|^2$ on $t\ge1$. By convexity, $-\frac{d}{dt}|T(t)|^2\le 2M/t$ and $\int_t^\infty Q(T(s))\,ds\le M/(3t)$ for $t\ge2$. Since $dQ(T(t))/dt$ is uniformly bounded, $Q(T(t))\longrightarrow0$ uniformly over all solutions, and for large $t$ the triples are uniformly close to the commuting triples on the common invariant level. Let $\tau$ denote the triple in $\Lie(T_K)^3$ corresponding to $q$. The commuting triples on this level form the compact orbit $K\cdot\tau$. Indeed, conjugate such a triple into the Cartan subalgebra. Its pencil agrees with that of $\tau$ up to a Weyl transformation, which is locally constant on the connected set of parameters at which the pencil is regular. The same Weyl transformation thus identifies all three coefficients.

		Put $P(T)\coloneqq\langle T_1,[T_2,T_3]\rangle$, so that $T'=\nabla P(T)$. As in the proof of Proposition~\ref{pole-hyp:pole}, the regular commuting triples form a critical submanifold of $P$ near $K\cdot\tau$ whose tangent space is the kernel of the Hessian, and the non-zero eigenvalues are $\pm|\alpha(q)|$. In coordinates $z$ normal to this submanifold, Taylor's theorem gives
		\[
			|\nabla P|\ge c_1|z|\qquad\text{and}\qquad |P|\le c_2|z|^2.
		\]
		By compactness of $K\cdot\tau$, we may take $c_1,c_2>0$ independent of the solution on a fixed neighbourhood of the orbit. Along the solution, $h\coloneqq-P(T)$ decreases to zero and satisfies $h'=-|\nabla P(T)|^2\le-(c_1^2/c_2)h$, which gives exponential decay of $h$. Since $|T'|=|\nabla P(T)|$, we also have
		\[
		-(h^{1/2})'=\tfrac12h^{-1/2}|\nabla P(T)|^2\ge\frac{c_1}{2c_2^{1/2}}|T'|
		\]
		wherever $h\ne0$. The remaining length of the trajectory is at most a constant multiple of $h^{1/2}$, which gives uniform exponential convergence after a common time.

		Part~\textup{(iii)} follows from the Arzel\`a--Ascoli theorem, compactness of the frame group, and~\textup{(ii)} in any slightly smaller exponential weight.
	\end{proof}

	\subsubsection{Escaping sequences and the critical value of the residue}

	By Lemma~\ref{compact-lem:uniform}, a sequence in $B_\rho(q)$ can fail to converge only because of its behaviour near $t=0$. The residue of the limit away from zero may then differ from $\rho$, and we show that it can only be larger, as measured by the critical value of $\mathcal W$. For a non-zero compact residue $\rho=(\sigma_1,\sigma_2,\sigma_3)$, put
	\[
	c(\rho)=\frac16\sum_i|\sigma_i|^2>0.
	\]
	There are finitely many compact conjugacy classes of non-zero $\mathfrak{su}_2$ residues and hence finitely many such critical values. The following proposition does not require distinct classes to have distinct critical values.

	\begin{proposition}\label{compact-prop:compactification}
		Fix a non-zero residue type $\rho$ and a regular $q$. Every sequence in $B_\rho(q)$ admits a subsequence $(T_j)$ satisfying one of the following conditions.
		\begin{itemize}
			\item[\textup{(i)}] The sequence $(T_j)$ converges in $B_\rho(q)$.
			\item[\textup{(ii)}] Away from zero, $(T_j)$ converges to a pole solution $T_\infty$ with the same regular asymptote and a residue $\rho'$ satisfying $c(\rho')>c(\rho)$.
		\end{itemize}
		In case~\textup{(ii)}, one has
		\begin{equation}\label{compact-eq:usc}
			\limsup_j B_{\afr}(\Lsc_0(T_j)v,v)
			\le B_{\afr}(\Lsc_0(T_\infty)v,v),
		\end{equation}
		for every fixed asymptotic Cartan slope $v$.
	\end{proposition}

	\begin{proof}
		Choose temporal representatives and apply Lemma~\ref{compact-lem:uniform}, passing to a subsequence along which the compact framing data also converge. Put $t\coloneqq e^{-s}$ and $S_j(s)\coloneqq tT_j(t)$. Each $S_j$ is a negative gradient trajectory of the function $\mathcal W$ of Lemma~\ref{nil-lem:asymptote}, and $\mathcal W(S_j(s))$ decreases to $c(\rho)$, the value of $\mathcal W$ at the residue. By \eqref{compact-eq:uniform}, the $S_j(s)$ with $s\ge0$ lie in a fixed ball. Their limit $S_\infty$ is a gradient trajectory with $\mathcal W(S_\infty)\ge c(\rho)>0$ and converges to a non-zero critical orbit, as in Section~\ref{subsec:backward-poles}. Thus $T_\infty$ has a pole with residue $\rho'$ satisfying $c(\rho')\ge c(\rho)$. Its asymptote is the same regular triple by Lemma~\ref{compact-lem:uniform}.

		Suppose that $c(\rho')=c(\rho)$. We show that \textup{(i)} holds. Fix an annulus between two small tubular neighbourhoods of the critical orbit of $\rho'$. Along a trajectory crossing the annulus, the value of $\mathcal W$ decreases by at least a fixed positive amount. Choose $s_0$ such that $S_\infty(s_0)$ lies in the inner neighbourhood and $\mathcal W(S_\infty(s_0))-c(\rho)$ is less than this amount. The same holds for $S_j(s_0)$ for sufficiently large $j$. After time $s_0$, the trajectories $S_j$ cannot cross the annulus, and their residues lie in the orbit of $\rho'$. By the local stable foliation theorem \cite[Theorem~4.1]{HPS}, the projection of the local stable manifold to the critical orbit is continuous, and the residues converge. Local smooth lifts of the residues to $K$ allow us to identify the corresponding strong stable leaves by conjugation. For $s_0$ sufficiently large, the chart of Section~\ref{subsec:backward-poles} then gives convergence of the parameters at the fixed time $t_0\coloneqq e^{-s_0}$. As these parameters are $t_0^{k/2}p_k$, the coefficients in \eqref{pole-eq:series} converge. Adjust the asymptotic frames by gauge transformations equal to $1$ near zero and constant near infinity. Convergence in $B_\rho(q)$ now follows from \textup{(ii)} of Proposition~\ref{pole-hyp:pole}.

		In case~\textup{(ii)}, fix a cut $a>0$. Restricting the trial fields in the minimizing property to those vanishing on $[0,a]$ gives $B_{\afr}(\Lsc_0(T_j)v,v)\le a|v|^2+B_{\afr}(\Lsc_a(T_j)v,v)$. The right-hand side is continuous under the convergence established above, implying that $\limsup_jB_{\afr}(\Lsc_0(T_j)v,v)\le a|v|^2+B_{\afr}(\Lsc_a(T_\infty)v,v)$. Letting $a\downarrow0$ and applying \eqref{eq:normal-pole-cut-limit} to $T_\infty$, we obtain \eqref{compact-eq:usc}. This argument requires no convergence of the pole boundary conditions.
	\end{proof}

	\subsubsection{Reduction to smaller rank at reducible points}

	The Gram matrix description of $\Lsc_0$ breaks down where $\Lsc_0$ has a kernel. At such points, the solution takes values in a proper Levi subalgebra, and the estimate reduces to smaller rank. Choose a temporal frame in which $iT_j(\infty)=q_j$ for $j=1,2,3$. Since $q$ is regular, the common centralizer $\cc_T\coloneqq\bigcap_{t>0,\,j}Z_\kk(T_j(t))$ is contained in $\Lie(T_K)$. By the description of $\ker\Lsc_0$ in Section~\ref{subsec:backward-poles}, we have $\ker\Lsc_0=i\cc_T$. A point of $B_\rho(q)$ is called \emph{reducible} if $\cc_T\ne0$, or equivalently if $\ker\Lsc_0\ne0$, and \emph{irreducible} otherwise. The irreducible locus is thus the open set on which $\Lsc_0>0$.

	Suppose that $\kk$ is simple, and let $0\ne v_0\in\ker\Lsc_0$ at a reducible point. The solution takes values in the proper compact Levi subalgebra $\mathfrak l\coloneqq Z_\kk(iv_0)$, which contains the asymptotic Cartan subalgebra. Let $L\coloneqq Z_G(iv_0)$ and $\Phi_L\coloneqq\Phi(L,T)$. The components of the solution in $Z(\mathfrak l)$ are constant. The component perpendicular to $\mathfrak l$ of a Jacobi field with slope in $\afr$ has zero trace and zero limit and hence vanishes by the energy identity. Thus $\Lsc_{0,G}=\Lsc_{0,[L,L]}\oplus0$, where $[L,L]$ has smaller semisimple rank and the projected asymptote is regular for it. For the root operator we have
	\[
	R_G(q)=\bigl(R_{[L,L]}(q_{\mathrm{der}})\oplus0\bigr)
	+\sum_{\alpha>0,\,\alpha\notin\Phi_L}
	\frac{\alpha^\sharp\otimes\alpha}{|\alpha|_{B_{\afr}}^2|\alpha(q)|},
	\]
	where $q_{\mathrm{der}}$ denotes the projection of $q$ to the Cartan subalgebra of the derived Levi in each factor. The sum is positive semidefinite with respect to $B_{\afr}$. The estimate at a reducible point therefore follows from that for the derived Levi. The residue in $[\mathfrak l,\mathfrak l]$ is non-zero, as the central components are constant. Its projection to a simple factor can nevertheless vanish.

	\begin{proof}[Proof of Theorem~\ref{thm:normal-sharp-bound}]
		We prove~\textup{(i)} and~\textup{(ii)} together by induction on the semisimple rank, in this order at each rank. In rank zero there are no non-zero residues and the Cartan subalgebra is zero, and both assertions are vacuous or trivial. Suppose that both hold in every smaller rank.

		For a product of two or more simple factors, the Jacobi problem and the root operator in~\textup{(i)} split, and the projected asymptote is regular on each factor. On a factor with non-zero projected residue, we apply~\textup{(i)} in smaller rank. If the projected residue vanishes, the projected solution has a finite limit at zero by \eqref{pole-eq:pole} and extends smoothly to zero. If it is non-constant, we apply~\textup{(ii)} in smaller rank to this smooth endpoint. A constant projection contributes zero to the scattering operator.

		We may now suppose that $\kk$ is simple. At a reducible point, we apply~\textup{(i)} in smaller rank to the derived subgroup $[L,L]$ of the Levi subgroup above. We have already proved equality for principal residues, and the lower bound follows from \eqref{eq:normal-energy}. For the upper bound at irreducible points for non-principal $\rho$, we proceed in decreasing order of the finitely many critical values $c(\rho)$.

		By Proposition~\ref{pole-hyp:pole}, the inverse Gram matrix of the auxiliary torus action on the irreducible locus is $-\mathsf L_0$. Fix a $B_{\afr}$-orthonormal basis $(e_a)$ of $\afr$, let $K_a$ denote the corresponding fundamental vector fields, and write $v=\sum_a v_ae_a$. Since the metric is positive definite on $\mathcal H$, Proposition~\ref{curv-prop:inverse} gives
		\[
	\Delta_{B_\rho(q)} B_{\afr}(\mathsf L_0v,v)=2\Bigl|\sum_{a,c}v_a(\operatorname{Gram}_g(K_\bullet)^{-1})^{ac}P_{\mathcal H}\nabla K_c|_{\mathcal H}\Bigr|_{\rm HS}^2\ge0.
	\]
	With $q$ and $v$ fixed, put $h(T)\coloneqq B_{\afr}(\Lsc_0(T)v,v)-B_{\afr}(R_G(q)v,v)$. This function is continuous on $B_\rho(q)$ by \textup{(ii)} of Proposition~\ref{pole-hyp:pole}. We claim that the superlevel sets $\{h\ge\epsilon\}$, $\epsilon>0$, are compact. Suppose that a sequence in one of them has no convergent subsequence. By Proposition~\ref{compact-prop:compactification}, a subsequence converges away from the pole to a solution whose residue has larger critical value. At this solution $h\le0$: by the equality already proved if its residue is principal, and otherwise by the reduction to smaller rank at a reducible point and the induction on critical values at an irreducible one. This contradicts \eqref{compact-eq:usc}.

	Suppose that $h$ is positive somewhere. By compactness of the superlevel sets, $h$ attains a maximum $M>0$. We have $h\le0$ at reducible points, so the maximum is attained in the irreducible locus, on which $h$ is subharmonic. Let $B'$ be the component of the irreducible locus containing such a point. The maximum principle gives $h=M$ on $B'$, and hence on the closure of $B'$ in $B_\rho(q)$ by continuity. This closure contains no reducible point, implying that $B'$ is both open and closed in $B_\rho(q)$. It is also contained in the compact set $\{h\ge M\}$. We conclude that $B'$ is a compact component of $B_\rho(q)$.

	After rotation to a regular complex asymptote $\beta$, Proposition~\ref{pole-hyp:pole} identifies $B_\rho(q)$ with $S_\rho\cap\mathcal O_\beta$. Since $\rho$ is non-principal, this intersection is smooth and affine of positive complex dimension $\dim_\C Z_\g(e_\rho)-\rk G$ and has no compact component. This contradiction completes the induction on critical values and proves~\textup{(i)} at the given rank.

	We now deduce~\textup{(ii)} at this rank. Suppose first that the solution has a pole at zero, and put $H_0\coloneqq\tfrac12(R_G(q)-\mathsf L_0)$. By~\textup{(i)}, $H_0\ge0$. By \eqref{eq:normal-cut-evolution} and \eqref{eq:normal-pole-cut-limit}, $s\mapsto H_s$ is non-decreasing with limit $H_0$ at zero, which gives $H_s\ge0$ for every $s>0$. If $B_{\afr}(H_{s_0}v,v)=0$, then $B_{\afr}(H_sv,v)=0$ for $0<s\le s_0$, and $|D_sv|=|v|$ by \eqref{eq:normal-cut-evolution}. Part~\textup{(i)} of Lemma~\ref{lem:normal-pole-compatibility} then gives $\mathsf L_sv=0$ and hence $B_{\afr}(R_G(q)v,v)=0$. Since $R_G(q)>0$ by \eqref{eq:normal-root-operator}, $v=0$.

	Suppose now that the solution is smooth at zero, and let $s\ge0$. If the solution is non-constant, then it has a pole at some $t_*<0$ by Section~\ref{subsec:backward-poles}. Translating this pole to zero carries the endpoint $s$ to the cut $s-t_*>0$ and preserves the asymptote, so the previous case applies. If the solution is constant, then $\mathsf L_s=0$, and the assertion reduces to $R_G(q)>0$. This proves~\textup{(ii)} and completes the induction on rank.
	\end{proof}

	\begin{corollary}\label{cor:normal-regular-balanced}
		Let $s$ be a marked real section associated with a smooth-endpoint Nahm solution with regular complex Cartan asymptote. Then $s$ is balanced, i.e.,
		\[
			N_{s/\Z}\cong\OO(1)^{\oplus\dim_{\C}\Q}.
		\]
	\end{corollary}

	\begin{proof}
		Part~\textup{(ii)} of Theorem~\ref{thm:normal-sharp-bound} and \eqref{eq:normal-scattering-H} give $D_rF_g(a,r)>0$. This operator is in particular invertible, and the assertion follows from \textup{(iii)} of Proposition~\ref{prop:normal-euler}.
	\end{proof}

	\section{Reconstruction and positivity on a dense open subset}
	\label{sec:global-evaluation}
	\label{sec:global-reconstruction}

	By Sections~\ref{sec:global-real-lines} and~\ref{sec:normal-bundles}, the positive-root marked sections over regular Cartan values are balanced real sections of $p:\Z\longrightarrow\PP^1$. We now show that they lie in a single connected component $\mathscr C_\Q$ of the space of balanced real sections and that evaluation at zero maps this component diffeomorphically onto a dense open subset $\Q_{\mathscr C}$ of $\Q$. Twistor reconstruction then gives a hyperk\"ahler metric on $\Q_{\mathscr C}$. Evaluation at zero is a local diffeomorphism by Section~\ref{subsec:real-deformations}. The positive-root marking gives a distinguished inverse over regular Cartan values in Section~\ref{subsec:regular-inverse}. In Section~\ref{subsec:continuation}, we show that the closure of its image is a $W$-stable connected component on which evaluation is injective. Section~\ref{subsec:positivity-zero} places the explicit sections through the zero section in this component, identifies the restriction of the metric to $G/U$, and deduces positivity. Section~\ref{subsec:Weyl-extension} treats the compact and Weyl symmetries and the rotation of the cotangent fibres.

	The subset $\Q_{\mathscr C}$ contains $T^*(G/U)_{\reg}$ and the zero section, but we do not prove at this stage that it is all of $\Q$. In Section~\ref{sec:main-theorem}, we extend the metric from $\Q_{\mathscr C}$ to $\Q$ by a different argument. We prove the equality $\Q_{\mathscr C}=\Q$ in Corollary~\ref{thm:canonical-evaluation} of Section~\ref{sec:leaf-twistors}.

	\subsection{The real deformation space}
	\label{subsec:real-deformations}

	Recall that $\dim_{\C}\Q=2\dim_{\C}(G/U)$ and that a real holomorphic section $s:\PP^1\longrightarrow\Z$ is \emph{balanced} if $N_{s/\Z}\cong\OO(1)^{\oplus\dim_{\C}\Q}$. Let $\mathscr S_{\Q}$ be the space of balanced real sections, endowed with the compact-open topology. Consider the evaluation map
	\[
	\ev_0:\mathscr S_{\Q}\longrightarrow\Q,\qquad s\longmapsto s(0).
	\]
	We do not assume that a point of $\Q$ lies on a unique balanced real section.

	\begin{lemma}\label{lem:real-section-evaluation}
		The following statements hold.
		\begin{enumerate}[label=\textup{(\roman*)}]
			\item The space $\mathscr S_{\Q}$ is a Hausdorff smooth real manifold of dimension $2\dim_{\C}\Q$.
			\item The map $\ev_0:\mathscr S_{\Q}\longrightarrow\Q$ is a local diffeomorphism.
			\item The twistor datum induces a canonical pseudo-hyperk\"ahler structure on $\mathscr S_{\Q}$ for which $\ev_0$ is a local holomorphic symplectomorphism in the distinguished complex structure.
		\end{enumerate}
	\end{lemma}

	\begin{proof}
		Fix $s\in\mathscr S_{\Q}$. As $N_{s/\Z}\cong\OO(1)^{\oplus\dim_{\C}\Q}$ has no higher cohomology, Kodaira's theorem \cite{Kodaira} gives a smooth complex deformation space at $s$ with tangent space $H^0(\PP^1,N_{s/\Z})$. Small deformations of $s$ are again balanced sections, and the real ones form a smooth manifold of real dimension $2\dim_{\C}\Q$.

		The deformation topology agrees with the compact-open topology. The argument applies to any smooth, locally closed, dilation-invariant subvariety of an affine variety with a positive grading, here $\Q\subset\overline{T^*(G/U)}$. In the untwisted charts of Section~\ref{subsec:twistor-gluing}, homogeneous generators of degrees $d_j$ identify sections near $s$ with tuples of elements of $H^0(\PP^1,\OO(d_j))$ satisfying the equations of the closure of the subvariety. The common kernel of the differentials of these equations at $s$ is $H^0(\PP^1,N_{s/\Z})$. By the implicit function theorem, the solution set and the deformation space have the same germ at $s$. This proves \textup{(i)}.

		A real infinitesimal deformation vanishing at zero also vanishes at infinity. It is therefore zero, as a section of $\OO(1)^{\oplus\dim_{\C}\Q}$, and \textup{(ii)} follows by equality of dimensions. Part~\textup{(iii)} is the twistor reconstruction theorem \cite[Theorem~2.2]{MayrandTwistor}.
	\end{proof}

	\subsection{The canonical section over the regular Cartan locus}
	\label{subsec:regular-inverse}

	Recall from Section~\ref{subsec:regular-chart} that $T^*(G/U)_{\reg}=\bigl(\mu_T|_{T^*(G/U)}\bigr)^{-1}(\tfr^{\reg})$. In the coordinates of \eqref{eq:regular-chart}, evaluation of a marked section is given by \eqref{eq:global-evaluation}. Once the orbit point $gT$ and the regular Cartan value $a$ are fixed, the real torus coordinate is determined by $F_g(a,r)$. The Dirichlet identity of Lemma~\ref{lem:normal-dirichlet} and the strict inequality in Theorem~\ref{thm:normal-sharp-bound} give
	\begin{equation}\label{eq:global-positive-derivative}
		D_rF_g(a,r)>0
	\end{equation}
	for every regular $a$, where positivity is taken with respect to $B_{\afr}$. The inequality that determined the splitting type of the normal bundle now determines $r$ from the value of the section at zero.

	\begin{proposition}\label{prop:canonical-regular}
		Each $x\in T^*(G/U)_{\reg}$ lies on a unique positive-root marked real section $\sigma_{\reg}(x)$ with $\sigma_{\reg}(x)(0)=x$. The resulting map $\sigma_{\reg}:T^*(G/U)_{\reg}\longrightarrow\mathscr S_{\Q}$ is smooth and satisfies $\ev_0\circ\sigma_{\reg}=\operatorname{id}_{T^*(G/U)_{\reg}}$.
	\end{proposition}

	\begin{proof}
		A marked section through $x$ exists by Proposition~\ref{prop:global-regular-sections}, and it belongs to $\mathscr S_\Q$ by Corollary~\ref{cor:normal-regular-balanced}. It is determined by the parameters $(a,r,gT)$ and the compact phase $k$ in \eqref{eq:global-evaluation}, by Section~\ref{subsec:regular-coverage}. The point $x$ determines $a$ and $gT$, and then $r$ and $k$, as $F_g(a,\cdot)$ is injective by \eqref{eq:global-positive-derivative}. Smoothness follows from the inverse function theorem and the interpolation argument following Lemma~\ref{lem:global-crossings}.
	\end{proof}

	The Gelfand--Graev transformations also act on real sections. In the untwisted charts of Section~\ref{subsec:twistor-gluing}, the transition function of $\Z$ is $\delta_{\zeta^{-1}}$ and the real fibre map is $\gamma_{w_0}\circ\jmath$. Both commute with $\gamma_w$ for all $w\in W$, by Lemma~\ref{lem:twistor-conical} and \eqref{eq:twistor-j-Weyl}, respectively. Each $\gamma_w$ induces an automorphism $\widetilde\gamma_w$ of $\Z$ that acts by $\gamma_w$ on the fibre over zero, commutes with the real structure, and preserves the relative symplectic form. The resulting action on $\mathscr S_{\Q}$ preserves its pseudo-hyperk\"ahler structure and satisfies $\ev_0\circ\widetilde\gamma_w=\gamma_w\circ\ev_0$.

	By the diagonal Fourier formulae on the regular Cartan locus, each $\gamma_w$ preserves $T^*(G/U)_{\reg}$. Left translation by an element $k\in K$ takes marked sections to marked sections, as a compact gauge transformation equal to $k$ near zero and to $1$ near infinity replaces $U_\zeta(0)$ by $kU_\zeta(0)$ in \eqref{eq:global-normalized-frame}.

	\subsection{The canonical component}
	\label{subsec:continuation}

	To extend $\sigma_{\reg}$ beyond $T^*(G/U)_{\reg}$, we take the closure of its image in $\mathscr S_{\Q}$. The following lemma shows that this closure is a connected component on which evaluation is injective, without any properness assumption on $\ev_0$.

	\begin{lemma}[Continuation lemma]\label{lem:canonical-continuation}
		Let $\pi:Y\longrightarrow X$ be a local homeomorphism of Hausdorff manifolds with $X$ non-empty and connected. Fix a dense open subset $D\subset X$ and a continuous section $\sigma:D\longrightarrow Y$ of $\pi$ over $D$. Suppose that each $x\in X$ has arbitrarily small connected open neighbourhoods $V$ such that $V\cap D$ is connected. Let $\mathscr C$ be the closure of $\sigma(D)$ in $Y$. The following statements hold.
		\begin{enumerate}[label=\textup{(\roman*)}]
			\item The subset $\mathscr C$ is a connected component of $Y$.
			\item The restriction of $\pi$ to $\mathscr C$ is a homeomorphism onto an open subset $\pi(\mathscr C)$ of $X$ containing $D$. It is a diffeomorphism if $\pi$ is a local diffeomorphism.
		\end{enumerate}
	\end{lemma}

	\begin{proof}
		The hypothesis on the neighbourhoods $V$ and the connectedness of $X$ imply that $D$ is connected, and therefore so is $\mathscr C$.

		Let $y\in\mathscr C$, put $x\coloneqq \pi(y)$, and let $j:V\longrightarrow Y$ be a local inverse of $\pi$ with $j(x)=y$, where $V$ is a connected open neighbourhood of $x$ with $V\cap D$ connected. As $j(V)$ is a neighbourhood of $y$, the maps $j$ and $\sigma$ agree at some point of $V\cap D$. Since $Y$ is Hausdorff, they agree on all of $V\cap D$, and $j(V)\subset\mathscr C$ by density. This shows that $\mathscr C$ is open, which proves \textup{(i)}.

		If $y'\in\mathscr C$ also lies over $x$, the local inverses of $\pi$ through $y$ and $y'$ both agree with $\sigma$ on a dense subset of a neighbourhood of $x$, so that $y'=y$. The restriction of $\pi$ to $\mathscr C$ is thus an injective local homeomorphism, and \textup{(ii)} follows.
	\end{proof}

	\begin{proposition}\label{prop:canonical-component}
		Let $\mathscr C_{\Q}$ be the closure of $\sigma_{\reg}(T^*(G/U)_{\reg})$ in $\mathscr S_{\Q}$, and put $\Q_{\mathscr C}\coloneqq\ev_0(\mathscr C_{\Q})$.
		\begin{enumerate}[label=\textup{(\roman*)}]
			\item The subset $\mathscr C_{\Q}$ is a connected component of $\mathscr S_{\Q}$, and evaluation at zero restricts to a diffeomorphism from $\mathscr C_{\Q}$ onto the open subset $\Q_{\mathscr C}$ of $\Q$. This subset is connected and dense in $\Q$, and it contains $T^*(G/U)_{\reg}$.
			\item For every $w\in W$, we have $\widetilde\gamma_w(\mathscr C_{\Q})=\mathscr C_{\Q}$ and $\gamma_w(\Q_{\mathscr C})=\Q_{\mathscr C}$.
		\end{enumerate}
	\end{proposition}

	\begin{proof}
		We apply Lemma~\ref{lem:canonical-continuation} to the local diffeomorphism $\ev_0$, the subset $D\coloneqq T^*(G/U)_{\reg}$, and the section $\sigma_{\reg}$. The manifold $\Q$ is connected by Proposition~\ref{prop:free-locus}. The moment map $\mu_T$ is a submersion on $T^*(G/U)$, as the right $T$-action is free, and hence on all of $\Q$ by \eqref{eq:weyl-cover} and \eqref{eq:weyl-moment}. By the same identities, $\Q\setminus D$ is the inverse image of the union of the root hyperplanes. In submersion coordinates, $D$ is therefore locally the complement of a complex hyperplane arrangement, and \textup{(i)} follows.

		To prove \textup{(ii)}, it suffices to consider a simple reflection $w=s_\alpha$. Since $\widetilde\gamma_{s_\alpha}$ permutes the connected components of $\mathscr S_\Q$, we need only find one element of $\mathscr C_\Q$ whose image lies in $\mathscr C_\Q$. We take a section arising from a constant Nahm solution, and show that its image is the left translate of a marked section by an element of $K$. The constant commuting Nahm solution with parameters $(a,r)$, where $a$ is regular, has normalized frame $U_\zeta\equiv1$ and gives the marked section $\zeta\mapsto[m_\zeta,a_\zeta]$, which belongs to $\mathscr C_\Q$. The formula $\gamma_{s_\alpha}[g,a]=[g\dot s_\alpha^{-1}\alpha^\vee(L_\alpha(a)),s_\alpha a]$ from the proof of Lemma~\ref{lem:longest-diagonal}, together with \eqref{eq:global-hopf-identity}, gives
		\[
		\gamma_{s_\alpha}[m_\zeta,a_\zeta]
		=\Bigl[\dot s_\alpha^{-1}\,\alpha^\vee\bigl(\widehat z_\alpha(\zeta)\bigr)\prod_{\beta\in\Phi^+\setminus\{\alpha\}}(s_\alpha\beta^\vee)\bigl(z_\beta(\zeta)\bigr),\,s_\alpha a_\zeta\Bigr].
		\]
		We compare the torus factor with the positive-root marking for the parameters $(s_\alpha a,s_\alpha r)$, whose Cartan pencil is $s_\alpha a_\zeta$. The factors at the positive roots other than $\alpha$, which $s_\alpha$ permutes, agree. By \eqref{eq:global-hopf-parameters} and \eqref{eq:global-hopf-factors}, the factor of the marking at $\alpha$ is
		\[
		z_{-\alpha}(\zeta)=\frac{\overline{L_\alpha(a)}}{|L_\alpha(a)|}\,\widehat z_\alpha(\zeta),
		\]
		computed with the parameters $(a,r)$. It differs from $\widehat z_\alpha(\zeta)$ by a constant of modulus one, which can be absorbed into the compact marking. Hence $\widetilde\gamma_{s_\alpha}$ takes the given section to the left translate by $\dot s_\alpha^{-1}\in K$ of a marked section over a regular Cartan value, which lies in $\mathscr C_\Q$. The assertion for $\Q_{\mathscr C}$ follows by equivariance of $\ev_0$.
	\end{proof}

	\subsection{The metric on \texorpdfstring{$\Q_{\mathscr C}$}{QC} and its positivity}
	\label{subsec:positivity-zero}

	Let
	\[
	\sigma_{\mathscr C}:\Q_{\mathscr C}\longrightarrow\mathscr C_\Q
	\]
	be the inverse of the diffeomorphism $\ev_0:\mathscr C_\Q\longrightarrow\Q_{\mathscr C}$ of Proposition~\ref{prop:canonical-component}. This map extends $\sigma_{\reg}$ and satisfies $\sigma_{\mathscr C}\circ\gamma_w=\widetilde\gamma_w\circ\sigma_{\mathscr C}$ for all $w\in W$. Pulling the pseudo-hyperk\"ahler structure of Lemma~\ref{lem:real-section-evaluation} back along $\sigma_{\mathscr C}$ gives a pseudo-hyperk\"ahler metric $g$ on $\Q_{\mathscr C}$. Its positivity will follow from a comparison with the K\"ahler metric of Section~\ref{sec:kahler-base} along the zero section, for which we need the explicit sections $s_x$ of Proposition~\ref{prop:zero-section-lines} to belong to $\mathscr C_\Q$.

	\begin{lemma}\label{lem:zero-lines-canonical}
		For all $x\in G/U$, the section $s_x$ belongs to $\mathscr C_{\Q}$. In particular, the zero section of $T^*(G/U)$ is contained in $\Q_{\mathscr C}$, and $\sigma_{\mathscr C}([x,0])=s_x$.
	\end{lemma}

	\begin{proof}
		The idea is to realize $s_x$ as a limit of marked sections, and to use that $\mathscr C_\Q$ is closed in $\mathscr S_\Q$. Write $x=k\exp(h)U$. Left translation by $k$ preserves the set of marked sections and takes $s_{\exp(h)U}$ to $s_x$ by \eqref{eq:zero-line-north}. We may therefore assume that $k=1$. Choose regular elements $a_j\longrightarrow0$, and consider the marked sections of the constant commuting Nahm solutions with parameters $(a_j,r_j)$. We seek $r_j\in\afr_+$ such that
		\[
		F_1(a_j,r_j)=\frac12\sum_{\alpha>0}\alpha^\vee\log d_\alpha(a_j,r_j)=h.
		\]
		As $d_\alpha(0,r)=L_\alpha(r)>0$ on $\afr_+$, the function $F_1$ extends smoothly to a neighbourhood of $\{0\}\times\afr_+$, with $F_1(0,r)=\nabla_{B_{\afr}}\Psi(r)$. The Hessian \eqref{eq:root-entropy-hessian} of $\Psi$ is positive definite, and the implicit function theorem gives solutions $r_j\longrightarrow r(h)$ for large $j$.

		The Hopf factors converge to $\sqrt{L_\alpha(r(h))}$ and the Cartan pencils to $-\zeta r(h)$, uniformly on compact subsets of the north chart. By reality, the same holds in the south chart. The corresponding marked sections $s_j\in\mathscr C_\Q$ thus converge uniformly on $\PP^1$ to the section $s_x$ of \eqref{eq:zero-line-north}--\eqref{eq:zero-line-south}. The limit is a balanced real section by Proposition~\ref{prop:zero-section-lines} and Lemma~\ref{lem:zero-lines-balanced}, and it lies in $\mathscr C_\Q$, which is closed in $\mathscr S_\Q$. The remaining assertions follow from $s_x(0)=[x,0]$.
	\end{proof}

	\begin{theorem}[Hyperk\"ahler metric on $\Q_{\mathscr C}$]\label{thm:global-hk-Q}\label{thm:global-positivity-M}
		Let $\mathscr C_\Q$ and $\Q_{\mathscr C}$ be as in Proposition~\ref{prop:canonical-component}. The pseudo-hyperk\"ahler metric $g$ induced on $\Q_{\mathscr C}$ by the diffeomorphism $\ev_0:\mathscr C_\Q\longrightarrow\Q_{\mathscr C}$ has the following properties.
		\begin{enumerate}[label=\textup{(\roman*)}]
			\item Its distinguished complex structure is the algebraic complex structure of $\Q$, and its holomorphic symplectic form is the restriction of $\Omega_{\Q}$.
			\item The zero section $G/U$ is contained in $\Q_{\mathscr C}$, and the restriction of $g$ to $G/U$ is the K\"ahler metric of Proposition~\ref{prop:base-kahler}.
			\item The metric $g$ is positive definite, hence hyperk\"ahler.
			\item Each Gelfand--Graev transformation $\gamma_w$, $w\in W$, restricts to a hyperk\"ahler isometry of $\Q_{\mathscr C}$.
		\end{enumerate}
	\end{theorem}

	\begin{proof}
		Evaluation at zero identifies the distinguished holomorphic symplectic form on $\mathscr C_\Q$ with the form on the fibre over zero \cite[Theorem~2.2]{MayrandTwistor}, which is $(\Q,\Omega_{\Q})$ by Theorem~\ref{thm:root-twistor}. This proves \textup{(i)}.

		Let $\iota:G/U\hookrightarrow T^*(G/U)$ be the zero section. By Lemma~\ref{lem:zero-lines-canonical}, its image lies in $\Q_{\mathscr C}$, and $g$ is reconstructed there from the sections $s_x$, whose evaluation at $\zeta$ is the map $j_\zeta$ of Lemma~\ref{lem:zero-line-omega}. Comparing the coefficients of $\zeta$ in \eqref{eq:zero-line-omega} and \eqref{eq:twistor-polynomial} gives $\iota^*\omega_I=\omega_0=i\partial\bar\partial\varphi$, which proves \textup{(ii)}.

		Let $x$ be a point of the zero section. Since $G/U$ is complex Lagrangian, $T_x(T^*(G/U))$ is the $g$-orthogonal sum of $T_x(G/U)$ and $J(T_x(G/U))$, and $g$ is positive definite on both by \textup{(ii)}. The signature of $g$ is constant on the connected manifold $\Q_{\mathscr C}$, which proves \textup{(iii)}. This argument is that of \cite[Lemma~3.6]{MayrandTwistor}.

		Part~\textup{(iv)} follows from \textup{(ii)} of Proposition~\ref{prop:canonical-component}, as each $\widetilde\gamma_w$ is an automorphism of the twistor datum.
	\end{proof}

	\subsection{Symmetries of the metric}
	\label{subsec:Weyl-extension}

	We shall use the following observation several times. Let $H$ be a connected Lie group acting continuously on $\Z$ by holomorphic automorphisms that permute the fibres of $p$ and commute with $\tau$. The formula $s\mapsto h\circ s\circ h^{-1}$, where $h^{-1}$ denotes the induced automorphism of $\PP^1$, then defines a continuous action of $H$ on $\mathscr S_\Q$. This action preserves the component $\mathscr C_\Q$, as $H$ is connected. If $H$ preserves the fibre $p^{-1}(0)=\Q$, then $\ev_0$ is equivariant and $H$ preserves $\Q_{\mathscr C}=\ev_0(\mathscr C_\Q)$.

	The group $W$ acts on $\Q$ by the transformations $\gamma_w$ of Section~\ref{subsec:gelfand-graev} and on $T_K$ by the usual Weyl group action.
	\begin{proposition}[Compact and Weyl symmetries]\label{prop:compact-equivariance}
		The natural actions of $K$, $T_K$, and $W$ on $\Q$ preserve $\Q_{\mathscr C}$. On this subset, they combine to give a triholomorphic action of $K\times(T_K\rtimes W)$ by isometries of the hyperk\"ahler metric in Theorem~\ref{thm:global-hk-Q}. In particular, the metric and each of its three K\"ahler forms are $K\times T_K$-invariant.
	\end{proposition}

	\begin{proof}
		Write $L_k$ for left multiplication by $k\in K$ and $r_t$ for the residual right action of $t\in T_K$. We lift the action to $\Z$ by setting, in the original north and south coordinates, respectively,
		\begin{align}
			(k,t,w)\cdot(x,\zeta)_0&=(L_k r_t\gamma_w(x),\zeta)_0\quad\text{and}\label{eq:compact-action-north}\\
			(k,t,w)\cdot(y,\eta)_\infty&=(L_k r_{w_0(t)}\gamma_{w_0ww_0}(y),\eta)_\infty.\label{eq:compact-action-south}
		\end{align}
		By \eqref{eq:weyl-torus} and Lemma~\ref{lem:twistor-conical}, these formulae define actions of $K\times(T_K\rtimes W)$ that agree under \eqref{eq:twistor-gluing}. The resulting automorphisms of $\Z$ commute with the real structure by \eqref{eq:twistor-jmap} and \eqref{eq:twistor-j-Weyl}, and they preserve the relative symplectic form. The component $\mathscr C_{\Q}$ is invariant under $K\times T_K$, which is connected, and under $W$ by Proposition~\ref{prop:canonical-component}. As evaluation at zero is equivariant, the action on $\Q$ preserves $\Q_{\mathscr C}$ and its hyperk\"ahler structure.
	\end{proof}

	Each $t\in\C^\times$ determines an algebraic automorphism $m_t$ of $\overline{T^*(G/U)}$, given on $T^*(G/U)$ by $m_t[g,y]=[g,ty]$. Since $m_t$ commutes with the right $T$-action, it preserves $\Q$. We have $m_t^*\Omega_{\Q}=t\Omega_{\Q}$, and \eqref{eq:twistor-conical-action} becomes
	\begin{equation}\label{eq:conical-factorization}
		\delta_\lambda=m_{\lambda^2}\circ r_{(2\rho^\vee)(\lambda)},\qquad\lambda\in\C^\times.
	\end{equation}

	\begin{proposition}\label{prop:DKS-twistor-circle}
		For all $\lambda\in\C^\times$ with $|\lambda|=1$, the transformations $\delta_\lambda$ and $m_\lambda$ preserve $\Q_{\mathscr C}$. They act on this subset by isometries of the metric of Theorem~\ref{thm:global-hk-Q} preserving the distinguished complex structure.
	\end{proposition}

	\begin{proof}
		For $|\lambda|=1$, define maps on the north and south charts of $\Z$ by
		\[
			(x,\zeta)_0\longmapsto(\delta_\lambda x,\lambda^2\zeta)_0\quad\text{and}\quad
			(y,\eta)_\infty\longmapsto(\delta_{\lambda^{-1}}y,\lambda^{-2}\eta)_\infty.
		\]
		These maps agree under \eqref{eq:twistor-gluing} and commute with the real structure by \eqref{eq:twistor-j-conical}. They preserve the relative form $\boldsymbol\Omega$, as the factor $\lambda^2$ in $\delta_\lambda^*\Omega_\Q=\lambda^2\Omega_\Q$ is cancelled by the action of the rotation on the frames \eqref{eq:twistor-O2-frames}. We obtain an action of $S^1$ on $\Z$ covering the rotations of $\PP^1$ about zero, and $\delta_\lambda$ preserves $\Q_{\mathscr C}$ by the observation above. The action intertwines evaluation at $\zeta$ with evaluation at $\lambda^2\zeta$, so the twistor polynomial \eqref{eq:twistor-polynomial} satisfies $\delta_\lambda^*\Omega_{\lambda^2\zeta}=\lambda^2\Omega_\zeta$ on $\Q_{\mathscr C}$. The coefficient of $\zeta$ gives $\delta_\lambda^*\omega_I=\omega_I$, and $\delta_\lambda$ is an isometry, being holomorphic.

		The assertion for $m$ follows from the one for $\delta$ and Proposition~\ref{prop:compact-equivariance}, by \eqref{eq:conical-factorization}.
	\end{proof}

	\section{Comparison with the hyperk\"ahler implosion in type \texorpdfstring{$A$}{A}}
	\label{sec:DKS-comparison}

	For $G=SL_n$, Dancer--Kirwan--Swann \cite{DKS} realize the universal hyperk\"ahler implosion as a hyperk\"ahler quotient of a flat quaternionic vector space and identify the resulting complex algebraic variety with $\overline{T^*(G/U)}$. In Section~\ref{subsec:quiver-open}, we identify the open hyperk\"ahler stratum of this quotient with $\Q$. The metric of this stratum and the metric of Theorem~\ref{thm:global-hk-Q} on $\Q_{\mathscr C}$ have the same restriction to the zero section, as we show in Section~\ref{subsec:quiver-zero} by computing the induced K\"ahler potential on $G/U$. Given the circle symmetry of Proposition~\ref{prop:DKS-twistor-circle}, the uniqueness theorem of Feix \cite{FeixCircle} and Kaledin \cite{Kaledin} then shows that the two germs along $G/U$ coincide, and equality on $\Q_{\mathscr C}$ follows in Section~\ref{subsec:equality-hk}. Once our metric has been extended to $\Q$ in Section~\ref{sec:main-theorem}, the equality holds on $\Q$ by continuity.

	\subsection{The quiver quotient and its open stratum}
	\label{subsec:quiver-open}

	Let $G=SL_n$. We first fix the coordinates in which our metric is compared with that of Dancer--Kirwan--Swann. Choose a $K$-invariant Hermitian inner product on $\C^n$ of determinant one, so that $K$ is its special unitary group. Choose also an orthonormal basis of determinant one consisting of $T_K$-eigenvectors ordered according to the flag fixed by $B$. In this basis, $B$ is upper triangular, $T$ is diagonal, and $K=SU(n)$. After a change of the phases of the basis vectors, the simple root vectors of Section~\ref{subsec:cotangent-basic} are the standard matrix units $E_{i,i+1}$, as their non-zero entries have modulus one.

	Write $A\in SL_n$ for the matrix of this basis and $U_{\mathrm{std}}$ for the standard upper unitriangular subgroup. We use the cotangent lift of the isomorphism
	\[
	G/U\longrightarrow SL_n/U_{\mathrm{std}},\qquad
	gU\longmapsto A^{-1}gA\,U_{\mathrm{std}}.
	\]
	This lift preserves the tautological one-form and induces an isomorphism of the affinizations identifying the free-torus loci. Conjugation by $A^{-1}$ preserves the trace pairing and carries the Iwasawa decomposition for $K$ to that for $SU(n)$. We work in these coordinates throughout the comparison.

	Consider the space $V_{\mathrm{fwd}}$ of forward arrows and its cotangent bundle
	\begin{equation}\label{eq:DKS-quiver-space}
		\begin{aligned}
			V_{\mathrm{fwd}}&\coloneqq\bigoplus_{i=1}^{n-1}\Hom(\C^i,\C^{i+1})\quad\text{and}\\
			T^*V_{\mathrm{fwd}}&\cong\bigoplus_{i=1}^{n-1}\left(\Hom(\C^i,\C^{i+1})\oplus\Hom(\C^{i+1},\C^i)\right).
		\end{aligned}
	\end{equation}
	In \eqref{eq:DKS-quiver-space}, we use the trace pairing to identify $\Hom(\C^i,\C^{i+1})^*$ with $\Hom(\C^{i+1},\C^i)$. Write $\alpha_i:\C^i\longrightarrow\C^{i+1}$ and $\beta_i:\C^{i+1}\longrightarrow\C^i$ for the forward and backward arrows, respectively. An element $(g_1,\ldots,g_{n-1})\in\prod_{i=1}^{n-1}U(i)$ acts by
	\[
	(\alpha_i,\beta_i)\longmapsto(g_{i+1}\alpha_i g_i^{-1},g_i\beta_i g_{i+1}^{-1}),\qquad 1\leq i<n,
	\]
	where $g_n\coloneqq\operatorname{id}_{\C^n}$. With its standard flat hyperk\"ahler metric, $T^*V_{\mathrm{fwd}}$ is a quaternionic representation of $\prod_{i=1}^{n-1}SU(i)$. The Dancer--Kirwan--Swann implosion is the hyperk\"ahler quotient $T^*V_{\mathrm{fwd}}\slll{}\prod_{i=1}^{n-1}SU(i)$, where $\slll{}$ denotes hyperk\"ahler reduction at zero. Its holomorphic symplectic form is obtained by reducing the standard cotangent form on the summands of \eqref{eq:DKS-quiver-space}. The determinant maps on the factors of $\prod_{i=1}^{n-1}U(i)$ identify the residual compact torus with $\prod_{i=1}^{n-1}U(1)$. Put $z_i\coloneqq\det(g_i)$ for $1\le i<n$ and $z_0=z_n=1$. We identify the complexification of the residual torus with $T$ by
	\[
	(z_1,\ldots,z_{n-1})\longmapsto
	t\coloneqq\operatorname{diag}(z_0/z_1,z_1/z_2,\ldots,z_{n-1}/z_n).
	\]
	Recall that a point of $SL_n/U_{\mathrm{std}}$ is a \emph{decorated flag}, i.e., a full flag $F_1\subset\cdots\subset F_{n-1}\subset\C^n$ together with a non-zero element of $\bigwedge^iF_i$ for each $i$. An injective chain $(\alpha_i)$ determines the decorated flag with $F_i=\operatorname{im}(\alpha_{n-1}\cdots\alpha_i)$ and the Pl\"ucker vectors $w_i$ of \eqref{eq:DKS-Pluecker}. The identification of the tori matches the right action of Section~\ref{subsec:cotangent-basic}: the composite $\alpha_{n-1}\cdots\alpha_i$ is multiplied on the right by $g_i^{-1}$, and the $i$-th Pl\"ucker vector of the decorated flag by $z_i^{-1}=\varpi_i(t)$.

	Dancer--Kirwan--Swann use the surjectivity of the backward arrows in the proof of \cite[Theorem~7.18]{DKS}. We use the following variant of their identification, obtained by requiring the forward arrows to be injective. Let $V_{\mathrm{fwd}}^{\mathrm{inj}}\subset V_{\mathrm{fwd}}$ be the open subset on which every arrow is injective. The decorated flag construction gives a principal $\prod_{i=1}^{n-1}SL_i$-bundle $V_{\mathrm{fwd}}^{\mathrm{inj}}\longrightarrow G/U$. A covector in $T^*V_{\mathrm{fwd}}^{\mathrm{inj}}$ belongs to the zero fibre of the complex moment map precisely when it annihilates the tangent space to the fibre of this principal bundle. The complex symplectic reduction of $T^*V_{\mathrm{fwd}}^{\mathrm{inj}}$ at zero is therefore $T^*(G/U)$, and the restriction of the tautological one-form to the zero fibre descends to $\lambda$.

	Set $H\coloneqq\prod_{i=1}^{n-1}SL_i$. Let $Z\subset T^*V_{\mathrm{fwd}}$ be the zero fibre of the complex moment map for $H$ and $Z^\circ$ the inverse image of $V_{\mathrm{fwd}}^{\mathrm{inj}}$ in $Z$. By the preceding description, $Z^\circ$ is the pullback of $T^*(G/U)$ to $V_{\mathrm{fwd}}^{\mathrm{inj}}$, hence smooth and irreducible of dimension $2\dim V_{\mathrm{fwd}}-\dim H$.
	We shall need the codimension estimate
	\[
	\dim(Z\setminus Z^\circ)\leq 2\dim V_{\mathrm{fwd}}-\dim H-2.
	\]
	This follows from \cite[Lemma~7.17]{DKS}, which bounds the dimension of a larger set. We also give a direct proof, as follows. We show that $V_{\mathrm{fwd}}$ is a finite union of orbits of $\prod_{i=1}^nGL_i$, compute the dimension of the inverse image in $Z$ of each orbit, and bound this dimension for the orbits outside $V_{\mathrm{fwd}}^{\mathrm{inj}}$.

	The group $\prod_{i=1}^n GL_i$ acts on $V_{\mathrm{fwd}}$ by changes of basis at all vertices, including the last. By Gabriel's theorem \cite{Gabriel} for the linearly oriented quiver of type $A_n$, every element of $V_{\mathrm{fwd}}$ is a direct sum of interval representations $[i,j]$, where $[i,j]$ has a copy of $\C$ at each of the vertices $i,\ldots,j$, zero elsewhere, and the identity on each arrow between these copies of $\C$. In particular, the action has only finitely many orbits.

	Fix a chain $\alpha=(\alpha_1,\ldots,\alpha_{n-1})$ with endomorphism algebra $\operatorname{End}(\alpha)$, and let $\operatorname{End}_0(\alpha)$ be the subspace of endomorphisms vanishing at the last vertex. Write $r_\alpha$ for the rank of the map
	\[
	\operatorname{End}_0(\alpha)\longrightarrow\C^{n-1},\qquad
	(A_1,\ldots,A_{n-1},0)\longmapsto(\tr A_1,\ldots,\tr A_{n-1}).
	\]
	Its kernel is the Lie algebra of the stabilizer of $\alpha$ in $H$, and the fibre of $Z\longrightarrow V_{\mathrm{fwd}}$ over $\alpha$ is the annihilator of $T_\alpha(H\cdot\alpha)$. Adding the dimensions of this fibre and of the orbit of $\alpha$ under $\prod_{i=1}^n GL_i$, we find that the inverse image of the orbit in $Z$ has dimension
	\begin{equation}\label{eq:DKS-orbit-dimension}
	2\dim V_{\mathrm{fwd}}-\dim H-r_\alpha-\Bigl(\dim\operatorname{End}(\alpha)-\dim\operatorname{End}_0(\alpha)-\frac{n(n+1)}2\Bigr).
	\end{equation}

	The difference $\dim\operatorname{End}(\alpha)-\dim\operatorname{End}_0(\alpha)$ is the dimension of the space of endomorphisms of $\C^n$ that extend to $\alpha$. Put $F_k\coloneqq\operatorname{im}(\alpha_{n-1}\cdots\alpha_k)$ for $1\leq k<n$. The summands $[i,n]$ of $\alpha$ together form the representation given by $F_1\subset\cdots\subset F_{n-1}\subset\C^n$ and the inclusions, so every endomorphism of $\C^n$ preserving the flag $(F_k)$ extends to $\alpha$. The difference is thus at least $n(n+1)/2$, with equality only if the flag is full.

	Suppose now that $\alpha_k$ has non-zero kernel, so that some interval summand ends at $k$. Projection onto this summand belongs to $\operatorname{End}_0(\alpha)$ and has trace one at $k$, giving $r_\alpha\geq1$. Moreover, $\dim F_k<k$, so the flag is not full and the expression in parentheses in \eqref{eq:DKS-orbit-dimension} is at least one. As there are finitely many orbits, the estimate follows.

	As $Z$ is cut out by $\dim H$ equations, each irreducible component has dimension at least $2\dim V_{\mathrm{fwd}}-\dim H$ and must meet $Z^\circ$. Hence $Z$ is an irreducible complete intersection, regular in codimension one, and is normal by Serre's criterion. Restriction to $Z^\circ$ and descent along the principal $H$-bundle now give
	\[
	\C[Z]^H\xrightarrow{\ \sim\ }\C[Z^\circ]^H
	\xrightarrow{\ \sim\ }\C[T^*(G/U)].
	\]
	The identification respects the Poisson brackets, as the reduced form on the cotangent bundle is the canonical one. With this choice of forward arrows, we obtain a $G\times T$-equivariant Poisson isomorphism
	\begin{equation}\label{eq:DKS-affine-identification}
		T^*V_{\mathrm{fwd}}\slll{}\prod_{i=1}^{n-1}SU(i)\cong\Spec\C[G\times\bfr]^U=\overline{T^*(G/U)}.
	\end{equation}
	Under \eqref{eq:DKS-affine-identification}, the quotient $Z^\circ/H$ and its reduced symplectic form are identified with the cotangent bundle and the form in \eqref{eq:cotangent-description}--\eqref{eq:canonical-symplectic}. The points of the open hyperk\"ahler stratum of the Dancer--Kirwan--Swann implosion are represented by the hyperk\"ahler-stable quivers of \cite[Definition~6.2]{DKS}.

	\begin{lemma}\label{lem:DKS-open-is-free}
		The isomorphism \eqref{eq:DKS-affine-identification} maps the open hyperk\"ahler stratum of the Dancer--Kirwan--Swann implosion onto the free-torus locus $\Q$ of Definition~\ref{def:free-locus}.
	\end{lemma}

	\begin{proof}
		If the forward arrows of a quiver are injective, the relations $g_{i+1}\alpha_i=\alpha_ig_i$ with $g_n=\operatorname{id}$ show that its stabilizer in $\prod_{i=1}^{n-1}U(i)$ is trivial, and $\prod_{i=1}^{n-1}U(1)$ then acts freely at its class. A hyperk\"ahler-stable quiver can be rotated by $SU(2)$, which commutes with the torus action, to one with injective forward arrows and surjective backward arrows \cite[Definition~6.2 and Lemma~6.5]{DKS}. The torus therefore acts freely on the open hyperk\"ahler stratum.

		At a point of any other stratum, the augmentation description in \cite[Proposition~5.27 and Theorem~6.13]{DKS} gives, after a common rotation, a quiver with a non-zero unframed interval summand supported on consecutive vertices strictly below the vertex $\C^n$. Scalar unitary multiplication on this summand fixes all the arrows and has non-trivial image under the determinant map, so the stabilizer in $\prod_{i=1}^{n-1}U(1)$ is non-trivial.

		A non-trivial algebraic subgroup of $T$ meets the maximal compact torus non-trivially, and the two free loci coincide under \eqref{eq:DKS-affine-identification}.
	\end{proof}

	\subsection{The K\"ahler metric on the zero section}
	\label{subsec:quiver-zero}

	The $\C^\times$-action given by $(\alpha_i,\beta_i)\mapsto(\alpha_i,t\beta_i)$ for all $t\in\C^\times$ is the action considered in \cite[Remark~7.19]{DKS}. On $Z^\circ$, the forward arrows determine the decorated flag and the backward arrows the covector at this flag, so the action descends under \eqref{eq:DKS-affine-identification} to cotangent-fibre dilation on $T^*(G/U)$ and hence on its affinization. Its fixed locus is the universal symplectic implosion, represented by quivers with $\beta_i=0$ for all $i$ \cite[Theorem~7.20]{DKS}. Requiring the $\alpha_i$ to be injective singles out the smooth open subset corresponding to the zero section $G/U\subset T^*(G/U)$. The K\"ahler metric on this subset is obtained by reducing the flat metric on the space $V_{\mathrm{fwd}}$ of forward arrows. We compare this reduced metric with the one constructed in Section~\ref{sec:kahler-base}.

	\begin{proposition}\label{prop:DKS-base-potential}
		Equip $T^*V_{\mathrm{fwd}}$ in \eqref{eq:DKS-quiver-space} with its standard flat quaternionic metric and take $B_{\g}$ to be the trace pairing. The restriction of the Dancer--Kirwan--Swann metric to $G/U$ has K\"ahler form $\omega_0=i\partial\bar\partial\varphi$ as in Proposition~\ref{prop:base-kahler}. In particular, $\varphi(k\exp(h)U)=B_{\afr}(\rho^\vee,r(h))$ is a K\"ahler potential for this restriction.
	\end{proposition}

	\begin{proof}
		By $K$-invariance, it suffices to compute the reduced potential at $\exp(h)U$, where $h=\operatorname{diag}(h_1,\dots,h_n)\in\afr$. With $B_{\g}(x,y)=\tr(xy)$, write $r(h)=\operatorname{diag}(r_1,\dots,r_n)$, where $r_1>\cdots>r_n$. We represent this point by the quiver with zero backward arrows and forward arrows
		\begin{equation}\label{eq:DKS-diagonal-arrows}
			\alpha_i(e_j)=\sqrt{r_j-r_{i+1}}\,e_j\qquad(1\leq j\leq i)
		\end{equation}
		in the standard bases. The complex moment-map equations hold, and so do the real ones, as
		\[
			\alpha_i^*\alpha_i-\alpha_{i-1}\alpha_{i-1}^*=(r_i-r_{i+1})\operatorname{id}_{\C^i}
		\]
		has zero trace-free part at each vertex, where $\alpha_0=0$ and $\alpha_i^*$ denotes the adjoint of $\alpha_i$ with respect to the standard Hermitian inner products.

		The point of $G/U$ represented by this quiver is determined by the fundamental Pl\"ucker coordinates of its decorated flag, i.e.,
		\begin{equation}\label{eq:DKS-Pluecker}
			w_i=\bigwedge\nolimits^i(\alpha_{n-1}\cdots\alpha_i)(e_1\wedge\cdots\wedge e_i)\in\bigwedge\nolimits^i\C^n,\qquad 1\leq i<n.
		\end{equation}
		Each $w_i$ is a positive multiple of $e_1\wedge\cdots\wedge e_i$, and by the defining relation \eqref{eq:rh-definition} for $r(h)$,
		\[
			\log\|w_i\|^2=\sum_{k=i}^{n-1}\sum_{j=1}^i\log(r_j-r_{k+1})=2(h_1+\cdots+h_i).
		\]
		The $w_i$ are therefore the Pl\"ucker coordinates of $\exp(h)U$.

		The flat K\"ahler potential on the forward-arrow space is $\Phi\coloneqq\frac12\sum_i\tr(\alpha_i^*\alpha_i)$. Its restriction to the zero level of the real moment map for $\prod_{i=1}^{n-1}SU(i)$ descends to a K\"ahler potential $\Phi_{\mathrm{red}}$ on the quotient, as $d^c\Phi$ is basic there, and
		\[
			\begin{aligned}
				\Phi_{\mathrm{red}}(\exp(h)U)&=\frac12\sum_{i=1}^{n-1}\sum_{j=1}^i(r_j-r_{i+1})=\frac12\sum_{\alpha\in\Phi^+}L_\alpha(r(h))\\
				&=B_{\afr}(\rho^\vee,r(h))=\varphi(\exp(h)U).
			\end{aligned}
		\]
	\end{proof}

	\subsection{Equality of the hyperk\"ahler metrics}
	\label{subsec:equality-hk}

	The two metrics on $\Q_{\mathscr C}$ induce the same K\"ahler metric on $G/U$ and are invariant under rotation of the cotangent fibres, which is enough to identify them near $G/U$. A similar argument is used by Abasheva \cite[Theorem~3.4]{Abasheva} for cotangent bundles of K\"ahler quotients.
	\begin{theorem}[Comparison with Dancer--Kirwan--Swann]\label{thm:DKS-isometry}
		Let $G=SL_n$ and take $B_{\g}$ to be the trace pairing. Use the coordinates of Section~\ref{subsec:quiver-open}. Under the identification of the open hyperk\"ahler stratum of the Dancer--Kirwan--Swann implosion with $\Q$ in \eqref{eq:DKS-affine-identification} and Lemma~\ref{lem:DKS-open-is-free}, the metric on this stratum restricts on $\Q_{\mathscr C}$ to the metric of Theorem~\ref{thm:global-hk-Q}. In particular, the Dancer--Kirwan--Swann metric is the unique continuous extension of this metric to $\Q$. This identification respects the given complex structure $I$ and the canonical holomorphic symplectic form $\Omega_\Q$. The same conclusions hold for finite products of groups $SL_n$ with the product trace pairing.
	\end{theorem}

	\begin{proof}
		The zero section $G/U\subset T^*(G/U)$ is contained in $\Q_{\mathscr C}$ by Theorem~\ref{thm:global-hk-Q}. Near it, both metrics have the canonical holomorphic symplectic form, and their restrictions to $G/U$ agree by Proposition~\ref{prop:DKS-base-potential} and Theorem~\ref{thm:global-positivity-M}. Feix--Kaledin uniqueness requires in addition that rotation of the cotangent fibres preserve both metrics. For ours, this is Proposition~\ref{prop:DKS-twistor-circle}. For the Dancer--Kirwan--Swann metric, note that for $|t|=1$ the unitary map $(\alpha_i,\beta_i)\mapsto(\alpha_i,t\beta_i)$ descends to an isometry of the hyperk\"ahler quotient, which is $m_t$ on $T^*(G/U)$ by Section~\ref{subsec:quiver-zero}.

		By the uniqueness theorem of Feix \cite[Corollary~1]{FeixCircle}, the two metrics agree on a neighbourhood of $G/U$ in $T^*(G/U)\cap\Q_{\mathscr C}$. To obtain the same conclusion from \cite[Theorem~1]{Kaledin}, note that a circle-equivariant holomorphic symplectomorphism over $G/U$ identifying the two germs has the form $(x,p)\mapsto(x,A(x)p)$ in local cotangent coordinates by equivariance, and comparing the coefficients of $dp_i\wedge dx_j$ in the canonical symplectic form and its pullback gives $A(x)=1$. The same computation applies to formal power series along the zero section, and the real analyticity of the two metrics, recalled below, then gives equality of the germs.

		The Dancer--Kirwan--Swann metric is real analytic on $\Q$, as it arises by regular hyperk\"ahler reduction of a flat metric, and ours is real analytic on $\Q_{\mathscr C}$ by holomorphic twistor reconstruction. The two metrics therefore agree on the connected manifold $\Q_{\mathscr C}$. The uniqueness of the extension follows from the density of $\Q_{\mathscr C}$ in $\Q$.

		For a finite product of groups $SL_n$, the quiver quotient, the potential $\varphi$, and the twistor space decompose accordingly, and the comparison applies to each factor.
	\end{proof}

	\section{The hyperk\"ahler structure on the free-torus locus}
	\label{sec:main-theorem}

	In this section, we extend the hyperk\"ahler metric of Theorem~\ref{thm:global-hk-Q} from the dense open subset $\Q_{\mathscr C}$ to the free-torus locus $\Q$. The result is Theorem~\ref{thm:main-introduction}, and the strategy is described after its statement.

	We return to the notation of Section~\ref{sec:preliminaries} and set $X\coloneqq\overline{T^*(G/U)}$. Let $E$ generate the one-parameter group $s\mapsto\delta_{e^s}$ arising from the conical action \eqref{eq:twistor-conical-action}. Recall the function $\Psi$ of \eqref{eq:root-entropy} and its Legendre transform $\Psi^*$. By Lemma~\ref{lem:root-gradient}, each $h\in\afr$ determines a unique $r(h)\in\afr_+$ satisfying $\nabla_{B_{\afr}}\Psi(r(h))=h$.

	\begin{theorem}\label{thm:main-introduction}
		Let $G$ be a connected, simply connected, complex semisimple group and $B=TU$ a Borel subgroup with maximal torus $T$ and unipotent radical $U$. Choose a maximal compact subgroup $K\subset G$ such that $T_K=K\cap T$ is a maximal torus of $K$, and let $W=N_G(T)/T$. Fix a pinning of $(G,B,T)$ compatible with $K$ and let $\gamma_w$ be the associated Gelfand--Graev transformation for each $w\in W$. Choose a $G$-invariant, non-degenerate complex bilinear form $B_{\g}$ on $\g$ whose restriction to $\kk$ is negative definite. The free-torus locus $\Q$ admits a positive-definite hyperk\"ahler metric $g$ with the following properties.
		\begin{enumerate}[label=\textup{(\roman*)}]
			\item Its distinguished complex structure is the natural algebraic complex structure on $\Q$, and its holomorphic symplectic form is $\Omega_\Q$.
			\item The group $K\times(T_K\rtimes W)$ acts on $\Q$ by hyperk\"ahler isometries, where each $w\in W$ acts by $\gamma_w$. The $K\times T_K$-action is tri-Hamiltonian with complex moment map $(\mu_G,\mu_T)$. The circle action rotating the cotangent fibres of $T^*(G/U)$ extends to an isometric action on $\Q$ preserving the distinguished complex structure and rotating $\Omega_\Q$.
			\item The restriction of the metric to the zero section $G/U$ has K\"ahler potential
			\[
			\varphi(k\exp(h)U)=\Psi^*(h)=B_{\afr}\bigl(\rho^\vee,r(h)\bigr)
			\]
			in Iwasawa coordinates. The corresponding K\"ahler form is
			\[
			\omega_0=i\partial\bar\partial\varphi
			=-\frac{i}{2}\,dB_{\g}\bigl(r(h),k^{-1}dk\bigr).
			\]
			\item Suppose that $G=SL_n$ and that $B_{\g}$ is the trace pairing. Choose coordinates in which $B$ is upper triangular, $T$ is diagonal, and $K=SU(n)$. The identification of $\Q$ with the open hyperk\"ahler stratum of the universal implosion of Dancer--Kirwan--Swann \cite{DKS} given in Section~\ref{subsec:quiver-open} is an isometry. The same holds for finite products of such groups with the product trace pairing and these choices on each factor.
			\item One has
			\[
			\delta_t^*g=t^2g\quad\text{and}\quad \nabla_X E=X
			\]
			for all $t\in\R_{>0}$ and all vector fields $X$ on $\Q$, where $\nabla$ is the Levi-Civita connection of $g$.
		\end{enumerate}
	\end{theorem}

	The proof occupies this section and starts from the hyperk\"ahler metric of Theorem~\ref{thm:global-hk-Q} on the dense open subset $\Q_{\mathscr C}$ of $\Q$. Sections~\ref{subsec:free-cone} and~\ref{subsec:free-rotations} show that this metric is conical with K\"ahler potential $F\coloneqq\tfrac12g(E,E)$ on $\Q_{\mathscr C}$ and that an action of $SU(2)$ rotates its three K\"ahler forms. In Section~\ref{subsec:radius}, we express $F$ over the regular Cartan values in terms of Nahm data and deduce that it lies between two positive multiples of a homogeneous function defined by the coordinate ring. Section~\ref{subsec:cone-completion} shows that a conical hyperk\"ahler metric with such a potential on a Zariski-open subset of a symplectic cone extends to the entire smooth locus. This step rests on the regularity of singular K\"ahler--Einstein metrics due to Berman--Boucksom--Eyssidieux--Guedj--Zeriahi \cite{BBEGZ}. Section~\ref{subsec:main-proof} applies this criterion to $X$ and completes the proof. We assume throughout that $G$ has positive rank, as the assertions of Theorem~\ref{thm:main-introduction} hold immediately for the trivial group.

	\subsection{The conical structure on \texorpdfstring{$\Q_{\mathscr C}$}{QC}}
	\label{subsec:free-cone}

	Let $g$ be the hyperk\"ahler metric of Theorem~\ref{thm:global-hk-Q} on $\Q_{\mathscr C}$, with Levi-Civita connection $\nabla$ and K\"ahler forms $\omega_I$, $\omega_J$, and $\omega_K$. For $\xi\in\kk\oplus\Lie(T_K)$, write $\xi_\Q$ for the vector field generating the action of $K\times T_K$ on $\Q$.

	\begin{proposition}\label{prop:free-cone}
		The following statements hold.
		\begin{enumerate}[label=\textup{(\roman*)}]
			\item The conical action $\delta$ of $\C^\times$ preserves $\Q_{\mathscr C}$. On this subset, $\delta_t^*g=t^2g$ for all $t\in\R_{>0}$, and $\delta_\lambda$ is an isometry for $|\lambda|=1$.
			\item We have $\nabla_XE=X$ for all vector fields $X$ on $\Q_{\mathscr C}$.
			\item For each $\omega_A\in\{\omega_I,\omega_J,\omega_K\}$, the map $\mu_A:\Q_{\mathscr C}\longrightarrow(\kk\oplus\Lie(T_K))^*$ defined by
			\[
			\langle\mu_A,\xi\rangle\coloneqq\tfrac12\omega_A(\xi_\Q,E)
			\]
			is an equivariant moment map for the action of $K\times T_K$ with respect to $\omega_A$. Moreover, $\mu_J+i\mu_K=(\mu_G,\mu_T)$ on $\Q_{\mathscr C}$.
		\end{enumerate}
	\end{proposition}

	\begin{proof}
		Fix $t\in\R_{>0}$. By \eqref{eq:twistor-conical-compatibility} and \eqref{eq:twistor-j-conical}, the action of $\delta_t$ on the first factors of $\Q\times \mathcal U_0$ and $\Q\times \mathcal U_\infty$ defines an automorphism of $\Z$ that commutes with the real structure and multiplies the relative holomorphic symplectic form by $t^2$. It preserves $\Q_{\mathscr C}$ by the observation at the beginning of Section~\ref{subsec:Weyl-extension}, and multiplies all coefficients of \eqref{eq:twistor-polynomial} by $t^2$. Hence $\delta_t^*g=t^2g$. The case $|\lambda|=1$ is Proposition~\ref{prop:DKS-twistor-circle}.

		Write $\nabla E$ for the endomorphism of $T\Q_{\mathscr C}$ given by $X\mapsto\nabla_X E$. The identities $\mathcal L_E g=2g$ and $\mathcal L_E I=0$ imply that $\nabla E-\operatorname{id}$ is skew-adjoint and commutes with $I$, so its composition with $I$ is self-adjoint. This composition is also $\nabla(IE)-I$, which is skew-adjoint because $IE$ generates the isometric circle action $t\mapsto\delta_{e^{it}}$. Hence $\nabla E=\operatorname{id}$.

		For \textup{(iii)}, note that $E$ is invariant under $K\times T_K$, as $\delta$ commutes with this group, so $\mu_A$ is equivariant. Since $\mathcal L_E\omega_A=2\omega_A$, Cartan's formula gives
		\[
		d\langle\mu_A,\xi\rangle
		=\tfrac12\mathcal L_E\iota_{\xi_\Q}\omega_A
		=\iota_{\xi_\Q}\omega_A.
		\]
		By \eqref{eq:moment-maps} and \eqref{eq:twistor-conical-moments}, the pairing of $\mu_J+i\mu_K$ with $\xi$ is
		\[
		\tfrac12\Omega_\Q(\xi_\Q,E)
		=\tfrac12 E\langle(\mu_G,\mu_T),\xi\rangle
		=\langle(\mu_G,\mu_T),\xi\rangle
		\]
		on $T^*(G/U)\cap\Q_{\mathscr C}$ and hence on $\Q_{\mathscr C}$.
	\end{proof}

	Set $F\coloneqq\tfrac12g(E,E)$ on $\Q_{\mathscr C}$. By \textup{(ii)} of Proposition~\ref{prop:free-cone}, we have $dF=g(E,\cdot)$ and hence $i\partial\bar\partial F=\omega_I$, and \textup{(i)} gives $F(\delta_\lambda x)=|\lambda|^2F(x)$ for all $\lambda\in\C^\times$. The only fixed point of the positive dilations on $X$ is the vertex, which lies outside $\Q$ because $T$ fixes it. Consequently, $E$ vanishes nowhere on $\Q$, and $F>0$ on $\Q_{\mathscr C}$.

	\subsection{Rotations}\label{subsec:free-rotations}
	Recall the untwisted charts of Section~\ref{subsec:twistor-gluing}. Write $\Z_X$ for the affine twistor fibration, with fibre $X$ and transition function $\delta_{\zeta^{-1}}$, and $J_X\coloneqq\gamma_{w_0}\circ\jmath$ for its real fibre map from the north chart to the south chart. In the north chart, the lift of
	\[
	 a=\begin{pmatrix}u&v\\-\bar v&\bar u\end{pmatrix}\in SU(2)
	 \quad\text{is}\quad
	 (x,\zeta)\longmapsto
	 \left(\delta_{(-\bar v\zeta+\bar u)^{-1}}x,
	                     \frac{u\zeta+v}{-\bar v\zeta+\bar u}\right)
	\]
	whenever the denominator is non-zero. The resulting action is induced by the linearization of $\OO(1)$. It commutes with the real structure, since $J_X$ intertwines $\delta_z$ with $\delta_{\bar z}$ and squares to $\delta_{-1}$. On the fibration with fibre $\Q$, it preserves the relative $\OO(2)$-valued symplectic form by homogeneity of degree two.

	For each $x\in\Q_{\mathscr C}$, put $s_x\coloneqq\sigma_{\mathscr C}(x)$, the section in $\mathscr C_\Q$ with $s_x(0)=x$. By Lemma~\ref{lem:zero-lines-canonical}, this notation is consistent with that of Proposition~\ref{prop:zero-section-lines} for points of the zero section. The action on sections given by $s\mapsto a\circ s\circ a^{-1}$ preserves $\mathscr C_\Q$ by the observation at the beginning of Section~\ref{subsec:Weyl-extension}. This gives an action $R$ of $SU(2)$ on $\Q_{\mathscr C}$ characterized by $s_{R_ax}=a\circ s_x\circ a^{-1}$. For $\zeta\in\C$, let $\ev^{\mathrm{tw}}_\zeta(x)$ denote the first coordinate of $s_x(\zeta)$ in the north chart. Thus $\ev^{\mathrm{tw}}_\zeta$ follows the section through $x$ from the fibre over $0$ to the fibre over $\zeta$. Applying the transformation law for sections to the inverse rotation and evaluating at zero gives
	\begin{equation}\label{eq:rotation-evaluation}
	 {\ev^{\mathrm{tw}}_\zeta}(x)= \delta_{\sqrt{1+|\zeta|^2}}R_{r_\zeta^{-1}}x,\qquad
	 r_\zeta\coloneqq\frac{1}{\sqrt{1+|\zeta|^2}}
	                   \begin{pmatrix}1&\zeta\\-\bar\zeta&1\end{pmatrix}.
	\end{equation}
	In this calculation, $r_\zeta$ takes zero to $\zeta$ and acts between the corresponding fibres by $\delta_{\sqrt{1+|\zeta|^2}}$. The diagonal matrix with entries $e^{it}$ and $e^{-it}$ acts on $\Q_{\mathscr C}$ by $\delta_{e^{it}}$ for all $t\in\R$, and the transformation law for sections gives
	\begin{equation}\label{eq:rotation-circle}
		{\ev^{\mathrm{tw}}_\zeta}(\delta_{e^{it}}x)=\delta_{e^{it}}{\ev^{\mathrm{tw}}_{e^{-2it}\zeta}}(x).
	\end{equation}

	The twistor reconstruction gives
	\begin{equation}\label{eq:free-twistor-forms}
	             {\ev^{\mathrm{tw}}_\zeta}^*\Omega_\Q=\Omega_\Q+2i\zeta\omega_I+\zeta^2\overline{\Omega_\Q}
	\end{equation}
	on $\Q_{\mathscr C}$. The coefficients of the three real forms, viewed as quadratic polynomials in $\zeta$, are
	\[
	                    2i\zeta,\qquad 1+\zeta^2,\qquad i(1-\zeta^2).
	\]
	They span the space of quadratics satisfying $p(\zeta)=\zeta^2\overline{p(-1/\bar\zeta)}$, on which $SU(2)$ acts through the double cover of $SO(3)$, and they are orthogonal of the same length for an invariant inner product. By equivariance of the relative form, the action on $\Q_{\mathscr C}$ rotates the three K\"ahler forms and is therefore by isometries.

	The compact and Weyl actions are given by the same formula in both untwisted charts, by \eqref{eq:compact-action-north} and \eqref{eq:compact-action-south}. They commute with $\delta$ and hence with $R$, as do the positive real dilations. In particular, the rotations preserve $E$ and $F$, and the three moment maps of Proposition~\ref{prop:free-cone} transform under the rotations by the same matrices as the three K\"ahler forms.

	The map ${\ev^{\mathrm{tw}}_\zeta}$ is equivariant for $K\times T_K$ and for positive real dilations. Evaluating half of \eqref{eq:free-twistor-forms} on $(\xi_\Q,E)$ therefore gives
	\begin{equation}\label{eq:free-moment-section}
	 (\mu_G,\mu_T)({\ev^{\mathrm{tw}}_\zeta}(x))
	    =(\mu_J+i\mu_K)(x)+2i\zeta\mu_I(x)+\zeta^2(\mu_J-i\mu_K)(x)
	\end{equation}
	for all $x\in\Q_{\mathscr C}$. This is the joint moment polynomial of $s_x$.

	\subsection{The K\"ahler potential over the regular Cartan values}\label{subsec:radius}

	Write $\Q_{\reg}$ for $T^*(G/U)_{\reg}$, regarded as a subset of $\Q$. By the proof of Proposition~\ref{prop:canonical-component}, the map $\mu_T:\Q\longrightarrow\tfr$ is a submersion and $\Q\setminus\Q_{\reg}$ is the inverse image of the union of the root hyperplanes. Hence $\Q_{\reg}$ is a Zariski-open subset of $X$ contained in $\Q_{\mathscr C}$. It is stable under $G\times T$ and under the conical action, as $\mu_T$ is $G$-invariant, $T$-invariant, and homogeneous of weight two.

	\begin{lemma}\label{lem:potential-derivative}
		For $x\in\Q_{\mathscr C}$, put $V(x)\coloneqq\partial_\zeta{\ev^{\mathrm{tw}}_\zeta}(x)|_{\zeta=0}\in T_x\Q$. Then
		\begin{equation}\label{eq:potential-V}
			\Omega_\Q(V,u)=g(E,u)+i\omega_I(E,u)\qquad\text{for all }u\in T_x\Q_{\mathscr C}.
		\end{equation}
		In particular, $\Omega_\Q(V,E)=2F$ on $\Q_{\mathscr C}$.
	\end{lemma}

	\begin{proof}
		Differentiating the commutation of ${\ev^{\mathrm{tw}}_\zeta}$ with positive real dilations along $E$ and \eqref{eq:rotation-circle} along $IE$ gives
		\[
		d{\ev^{\mathrm{tw}}_\zeta}(E)=E\quad\text{and}\quad
		d{\ev^{\mathrm{tw}}_\zeta}(IE)=IE-2i\zeta\,\partial_\zeta{\ev^{\mathrm{tw}}_\zeta}
		\]
		at ${\ev^{\mathrm{tw}}_\zeta}(x)$. As $\Omega_\Q$ is complex bilinear, we obtain
		\[
		({\ev^{\mathrm{tw}}_\zeta}^*\Omega_\Q)(IE,u)-i({\ev^{\mathrm{tw}}_\zeta}^*\Omega_\Q)(E,u)
		=-2i\zeta\,\Omega_\Q\bigl(\partial_\zeta {\ev^{\mathrm{tw}}_\zeta}(x),d{\ev^{\mathrm{tw}}_\zeta}(u)\bigr)
		\]
		for $u\in T_x\Q_{\mathscr C}$. Comparing the coefficients of $\zeta$ by means of \eqref{eq:free-twistor-forms} gives \eqref{eq:potential-V}. The last assertion is the case $u=E$.
	\end{proof}

	For $x\in\Q_{\reg}$, the section $s_x=\sigma_{\reg}(x)$ is a marked section. The north chart of $\Z_X$ is that of $\Z$, so $\zeta\mapsto{\ev^{\mathrm{tw}}_\zeta}(x)$ is the expression \eqref{eq:global-marked-section} of this section near $\zeta=0$. Together with Lemma~\ref{lem:potential-derivative}, this expresses $F$ in terms of Nahm data. Write $|z|^2\coloneqq B_{\g}(z,z^*)$ for $z\in\g$. On $\kk$ this is the squared norm of Section~\ref{subsec:marked-nahm}, and $|z_1+iz_2|^2=|z_1|^2+|z_2|^2$ for $z_1,z_2\in\kk$.

	\begin{proposition}\label{prop:potential-formula}
		Let $x\in\Q_{\reg}$, and let $(T_0,T_1,T_2,T_3)$ be Nahm data of the marked section $s_x$, with limits $\tau_i$, Cartan parameters $(a,r)$, and $\beta=T_2+iT_3$. Then
		\begin{equation}\label{eq:potential-formula}
			F(x)=\frac12\sum_{\alpha\in\Phi^+}\Delta_\alpha(a,r)+\int_0^\infty\bigl(|\beta(t)|^2-|a|^2\bigr)\,dt.
		\end{equation}
		The integrand is non-negative and equals $\tfrac23\sum_{i=1}^3\bigl(|T_i(t)|^2-|\tau_i|^2\bigr)$.
	\end{proposition}

	\begin{proof}
		The points ${\ev^{\mathrm{tw}}_\zeta}(x)$ for small $\zeta$ lie in $T^*(G/U)$, where $\Omega_\Q=-d\lambda$ and $\mathcal L_E\lambda=2\lambda$, so that $\iota_E\Omega_\Q=d(\lambda(E))-2\lambda$. By \eqref{eq:twistor-conical-action}, we have $\lambda(E)=B_{\g}(y,2\rho^\vee)=B_{\g}(\mu_T,2\rho^\vee)$ at $[g,y]$, as $\ufr$ is orthogonal to $\tfr$. Since $\mu_T({\ev^{\mathrm{tw}}_\zeta}(x))=a_\zeta=a-r\zeta+\theta(a)\zeta^2$ and $2\rho^\vee=\sum_{\alpha>0}\alpha^\vee$, Lemma~\ref{lem:potential-derivative} yields
		\[
		2F(x)=\Omega_\Q(V,E)=2\lambda(V)-d(\lambda(E))(V)=2\lambda(V)+\sum_{\alpha\in\Phi^+}L_\alpha(r).
		\]
		To compute $\lambda(V)$, put $g_\zeta\coloneqq U_\zeta(0)m_\zeta k$, so that $\lambda(V)=B_{\g}(a,g_0^{-1}\partial_\zeta g_\zeta|_{\zeta=0})$. As $m_0k\in T$ fixes $a$, we obtain
		\[
		\lambda(V)=B_{\g}\bigl(a,m_0^{-1}\partial_\zeta m_\zeta|_{\zeta=0}\bigr)+B_{\g}\bigl(\Ad_{U_0(0)}a,\Xi(0)\bigr),\qquad
		\Xi(t)\coloneqq\bigl(\partial_\zeta U_\zeta(t)\bigr)U_\zeta(t)^{-1}\big|_{\zeta=0}.
		\]
		By \eqref{eq:global-positive-marking} and \eqref{eq:global-hopf-factors}, we have $m_0^{-1}\partial_\zeta m_\zeta|_{\zeta=0}=\sum_{\alpha>0}\bigl(\overline{L_\alpha(a)}/d_\alpha(a,r)\bigr)\alpha^\vee$. The first term is therefore
		\[
		\sum_{\alpha\in\Phi^+}\frac{|L_\alpha(a)|^2}{d_\alpha(a,r)}
		=\sum_{\alpha\in\Phi^+}\bigl(d_\alpha(a,r)-L_\alpha(r)\bigr)
		=\frac12\sum_{\alpha\in\Phi^+}\bigl(\Delta_\alpha(a,r)-L_\alpha(r)\bigr).
		\]
		For the second term, differentiate the connection equation in \eqref{eq:global-normalized-frame} with respect to $\zeta$ at $\zeta=0$. Since $\partial_\zeta s_\zeta=a^*$ and $\partial_\zeta A_\zeta=-\beta^*$, the terms containing $s_0$ cancel and
		\[
		\Xi'=\beta^*+\Ad_{U_0}a^*-[\mathcal A,\Xi].
		\]
		At $\zeta=0$, the Lax equation reads $\beta'=[\beta,\mathcal A]$ and the intertwining equation reads $\Ad_{U_0}a=-\beta$. By invariance of $B_{\g}$,
		\[
		\frac{d}{dt}B_{\g}(\beta,\Xi)=B_{\g}(\beta,\beta^*)+B_{\g}\bigl(\Ad_{U_0}^{-1}\beta,a^*\bigr)=|\beta|^2-|a|^2.
		\]
		The function $\Xi$ tends to zero at infinity by Section~\ref{subsec:marked-nahm}, and $\beta$ is bounded. As the Nahm data converge exponentially, integration gives
		\[
		B_{\g}\bigl(\Ad_{U_0(0)}a,\Xi(0)\bigr)=-B_{\g}\bigl(\beta(0),\Xi(0)\bigr)=\int_0^\infty\bigl(|\beta(t)|^2-|a|^2\bigr)\,dt.
		\]
		Adding the three contributions to $2F(x)$ proves \eqref{eq:potential-formula}. For the last assertion, we may work in temporal gauge. There, each $|T_i|^2$ is non-increasing with limit $|\tau_i|^2$, and the three differences $|T_i|^2-|\tau_i|^2$ coincide, by the identities preceding Lemma~\ref{lem:frame-convexity}. The integrand $|\beta|^2-|a|^2$ is the sum of the differences for $i=2,3$.
	\end{proof}

	For a constant solution, \eqref{eq:potential-formula} reads $F=\frac12\sum_{\alpha>0}\Delta_\alpha(a,r)$. Applied to the values at zero of the sections $s_j$ in the proof of Lemma~\ref{lem:zero-lines-canonical}, it gives $F([\exp(h)U,0])=\frac12\sum_{\alpha>0}L_\alpha(r(h))=B_{\afr}(\rho^\vee,r(h))$ in the limit. As $F$ is $K$-invariant, it restricts on the zero section to the potential $\varphi$ of Theorem~\ref{thm:main-introduction}.

	Our next task is to bound $F$ above and below by positive multiples of a homogeneous function defined by the coordinate ring of $X$. We define this function for a general cone, as it is also used in Section~\ref{subsec:cone-completion}. Let $A$ be an irreducible normal affine variety of positive dimension with a positive grading and vertex $o$. Choose homogeneous generators $f_1,\ldots,f_m$ of its coordinate ring with respective positive degrees $d_1,\ldots,d_m$ and set
	\[
	                    R_A(x)\coloneqq\max_{1\leq j\leq m}|f_j(x)|^{2/d_j}.
	\]
	This function is continuous, proper, and homogeneous of degree two, and vanishes precisely at $o$. Compactness of the unit level set and homogeneity imply that any two such functions bound one another up to positive constant multiples.

	\begin{proposition}\label{prop:potential-estimate}
	There exist positive constants $c,C$ such that $cR_X\leq F\leq CR_X$ on $\Q_{\mathscr C}$.
	\end{proposition}

	\begin{proof}
	By continuity, it suffices to prove both bounds on the dense subset $\Q_{\reg}$, where \eqref{eq:potential-formula} is available. For the lower bound, we show that $F(x)$ bounds the coefficients of the joint moment polynomial of $s_x$, and hence the functions $f_j$. For the upper bound, we bound $F(x)$ by a multiple of the size of the Nahm data of $s_x$. The latter is bounded on the set where $R_X=1$, and the general case follows by homogeneity.

	Choose homogeneous generators $f_1,\ldots,f_m$ of $\C[X]$ that are eigenfunctions for the right action of $T$. Let $x\in\Q_{\reg}$, and let $(T_1,T_2,T_3)$ be Nahm data of $s_x$ in the temporal gauge based at zero. Their limit at infinity is conjugate under $K$ to the Cartan triple $\tau$ of $s_x$, whose Cartan parameters we denote by $(a,r)$. Write $|T|^2\coloneqq\sum_i|T_i|^2$. As in the proof of Lemma~\ref{lem:global-moment-bound}, the coefficients of the joint moment polynomial $(-B_\zeta(0),a_\zeta)$ of $s_x$ are real-linear functions of $a$, $r$, and the $T_i(0)$. Since the coroots span $\tfr$, \eqref{eq:global-hopf-parameters} gives constants $c_1,C_1>0$ such that
	\begin{equation}\label{eq:potential-asymptotic-term}
		c_1(|a|+|r|)\le\frac12\sum_{\alpha\in\Phi^+}\Delta_\alpha(a,r)\le C_1(|a|+|r|).
	\end{equation}

	We begin with the lower bound. Both terms of \eqref{eq:potential-formula} are non-negative, so that $|a|+|r|\le c_1^{-1}F(x)$. Put $n\coloneqq|T(0)|$, which we may suppose positive. Nahm's equations give $|T'|\le c_0|T|^2$ for a constant $c_0$ depending only on $\kk$, and hence $|T(t)|\ge n/2$ for $0\le t\le 1/(c_0n)$. If $n\ge4|\tau|$, then $|T|^2-|\tau|^2\ge 3n^2/16$ on this interval, and the integral in \eqref{eq:potential-formula} is at least $n/(8c_0)$ by the last assertion of Proposition~\ref{prop:potential-formula}. Otherwise, $n$ is bounded by a multiple of $|a|+|r|$. In both cases, $|T(0)|\le C_2F(x)$, and the coefficients of the joint moment polynomial of $s_x$ are bounded by a constant multiple of $F(x)$. Evaluating the estimate of Lemma~\ref{lem:global-coefficient-bound} for $s_x$ and $f_j$ at zero gives $|f_j(x)|\le C_{f_j}F(x)^{d_j/2}$ for all $j$, which is the lower bound on $\Q_{\reg}$.

	For the upper bound, set $u\coloneqq-\langle T_1,[T_2,T_3]\rangle$. The identities preceding Lemma~\ref{lem:frame-convexity} give $(|T_i|^2)'=-2u$ for each $i$. Moreover $u'=-|T'|^2$, as the right-hand side of Nahm's equations in temporal gauge is the gradient of $-u$. Since $u$ tends to zero at infinity, it is non-negative and non-increasing, and
	\[
	\int_0^\infty\bigl(|\beta(t)|^2-|a|^2\bigr)\,dt=4\int_0^\infty\!\!\int_t^\infty u(s)\,ds\,dt=4\int_0^\infty su(s)\,ds.
	\]
	The inequality \eqref{eq:cubic-gradient}, which holds for all triples in $\kk$, gives $u\le C_0|T'|^{3/2}$ for a constant $C_0$, and hence $(u^{-1/3})'\ge C_3$ wherever $u>0$, with $C_3\coloneqq\tfrac13C_0^{-4/3}$. If $u(0)=0$, then $u$ vanishes identically. Otherwise,
	\[
	4\int_0^\infty su(s)\,ds\le4\int_0^\infty\frac{s\,ds}{(u(0)^{-1/3}+C_3s)^3}=\frac{2u(0)^{1/3}}{C_3^2}\le C_4|T(0)|.
	\]
	Together with \eqref{eq:potential-asymptotic-term}, this gives $F(x)\le C_5(|a|+|r|+|T(0)|)$. By Lemma~\ref{lem:global-moment-bound}, applied to the compact set $\{R_X\le1\}$, the right-hand side is bounded for $x\in\Q_{\reg}$ with $R_X(x)=1$, and $F\le CR_X$ on $\Q_{\reg}$ by homogeneity.
	\end{proof}

	\subsection{The metric completion of a symplectic cone}
	\label{subsec:cone-completion}

	We now give a criterion for extending a conical hyperk\"ahler metric from a Zariski-open subset of an affine symplectic variety to its smooth locus and for recovering the variety as a metric completion. We allow for the possibility that the vertex is smooth.
	By an \emph{affine symplectic variety} we mean a normal affine variety $A$ together with a holomorphic symplectic form $\Omega$ on its smooth locus $A_{\mathrm{sm}}$ whose pullback to a resolution of singularities of $A$ extends to a regular two-form. Thus $A$ has symplectic singularities in the sense of Beauville \cite{Beauville}, and $\Omega$ is part of the data. The form $\Omega$ induces a Poisson bracket on $\C[A]$, and by Kaledin \cite[Theorem~2.3]{KaledinLeaves} the variety $A$ is a finite union of symplectic leaves, each a smooth locally closed subvariety. The extension condition enters only through this fact, in \textup{(iii)} below.

	Let $A$ be an irreducible affine symplectic variety of positive dimension. Suppose that a $\C^\times$-action $\delta$ defines a positive grading of $\C[A]$ with $\C[A]_0=\C$ and that $\Omega$ has weight two. Write $o$ for the vertex and $E$ for the vector field generating $s\mapsto\delta_{e^s}$. Let $R_A:A\longrightarrow\R_{\geq 0}$ be continuous and proper, vanish precisely at $o$, and satisfy $R_A(\delta_z x)=|z|^2R_A(x)$. For instance, one may take the function $R_A$ of Section~\ref{subsec:radius}.

	\begin{proposition}\label{prop:cone-completion}
		Let $D\subset A_{\mathrm{sm}}$ be a non-empty $\C^\times$-stable Zariski-open subset. Suppose that $D$ admits a hyperk\"ahler metric $g$ whose distinguished complex structure is the given one and whose holomorphic symplectic form is $\Omega|_D$. Assume that $\nabla_XE=X$ for all vector fields $X$ on $D$ and that
		\[
			cR_A\leq F\leq CR_A,\qquad F\coloneqq\tfrac12g(E,E),
		\]
		on $D$ for some $c,C>0$. The following statements hold.
		\begin{enumerate}[label=\textup{(\roman*)}]
			\item The function $F$ extends to a continuous plurisubharmonic function on $A$, smooth on $A_{\mathrm{sm}}$. On $A_{\mathrm{sm}}$ it is a K\"ahler potential for the unique hyperk\"ahler extension of $g$, with holomorphic symplectic form $\Omega$.
			\item Let $D'$ be an open subset of $A_{\mathrm{sm}}$ containing $D$. The inclusion $D'\hookrightarrow A$ extends to a homeomorphism from the metric completion of $D'$ to $A$. The completed distance $d$ does not depend on $D'$. It restricts to the Riemannian distance of $A_{\mathrm{sm}}$ and satisfies $d(o,x)^2=2F(x)$ for all $x\in A$.
			\item For each $f\in\C[A]$ and each compact subset $B\subset A$, the dual norm of $df$ is bounded on $B\cap A_{\mathrm{sm}}$. The restriction of $d$ to any symplectic leaf of $A$ is locally bi-Lipschitz equivalent to the distance of any smooth Riemannian metric on the leaf.
		\end{enumerate}
	\end{proposition}

	No condition is imposed on the codimension of $A\setminus D$. When this codimension is at least two, the extension in \textup{(i)} is close to \cite[Proposition~3.8]{BBEGZ}. In the application to $X$, the complement of $D=\Q_{\reg}$ contains a hypersurface, and the two-sided bound on $F$ takes the place of the hypothesis on the codimension.

	\begin{proof}
		The identity $\nabla_XE=X$ gives $dF=g(E,\cdot)$ and $\mathcal L_Eg=2g$, and hence $F(\delta_z x)=|z|^2F(x)$ for all $z\in\C^\times$. As $\delta$ is holomorphic, we also have
		\[
			2i\partial\bar\partial F=\mathcal L_E\omega_I=2\omega_I,\qquad
			|\partial F|^2_{\omega_I}=\tfrac12|dF|^2_g=F.
		\]

		The idea of the proof of \textup{(i)} is as follows. The function $F+|u|^2+|v|^2$ is the potential of a Ricci-flat conical metric on $D\times\C^2$. Its logarithm therefore induces a K\"ahler--Einstein metric on the quotient by $\C^\times$, just as the flat metric on $\C^{n+1}$ induces the Fubini--Study metric on $\PP^n$. This quotient is a Zariski-open subset of a projective variety $P$, and $A$ is a slice of the affine chart $A\times\C$ of $P$ given by $u=1$. Two additional variables are used, and not one, so that the points of $P$ that are not smooth points of such a chart form a set of codimension two. By the bound $cR_A\le F\le CR_A$, the local potentials remain bounded near the complement. The K\"ahler--Einstein equation then holds on $P$ in the weak sense of \cite{BBEGZ}, whose regularity theorem shows that the metric is smooth on the smooth locus of $P$. Restricting to $A$, we recover $F$ and extend $g$. To prove \textup{(ii)}, we compare the distance of $A_{\mathrm{sm}}$ with that of $P_{\mathrm{sm}}$, whose metric completion is known by \cite{GSS}. For \textup{(iii)}, we combine the lower bound on the metric given by \cite{CCHSTT} with the flows of Hamiltonian vector fields.

		\emph{A projective variety associated to $A$.}
		Write $2m=\dim_\C A$ and $N=2m+2$. Consider the normal projective variety
		\[
			P\coloneqq\operatorname{Proj}\C[A][u,v],\qquad
			\deg u=\deg v=1.
		\]
		Let $P^\natural$ and $P^\circ$ be the images in $P$ of $A_{\mathrm{sm}}\times(\C^2\setminus\{0\})$ and $D\times(\C^2\setminus\{0\})$, respectively. The charts $u=1$ and $v=1$ are isomorphic to $A\times\C$, so $P^\natural$ is smooth and $P^\circ$ is a non-empty Zariski-open subset of $P^\natural$. The complement of $P^\natural$ in $P$ has codimension at least two, as $A$ is normal and the locus $u=v=0$ has codimension two in the punctured cone.

		The nowhere vanishing form $\Omega^{\wedge m}\wedge du\wedge dv$ on $A_{\mathrm{sm}}\times\C^2$ has weight $N$, so the canonical bundle of $P^\natural$ is $\OO_P(-N)|_{P^\natural}$. For each sufficiently divisible positive integer $k$, the sheaf $\OO_P(kN)$ is invertible and ample, and it agrees with $\OO_P(-kK_P)$ by reflexivity. In particular, $-K_P$ is $\mathbb Q$-Cartier and ample.

		\emph{A K\"ahler--Einstein metric on $P^\circ$.}
		Put $H(x,u,v)\coloneqq F(x)+|u|^2+|v|^2$ on $D\times\C^2$. The identity $|\partial H|^2_{i\partial\bar\partial H}=H$ implies that $i\partial\bar\partial\log H$ is semipositive wherever $H>0$ and that its kernel is the complex dilation direction. It induces a K\"ahler form $\Theta$ on $P^\circ$. For a homogeneous element $b$ of sufficiently divisible degree $k>0$, the function
		\[
			\log H-\tfrac1k\log|b|^2
		\]
		is a potential for $\Theta$ on $D_+(b)\cap P^\circ$. This potential is locally bounded near every point of the complement of $P^\circ$ in $D_+(b)$. Indeed, replacing $F$ by $R_A$ changes it by a bounded function, by the two-sided bound on $F$, and gives a continuous function on $D_+(b)$. The complement of $P^\circ$ is a proper closed analytic subset of the normal space $P$. By the extension theorem of Grauert--Remmert \cite[Satz~3]{GrauertRemmert}, a plurisubharmonic function defined outside such a subset and locally bounded above near it extends uniquely to a plurisubharmonic function. The extended potentials are locally bounded and still differ by the changes of weight for $\OO_P(k)$ divided by $k$. They therefore define a closed positive current $\Theta_P$ on $P$ that extends $\Theta$ and for which $N\Theta_P/(2\pi)$ represents $c_1(-K_P)$.

		To compute the Ricci form, use a local holomorphic slice over $P^\circ$ and write
		\[
			\log H=w+\bar w+\varphi,\qquad
			\Omega^{\wedge m}\wedge du\wedge dv=e^{Nw}dw\wedge\beta,
		\]
		where $e^w$ is the orbit parameter and $\varphi$ and $\beta$ are defined on the slice. By the hyperk\"ahler volume identity on $D$, the volume form of $i\partial\bar\partial H$ is a constant multiple of the squared absolute value of the displayed holomorphic form. It also equals $NH^N i\,dw\wedge d\bar w\wedge(i\partial\bar\partial\varphi)^{N-1}$, and we obtain
		\begin{equation}\label{eq:cone-volume}
			\Theta^{N-1}=c_0 e^{-N\varphi}i^{(N-1)^2}\beta\wedge\bar\beta
		\end{equation}
		for some $c_0>0$. In particular, $\operatorname{Ric}(\Theta)=N\Theta$ on $P^\circ$, with $\operatorname{Ric}(\Theta)=-i\partial\bar\partial\log\Theta^{N-1}$.

		\emph{The K\"ahler--Einstein equation on $P$.}
		We verify that $N\Theta_P/(2\pi)$ is a K\"ahler--Einstein metric for the pair $(P,0)$ in the sense of Berman--Boucksom--Eyssidieux--Guedj--Zeriahi \cite[Definition~3.5]{BBEGZ}, in their normalization. For every sufficiently divisible positive integer $k$, the local potentials $\varphi$ of $\Theta_P$ constructed above give weights $kN\varphi$ of a singular Hermitian metric on the line bundle $\OO_P(kN)\cong\OO_P(-kK_P)$. Dividing these weights by $k$ gives a singular Hermitian metric on the $\mathbb Q$-line bundle $-K_P$, independently of the choice of $k$. On $P_{\mathrm{sm}}$, this metric determines a positive measure $\mu$, given by $e^{-N\varphi}i^{(N-1)^2}\beta\wedge\bar\beta$ in terms of a local frame $\beta$ of the canonical bundle and the corresponding local weight $N\varphi$. Since the weights are locally bounded, so is the density of $\mu$ with respect to Lebesgue measure. We extend $\mu$ by zero to $P$. With these conventions, \eqref{eq:cone-volume} reads $\Theta^{N-1}=c_0\mu$ on $P^\circ$.

		Since the potentials of $\Theta_P$ are locally bounded, its Monge--Amp\`ere measure $\Theta_P^{N-1}$ is defined, and the truncations in the definition of full Monge--Amp\`ere mass are stationary. This measure has full mass, equal to $(2\pi/N)^{N-1}c_1(-K_P)^{N-1}$, and it gives no mass to pluripolar sets \cite[Sections~1.1--1.2]{BBEGZ}. In particular, it gives no mass to the proper analytic subset $P\setminus P^\circ$. Hence $\mu(P^\circ)$ is finite. As $P_{\mathrm{sm}}\setminus P^\circ$ is a proper analytic subset of the manifold $P_{\mathrm{sm}}$ and the density of $\mu$ is locally bounded, we obtain $\mu(P)=\mu(P^\circ)<\infty$.
		The weights $N\varphi$ differ from those of a smooth metric on $-K_P$ by a globally bounded function. The adapted measure of \cite[Definition~3.1]{BBEGZ} associated with this smooth metric therefore has finite mass. By the criterion stated after that definition, $P$ has Kawamata log terminal singularities, so that $(P,0)$ is a log Fano pair. Finally, the measures $\Theta_P^{N-1}$ and $c_0\mu$ agree on $P^\circ$, and hence on $P$ because neither charges $P\setminus P^\circ$. After division by the total masses, this is the equation required in \cite[Definition~3.5]{BBEGZ} for the current $N\Theta_P/(2\pi)$, which has full Monge--Amp\`ere mass.

		By \cite[Lemma~3.6]{BBEGZ}, the local potentials of $\Theta_P$ are continuous on $P$ and $\Theta_P$ is smooth on $P_{\mathrm{sm}}$. The identity $\Theta_P^{N-1}=c_0\mu$ then holds pointwise on $P_{\mathrm{sm}}$, where $\mu$ has a positive density. Thus $\Theta_P$ is a K\"ahler form on $P_{\mathrm{sm}}$ with $\operatorname{Ric}(\Theta_P)=N\Theta_P$. We henceforth write $\Theta$ for $\Theta_P$.

		\emph{The affine chart.}
		On the chart $u=1$, which is isomorphic to $A\times\C$, the function $\varphi=\log(1+F+|v|^2)$ extends continuously, and it is smooth on $A_{\mathrm{sm}}\times\C$ by local elliptic regularity applied to $i\partial\bar\partial\varphi=\Theta$. Hence $F(x)=e^{\varphi(x,0)}-1$ has the asserted regularity, and it is plurisubharmonic, as the exponential is convex and increasing. Setting $\varrho\coloneqq F+|v|^2$, we obtain
		\[
			i\partial\bar\partial\varrho=e^\varphi(\Theta+i\partial\varphi\wedge\bar\partial\varphi)>0
		\]
		on $A_{\mathrm{sm}}\times\C$. Restriction to $v=0$ gives a K\"ahler metric on $A_{\mathrm{sm}}$ extending $g$. Raising an index in $\operatorname{Re}\Omega$ and $\operatorname{Im}\Omega$ with this metric extends $J$ and $K$, and by density the extended structure is hyperk\"ahler, satisfies $\nabla E=\operatorname{id}$, and is unique. This proves \textup{(i)}, including the assertion at $o$ if $o$ is smooth.

		\emph{The distance.}
		The complement $A_{\mathrm{sm}}\setminus D$ is a finite union of smooth locally closed subvarieties of real codimension at least two. By transversality, a smooth path in $A_{\mathrm{sm}}$ with endpoints in $D'$ is therefore a $C^1$-limit of paths in $D'$ with the same endpoints. The Riemannian distance on $D'$ is thus the restriction of that on $A_{\mathrm{sm}}$, and in what follows, we may replace $D'$ by $A_{\mathrm{sm}}$.

		The results of Guo--Song--Sturm \cite[Corollaries~1.1 and~1.2]{GSS} concern a compact normal K\"ahler variety of dimension at least two with log terminal singularities, together with a closed positive current that has bounded local potentials and satisfies the K\"ahler--Einstein equation on the regular locus. All of this was verified above for $P$ and $\Theta$, and $\dim_\C P=2m+1\ge3$. Their integrability condition \cite[Definition~1.1]{GSS}, that the density of the volume form with respect to an adapted measure belong to $L^p$ for some $p>1$, holds as well, since $\Theta^{N-1}=c_0\mu$ is a bounded multiple of an adapted measure of finite mass. By these corollaries, the inclusion $P_{\mathrm{sm}}\hookrightarrow P$ identifies the metric completion for $\Theta$ with $P$. Write $d_P$ for the completed distance. On $A_{\mathrm{sm}}\times\C$, the identity $|\partial\varrho|^2_{i\partial\bar\partial\varrho}=\varrho$ and the Cauchy--Schwarz inequality give
		\begin{equation}\label{eq:cone-projective-estimate}
			\frac{i\partial\bar\partial\varrho}{(1+\varrho)^2}
			\leq \Theta\leq \frac{i\partial\bar\partial\varrho}{1+\varrho}.
		\end{equation}
		Embed $A$ in the affine chart by $x\mapsto(x,0)$. We claim that a sequence in $A_{\mathrm{sm}}$ is Cauchy if and only if it converges in $A$. By the second inequality, every Cauchy sequence in $A_{\mathrm{sm}}$ is $d_P$-Cauchy. The function $\sqrt{2F}$ is $1$-Lipschitz on $A_{\mathrm{sm}}$, as $|dF|_g^2=2F$. Since $F\geq cR_A$, the sequence stays in a compact subset of $A$, which contains its limit in $P$.

		To prove the converse, fix $x\in A$ and choose a $d_P$-ball about $(x,0)$ with closure in the affine chart. Between two points of $A_{\mathrm{sm}}\times\{0\}$ in the concentric ball of one fourth the radius, paths in $P_{\mathrm{sm}}$ of nearly minimal length stay in the larger ball, where $\varrho$ is bounded. By the first inequality in \eqref{eq:cone-projective-estimate}, projecting these paths to $A_{\mathrm{sm}}$ increases lengths by at most a fixed factor. The inclusion thus induces a homeomorphism from the completion of $A_{\mathrm{sm}}$ to $A$. Finally, for $x\in D$ the radial path $t\mapsto\delta_t x$, $0<t\leq1$, has length $\sqrt{2F(x)}$ and tends to $o$. Together with the Lipschitz bound, this gives $d(o,x)=\sqrt{2F(x)}$, and \textup{(ii)} follows by continuity.

		\emph{Hamiltonian vector fields.}
		By \cite[Theorem~1.1]{CCHSTT}, a singular K\"ahler--Einstein metric on a log terminal pair, in the sense of \cite[Section~2]{CCHSTT}, is a K\"ahler current. This applies to $N\Theta$ and the pair $(P,0)$. Indeed, $\operatorname{Ric}(N\Theta)=N\Theta$ on $P_{\mathrm{sm}}$, the potentials are bounded, and the volume identity holds on $P$ as an equality of measures, where the constant $N^{N-1}$ is absorbed into the potential relative to a smooth reference metric on $-K_P$. Hence $N\Theta$ is a K\"ahler current, i.e., it dominates a positive multiple of a smooth ambient K\"ahler form on $P$. The second inequality in \eqref{eq:cone-projective-estimate} gives a lower bound of the same kind for $\omega_I$ on the slice $v=0$. As regular functions on $A$ extend locally to holomorphic functions in the ambient space, the asserted bound on the dual norm of $df$ follows. In particular, $f$ is locally Lipschitz for $d$.

		Let $S$ be a symplectic leaf and write $X_f$ for the real vector field underlying the holomorphic Hamiltonian vector field of $f$, with $\iota_{X_f}\Omega=df$ on $A_{\mathrm{sm}}$. Then $\iota_{X_f}\omega_J=d\operatorname{Re}f$, so that $|X_f|_g=|d\operatorname{Re}f|_g$. In an affine embedding of $A$, the derivation $\{f,\cdot\}$ of $\C[A]$ lifts to a polynomial vector field that preserves the defining ideal. Its local flow therefore preserves $A$ and restricts on each leaf to the Hamiltonian flow. Approximating a point of $S$ by points of $A_{\mathrm{sm}}$ and applying \textup{(ii)} gives the same locally uniform bound on the distance travelled per unit time on $S$.

		By non-degeneracy of the symplectic form on $S$, the real Hamiltonian fields of suitable affine coordinates and their multiples by $i$ form a frame of $S$ near a given point. Successive flows of these fields join any two nearby points $p,q\in S$ in total time at most a constant times their coordinate distance, by the inverse function theorem. This gives the upper bound for $d(p,q)$. The lower bound follows from local Lipschitz continuity of the affine coordinates, a subset of which gives local coordinates on $S$. This proves \textup{(iii)}.
	\end{proof}

	\subsection{Proof of Theorem~\ref{thm:main-introduction}}
	\label{subsec:main-proof}

	By \cite[Theorem~1.1]{Gannon}, the affinization $X$ is an irreducible normal affine variety with symplectic singularities, and the conical action $\delta$ gives a positive grading of $\C[X]$ with $\C[X]_0=\C$. The symplectic form on $X_{\mathrm{sm}}$ restricts to $\Omega_\Q$ and has weight two by \eqref{eq:twistor-conical-moments}. We apply Proposition~\ref{prop:cone-completion} with $A=X$ and $D=\Q_{\reg}$, which is non-empty, Zariski-open, and $\C^\times$-stable. On this subset, the metric of Theorem~\ref{thm:global-hk-Q} is hyperk\"ahler with the given complex structure and holomorphic symplectic form, $\nabla E=\operatorname{id}$ by Proposition~\ref{prop:free-cone}, and the two-sided bound on $F$ is Proposition~\ref{prop:potential-estimate}. We obtain a hyperk\"ahler metric $g_X$ on $X_{\mathrm{sm}}$, with the given complex structure and holomorphic symplectic form, which agrees with the metric of Theorem~\ref{thm:global-hk-Q} on $\Q_{\reg}$ and hence, by density, on $\Q_{\mathscr C}$. Only \textup{(i)} of Proposition~\ref{prop:cone-completion} is used here and in the following proof. Among the results cited in the proof of that proposition, this part depends on \cite{BBEGZ} but not on \cite{GSS} or \cite{CCHSTT}.

	\begin{proof}[Proof of Theorem~\ref{thm:main-introduction}]
		Let $g$ be the restriction of $g_X$ to $\Q$. It is a positive-definite hyperk\"ahler metric satisfying \textup{(i)}, and it is the unique continuous extension to $\Q$ of the metric of Theorem~\ref{thm:global-hk-Q}. A diffeomorphism of $\Q$ that preserves $\Q_{\mathscr C}$ and is an isometry there is an isometry of $\Q$ by continuity, and likewise for the three K\"ahler forms. The assertions on $K\times(T_K\rtimes W)$ and the circle in \textup{(ii)} therefore follow from Propositions~\ref{prop:compact-equivariance} and~\ref{prop:DKS-twistor-circle}. Part~\textup{(iii)} follows from \textup{(ii)} of Theorem~\ref{thm:global-hk-Q}, Proposition~\ref{prop:base-kahler}, and \eqref{eq:root-potential}, part~\textup{(iv)} follows from the uniqueness assertion in Theorem~\ref{thm:DKS-isometry}, and the identities in \textup{(v)} extend from $\Q_{\mathscr C}$ by Proposition~\ref{prop:free-cone}.

		For the tri-Hamiltonian assertion in~\textup{(ii)}, define $\mu_I$, $\mu_J$, and $\mu_K$ on $\Q$ by the formula in \textup{(iii)} of Proposition~\ref{prop:free-cone}. The proof given there uses only the invariance of $E$ and of the three K\"ahler forms, the identity $\mathcal L_E\omega_A=2\omega_A$, and \eqref{eq:moment-maps}, and applies on $\Q$ without change.
	\end{proof}

	The proof of Theorem~\ref{thm:main-introduction} does not show that every point of $\Q$ lies on a balanced real section of $\Z$. Away from $\Q_{\mathscr C}$, the metric is obtained from the K\"ahler--Einstein equation rather than from the twistor space. We return to this point in Corollary~\ref{thm:canonical-evaluation}.

	\section{The metric completion of the free-torus locus}\label{sec:completion}

	We now pass from $\Q$ to its affinization $X=\overline{T^*(G/U)}$. In Section~\ref{sec:main-theorem}, we obtained a hyperk\"ahler metric on the smooth locus $X_{\mathrm{sm}}$. The remaining task is to equip the other symplectic leaves with hyperk\"ahler structures. In Section~\ref{subsec:leaf-stratification}, we state the result and show that the symplectic leaves form a Whitney stratification. In Section~\ref{subsec:extended-sections}, we identify $X$ with the metric completion of $\Q$, and use the completed distance to extend the action of $SU(2)$ and the real sections from $\Q_{\mathscr C}$ to $X$. Section~\ref{sec:leaf-invariance} shows that this action preserves each leaf, and Section~\ref{sec:leaf-twistors} constructs the hyperk\"ahler structures on the leaves.

	\subsection{The stratification by symplectic leaves}
	\label{subsec:leaf-stratification}
	We retain the hypotheses and notation of Theorem~\ref{thm:main-introduction}, with $X=\overline{T^*(G/U)}$. Sections~\ref{sec:completion}--\ref{sec:leaf-twistors} are devoted to proving the following result.

	\begin{theorem}\label{thm:global-implosion}
	The symplectic leaves of $X$ give it the structure of a $K\times(T_K\rtimes W)$-equivariant stratified hyperk\"ahler space in the sense of \cite[Definition~3.1.9]{MayrandThesis}. The following statements hold.
	\begin{enumerate}
	\item[\textup{(i)}] The complex-analytic Poisson space for the standard frame is the analytification of $X$ with its cotangent Poisson bracket.
	\item[\textup{(ii)}] The hyperk\"ahler structure on $X_{\mathrm{sm}}$ restricts to that of Theorem~\ref{thm:main-introduction} on $\Q$. The inclusion $\Q\hookrightarrow X$ extends to a homeomorphism from the metric completion of $(\Q,g)$ to $X$.
	\item[\textup{(iii)}] The function $\tfrac12g(E,E)$ extends to a continuous plurisubharmonic function on $X$ whose restriction to each symplectic leaf is a smooth K\"ahler potential for the distinguished complex structure.
	\item[\textup{(iv)}] The three moment maps for $K\times T_K$ extend continuously to $X$ and restrict to moment maps on every symplectic leaf. There is a continuous action of $SU(2)$ on $X$ preserving each leaf and rotating its three K\"ahler forms.
	\end{enumerate}
	\end{theorem}

	We prove \textup{(ii)} in Section~\ref{subsec:extended-sections}, and complete the proof in Section~\ref{subsec:leaf-poisson}. Stratified hyperk\"ahler spaces were described before Theorem~\ref{intro:global}, and their automorphisms are defined in \cite[Definition~3.1.11]{MayrandThesis}. The standard frame is the standard basis of $\R^3$, whose first vector corresponds to the distinguished complex structure. In our setting, $K\times T_K$ preserves each stratum, while a Gelfand--Graev transformation may permute the strata.

	We first record a criterion for the Whitney conditions, which we shall also apply to the quotients in Section~\ref{sec:product}, where the partition is only known to be countable at the outset.

	\begin{lemma}\label{lem:rank}
		Let a reduced, second countable complex-analytic Poisson space be partitioned into at most countably many connected complex submanifolds. Suppose that each submanifold carries a holomorphic symplectic form for which the inclusion is Poisson. The partition is a locally finite complex-analytic Whitney stratification, and its strata are the symplectic leaves.
	\end{lemma}

	\begin{proof}
		In a local embedding in a complex manifold, the brackets of the coordinate functions form a holomorphic matrix, whose rank at a point is the dimension of the piece containing that point. The locus of rank at most $r$ is therefore analytic. Local Hamiltonian fields lift to holomorphic fields on the ambient manifold that preserve the defining ideal. Along an integral curve, the values of a finite set of local generators of this ideal satisfy a homogeneous linear system, so the local flows preserve the analytic space. The fields are tangent to each piece by the Poisson property, and by uniqueness of integral curves, the times that a curve spends in a given piece form an open set. The flows therefore preserve each piece. As the Hamiltonian fields span the tangent spaces of the pieces, which are connected, the pieces are precisely the symplectic leaves.

		The locus of rank $r$ is analytic in the open set of rank at least $r$, and it is the union of the countably many pieces of dimension $r$. A countable union of $r$-dimensional submanifolds has measure zero in a manifold of larger dimension, so the rank-$r$ locus has dimension at most $r$ and its singular locus has dimension less than $r$. The local flows preserve the singular locus, which is thus a union of pieces of dimension $r$ and must be empty. Hence the rank-$r$ locus is smooth of dimension $r$, and its connected components are precisely the pieces in it.

		For local finiteness, note that the rank-$r$ locus is the complement of an analytic subset in the analytic set of rank at most $r$, and that it consists of smooth points of this set. The closures of its components are therefore irreducible components of this set, distinct for distinct pieces, and form a locally finite family \cite[Chapter~II, Remark~4.2, Theorem~5.3 and Corollary~5.4]{Demailly}. Only finitely many ranks occur in each ambient chart.

		The flows preserve the closure of every piece, which is therefore a union of pieces, as these are connected and their tangent spaces are spanned by Hamiltonian fields. By the description of the rank loci, a piece in the boundary of another has strictly smaller dimension. Whitney's lemma \cite[Lemma~4.8]{MayStrat} gives Whitney regularity on a dense open subset of the smaller piece, and the ambient flows transport it to every point of that piece.
	\end{proof}

	\begin{proposition}\label{prop:whitney-implosion}
	The symplectic leaves of an irreducible affine variety with symplectic singularities form a finite algebraic Whitney stratification. Its open leaf is the smooth locus.
	\end{proposition}

	\begin{proof}
	By \cite[Theorems~2.3 and~2.5]{KaledinLeaves}, there are finitely many symplectic leaves, each a smooth locally closed algebraic subvariety. Their inclusions are Poisson, so Lemma~\ref{lem:rank} gives the Whitney conditions. The smooth locus is the open leaf, as it is connected and symplectic.
	\end{proof}

	By \cite[Theorem~1.1]{Gannon}, Proposition~\ref{prop:whitney-implosion} applies to $X$. The action of $\C^\times$ by $\delta$ rescales the Poisson bracket, and $\C^\times$ and $G\times T$, being connected, preserve each of the finitely many leaves.

	\subsection{Real sections through the points of the affinization}
	\label{subsec:extended-sections}
	If the group is trivial, the affinization is a point and there is nothing to prove in Theorem~\ref{thm:global-implosion}. Suppose that $G$ has positive rank. We saw in Section~\ref{subsec:main-proof} that Proposition~\ref{prop:cone-completion} applies with $A=X$ and $D=\Q_{\reg}$, and that the resulting hyperk\"ahler metric $g_X$ on $X_{\mathrm{sm}}$ restricts to the metric $g$ of Theorem~\ref{thm:main-introduction} on $\Q$. Write $d$ for the resulting distance on $X$. Taking $D'=\Q$ in \textup{(ii)} of that proposition identifies $(X,d)$ with the metric completion of $(\Q,g)$. This proves \textup{(ii)} of Theorem~\ref{thm:global-implosion} for the metric $g_X$.

	Taking $D'=\Q_{\mathscr C}$ instead shows that $d$ restricts to the Riemannian distance of $\Q_{\mathscr C}$. The rotations $R_a$ of Section~\ref{subsec:free-rotations} are therefore isometries of the dense subset $\Q_{\mathscr C}$ of $(X,d)$.

	\begin{proposition}\label{prop:extended-sections}
	The rotations $R_a$ on $\Q_{\mathscr C}$ extend to a continuous isometric action of $SU(2)$ on $(X,d)$. For every $x\in X$, formula~\eqref{eq:rotation-evaluation} defines a real holomorphic section $s_x$ of $\Z_X$. The map $x\mapsto s_x$ is continuous for the compact-open topology and equivariant for $SU(2)$. Each orbit map $a\mapsto R_ax$ is real analytic in affine coordinates.
	\end{proposition}

	\begin{proof}
	The isometries $R_a$ of $\Q_{\mathscr C}$ extend uniquely to a continuous action of $SU(2)$ on the complete space $(X,d)$, which commutes with the compact and Weyl actions and with positive real dilations.

	Embed $X$ equivariantly in $\C^l$ by homogeneous generators $f_j$ of positive degrees $d_j$, so that $\Z_X$ embeds in $\bigoplus_j\OO(d_j)$. For $x\in \Q_{\mathscr C}$, the polynomial $f_j({\ev^{\mathrm{tw}}_\zeta}(x))$ has degree at most $d_j$, and interpolation recovers its coefficients from its values at $d_j+1$ distinct finite points. By \eqref{eq:rotation-evaluation}, these values extend continuously to $X$, and so do the coefficients. By density, the resulting polynomials define real sections of $\Z_X$ satisfying $s_{R_ax}=a\circ s_x\circ a^{-1}$. Thus $R_ax$ is the fibre coordinate at zero of $a\circ s_x\circ a^{-1}$, and the linear action on binary forms shows that its affine coordinates are real analytic functions of $a$.
	\end{proof}

	The coefficients in \eqref{eq:free-moment-section} also extend continuously to $X$, as the moment maps $\mu_G$ and $\mu_T$ are regular.

	\section{The action of \texorpdfstring{$SU(2)$}{SU(2)} on the symplectic leaves}
	\label{sec:leaf-invariance}

	We shall prove that each symplectic leaf of $\overline{T^*(G/U)}$ is preserved by the action of $SU(2)$ of Proposition~\ref{prop:extended-sections}. The two moment maps in \eqref{eq:simultaneous-moment-map} play different roles in the proof. The Cartan component controls the torus stabilizers on a leaf. For the left moment values, note that, by Jordan decomposition, the $G$-orbit of a pair $(\mu_G,\mu_T)(x)$ is determined by $z=\mu_T(x)$ and a nilpotent orbit in the centralizer of $z$. We show that this nilpotent orbit does not change under small rotations as long as the centralizer does not change, by identifying it with the residue at infinity of a limiting solution of Nahm's equations. This is the content of Lemma~\ref{lem:rotation-nilpotent-orbit}. In Section~\ref{subsec:closed-orbits}, we bound the torus stabilizers and combine the two arguments to prove Proposition~\ref{prop:rotation-leaves}. It follows that the real sections through the points of a leaf take values in the twistor space of that leaf. We use this fact in Section~\ref{sec:leaf-twistors}.

	\subsection{The nilpotent orbit of a limiting Nahm solution}

	We work in the untwisted charts of Section~\ref{subsec:twistor-gluing}. Let $(p_G,p_T)$ be a coefficientwise limit of pairs of moment polynomials
	\[
	\bigl(\mu_G\circ\sigma_{\reg}(x_j),\mu_T\circ\sigma_{\reg}(x_j)\bigr),\qquad x_j\in T^*(G/U)_{\reg},
	\]
	where $\sigma_{\reg}$ is as in Proposition~\ref{prop:canonical-regular}. The points $x_j$ need not converge. For a quadratic $p$ and $a\in SU(2)$ near the identity, denote the value at zero of the rotated quadratic by $p^a$. Explicitly,
	\[
	p^a=\bar u^2p(v/\bar u),\qquad
	a^{-1}=\begin{pmatrix}u&v\\-\bar v&\bar u\end{pmatrix}.
	\]
	By \eqref{eq:simultaneous-moment-map} and homogeneity, $\chi(p_G^a)=\chi(p_T^a)$. Conjugate the semisimple part of $p_G^a$ to $p_T^a$ and apply the same conjugation to its nilpotent part. The resulting nilpotent element is well defined up to the action of $G_{p_T^a}$. We use the notation $G_z$ and $\g_z$ of Section~\ref{subsec:regular-chart}.

	\begin{lemma}\label{lem:rotation-nilpotent-orbit}
		If $G_{p_T^a}=G_{p_T^1}$ for all $a$ in a neighbourhood of the identity, then the resulting nilpotent orbit in $\g_{p_T^1}$ is constant on that neighbourhood.
	\end{lemma}

	\begin{proof}
		Let $Y=(T_1,T_2,T_3)$ and $\tau$ be the limiting solution and the limiting triple given by Lemma~\ref{lem:limit-nahm-data} for the sections $\sigma_{\reg}(x_j)$, and let $\Sigma$ be as in Corollary~\ref{cor:limit-expansion}. Then $p_G$ is the polynomial $-B_\zeta(0)$ of $Y$, up to conjugation by a constant element of $K$, and $p_T$ is $-B_\zeta(\infty)$. We use the group $G_\tau$ and the Lie algebra $\g_\tau$ of Section~\ref{subsec:singular-coverage}.

		By \eqref{eq:global-lax-data}, the coefficients of $-B_\zeta$ with respect to $2i\zeta$, $1+\zeta^2$, and $i(1-\zeta^2)$ are $T_1$, $-T_2$, and $-T_3$. The change of coordinate at the end of Section~\ref{subsec:marked-nahm} acts on the real span of these three polynomials through $SO(3)$, as in Section~\ref{subsec:free-rotations}. The column of coefficients is $D(T_1,T_2,T_3)^{\mathsf t}$ with $D\coloneqq\operatorname{diag}(1,-1,-1)$. If it is rotated by $R\in SO(3)$, then the triple $(T_1,T_2,T_3)$, its asymptote $\tau$, and its residue $\Sigma$ are all rotated by $DRD$. As the substitution commutes with coefficientwise limits, a single limiting solution serves for all $a$.

		By hypothesis, every root vanishing on $p_T^1$ vanishes on $p_T^a$ for $a$ near the identity, and therefore on the entire polynomial $p_T$ and on all three $\tau_i$, by \eqref{eq:global-cartan-pencil}. Thus $G_{p_T^1}=G_\tau$, and the rotated Cartan triples take values in $Z(\g_\tau)$.

		Fix a rotation and use the same notation for the rotated data. Set
		\[
		b\coloneqq\tau_2+i\tau_3\quad\text{and}\quad e\coloneqq\Sigma_2+i\Sigma_3.
		\]
		Then $-b=p_T^a$, so that $Z_{\g}(b)=\g_\tau$ by the preceding paragraph. By Corollary~\ref{cor:limit-expansion} and Nahm's equations, the solution differs from its model $t\mapsto\tau_i+\Sigma_i/(t+1)$ by $O(t^{-1-\varepsilon})$ for some $\varepsilon>0$, and the derivative of the difference is $O(t^{-2-\varepsilon})$, as $\tau$ is central in $\g_\tau$ and the component orthogonal to $\g_\tau$ decays exponentially. Write $A_j(t)$ for the difference from the model. As $[\tau_i,A_j(t)]$ decays exponentially and $[\Sigma_i/(t+1),A_j(t)]=O(t^{-2-\varepsilon})$, the covariant derivative with respect to the model satisfies the same bound. After the change of variable $u=-t$, these are the asymptotic conditions of Biquard \cite[Section~3, pp.~264--265]{Biquard96}, \cite[Sections~1.2--1.4]{Biquard98}, whose residue $\sigma$ is normalized by $[\sigma_i,\sigma_j]=-2\sigma_k$. Thus $\sigma=2\Sigma$ and $\tfrac12(\sigma_2+i\sigma_3)=e$. Since $b$ and the triple $\tau$ have the same centralizer, we are in Biquard's regular case. It follows that $T_2(0)+iT_3(0)$ belongs to the adjoint orbit of $b+e$ \cite[Corollaire~4.5, p.~272]{Biquard96}, \cite[Section~3.1, pp.~91--92, Th\'eor\`eme~4\textup{(b)}]{Biquard98}. This includes the cases $\tau=0$ and $\Sigma=0$.

		It follows that $p_G^a$ is conjugate to $-b-e$, where $e$ is a nilpotent element of $\g_\tau$, and its nilpotent orbit relative to $p_T^a$ is that of $-e$. Finally, rotations of $\Sigma$ are induced by conjugation in the image of the homomorphism $SU(2)\longrightarrow K\cap G_\tau$ integrating the compact triple in \eqref{eq:limiting-residue}, so the orbit of $-e$ under $G_\tau$ does not depend on the rotation.
	\end{proof}

	\subsection{Closed torus orbits and symplectic leaves}
	\label{subsec:closed-orbits}

	To pass from Lemma~\ref{lem:rotation-nilpotent-orbit} to the symplectic leaves, we use the fact that $\mu_G$ and $\mu_T$ separate the closed $T$-orbits in $X=\overline{T^*(G/U)}$. The idea is to compare a small rotation $R_ay$ of a point $y$ with a point of the leaf of $y$ having the same moment values up to the action of $G$.

	\begin{lemma}\label{lem:cartan-stabilizer}
		For all $a\in\tfr$ and $x\in X$ with $\mu_T(x)=a$, we have
		\[
			\Stab_T(x)\subset T\cap[G_a,G_a].
		\]
	\end{lemma}

	\begin{proof}
		By \eqref{eq:weyl-torus} and \eqref{eq:weyl-moment}, we may replace $x$ by $\gamma_w(x)$ for any $w\in W$. Write $a=b+ic$ with $b,c\in\afr$ and choose $s\in\R$ such that $b+sc$ and $a$ have the same vanishing roots. Taking $b+sc$ into the closed positive Weyl chamber, we may assume that the roots vanishing on $a$ are the integral combinations in $\Phi$ of the simple roots vanishing on $a$.

		Let $\alpha_1,\ldots,\alpha_r$ be the simple roots and $\varpi_1,\ldots,\varpi_r$ the fundamental weights. For a dominant integral weight $\lambda$, let $v_\lambda\in V_\lambda$ be a highest-weight vector and $P_\lambda:X\longrightarrow V_\lambda$ the extension of the map $[g,y]\mapsto gv_\lambda$, so that $P_\lambda(x\cdot t)=\lambda(t)P_\lambda(x)$ for all $t\in T$. Put $\lambda^*\coloneqq-w_0\lambda$ and identify $V_{\lambda^*}$ with the dual of $V_\lambda$. The vector $\dot w_0^{-1}v_{\lambda^*}$ has weight $-\lambda$ and therefore pairs non-trivially with $v_\lambda$. By \eqref{eq:longest-multiplier} and \eqref{eq:longest-diagonal}, there is a non-zero constant $c_\lambda$ such that
		\[
			\bigl\langle P_\lambda(y),P_{\lambda^*}(\gamma_{w_0}(y))\bigr\rangle
			=c_\lambda\prod_{\alpha\in\Phi^+}L_\alpha(\mu_T(y))^{\lambda(\alpha^\vee)}
		\]
		for all $y\in T^*(G/U)_{\reg}$, and hence for all $y\in X$ by density.

		Take $\lambda=\varpi_j$ with $\alpha_j(a)\neq0$. If $\varpi_j(\alpha^\vee)>0$ for some $\alpha\in\Phi^+$, then $\alpha_j$ occurs in $\alpha$, so that $\alpha(a)\neq0$ by the choice of $a$. The right-hand side is therefore non-zero at $x$. Hence $P_{\varpi_j}(x)\neq0$, and $\varpi_j(t)=1$ for all $t\in\Stab_T(x)$. Since $G$ is simply connected, $T$ is the direct product of the subgroups $\alpha_i^\vee(\C^\times)$, on which $\varpi_j(\alpha_i^\vee(z))=z^{\delta_{ij}}$. Thus $\Stab_T(x)$ is contained in the product of the subgroups $\alpha_i^\vee(\C^\times)$ with $\alpha_i(a)=0$, and hence in $[G_a,G_a]$.
	\end{proof}

	\begin{proposition}\label{prop:rotation-leaves}
		The $SU(2)$-action of Proposition~\ref{prop:extended-sections} preserves each symplectic leaf of $X$.
	\end{proposition}

	\begin{proof}
		The proof has four steps. We first express the moment values of $R_ay$ in terms of a single pair of polynomials, for $a\in SU(2)$ near the identity. We then show that, for generic points $y$ of a leaf $S$, the $T$-orbit of $R_ay$ is closed and the nilpotent orbit determined by $(\mu_G,\mu_T)(R_ay)$ does not depend on $a$, for such $a$. By comparing moment values, we deduce that $R_ay\in S$. The general case follows by analyticity and density.

		For each $y\in X$, there is a single pair $(p_G,p_T)$ of limiting moment polynomials as in Lemma~\ref{lem:rotation-nilpotent-orbit} such that $\bigl(\mu_G(R_a y),\mu_T(R_a y)\bigr)=(p_G^a,p_T^a)$ for all $a$ near the identity. To obtain it, approximate $y$ by points $x_j\in T^*(G/U)_{\reg}$. By Proposition~\ref{prop:extended-sections}, the sections $\sigma_{\reg}(x_j)=s_{x_j}$ converge coefficientwise to $s_y$ in the untwisted charts, and so do their moment polynomials, as $\mu_G$ and $\mu_T$ are regular. The limit is the pair $(p_G,p_T)$, and the identity follows from the equivariance of the sections.

		By Lemma~\ref{lem:cartan-stabilizer}, the Lie algebra of the stabilizer $T_y$ of a point $y\in X$ is contained in $\tfr\cap[\g_{\mu_T(y)},\g_{\mu_T(y)}]$. It is therefore orthogonal to $\mu_T(y)$, which is central in $\g_{\mu_T(y)}$, with respect to $B_{\g}$.

		Let $S$ be a symplectic leaf. It is irreducible and preserved by $G\times T$. In an equivariant embedding of $X$ in a $T$-module, the non-zero coordinates of a point determine its stabilizer in $T$, which is thus constant on a dense open subset of $S$. Let $H$ be its identity component and put $\mathfrak h\coloneqq\Lie(H)$. Then $H$ fixes $S$ pointwise, so that $\mu_T(S)\subset\mathfrak h^\perp$, where the orthogonal complement is taken in $\tfr$. Since the symplectic form on $S$ is non-degenerate, $\mu_T|_S$ has generic rank $\dim T-\dim H$, and hence $\overline{\mu_T(S)}=\mathfrak h^\perp$.

		Let $V\subset\mathfrak h^\perp$ be the complement of the hyperplanes cut out by the roots which do not vanish identically on $\mathfrak h^\perp$. The centralizer $G_z$ is independent of $z\in V$. For $z\in V$, each coroot of $G_z$ belongs to $\mathfrak h$, as the corresponding root vanishes on $\mathfrak h^\perp$. If $y$ is fixed by $H$ and $\mu_T(y)=z$, Lemma~\ref{lem:cartan-stabilizer} gives
		\[
			\mathfrak h\subset\Lie(T_y)\subset\tfr\cap[\g_z,\g_z]\subset\mathfrak h.
		\]
		The same applies to every point of $\overline{yT}$. Hence $yT$ is closed, as an orbit in its boundary would have smaller dimension.

		Take $y\in S$ with $\mu_T(y)\in V$. The rotations commute with the action of $T_K$, so $R_a y$ is fixed by $H\cap T_K$ and hence by its Zariski closure $H$ for every $a\in SU(2)$. By the orthogonality just established, $\mu_T(R_a y)$ lies in $\mathfrak h^\perp$, and it lies in $V$ for $a$ near the identity. For all such $a$, the $T$-orbit of $R_a y$ is closed and the centralizer $G_{\mu_T(R_a y)}$ does not depend on $a$. This is the hypothesis of Lemma~\ref{lem:rotation-nilpotent-orbit} for the pair $(p_G,p_T)$ associated to $y$, so the nilpotent orbit of $\mu_G(R_a y)$ relative to $\mu_T(R_a y)$ does not depend on $a$ either.

		Since $G_z$ is a fixed connected reductive group for $z\in V$, only finitely many nilpotent orbits occur in this way \cite[Chapter~3]{CollingwoodMcGovern}. The points of $S\cap\mu_T^{-1}(V)$ giving a fixed orbit $\mathcal O$ form the inverse image under $(\mu_T,\mu_G)$ of the image of
		\[
		V\times G\times\mathcal O\longrightarrow V\times\g,\qquad
		(z,g,n)\longmapsto \bigl(z,\Ad_g(z+n)\bigr),
		\]
		and hence a constructible subset by Chevalley's theorem \cite[Tag~054K]{Stacks}. By irreducibility, one orbit occurs on a dense open subset $S^\circ$ of $S\cap\mu_T^{-1}(V)$. Since $\mu_T(S)$ is dense in $\mathfrak h^\perp$, the image $\mu_T(S^\circ)$ contains a non-empty Zariski-open subset $V^\circ$ of $V$.

		Choose $y\in S^\circ$ with $\mu_T(y)\in V^\circ$. For $a$ sufficiently close to the identity, $\mu_T(R_a y)$ belongs to $V^\circ$, and we may choose $y'\in S^\circ$ with $\mu_T(y')=\mu_T(R_a y)$. The nilpotent orbits of $y'$ and $R_ay$ coincide, so $\mu_G(g\cdot y')=\mu_G(R_a y)$ for some $g\in G$. The $T$-orbits of $g\cdot y'$ and $R_ay$ are closed and have the same moment values. By Section~\ref{subsec:affinization}, they are equal, so that $R_a y\in S$.

		For each regular function $f$ vanishing on $S$, the function $a\mapsto f(R_a y)$ is real analytic by Proposition~\ref{prop:extended-sections} and vanishes near the identity, hence on all of $SU(2)$. Such points $y$ are dense in $S$, so that $R_a\overline S\subset\overline S$, with equality on applying the inverse rotation. This holds for every leaf, and $\overline S\setminus S$ is a union of closures of leaves. We conclude that $R_a S=S$.
	\end{proof}

	The Weyl group need not preserve the leaves, as the following example shows.

	\begin{example}\label{ex:weyl-permutation}
	Let $G=SL_4$ and take $B$ and $T$ to be the upper triangular and diagonal subgroups, respectively. In this case, the Gelfand--Graev action of $W$ on $X=\overline{T^*(G/U)}$ permutes the symplectic leaves non-trivially. Let $D\cong SL_3$ be the lower right block and put $U_D\coloneqq U\cap D$. The map $gU\mapsto ge_1$ is a fibration $G/U\longrightarrow\C^4\setminus\{0\}$ with fibre $D/U_D$. Put $V\coloneqq\{v\in\C^4:v_1\neq0\}$ and write $f$ for the regular function on $X$ induced by $gU\mapsto(ge_1)_1$. The matrix with first column $v\in V$, diagonal entries $v_1,v_1^{-1},1,1$, and all other entries zero has determinant one and sends $e_1$ to $v$. These matrices trivialize the fibration over $V$ and identify the open subset $\{f\ne0\}$ of $T^*(G/U)$ with $T^*V\times T^*(D/U_D)$ as a symplectic variety. Taking regular functions, we obtain a Poisson isomorphism
	\[
	X_f\cong T^*V\times\overline{T^*(D/U_D)},
	\]
	where $X_f\subset X$ is the principal open subset defined by $f$.

	The vertex $o'$ of the second factor is singular by \cite[Proposition~6.6]{Gannon}, so $N\coloneqq T^*V\times\{o'\}$ consists of singular points of $X$. The Hamiltonian vector fields on $X_f$ of functions pulled back from $T^*V$ are tangent to $N$ and span its tangent spaces. Hence $N$ is contained in a single leaf $L$, and $L$ is contained in the singular locus.

	Choose $\xi\in\tfr$ with non-zero first diagonal entry. The vector field $\xi_X$ projects to a non-zero multiple of the Euler field of $V$ and has no zeros on $N$. Since $\Omega_L$ is non-degenerate, $\mu_T$ is not constant on $L$, and $\mu_T(L)\neq\{0\}$. On the other hand, $X$ is smooth over the regular elements of $\tfr$ by Section~\ref{subsec:regular-chart} and localization at the product of the roots, so $\mu_T(L)$ is contained in a root hyperplane $\mathcal H$. If $L$ were $W$-stable, then $\mu_T(L)$ would be contained in $\bigcap_{w\in W}w\mathcal H$ by \eqref{eq:weyl-moment}. This intersection is zero, as $\tfr$ is an irreducible representation of $W$, a contradiction.
	\end{example}

	\section{Hyperk\"ahler structures on the symplectic leaves}
	\label{sec:leaf-twistors}

	In this section, we complete the proof of Theorem~\ref{thm:global-implosion}. By Proposition~\ref{prop:rotation-leaves}, the real sections through the points of a symplectic leaf $L$ take values in the twistor space of $L$. We determine their normal bundles in Section~\ref{subsec:leaf-sections}. This allows us to construct the hyperk\"ahler structure on $L$ in Section~\ref{subsec:leaf-positivity}, where its positivity is deduced from the properties of $F$. In Section~\ref{subsec:leaf-poisson}, we assemble the structures on the leaves into a stratified hyperk\"ahler structure. Section~\ref{subsec:central-quotients} removes the assumption that $G$ is simply connected, and Section~\ref{subsec:coulomb-branches} concerns Coulomb branches.

	\subsection{Real sections and symplectic leaves}
	\label{subsec:leaf-sections}

	The real sections of Proposition~\ref{prop:extended-sections} will give the hyperk\"ahler structure on each symplectic leaf of $X$. There are two difficulties. The calculation of the normal bundle requires infinitesimal deformations of a section, although we know only that the sections depend continuously on their values at zero. Positivity on $\Q$ does not immediately imply positivity on a leaf disjoint from $\Q$. We address the first by a compactness argument for difference quotients and the second by means of the plurisubharmonic function $F$.

	Write $\Omega_L$ for the holomorphic symplectic form on a leaf $L$. The conical action preserves each leaf by Section~\ref{sec:completion}, and $\delta_\lambda^*\Omega_L=\lambda^2\Omega_L$ for all $\lambda\in\C^\times$. Recall from Section~\ref{subsec:free-rotations} the fibration $\Z_X\longrightarrow\PP^1$ with fibre $X$ and transition function $\delta_{\zeta^{-1}}$, whose real structure is given by $J_X=\gamma_{w_0}\circ\jmath$. The antiholomorphic automorphism $J_X$ carries the Poisson bracket to its complex conjugate. We shall use the following properties of the rotations $R_a$, the sections $s_x$, and the potential.
	\begin{enumerate}[label=\textup{(\roman*)}]
		\item The action $R$ of $SU(2)$ on $X$ is continuous, commutes with positive real dilations, and preserves each leaf by Proposition~\ref{prop:rotation-leaves}. The element $\operatorname{diag}(e^{it},e^{-it})$ acts by $\delta_{e^{it}}$. As the rotations are isometries of $(X,d)$, each $R_a|_L$ is locally Lipschitz in smooth coordinates by \textup{(iii)} of Proposition~\ref{prop:cone-completion}.
		\item The assignment $x\mapsto s_x$ of Proposition~\ref{prop:extended-sections} is continuous and $SU(2)$-equivariant, and $s_x(0)=x$. As before, we write $s_x(\zeta)=({\ev^{\mathrm{tw}}_\zeta}(x),\zeta)_0$ for $\zeta\in\C$, so that ${\ev^{\mathrm{tw}}_\zeta}$ is given by \eqref{eq:rotation-evaluation} on $X$. At this stage, we know that ${\ev^{\mathrm{tw}}_\zeta}$ is smooth and satisfies \eqref{eq:free-twistor-forms} only on the dense open subset $\Q_{\mathscr C}$.
		\item The continuous plurisubharmonic function $F$ on $X$ given by Proposition~\ref{prop:cone-completion} is smooth on $X_{\mathrm{sm}}$. There, it satisfies $F=\frac12g_X(E,E)$ and $dF=g_X(E,\cdot)$.
	\end{enumerate}
	The proof of the next proposition uses only these properties, the conical action, and $J_X$, and applies to any symplectic cone with such data.

	\begin{proposition}\label{prop:leaf-reconstruction}
		Each symplectic leaf $L$ of $X$ has a compatible hyperk\"ahler structure $(g_L,I_{1,L},I_{2,L},I_{3,L})$ for which
		\begin{equation}\label{eq:leaf-polynomial}
			({\ev^{\mathrm{tw}}_\zeta}|_L)^*\Omega_L=\Omega_L+2i\zeta\omega_{1,L}+\zeta^2\overline{\Omega_L}.
		\end{equation}
		The metric on the open leaf is $g_X$. The function $F|_L$ is smooth with
		\[
		d(F|_L)=g_L(E,\cdot)\qquad\text{and}\qquad i\partial\bar\partial(F|_L)=\omega_{1,L}.
		\]
		On each leaf, $SU(2)$ acts by isometries rotating the three K\"ahler forms by the same double cover $SU(2)\longrightarrow SO(3)$.
	\end{proposition}

	The proof occupies the rest of this subsection and Section~\ref{subsec:leaf-positivity}. We first show that the sections $s_x$, $x\in L$, take values in a twistor space with fibre $L$. Let $\Z_L\subset\Z_X$ be the subbundle with fibre $L$. If $x\in L$, then $s_x$ takes values in $\Z_L$ over $\C$ by \eqref{eq:rotation-evaluation} and \textup{(i)}. The same holds at infinity, as a rotation interchanging zero and infinity acts between the corresponding fibres by a dilation. The reality of the sections now gives $J_X(L)=L$ and $J_X^*\Omega_L=\overline{\Omega_L}$. As in the proof of Theorem~\ref{thm:root-twistor}, the frames \eqref{eq:twistor-O2-frames} give a relative $\OO(2)$-valued form on $\Z_L$ satisfying the reality condition of Section~\ref{subsec:twistor-conventions}.

	\begin{lemma}\label{lem:leaf-balanced}
		For all $x\in L$, the normal bundle of $s_x$ in $\Z_L$ is isomorphic to $\OO(1)^{\oplus\dim_\C L}$.
	\end{lemma}

	\begin{proof}
		Put $N_x\coloneqq s_x^*T_{\Z_L/\PP^1}$. We first show that every $v\in T_xL$ is the value at zero of a real holomorphic section of $N_x$. Homogeneous generators of $\C[X]$ of degrees $d_1,\ldots,d_m>0$ embed $\Z_X$ in $\bigoplus_{j=1}^m\OO(d_j)$. Let $x(t)$ be a smooth real curve in $L$ with $x(0)=x$ and $x'(0)=v$, and consider the sections
		\[
		\frac{s_{x(t)}-s_x}{t},\qquad t\ne0,
		\]
		of this vector bundle. By \eqref{eq:rotation-evaluation} and the local Lipschitz condition in \textup{(i)}, their values at any given finite point remain bounded as $t\longrightarrow0$. By interpolation, so do their coefficients, and we obtain a limit in $\bigoplus_{j=1}^m H^0(\PP^1,\OO(d_j))$ along a subsequence. At each point of $\PP^1$, including infinity, this limit is a limit of secants of a copy of the submanifold $L$, and is therefore tangent to it. We obtain a real holomorphic section of $N_x$ with value $v$ at zero.

		The relative symplectic form gives $N_x^\vee\cong N_x(-2)$, so the degree of $N_x$ equals its rank $\dim_\C L$, and Lemma~\ref{lem:balanced-criterion} applies.
	\end{proof}

	\subsection{Reconstruction and positivity}
	\label{subsec:leaf-positivity}

	Since $L$ is smooth, locally closed, and dilation-invariant, the proof of \textup{(i)} and \textup{(ii)} of Lemma~\ref{lem:real-section-evaluation} applies to $\Z_L$. By Lemma~\ref{lem:leaf-balanced}, evaluation at zero is thus a local diffeomorphism near $s_x$ on the space of balanced real sections with the compact-open topology, and its continuous right inverse $x\mapsto s_x$ is smooth on $L$. The twistor reconstruction theorem \cite[Section~3(F), Theorem~3.3]{HKLR}, in the form of \cite[Theorem~2.2 and Corollary~2.3]{MayrandTwistor}, gives a compatible pseudo-hyperk\"ahler structure on $L$ satisfying \eqref{eq:leaf-polynomial}. On the open leaf, the reconstructed metric agrees with $g$ on $\Q_{\mathscr C}$ by \eqref{eq:free-twistor-forms}, and with $g_X$ on $X_{\mathrm{sm}}$ by continuity.

	The restrictions of the rotations to $L$ are smooth, since $R_ax$ is the value at zero of $a\circ s_x\circ a^{-1}$. By the equivariance of the sections, they act on the polynomial \eqref{eq:leaf-polynomial} as $SU(2)$ acts on the sections of $\OO(2)$. As in Section~\ref{subsec:free-rotations}, they are isometries rotating the three K\"ahler forms by the double cover $SU(2)\longrightarrow SO(3)$, which is the same for all leaves.

	\begin{lemma}\label{lem:leaf-positivity}
		On each leaf $L$, the restriction $F|_L$ is smooth and $d(F|_L)=g_L(E,\cdot)$.
	\end{lemma}

	\begin{proof}
		Put $V(x)\coloneqq\left.\frac{d}{ds}\right|_{s=0}{\ev^{\mathrm{tw}}_s}(x)$ for $s\in\R$. This vector field is smooth on each leaf. For every $b\in\C[X]$, the function $db(V)$ is continuous on all of $X$, since it is the coefficient of $\zeta$ in $b({\ev^{\mathrm{tw}}_\zeta}(x))$.
		The proof of Lemma~\ref{lem:potential-derivative}, with \eqref{eq:leaf-polynomial} in place of \eqref{eq:free-twistor-forms}, gives
		\[
		\Omega_L(V,u)=g_L(E,u)+i\omega_{1,L}(E,u)
		\]
		for $u\in T_xL$.
		For $b\in\C[X]$, let $X_b$ be the real vector field underlying the holomorphic Hamiltonian vector field with $\iota_{X_b}\Omega_L=d(b|_L)$. Evaluating the preceding identity on this field and taking real parts gives
		\[
		g_L(E,X_b)=-\operatorname{Re}db(V).
		\]
		The right-hand side is continuous on all of $X$, and we use it to pass from the open leaf, where the lemma holds by \textup{(iii)}, to $L$. Write $\phi_t$ for the local real flow of $X_b$ on $X$, which exists and preserves the leaves by the proof of \textup{(iii)} of Proposition~\ref{prop:cone-completion}. Integrating along the flow on the open leaf and then passing to a limit of initial points gives
		\[
		F(\phi_t x)-F(x)=-\int_0^t\operatorname{Re}db_{\phi_s x}\bigl(V(\phi_s x)\bigr)\,ds
		\]
		for all $x\in X$ and sufficiently small $t$.

		Near any given point of $L$, select a real frame from the fields $X_{b_j}$ and $X_{ib_j}$, where the $b_j$ generate $\C[X]$. Successive flows of the selected fields give smooth local coordinates on $L$. As $-\operatorname{Re}db(V)=g_L(E,X_b)$ is smooth on $L$, the integral identity shows that $F|_L$ is a smooth function of the flow times, with derivative $g_L(E,X_b)$ along each field of the frame. This is the asserted identity.
	\end{proof}

	\begin{proof}[Proof of Proposition~\ref{prop:leaf-reconstruction}]
		The structure on $L$, its rotations, and the identity for $d(F|_L)$ were obtained above. The linear term in \eqref{eq:leaf-polynomial} gives $\mathcal L_E\omega_{1,L}=2\omega_{1,L}$. With $d^cf=-df\circ I_{1,L}$, we obtain from Lemma~\ref{lem:leaf-positivity} that
		\[
		2i\partial\bar\partial(F|_L)=dd^c(F|_L)=d\iota_E\omega_{1,L}=2\omega_{1,L}.
		\]
		The function $F|_L$ is plurisubharmonic, so $g_L$ is positive semidefinite and, being non-degenerate, positive definite.
	\end{proof}

	\subsection{The complex-analytic Poisson structures}
	\label{subsec:leaf-poisson}

	For $u=(u_1,u_2,u_3)\in S^2$, put $I_{u,L}\coloneqq\sum_{j=1}^3 u_jI_{j,L}$ and use the analogous convention for $\omega_{u,L}$. The following proposition assembles the hyperk\"ahler structures on the leaves into a stratified hyperk\"ahler structure in the sense of \cite[Definition~3.1.9]{MayrandThesis}.

	\begin{proposition}\label{prop:rotation-sheaves}
		Let $A$ be a finite-dimensional, Hausdorff, second countable, reduced complex-analytic Poisson space whose symplectic leaves form a Whitney stratification and carry compatible hyperk\"ahler structures. Suppose that a continuous $SU(2)$-action on $A$ preserves each leaf and acts there by hyperk\"ahler rotations for a fixed double cover $SU(2)\longrightarrow SO(3)$. Assume also that the inverse image of the stabilizer of $(1,0,0)$ acts holomorphically and that $-1$ acts by a Poisson automorphism. Then the hyperk\"ahler structures on the leaves give $A$ the structure of a stratified hyperk\"ahler space with the given complex-analytic Poisson structure for the standard frame. Holomorphic Poisson automorphisms commuting with the $SU(2)$-action are automorphisms of this stratified hyperk\"ahler space.
	\end{proposition}

	\begin{proof}
		The Whitney stratification gives $A$ the structure of a stratified space by \cite[Proposition~2.1.7]{MayrandThesis}. Given a positively oriented orthonormal frame $(u,v,w)$ of $\R^3$, choose a lift $a\in SU(2)$ of the matrix with columns $u,v,w$. Then $R_a$ carries $(I_{1,L},I_{2,L},I_{3,L})$ to $(I_{u,L},I_{v,L},I_{w,L})$ on each leaf. For an open subset $O\subset A$, put
		\[
		\OO^u(O)\coloneqq\{b:O\longrightarrow\C:b\circ R_a\in\OO_A(R_a^{-1}O)\},
		\]
		and define the bracket of $b,c\in\OO^u(O)$ by $\{b,c\}^{(u,v,w)}\circ R_a\coloneqq\{b\circ R_a,c\circ R_a\}_A$.
		By the assumptions on the stabilizer of $(1,0,0)$ and on $-1$, the sheaf depends only on $u$ and the bracket only on the frame.

		By construction, $R_a$ is a biholomorphism from $A$ to $(A,\OO^u)$ preserving each leaf, so the stratification is complex-analytic and Whitney for $\OO^u$. The inclusion of $L$ in $A$ is holomorphic Poisson for $(I_{1,L},\Omega_L)$, and transport by $R_a$ gives the same conclusion for $(I_{u,L},\omega_{v,L}+i\omega_{w,L})$ and the bracket just defined. These are the two conditions of \cite[Definition~3.1.9]{MayrandThesis}. A holomorphic Poisson automorphism commuting with the rotations preserves the transported sheaves and brackets, as required by \cite[Definition~3.1.11]{MayrandThesis}, and maps each leaf onto a leaf by a hyperk\"ahler isometry.
	\end{proof}

	\begin{proof}[Proof of Theorem~\ref{thm:global-implosion}]
		The stratification is given by Proposition~\ref{prop:whitney-implosion}, and the metrics and potentials on the leaves by Proposition~\ref{prop:leaf-reconstruction}. The metric on the open leaf is $g_X$, for which \textup{(ii)} was proved in Section~\ref{subsec:extended-sections}. The inverse image of the stabilizer of $(1,0,0)$ is the diagonal circle, which acts by holomorphic dilations, and $\delta_{-1}$ is Poisson, so Proposition~\ref{prop:rotation-sheaves} applies. As the action of $K\times(T_K\rtimes W)$ is holomorphic Poisson and commutes with the rotations, it is an action by automorphisms of the stratified hyperk\"ahler space.

		As noted after Proposition~\ref{prop:extended-sections}, the coefficients of the polynomial \eqref{eq:free-moment-section} extend continuously to $X$. Write $\mu_1$, $\mu_2$, and $\mu_3$ for the extensions of $\mu_I$, $\mu_J$, and $\mu_K$, respectively. They are $K\times T_K$-equivariant and satisfy
		\begin{equation}\label{eq:leaf-moment-section}
			(\mu_G,\mu_T)({\ev^{\mathrm{tw}}_\zeta}(x))=(\mu_2+i\mu_3)(x)+2i\zeta\mu_1(x)+\zeta^2(\mu_2-i\mu_3)(x)
		\end{equation}
		for all $x\in X$ and $\zeta\in\C$. In particular, $\mu_2+i\mu_3=(\mu_G,\mu_T)$. The restriction of $(\mu_G,\mu_T)$ to each leaf $L$ is a moment map with respect to $\Omega_L$, as the Hamiltonian identities hold for derivations of $\C[X]$. Let $\xi\in\kk\oplus\Lie(T_K)$. Since ${\ev^{\mathrm{tw}}_\zeta}:L\longrightarrow L$ is smooth and commutes with the action of $K\times T_K$, we have
		\[
		d\bigl\langle(\mu_G,\mu_T)\circ{\ev^{\mathrm{tw}}_\zeta},\xi\bigr\rangle\big|_L
		=\iota_{\xi_L}\bigl({\ev^{\mathrm{tw}}_\zeta}^*\Omega_L\bigr).
		\]
		Comparing coefficients by means of \eqref{eq:leaf-moment-section} and \eqref{eq:leaf-polynomial} gives $d\langle\mu_j,\xi\rangle|_L=\iota_{\xi_L}\omega_{j,L}$ for $j=1,2,3$.

		Finally, put $\mu_u\coloneqq\sum_{j=1}^3u_j\mu_j$ for $u\in S^2$. For the lift $a$ of a frame $(u,v,w)$ in the proof of Proposition~\ref{prop:rotation-sheaves}, the transformation law of the moment maps in Section~\ref{subsec:free-rotations} gives
		\[
		(\mu_v+i\mu_w)\circ R_a=\mu_2+i\mu_3
		\]
		on $\Q_{\mathscr C}$ and hence on $X$ by continuity. This identifies the complex moment map for each frame with the transport of $(\mu_G,\mu_T)$.
	\end{proof}

	The hyperk\"ahler structure on the open leaf was obtained from real sections through all of its points, and these include the points of $\Q$ over the root hyperplanes.

	\begin{corollary}\label{thm:canonical-evaluation}
		The open subset $\Q_{\mathscr C}$ of Proposition~\ref{prop:canonical-component} is all of $\Q$. Consequently, evaluation at zero restricts to a diffeomorphism
		\[
			\ev_0:\mathscr C_{\Q}\xrightarrow{\ \sim\ }\Q,
		\]
		whose inverse $x\mapsto s_x$ satisfies $s_{\gamma_wx}=\widetilde\gamma_ws_x$ for all $w\in W$. In particular, every point of $\Q$ lies on a unique section in $\mathscr C_\Q$, and the metric of Theorem~\ref{thm:main-introduction} is the one obtained from $\mathscr C_\Q$ by twistor reconstruction.
	\end{corollary}

	\begin{proof}
		Let $x\in\Q$ and let $s_x$ be the section of $\Z_X$ given by Proposition~\ref{prop:extended-sections}. We first show that $s_x$ takes values in $\Q$. Let $a\in SU(2)$. As $R_a$ commutes with the action of $T_K$, the stabilizer of $R_ax$ in $T_K$ is trivial, and so is its stabilizer in $T$, which is algebraic. Hence $R_ax\in\Q$. Since $\delta$ and $\gamma_{w_0}$ preserve $\Q$, formula~\eqref{eq:rotation-evaluation} and the argument following Proposition~\ref{prop:leaf-reconstruction} for the value at infinity show that $s_x$ is a real holomorphic section of $\Z$.

		By Lemma~\ref{lem:leaf-balanced} for the open leaf $L=X_{\mathrm{sm}}$, and since $\Z$ is open in $\Z_L$, the section $s_x$ is balanced, that is, $s_x\in\mathscr S_\Q$. For $x_j\in T^*(G/U)_{\reg}$ with $x_j\longrightarrow x$, the sections $s_{x_j}=\sigma_{\reg}(x_j)\in\mathscr C_\Q$ converge to $s_x$ in the compact-open topology by Proposition~\ref{prop:extended-sections}. Since $\mathscr C_\Q$ is closed in $\mathscr S_\Q$, it contains $s_x$, and $x=\ev_0(s_x)\in\Q_{\mathscr C}$. The remaining assertions follow from Proposition~\ref{prop:canonical-component} and the construction of the metric in Section~\ref{subsec:main-proof}.
	\end{proof}

	Corollary~\ref{thm:canonical-evaluation} depends on Proposition~\ref{prop:cone-completion} and therefore on the results of \cite{BBEGZ,GSS,CCHSTT} used in its proof. It is not used elsewhere in this paper.

	\subsection{Central quotients}\label{subsec:central-quotients}

	We now remove the simple connectivity hypothesis from Theorem~\ref{thm:global-implosion}. A finite quotient may have additional symplectic leaves, which we determine explicitly.

	\begin{corollary}\label{cor:central-implosion}
		Let $G$ be a connected complex semisimple group. The conclusions of Theorem~\ref{thm:global-implosion} hold for $X=\overline{T^*(G/U)}$, with the metric on $\Q$ obtained by descent from the simply connected cover.
	\end{corollary}

	\begin{proof}
		We may suppose that $G$ is non-trivial. Let $\widetilde G\longrightarrow G$ be the simply connected cover with kernel $C$, and use tildes for the corresponding objects associated to $\widetilde G$. The induced finite \'etale covering of the cotangent bundles gives
		\[
		X=\widetilde X/C,\qquad \Q=\widetilde{\Q}/C,
		\]
		where the second identity follows from \cite[Proposition~5.19 and proof of Theorem~6.2]{Gannon} and a comparison of stabilizers. The stabilizer of the image of a point is the image of its stabilizer, as $C\subset\widetilde T$ acts by right translation. It is therefore finite exactly when the stabilizer in $\widetilde T$ is, and every finite stabilizer in $\widetilde T$ is trivial. The group $C$ acts by hyperk\"ahler isometries commuting with the rotations, so the metric, the function $\widetilde F$, and the rotations descend to $\Q$. The function $R_{\widetilde X}$ descends to $X$ if it is defined by generators that are weight vectors for $\widetilde T$. The variety $X$ is an affine symplectic variety by \cite[Theorem~6.3]{Gannon}. Proposition~\ref{prop:cone-completion}, applied to $A=X$, the image $D$ of $\widetilde{\Q}_{\reg}$ in $X$, and $D'=\Q$, identifies the completion of $\Q$ with $X$ and shows that $\widetilde F$ descends to a continuous plurisubharmonic function on $X$.

		Fix a symplectic leaf $\widetilde L$ of $\widetilde X$ and a subgroup $H\subset C$. Since $C\subset T_{\widetilde K}$, it preserves $\widetilde L$ and acts on it by hyperk\"ahler isometries. The subset
		\[
		\widetilde L_H\coloneqq\{x\in\widetilde L:\Stab_C(x)=H\}
		\]
		is open in the fixed locus $\widetilde L^H$, and is thus a hyperk\"ahler submanifold of $\widetilde L$. The group $C/H$ acts freely on it, and the quotient $\widetilde L_H/(C/H)$ inherits a hyperk\"ahler structure.

		We claim that the connected components of these quotients are precisely the symplectic leaves of $X$. The Hamiltonian vector field of a regular function on $X$ is the projection of that of its pullback, whose local flow preserves $\widetilde L$ and the stabilizers in $C$. Conversely, every cotangent vector to $\widetilde L_H$ at $x$ is the restriction of the differential of an invariant regular function on $\widetilde X$. To obtain such a function, lift the covector to $\mathfrak m_x/\mathfrak m_x^2$, average over $H$, choose a regular function whose first jets along $Cx$ are the translates of this one, and average it over $C$. Hence the Hamiltonian fields span the tangent spaces of the quotients and induce the descended symplectic forms, which proves the claim.

		The leaf stratification is Whitney by Proposition~\ref{prop:whitney-implosion} and \cite[Theorem~6.3]{Gannon}. The descended rotations preserve the connected components just described, since $SU(2)$ is connected, and Proposition~\ref{prop:rotation-sheaves} applies to them. The function induced by $\widetilde F$ restricts to a smooth K\"ahler potential on each leaf, and the moment maps descend under the identifications of Lie algebras given by the covering maps. Finally, the left and right actions of $C$ coincide and $W$ fixes $C$ pointwise, so the action of $\widetilde K\times(T_{\widetilde K}\rtimes W)$ induces the required action of $K\times(T_K\rtimes W)$.
	\end{proof}

	\subsection{Coulomb branches in type \texorpdfstring{$A$}{A}}\label{subsec:coulomb-branches}

	We now explain what Theorem~\ref{thm:global-implosion} implies for the Coulomb branches mentioned in Section~\ref{subsec:intro-related}. Let $G=SL_n$, where $n\geq 2$. The quiver $Q_n$ of Dancer--Hanany--Kirwan \cite{DHK} has a chain of vertices of dimensions $1,2,\ldots,n-1$ and $n$ additional one-dimensional vertices, each joined to the last vertex of the chain. We orient the arrows along the chain in order of increasing dimension and the remaining arrows from the last vertex of the chain to the additional vertices. The associated complex gauge group is
	\[
	\left(\prod_{i=1}^{n-1}GL_i\times(\C^\times)^n\right)\big/\C^\times_{\mathrm{diag}},
	\]
	where the diagonal scalar subgroup acts trivially on the arrow maps. Let $\mathcal M_C(Q_n)$ denote the Coulomb branch of Braverman--Finkelberg--Nakajima \cite{BFN} for this gauge group and its arrow representation. Gannon--Williams \cite{GW} establish the Coulomb-branch interpretation in a quantized form. They construct an isomorphism of $\C[\hbar]$-algebras
	\[
	D_\hbar(SL_n/U)\cong\C_\hbar[\mathcal M_C(Q_n)],
	\]
	where the left-hand side is the Rees algebra of global differential operators for the order filtration and the right-hand side is the quantized Coulomb-branch algebra. The symbol isomorphism of Ginzburg--Riche \cite{GinzburgRiche} identifies the specialization of the left-hand side at $\hbar=0$ with $\C[T^*(SL_n/U)]$. We use the Poisson bracket obtained by specializing $\hbar^{-1}[\widetilde f,\widetilde g]$ at $\hbar=0$, where $\widetilde f$ and $\widetilde g$ lift $f$ and $g$, respectively. In cotangent coordinates $(q_i,p_i)$, this gives $\{p_i,q_j\}=\delta_{ij}$. We thus obtain a Poisson isomorphism
	\[
	\overline{T^*(SL_n/U)}\cong\mathcal M_C(Q_n).
	\]
	Gannon--Williams \cite{GW} also identify the Gelfand--Graev action of $S_n$ with permutations of the $n$ additional one-dimensional vertices. More generally, for each Lie algebra character of $\Lie(U)$, they identify the affine Hamiltonian reduction of $T^*SL_n$ by $U$ at this character with the Coulomb branch of a quiver determined by the character. This last identification is an isomorphism of affine varieties.

	By this isomorphism and Theorem~\ref{thm:global-implosion}, the symplectic leaves of $\mathcal M_C(Q_n)$ give it the structure of a stratified hyperk\"ahler space. The permutations of the $n$ additional one-dimensional vertices of $Q_n$ act by automorphisms of this structure.

	\section{Hyperk\"ahler reduction of a product with the universal implosion}
	\label{sec:product}

	Let $X=\overline{T^*(G/U)}$ be the universal hyperk\"ahler implosion for $K$. The hyperk\"ahler implosion of a tri-Hamiltonian $K$-manifold $M$ is the quotient of $M\times X$ by the diagonal action of $K$ at zero. The product of $M$ and a symplectic leaf of $X$ is a hyperk\"ahler manifold, so the orbit-type pieces of its quotient carry hyperk\"ahler structures. To obtain a stratified hyperk\"ahler structure on the implosion of $M$, it remains to relate the complex structures and holomorphic Poisson brackets on these pieces as the leaf varies.

	The same issue arises in reducing $X$ by $T_K$. We treat both reductions at once by letting a compact, connected Lie group $C$ act on the product of a hyperk\"ahler manifold $N$ and $X$. In Section~\ref{subsec:pieces}, we define the pieces of the quotient and state the main result, Theorem~\ref{thm:product}. Section~\ref{subsec:slice} gives a local model for $N\times X$ near a compact orbit. This allows us to identify the quotient locally with an analytic Hilbert quotient in Section~\ref{subsec:comparison}. We obtain the holomorphic functions and Poisson brackets in Section~\ref{subsec:sheaf}, and complete the proof in Section~\ref{subsec:rank}.

	\subsection{The moment maps and the orbit-type pieces}
	\label{subsec:pieces}

	In Sections~\ref{sec:product}--\ref{sec:implosion}, $G$ is an arbitrary connected complex semisimple group. We use the notation of Section~\ref{subsec:cotangent-basic} and put $\tfr_K\coloneqq\Lie(T_K)$. Equip $X$ with the stratified hyperk\"ahler structure of Theorem~\ref{intro:global}. Write $\boldsymbol\mu_K$ and $\boldsymbol\mu_{T_K}$ for the two triples of moment maps, with complex components $\mu_G$ and $\mu_T$, respectively. We regard the right action of $T$ as a left action by setting $t\cdot x\coloneqq x\cdot t$ for all $t\in T$ and $x\in X$, as $T$ is abelian.

	If $G$ is trivial, then $X$ is a point and $F=0$. The hyperk\"ahler implosion of $M$ is then $M$ itself, and Theorem~\ref{thm:product} specializes to the hyperk\"ahler reduction of a manifold.

	Let $E_X$ generate the positive real dilations on $X$. Write $\mu_{K\times T_K,j}\coloneqq(\mu_{K,j},\mu_{T_K,j})$ for the $j$-th component of $\boldsymbol\mu_{K\times T_K}\coloneqq(\boldsymbol\mu_K,\boldsymbol\mu_{T_K})$. The three components have weight two under these dilations by \eqref{eq:twistor-conical-moments}, \eqref{eq:leaf-moment-section} and the commutation of the rotations with the dilations. On each symplectic leaf $L$, differentiation in the direction of $E_X$ gives
	\begin{equation}\label{eq:moment-euler}
		2\langle\mu_{K\times T_K,j},\xi\rangle|_L
		=\omega_{j,L}(\xi_L,E_X)
	\end{equation}
	for all $\xi\in\kk\oplus\tfr_K$ and $j\in\{1,2,3\}$. For a finite central quotient, these identities follow by descent as in Corollary~\ref{cor:central-implosion}.

	Let $C$ be a compact, connected Lie group with Lie algebra $\cc$ and let $N$ be a hyperk\"ahler manifold equipped with a tri-Hamiltonian $C$-action and equivariant moment map $\boldsymbol\mu_N:N\longrightarrow(\cc^*)^3$. A homomorphism $\rho:C\longrightarrow K\times T_K$ induces an action of $C$ on $X$. Write $\boldsymbol\mu_X$ for the composite of $\boldsymbol\mu_{K\times T_K}$ with the transpose of $d\rho$ in each component. Fix $\boldsymbol\lambda\in((\cc^*)^C)^3$ and set
	\begin{equation}\label{eq:shifted}
		Y\coloneqq N\times X,\qquad
		\boldsymbol\mu(n,x)\coloneqq\boldsymbol\mu_N(n)+\boldsymbol\mu_X(x)-\boldsymbol\lambda
	\end{equation}
	for all $(n,x)\in Y$. The action of $C$ on $Y$ is diagonal. By a \emph{piece} of $Y\slll{\boldsymbol\lambda}C\coloneqq\boldsymbol\mu^{-1}(0)/C$, we mean a connected component of
	\begin{equation}\label{eq:piece}
		\{(n,x)\in N\times L:\boldsymbol\mu(n,x)=0,\ C_{(n,x)}\text{ is conjugate to }H\}/C,
	\end{equation}
	where $L$ is a symplectic leaf of $X$ and $H\subset C$ is a closed subgroup. These are precisely the orbit-type pieces obtained by reducing the individual manifolds $N\times L$. If $S$ is such a piece, denote the quotient map on its inverse image by $\pi_S$ and the inclusion of that inverse image in $N\times L$ by $\iota_S$. The result of Dancer--Swann \cite{DS}, in the formulation of \cite[Theorem~1.1]{MayStrat}, gives $S$ a unique hyperk\"ahler structure satisfying
	\begin{equation}\label{eq:piece-forms}
		\pi_S^*\omega_{j,S}=\iota_S^*\omega_{j,N\times L},\qquad j\in\{1,2,3\}.
	\end{equation}

	\begin{theorem}\label{thm:product}
		The pieces in \eqref{eq:piece} give $Y\slll{\boldsymbol\lambda}C$ the structure of a stratified hyperk\"ahler space in the sense of \cite[Definition~3.1.9]{MayrandThesis}. In every hyperk\"ahler frame, the symplectic leaves of the holomorphic Poisson structure are precisely these pieces. For each induced complex structure, a function on an open subset of the quotient is holomorphic if and only if its pullback is locally the restriction of a $C$-invariant holomorphic function on $Y$ near each compact orbit above that subset.
	\end{theorem}

	We prove Theorem~\ref{thm:product} in Section~\ref{subsec:rank}. If $N$ is a point and $C=T_K$, then it gives the torus reductions of Section~\ref{sec:torus}. If $N=M$ and $C=K$, then it gives the hyperk\"ahler implosion of $M$ in Section~\ref{sec:implosion}. Theorem~1.4 of \cite{MayStrat} treats a smooth source with a holomorphic action of $C_{\C}$. In our setting, the source can be singular and the action on $N$ need only admit a local holomorphic complexification. For K\"ahler manifolds, the description of the reduction as a complex space is due to Heinzner--Loose \cite{HL}, Heinzner--Huckleberry--Loose \cite{HHL}, and Sjamaar \cite{SjamaarSlices}. Heinzner--Stratmann \cite[Theorems~1 and~2]{HStrat} obtain it without assuming that the action extends to the complexified group. We adapt these ideas to the product $Y$, which can be singular.

	Choose a positively oriented orthonormal frame $(u,v,w)$ of $\R^3$. Use $I,J,K'$ for the complex structures associated to $u,v,w$ on each $N\times L$. Put $\mu_{\R}\coloneqq\mu_u$ and $\mu_{\C}\coloneqq\mu_v+i\mu_w$, where $\boldsymbol\mu=(\mu_1,\mu_2,\mu_3)$, $\mu_u\coloneqq\sum_{j=1}^3u_j\mu_j$ and likewise for $v$ and $w$. The complex structure associated to $u$ gives $Y$ the structure of a complex-analytic space, and $\mu_{\C}$ is holomorphic by the proof of Theorem~\ref{thm:global-implosion} and the corresponding fact for $N$. Write
	\[
		Z\coloneqq\mu_{\C}^{-1}(0)_{\mathrm{red}}\subset Y.
	\]
	All analytic subsets considered below have their reduced structures. On each $N\times L$ we use the conventions $\omega_I=g(I\cdot,\cdot)$ and $d\langle\mu_{\R},\xi\rangle=\iota_{\xi_Y}\omega_I$ for all $\xi\in\cc$.

	\subsection{A neighbourhood of a compact orbit}
	\label{subsec:slice}

	By Proposition~\ref{prop:rotation-sheaves} and Corollary~\ref{cor:central-implosion}, rotation identifies $X$ in the chosen complex structure with the analytification of the original affine variety, equivariantly for $K\times T_K$. We may thus embed $X$ as a closed analytic subset of a complex $C$-module $V$, and $N\times V$ is a smooth ambient complex manifold for $Y$. The infinitesimal $C$-action extends complex linearly to an action of $\cc_{\C}$ by holomorphic vector fields. On $X$, their flows are given by the algebraic action in the rotated affine realization and preserve every leaf by the observation following Proposition~\ref{prop:whitney-implosion} and the description of the leaves in Corollary~\ref{cor:central-implosion}. On $N$, only local flows are available.

	\begin{lemma}\label{lem:local-model}
		Fix $p\in\boldsymbol\mu^{-1}(0)$, write $H\coloneqq C_p$, and put $A\coloneqq N\times V$. There is a complex $H$-module $E$ and a $C$-equivariant biholomorphism from a neighbourhood of $Cp$ in $A$ to a neighbourhood of $C[1,0]$ in
		\[
			P\coloneqq C_{\C}\times_{H_{\C}}E
		\]
		taking $p$ to $[1,0]$. After shrinking this neighbourhood, $\langle\mu_{\R}(y),\xi\rangle=0$ for all $y\in Y$ in the neighbourhood and $\xi\in\Lie(C_y)$.
	\end{lemma}

	\begin{proof}
		Write $p=(n_0,x_0)$, and let $L$ be the leaf containing $x_0$. Since $\mu_{\R}(p)=0$, equivariance implies that $T_p(Cp)$ is isotropic in $T_p(N\times L)$ for $\omega_I$. By positivity of the metric, $T_p(Cp)\cap IT_p(Cp)=0$, so $Cp$ is a totally real submanifold of $A$. Choose an $H$-invariant complex complement $E$ to $T_p(Cp)\oplus IT_p(Cp)$ in $T_p A$.

		The squared distance to $Cp$ for a $C$-invariant Hermitian metric on $A$ is strictly plurisubharmonic near $Cp$, since $Cp$ is totally real. Its small sublevel sets are therefore $C$-invariant Stein neighbourhoods of $Cp$. The local slice theorem of Heinzner--Stratmann \cite[Theorem~34]{HStrat} identifies a neighbourhood of a totally real orbit of $C$ in a Stein manifold with a model that depends, up to shrinking, only on $C$, the stabilizer $H$ and the $H$-module $E$, as the complexification of $C$ is unique near $C$. It applies to $Cp$ and also to the orbit $C[1,0]$ in $P$, which is a smooth affine variety, as we recall below. The latter orbit is also totally real with stabilizer $H$ and $H$-module $E$, so the two orbits have equivariantly biholomorphic neighbourhoods.

		For the last assertion, the smooth slice theorem in $A$ allows us to take $y=(n,x)$ close to $p$ with $C_y\subset H$, after translation by an element of $C$. Equation~\eqref{eq:moment-euler} gives
		\[
			\langle\mu_{X,u}(x),\xi\rangle
			=\tfrac12\omega_{u,L_x}(\xi_{L_x},E_X)(x)=0
		\]
		for all $\xi\in\Lie(C_y)$, where $L_x$ is the leaf through $x$. The same identity holds at $x_0$, since $C_y\subset H$. An $H$-equivariant exponential chart at $n_0$ joins $n_0$ to $n$ by a path fixed by $C_y$, along which $\langle\mu_{N,u},\xi\rangle$ is constant. The assertion now follows from \eqref{eq:shifted}, as $\boldsymbol\mu(p)=0$.
	\end{proof}

	The variety $P$ is smooth and affine, as it is the quotient of $C_{\C}\times E$ by the free action $h\cdot(g,e)=(gh^{-1},he)$ of $H_{\C}$ with closed orbits \cite[Section~5.1]{BKS}. Identify $p$ with $[1,0]$. Denote the affine quotient by $q:P\longrightarrow P//C_{\C}$. We use the following observation both at $p$ and at other points where the real moment map vanishes.

	\begin{lemma}\label{lem:germs}
		Let $P$ be an affine $C_{\C}$-variety with quotient map $q:P\longrightarrow P//C_{\C}$ and $y\in P$ a point with closed orbit and $(C_{\C})_y=(C_y)_{\C}$. There is a closed equivariant embedding of $P$ in a Hermitian $C$-module for which $y$ minimizes the norm on $C_{\C}y$. In this embedding, sets of the form
		\begin{equation}\label{eq:tube}
			D\coloneqq q^{-1}(U_0)\cap\{z:\|z\|<R\},\qquad R>\|y\|,
		\end{equation}
		where $U_0$ is an open neighbourhood of $q(y)$, form a neighbourhood basis of $Cy$. They may be chosen so that $C_{\C}D=q^{-1}(U_0)$. For a $C_{\C}$-invariant closed analytic subset of $q^{-1}(U_0)$ containing $y$, the germs on its analytic Hilbert quotient at $q(y)$ are the $C$-invariant holomorphic germs on the subset along $Cy$.
	\end{lemma}

	\begin{proof}
		Begin with a closed equivariant embedding in a module $V_0$ and choose a $C$-invariant Hermitian form on $V_0$. Give the conjugate vector space $\overline V_0$ the complexification of the conjugate $C$-representation. Since $C_y$ fixes $\bar y$, so does its complexification, and $gy\mapsto g\bar y$ is a well-defined regular equivariant map from the closed orbit to $\overline V_0$. Extend its coordinates to regular functions on $P$ and average over $C$ to obtain an equivariant extension to $P$. In the embedding of $P$ by its graph, the two contributions to the linear moment map at $(y,\bar y)$ cancel, and convexity of the squared norm along $\exp(it\xi)$, $\xi\in\cc$, gives the asserted minimum.

		By the linear Kempf--Ness theorem, the points of minimum norm in the fibre of $q(y)$ form the orbit $Cy$, and the minimum norm is a continuous function on the quotient. For fixed $R>\|y\|$, every sufficiently close fibre therefore has minimum norm less than $R$. Every orbit in such a fibre has the closed orbit in its closure and hence meets $D$, so $C_{\C}D=q^{-1}(U_0)$ for $U_0$ small. As $R$ decreases to $\|y\|$ and $U_0$ shrinks to $q(y)$, the closures of the tubes lie in any prescribed neighbourhood of $Cy$ by compactness. If $z,\exp(i\xi)z\in D$, convexity gives $\exp(it\xi)z\in D$ for all $t\in[0,1]$, so the sets $D$ are orbit-convex neighbourhoods as in \cite[Proposition~3.1.6]{HHquot}.

		On a smaller such neighbourhood, a $C$-invariant holomorphic germ on the subset extends by translation to its complex saturation. The extension is well defined by polar decomposition and analytic continuation along the preceding segments \cite[Lemmas~3.2.2--3.2.3]{HHquot}, and it descends by the definition of the analytic Hilbert quotient. Conversely, a germ on the quotient pulls back to an invariant germ along $Cy$. The two operations are inverse, since the smaller neighbourhood meets every orbit over a neighbourhood of $q(y)$. The analytification of $q$ is an analytic Hilbert quotient \cite[Example~2.11]{MayStrat}. Its restriction to a saturated open set or a closed invariant analytic subset is an analytic Hilbert quotient onto its image \cite[Proposition~2.12]{MayStrat}.
	\end{proof}

	\subsection{Comparison of the two real moment maps}
	\label{subsec:comparison}

	Apply Lemma~\ref{lem:germs} to $p=[1,0]$ in Lemma~\ref{lem:local-model}, whose orbit is the zero section with stabilizer $H_{\C}$. Choose $D$ as in \eqref{eq:tube} with $U_0$ relatively compact, so that the closed tube $\{b\in P:q(b)\in\overline{U_0},\ \|b\|\leq R\}$ lies in the neighbourhood of Lemma~\ref{lem:local-model}. The sets $Y\cap D$ and $Z\cap D$ are closed analytic subsets of $D$. By \cite[Lemma~3.2.3]{HHquot}, their translates under $C_{\C}$ form closed analytic subsets of $q^{-1}(U_0)$, whose intersections with $D$ are the original sets. Write
	\[
		Z^{\C}\coloneqq C_{\C}(Z\cap D).
	\]
	Thus $q(Z^{\C})$ is a closed analytic subspace of $U_0$ with quotient map $q|_{Z^{\C}}$ by \cite[Proposition~2.12]{MayStrat}. This construction takes place in $P$ and requires no global action of $C_{\C}$ on $N$.

	The zeros of the moment map for a linear action are described by the Kempf--Ness theorem, while those of $\mu_{\R}$ define the hyperk\"ahler quotient. To compare them, we join the two moment maps by a path $\nu_s$, $0\le s\le1$. We shall show that a closed $C_{\C}$-orbit in $Z^{\C}$ containing a zero of $\nu_0$ near $p$ also contains a zero of $\nu_1$ near $p$.

	Denote the K\"ahler form of the ambient Hermitian module by $\omega_{\mathrm{lin}}$ and take $\langle\mu_{\mathrm{lin}}(y),\xi\rangle\coloneqq\tfrac12\omega_{\mathrm{lin}}(\xi_P(y),y)$. Then $\mu_{\mathrm{lin}}(p)=0$, as $p$ minimizes the norm on its complex orbit. On $Y$ in the coordinate neighbourhood, set
	\[
		\nu_s\coloneqq(1-s)\mu_{\mathrm{lin}}+s\mu_{\R},\qquad 0\leq s\leq1.
	\]
	For $y$ in this neighbourhood, both summands annihilate $\Lie(C_y)$ by Lemma~\ref{lem:local-model} and the formula for $\mu_{\mathrm{lin}}$. Along a segment $y_t\coloneqq\exp(it\xi)y$ in the neighbourhood starting on $Y$, the two Hamiltonian identities give
	\begin{equation}\label{eq:monotone}
		\frac{d}{dt}\langle\nu_s(y_t),\xi\rangle
		=(1-s)\|\xi_P(y_t)\|_{\mathrm{lin}}^2+s\|\xi_Y(y_t)\|^2_{N\times L}.
	\end{equation}
	Here $N\times L$ is the smooth product containing the segment, and the right-hand side is positive unless $\xi$ fixes $y$ infinitesimally.

	Suppose that $y\in P$ has a non-closed $C_{\C}$-orbit. By the Hilbert--Mumford criterion in the form of \cite[Corollary~15.7]{HSchwarz}, there is $\xi\in\cc$ such that $y_t\coloneqq\exp(it\xi)y$ converges as $t\to\infty$ to a point $y_\infty$ of the closed orbit in $\overline{C_{\C}y}$ and $\xi\in\Lie(C_{y_\infty})$. The function $\|y_t\|^2$ is convex with a finite limit, and hence non-increasing. If $y$ lies in $Z$ and in the closed tube $\{b:q(b)\in U_0,\ \|b\|\leq R\}$, then so do $y_t$ for all $t\geq0$ and $y_\infty$, as $Z$ is closed in the coordinate neighbourhood and preserved by the local flows.

	\begin{lemma}\label{lem:separate}
		Suppose that $y\in Z$ lies in the closed tube and $\nu_s(y)=0$. Then $C_{\C}y$ is closed in $P$ and $(C_{\C})_y=(C_y)_{\C}$. If $z\in Z$ also lies in the closed tube, $\nu_s(z)=0$ and $q(z)=q(y)$, then $z\in Cy$.
	\end{lemma}

	\begin{proof}
		If $C_{\C}y$ is not closed, take $\xi$ and $y_\infty$ as above. Since $y_\infty\notin C_{\C}y$, the element $\xi$ fixes no point of the path $y_t$, and by \eqref{eq:monotone} the function $\langle\nu_s(y_t),\xi\rangle$ increases strictly from the value zero at $t=0$. Its limit $\langle\nu_s(y_\infty),\xi\rangle$ is zero, however, since $\nu_s(y_\infty)$ annihilates $\Lie(C_{y_\infty})$, a contradiction.

		Let $z$ be as in the last assertion. Its orbit is also closed, so $z\in C_{\C}y$, as each fibre of $q$ contains only one closed orbit. Write $z=k\exp(i\xi)y$ with $k\in C$ and $\xi\in\cc$. The segment $\exp(it\xi)y$, $t\in[0,1]$, lies in the closed tube by convexity of the squared norm. It also lies in $Z$ and in a single product $N\times L$, as $Z$ is closed in the coordinate neighbourhood and the local flows preserve $Z$ and the leaves. At the same time, $\langle\nu_s(\exp(it\xi)y),\xi\rangle$ vanishes at both ends by equivariance. Equation~\eqref{eq:monotone} gives $\xi\in\Lie(C_y)$, so $z=ky$. Taking $z=y$, we see that $(C_{\C})_y$ is generated by $C_y$ and $\exp(i\Lie(C_y))$, which proves the assertion about the stabilizer.
	\end{proof}

	\begin{proposition}\label{prop:local-quotient}
		After shrinking $U_0$, the map $q$ induces a homeomorphism
		\[
			(\boldsymbol\mu^{-1}(0)\cap D)/C\longrightarrow q(Z^{\C}).
		\]
		Every point of $\boldsymbol\mu^{-1}(0)\cap D$ has closed $C_{\C}$-orbit in $P$.
	\end{proposition}

	\begin{proof}
		Since $\nu_s(p)=0$ for all $s\in[0,1]$, Lemma~\ref{lem:separate} implies that all zeros of $\nu_s$ on $Z$ in the closed tube over $q(p)$ lie in $Cp$, and hence not on the boundary $\|y\|=R$. By compactness of the sphere and of $[0,1]$, we may shrink $U_0$ so that no $\nu_s$ has a zero in $Z$ on this boundary over $U_0$.

		Fix $b\in q(Z^{\C})$. The unique closed complex orbit $\mathcal O$ in $q^{-1}(b)$ is contained in $Z^{\C}$, as the latter is closed and invariant over $U_0$. By the choice of the tube, $D$ contains a point of minimum norm in $\mathcal O$. Set
		\[
			A_{\mathcal O}\coloneqq\{s\in[0,1]:\mathcal O\cap D\cap\nu_s^{-1}(0)\ne\varnothing\}.
		\]
		The point of minimum norm gives $0\in A_{\mathcal O}$, and $A_{\mathcal O}$ is closed by compactness of the closed ball and the exclusion of boundary zeros.

		Fix $s\in A_{\mathcal O}$ and choose $y\in\mathcal O\cap D$ with $\nu_s(y)=0$. Let $\mm$ be the orthogonal complement of $\Lie(C_y)$ in $\cc$ for a $C$-invariant inner product. The map
		\[
			(\eta,t)\longmapsto\nu_t(\exp(i\eta)y)|_{\mm}
		\]
		from a neighbourhood of $(0,s)$ in $\mm\times\R$ to $\mm^*$ is smooth, since $\exp(i\eta)y$ stays in one smooth product $N\times L$. By \eqref{eq:monotone}, its derivative in $\eta$ at $(0,s)$ pairs positively with every non-zero vector of $\mm$ on the diagonal, and is therefore invertible. The implicit function theorem gives a unique small solution $\eta(t)$ for $t$ near $s$, which is fixed by $C_y$ by equivariance, and so $C_y$ fixes $\exp(i\eta(t))y$. The remaining equations on $\Lie(C_y)$ now hold by Lemma~\ref{lem:local-model} and the formula for $\mu_{\mathrm{lin}}$. Hence $A_{\mathcal O}$ is open in $[0,1]$, and $1\in A_{\mathcal O}$.

		By Lemma~\ref{lem:separate}, the zeros of $\mu_{\R}$ on $Z\cap D$ have closed complex orbits, and those over $b$ form a single $C$-orbit. The induced map is thus a continuous bijection. Over a compact subset of $q(Z^{\C})$, the zero set in the tube is compact, since its closure in the closed ball misses the boundary. The map is therefore proper, and hence a homeomorphism.
	\end{proof}

	\subsection{The analytic structure and Poisson bracket}
	\label{subsec:sheaf}

	The left-hand side in Proposition~\ref{prop:local-quotient} is an open subset of the original topological quotient, and we transport the structure sheaf of $q(Z^{\C})$ to it. To describe this sheaf near the image of a point $y\in\boldsymbol\mu^{-1}(0)\cap D$, we apply Lemma~\ref{lem:germs} with centre $y$, using a new graph embedding of $P$ if necessary. This is possible by Proposition~\ref{prop:local-quotient} and Lemma~\ref{lem:separate}. Choose the smaller tube inside $D$, where $Z^{\C}$ agrees with $Z$. A holomorphic germ on the quotient pulls back to an invariant holomorphic germ on $Z$ along $Cy$, which has an invariant lift to the ambient space, as $q(Z^{\C})$ is a closed analytic subspace of $U_0$. Conversely, an invariant germ on $Y$ restricts to an invariant germ on $Z$, which descends by Lemma~\ref{lem:germs}. By continuity of the inverse in Proposition~\ref{prop:local-quotient}, the descended germ agrees with the original function on the real level. Thus the transported sheaf consists locally of restrictions of invariant holomorphic functions on $Y$, and the sheaves agree on overlaps.

	\begin{proposition}\label{prop:poisson}
		Each piece is a complex submanifold for this sheaf and its induced complex structure is the one in \eqref{eq:piece-forms}. There is a unique holomorphic Poisson bracket for which the inclusion of each piece $S$ is Poisson with respect to $\omega_{J,S}+i\omega_{K',S}$. Its rank at every point of $S$ is $\dim_{\C}S$.
	\end{proposition}

	\begin{proof}
		Let $p\in N\times L$ lie over a point of $S$, put $H\coloneqq C_p$, and set
		\[
			V_p\coloneqq T_p(Cp),\qquad
			D_p\coloneqq(V_p\oplus IV_p\oplus JV_p\oplus K'V_p)^\perp
			\subset T_p(N\times L).
		\]
		Equivariance at the zero level makes the four summands orthogonal. By the fixed point description of \cite[Section~2.5]{MayStrat}, the tangent space to $S$ at $[p]$ identifies with $D_p^H$, with its three complex structures and restricted forms. Indeed, the three moment equations remove the fixed parts of $IV_p$, $JV_p$, and $K'V_p$ from $T_p(N\times L)^H$, and the tangent space to the orbit of $N_C(H)/H$ is $V_p^H$.

		An invariant lift of a holomorphic function descends to a smooth function on $S$, whose differential on $D_p^H$ is complex linear, so it is holomorphic on $S$. Conversely, extend any complex covector on $D_p^H$ to the ambient tangent space so that it annihilates $V_p\oplus IV_p$, and average over $H$. In the model of Lemma~\ref{lem:local-model}, the restriction of the resulting covector to $E$ is an $H_{\C}$-invariant linear function $\ell$. By the preceding description of the sheaf, $[g,e]\mapsto\ell(e)$ gives a holomorphic germ on the quotient with the prescribed differential on $D_p^H$. The inclusion of $S$ is therefore an immersion. It is also a topological embedding, as passing to the quotient by a compact group is compatible with restriction to invariant subsets. The first assertion follows from the holomorphic constant rank theorem in a local ambient embedding.

		For two local holomorphic functions on the quotient, take invariant holomorphic lifts to $Y$ near $Cp$. Their Poisson bracket is invariant, so its restriction to the real level descends to a holomorphic germ. To compute this germ, put $\Omega\coloneqq\omega_J+i\omega_{K'}$ on $N\times L$. The differentials of the lifts annihilate $V_p\oplus IV_p$ by invariance and complex linearity, and their $\Omega$-Hamiltonian vectors are thus $H$-fixed and belong to
		\[
			(V_p\oplus IV_p)^{\perp_\Omega}
			=(V_p\oplus IV_p)\oplus D_p.
		\]
		The first summand pairs trivially with this entire space. By \eqref{eq:piece-forms}, the projections to $D_p^H$ are therefore the Hamiltonian vectors of the restrictions to $S$, which gives the required bracket identity at every point of every piece. As the quotient is reduced, the bracket is independent of the lifts, agrees on overlaps, and satisfies the Poisson identities. The rank assertion follows from the extension of covectors above.
	\end{proof}

	\subsection{The Whitney conditions}
	\label{subsec:rank}

	\begin{proof}[Proof of Theorem~\ref{thm:product}]
		The quotient is second countable, as the quotient map is open. By the slice theorem, orbit types are locally finite in the smooth ambient manifold, so there are at most countably many. There are finitely many leaves of $X$ by Proposition~\ref{prop:whitney-implosion}, and for each leaf and orbit type, the corresponding smooth quotient has at most countably many connected components. Proposition~\ref{prop:poisson} and Lemma~\ref{lem:rank} give the Whitney stratification and identify its strata with the symplectic leaves.

		The same construction applies to every frame. For fixed $u$, changing $(v,w)$ multiplies $\mu_{\C}$ by a non-zero scalar and leaves the analytic structure on $Y$ unchanged, so the germ description in Section~\ref{subsec:sheaf} gives a single sheaf for $u$. As the pieces and the forms \eqref{eq:piece-forms} are independent of the frame, Proposition~\ref{prop:poisson} gives the holomorphic Poisson inclusions required in \cite[Definition~3.1.9]{MayrandThesis} for all frames.
	\end{proof}

	\section{Torus reduction and Kostant varieties}\label{sec:torus}

	In this section, we prove Theorem~\ref{intro:torus}\textup{(i)}. For $SU(n)$, Dancer--Kirwan--Swann \cite{DKS} realize the regular semisimple adjoint orbits of $SL_n$ as hyperk\"ahler quotients of the universal hyperk\"ahler implosion by a maximal torus, and find that reduction at zero gives the entire nilpotent cone \cite[Introduction]{DKS}. Both are fibres of the adjoint quotient.

	For $a\in\tfr$, the restriction of $\mu_G$ to $\mu_T^{-1}(a)$ is $T$-invariant and takes values in the \emph{Kostant variety} $\chi^{-1}(\chi(a))$ by \eqref{eq:simultaneous-moment-map}. We give both fibres their reduced structures. For $a=a_2+ia_3$ with $a_2,a_3\in\tfr_K$ and $\lambda\in\tfr_K$, write $(\lambda,a)$ for the moment value $(\lambda,a_2,a_3)$. The Poisson bracket on $\g$ is determined by $\{\ell_\xi,\ell_\eta\}=-\ell_{[\xi,\eta]}$, where $\ell_\xi(z)\coloneqq B_{\g}(z,\xi)$ for $\xi,\eta,z\in\g$.

	Each fibre of the adjoint quotient is an affine Hamiltonian reduction of $X$ by $T$, as we recall in Section~\ref{subsec:affine-kostant}. In Section~\ref{subsec:real-torus}, we give a condition under which the real moment level meets precisely the closed $T$-orbits in the complex moment level. The two reductions are compared in Section~\ref{subsec:comparison-kostant}.

	\subsection{The affine Hamiltonian reduction}\label{subsec:affine-kostant}

	\begin{lemma}\label{lem:affine-kostant}
		For all $a\in\tfr$, the morphism $\mu_G$ induces a $G$-equivariant Poisson isomorphism
		\[
			\mu_T^{-1}(a)//T\xrightarrow{\ \sim\ }\chi^{-1}(\chi(a)).
		\]
	\end{lemma}

	\begin{proof}
		We first show that $\mu_G$ maps $\mu_T^{-1}(a)$ onto $\chi^{-1}(\chi(a))$. Up to conjugation, an element of $\chi^{-1}(\chi(a))$ has the form $a+n$ with $n$ nilpotent in $\g_a=Z_{\g}(a)$. Since $B\cap Z_G(a)$ is a Borel subgroup of $Z_G(a)$, we may also take $n\in\ufr\cap\g_a$. Then $[1,a+n]\in\mu_T^{-1}(a)$ has image $a+n$ under $\mu_G$.

		The components of $\mu_G$ and $\mu_T$ generate $\C[X]^T$ by Section~\ref{subsec:affinization} when $G$ is simply connected. The same holds for a central quotient $G=\widetilde G/C$ of the simply connected cover, since $\C[X]^T=\C[\widetilde X]^{\widetilde T}$ by Corollary~\ref{cor:central-implosion}. As $\C[X]^T\longrightarrow\C[\mu_T^{-1}(a)]^T$ is surjective and $\mu_T$ is constant on the fibre, pullback by $\mu_G$ gives a surjection
		\[
			\C[\chi^{-1}(\chi(a))]\longrightarrow\C[\mu_T^{-1}(a)]^T,
		\]
		which is injective by the first paragraph. The Hamiltonian derivation $D$ of a $T$-invariant regular function preserves the ideal generated by the components of $\mu_T-a$. It also preserves the radical, since $D^m(f^m)=m!(Df)^m$ modulo the radical if $f^m$ lies in the ideal. The bracket of invariant lifts therefore induces a bracket on the reduced quotient. For $\xi,\eta\in\g$, we have
		\[
			\{\mu_G^*\ell_\xi,\mu_G^*\ell_\eta\}
			=B_{\g}([\xi,\mu_G],\eta)=-\mu_G^*\ell_{[\xi,\eta]}.
		\]
		The restrictions of the linear functions generate the coordinate ring of the Kostant variety, giving the assertion.
	\end{proof}

	\subsection{The real moment level}\label{subsec:real-torus}

	Write $\boldsymbol\mu_{T_K}=(\mu_{T_K,1},\mu_T)$ using $\tfr_K^3=\tfr_K\oplus\tfr$. The comparison of the two reductions at $(0,a)$ applies to all $(\lambda,a)\in\tfr_K\oplus\tfr$ satisfying
	\begin{equation}\label{eq:centralizer-torus}
		Z_G(a)=Z_G(\lambda,a),
	\end{equation}
	the Biquard-regularity condition in \cite[Theorem~4.11]{DKR}. It ensures that $\lambda$ is orthogonal to the Lie algebras of the stabilizers in $T$ of the points of $\mu_T^{-1}(a)$. Fix $x\in\mu_T^{-1}(a)$ and write $T_x$ for its stabilizer in $T$. If $G$ is simply connected, Lemma~\ref{lem:cartan-stabilizer} gives
	\[
		\Lie(T_x)\subset\tfr\cap[\g_a,\g_a].
	\]
	This also holds for a finite central quotient, where $T_x$ is the image of the stabilizer of a lift. Under \eqref{eq:centralizer-torus}, $\lambda$ is central in $\g_a$, and hence $B_{\g}(\lambda,\Lie(T_x))=0$.

	Let $o$ be the vertex of $X$ and put $F\coloneqq\tfrac12d(o,\cdot)^2$. By Proposition~\ref{prop:cone-completion} and Corollary~\ref{cor:central-implosion}, $F$ is proper, homogeneous of degree two and positive away from $o$. On each leaf $L$ we have
	\[
		d(F|_L)=g_L(E_X,\cdot)\quad\text{and}\quad
		B_{\g}(\mu_{T_K,1},\xi)|_L=\tfrac12\omega_{1,L}(\xi_L,E_X)
	\]
	for all $\xi\in\tfr_K$ by Proposition~\ref{prop:leaf-reconstruction}, Corollary~\ref{cor:central-implosion} and \eqref{eq:moment-euler}. The right $T$-action preserves $L$. For $x\in L$, set $x_t\coloneqq x\exp(it\xi)$ for all $t\in\R$. Since $\dot x_t=I_{1,L}\xi_L(x_t)$, the two identities and the moment map condition give
	\begin{equation}\label{eq:torus-convexity}
		\frac{d}{dt}F(x_t)=2B_{\g}(\mu_{T_K,1}(x_t),\xi)
		\quad\text{and}\quad
		\frac{d^2}{dt^2}F(x_t)=2\|\xi_L(x_t)\|^2.
	\end{equation}

	\begin{lemma}\label{lem:torus-closed}
		Suppose that $(\lambda,a)$ satisfies \eqref{eq:centralizer-torus}. A $T$-orbit in $\mu_T^{-1}(a)$ meets $\mu_{T_K,1}^{-1}(\lambda)$ if and only if it is closed. In this case, the intersection is a single $T_K$-orbit.
	\end{lemma}

	\begin{proof}
		Fix $x\in\mu_T^{-1}(a)$ and let $\mm_x$ be the orthogonal complement of $\Lie((T_K)_x)$ in $\tfr_K$ with respect to $-B_{\g}$. By polar decomposition, $x\exp(i\mm_x)$ meets every $T_K$-orbit in $xT$. Consider the function
		\[
			\mm_x\longrightarrow\R,\qquad
			\xi\longmapsto F(x\exp(i\xi))-2B_{\g}(\lambda,\xi).
		\]
		No non-zero element of $\mm_x$ fixes a point of $xT$, so it is strictly convex along every line by \eqref{eq:torus-convexity}. Since $\lambda$ and the real moment values on $xT$ annihilate $\Lie((T_K)_x)$ under $B_{\g}$, its critical points are the $\xi$ with $\mu_{T_K,1}(x\exp(i\xi))=\lambda$. This proves uniqueness up to the action of $T_K$.

		Choose homogeneous $T$-eigenfunctions $f_1,\ldots,f_m$ of positive degrees $d_1,\ldots,d_m$ generating $\C[X]$. Define $\beta_j\in\tfr_K^*$ by
		\[
			f_j(y\exp(i\xi))=e^{\beta_j(\xi)}f_j(y)
		\]
		for all $y\in X$ and $\xi\in\tfr_K$, and put $J_x\coloneqq\{j:f_j(x)\ne0\}$. If $\beta_j(\xi)\leq0$ for all $j\in J_x$, then $x_t=x\exp(it\xi)$ converges as $t\to\infty$ to a point of $\mu_T^{-1}(a)$ fixed by $\exp(is\xi)$ for all $s\in\R$. By homogeneity and compactness of $\{F=1\}$, each function $|f_j|^{2/d_j}$ is bounded above by a constant multiple of $F$.

		Suppose first that $xT$ is closed. A convex function on $\mm_x$ attains its minimum if it tends to infinity along every ray from the origin. If the displayed function does not do so along the ray spanned by $\xi\ne0$, it is non-increasing on this ray by convexity, so that $F(x_t)\leq F(x)+2tB_{\g}(\lambda,\xi)$ for all $t\geq0$. The bound on the $f_j$ gives $\beta_j(\xi)\leq0$ for all $j\in J_x$. The limit of $x_t$ then lies in the closed orbit $xT$ and is fixed by $\exp(is\xi)$ for all $s\in\R$. Points of $xT$ have the same stabilizer, so $\xi\in\Lie((T_K)_x)$, contradicting $0\ne\xi\in\mm_x$. The function therefore has a critical point.

		Suppose now that $\mu_{T_K,1}(x)=\lambda$ and that $xT$ is not closed. By the Hilbert--Mumford criterion \cite[Corollary~15.7]{HSchwarz}, there is $\xi\in\tfr_K$ such that $x_t$ converges as $t\to\infty$ to a point $y$ of the closed orbit in $\overline{xT}\subset\mu_T^{-1}(a)$ with $\xi\in\Lie((T_K)_y)$. As $y\notin xT$, the element $\xi$ does not fix $x$. By \eqref{eq:torus-convexity}, the function $B_{\g}(\mu_{T_K,1}(x_t)-\lambda,\xi)$ is strictly increasing and vanishes at $t=0$. Its limit $B_{\g}(\mu_{T_K,1}(y)-\lambda,\xi)$ is zero, as both $\mu_{T_K,1}(y)$ and $\lambda$ annihilate $\Lie((T_K)_y)$. This contradiction shows that $xT$ is closed.
	\end{proof}

	\subsection{Comparison of the reductions}\label{subsec:comparison-kostant}

	By Theorem~\ref{thm:product}, applied to $T_K$ with the first factor a point, each quotient $X\slll{(\lambda,a)}T_K$ is a stratified hyperk\"ahler space. We compare its distinguished complex-analytic Poisson structure with that of Lemma~\ref{lem:affine-kostant}.

	\begin{proposition}\label{prop:torus-kostant}
		For all $(\lambda,a)$ satisfying \eqref{eq:centralizer-torus}, the map
		\[
			X\slll{(\lambda,a)}T_K\longrightarrow\chi^{-1}(\chi(a)),\qquad
			[x]\longmapsto\mu_G(x)
		\]
		is a $K$-equivariant isomorphism of complex-analytic Poisson spaces in the distinguished complex structure. It identifies the strata with the adjoint orbits in $\chi^{-1}(\chi(a))$.
	\end{proposition}

	\begin{proof}
		Each fibre of the affine quotient contains a unique closed $T$-orbit \cite[Section~2.4.1]{MayStrat}. Lemmas~\ref{lem:affine-kostant} and~\ref{lem:torus-closed} therefore show that the map is a continuous $K$-equivariant bijection.

		We claim that $\mu_G$ is proper on the joint level $(\lambda,a)$, so that this bijection is a homeomorphism. Otherwise, by properness of $F$, there is a sequence $(x_j)$ in this level with $(\mu_G(x_j))$ bounded and $F(x_j)\to\infty$. Put $y_j\coloneqq\delta_{F(x_j)^{-1/2}}x_j$. Homogeneity gives
		\[
			F(y_j)=1,\qquad
			\mu_G(y_j)=\frac{\mu_G(x_j)}{F(x_j)},\qquad
			\boldsymbol\mu_{T_K}(y_j)=\frac{(\lambda,a)}{F(x_j)}.
		\]
		A subsequence converges to a point $y$ with $F(y)=1$, $\mu_G(y)=0$, and $\boldsymbol\mu_{T_K}(y)=0$. By Lemma~\ref{lem:torus-closed} at $(0,0)$, the orbit $yT$ is closed. By Lemma~\ref{lem:affine-kostant} at $a=0$, it is therefore $\{o\}$, contradicting $F(y)=1$.

		We now show that this homeomorphism is biholomorphic. The analytification of the affine quotient is an analytic Hilbert quotient \cite[Example~2.11]{MayStrat}. For each $x$ in the joint level, $xT$ is closed and $T_x$ is the complexification of $(T_K)_x$, as $T_x$ is an algebraic subgroup of $T$. Apply Lemma~\ref{lem:germs} with $P=X$ and the reduced fibre $\mu_T^{-1}(a)$ as invariant analytic subset. Each germ on the quotient of this fibre extends locally to $X//T$, as the restriction of the invariant ring is surjective, and so pulls back to the restriction of a $T_K$-invariant holomorphic germ on $X$ along $xT_K$. Conversely, every such germ restricts to the fibre and descends by the lemma. By Theorem~\ref{thm:product}, these are precisely the germs on the hyperk\"ahler reduction at $[x]$, and the homeomorphism is biholomorphic.

		It remains to compare the Poisson brackets and the strata. The brackets agree on the restrictions of linear functions, since both are computed from the invariant lifts $\mu_G^*\ell_\xi$, and hence on all germs. By Theorem~\ref{thm:product}, the strata are the symplectic leaves. Those of the Kostant variety are the adjoint orbits, as the Hamiltonian vector field of $\ell_\xi$ is $z\mapsto[\xi,z]$.
	\end{proof}

	\begin{proof}[Proof of Theorem~\ref{intro:torus}\textup{(i)}]
		For all $a\in\tfr$, we have $Z_G(0,a)=Z_G(a)$. The result follows from Proposition~\ref{prop:torus-kostant} with $\lambda=0$.
	\end{proof}

	Condition \eqref{eq:centralizer-torus} can always be arranged by a choice of frame. This allows us to apply Proposition~\ref{prop:torus-kostant} at every moment value. Let $(b_1,b_2,b_3)\in\tfr_K^3$. It suffices to choose the first unit vector not parallel to any of the non-zero vectors
	\[
		\bigl(i\alpha(b_1),i\alpha(b_2),i\alpha(b_3)\bigr)\in\R^3,\qquad \alpha\in\Phi.
	\]
	Indeed, let $(\lambda,a_2,a_3)$ be the components in such a frame. As the roots are imaginary on $\tfr_K$, those vanishing on $a_2+ia_3$ vanish on $a_2$ and $a_3$, and then on $\lambda$ by the choice of the first vector. The two centralizers therefore coincide. The rotations of Theorem~\ref{thm:global-implosion} and Corollary~\ref{cor:central-implosion} identify the reduction in this frame with the one in Proposition~\ref{prop:torus-kostant} for $a=a_2+ia_3$.

	\begin{lemma}\label{lem:moment-triples}
		Two points of $X$ with the same values under $\boldsymbol\mu_K$ and $\boldsymbol\mu_{T_K}$ belong to the same $T_K$-orbit.
	\end{lemma}

	\begin{proof}
		Choose a frame in which the common value of $\boldsymbol\mu_{T_K}$ satisfies \eqref{eq:centralizer-torus}. The corresponding rotation of $X$ commutes with $K\times T_K$ and with positive real dilations, and rotates the two moment triples by \eqref{eq:moment-euler}. The rotated points have the same $T_K$-moment triple and the same complex $G$-moment, and lie in one $T_K$-orbit by Proposition~\ref{prop:torus-kostant}. The same is then true of the original points.
	\end{proof}

	\begin{example}\label{ex:exceptional-frame}
		Suppose that $G=SL_2$ and write $X=\C^2\times(\C^2)^*$ as in Section~\ref{subsec:rank-one-basic}. At $a=0$ the complex moment equation is $\varphi(v)=0$ for $(v,\varphi)\in X$. Choose $\xi\in\tfr_K$ so that $\exp(it\xi)$ acts by $(v,\varphi)\mapsto(e^t v,e^{-t}\varphi)$ for all $t\in\R$, and take $B_{\g}(\lambda,\xi)>0$. If $v=0$, the limit as $t\to\infty$ is the vertex, so that \eqref{eq:torus-convexity} precludes a representative at real level $\lambda$. If $v\ne0$, the function
		\[
			t\longmapsto F(e^t v,e^{-t}\varphi)-2tB_{\g}(\lambda,\xi)
		\]
		tends to infinity at both ends of $\R$, by the homogeneous coordinate bound in the proof of Lemma~\ref{lem:torus-closed} at $+\infty$ and non-negativity of $F$ at $-\infty$. Its unique critical point depends smoothly on $(v,\varphi)$ by \eqref{eq:torus-convexity}, so that the reduction is the geometric quotient of the locus $v\ne0$, $\varphi(v)=0$ by $\C^\times$. Its holomorphic functions are the invariant ones, as one sees on the slices where a coordinate of $v$ equals one. The map sending $(v,\varphi)$ to the linear map $\C^2/\C v\longrightarrow\C v$, $[u]\mapsto\varphi(u)v$, identifies this quotient with $T^*\PP^1$. Its zero section is contracted to the origin by $\mu_G$, while the reduction at $(0,0)$ is the nilpotent cone by Theorem~\ref{intro:torus}\textup{(i)}.
	\end{example}

	\section{Hyperk\"ahler metrics on adjoint orbits}
	\label{sec:orbit-metrics}

	Hyperk\"ahler metrics on adjoint orbits are due to Kronheimer \cite{KronheimerOrbits,KronheimerNilpotent} in the regular semisimple and nilpotent cases, and to Biquard \cite{Biquard96,Biquard98} and Kovalev \cite{Kovalev} in general. We use Biquard's construction. Let $a=a_2+ia_3\in\tfr$ with $a_2,a_3\in\tfr_K$. Each adjoint orbit in $\chi^{-1}(\chi(a))$ carries a hyperk\"ahler metric constructed in \cite[Th\'eor\`eme~1\textup{(2)}]{Biquard96}, \cite[Th\'eor\`eme~4]{Biquard98}. In this section, we prove Theorem~\ref{intro:torus}\textup{(ii)} by comparing this metric with the reduced metric on the corresponding stratum of $X\slll{(0,a)}T_K$. By Lemma~\ref{lem:orbit-comparison} below, it is enough to compare the moment maps for $K$. We compute the moment maps for Biquard's structure in Section~\ref{subsec:orbit-endpoint}, and those of the torus quotient in Section~\ref{subsec:orbit-reduction}. Both are given by initial values of solutions of Nahm's equations. The uniqueness result of Section~\ref{subsec:temporal-uniqueness} shows that these agree, and the proof is completed in Section~\ref{subsec:metric-comparison}.

	\begin{lemma}\label{lem:orbit-comparison}
		Let $\mathcal O\subset\g$ be an adjoint orbit. Suppose that two hyperk\"ahler structures on $\mathcal O$ have the given complex structure as their first complex structure. If the action of $K$ is tri-Hamiltonian with the same three moment maps for both structures, the two hyperk\"ahler structures coincide.
	\end{lemma}

	\begin{proof}
		Write $I$ for the complex structure on $\mathcal O$. At each $z\in\mathcal O$, the vectors $[\xi,z]$ and $I[\xi,z]$, $\xi\in\kk$, span $T_z\mathcal O$ over $\R$, as $\g=\kk\oplus i\kk$. The difference $\eta$ of the first K\"ahler forms satisfies $\iota_{\xi_{\mathcal O}}\eta=0$ for all $\xi\in\kk$. Since $\eta$ has type $(1,1)$, we also have $\eta(I\xi_{\mathcal O},\cdot)=-\eta(\xi_{\mathcal O},I\cdot)=0$. Hence $\eta=0$, and the two metrics are equal. The difference of the holomorphic symplectic forms likewise vanishes on contraction with $\xi_{\mathcal O}$, and by complex linearity with $I\xi_{\mathcal O}$. These forms and the metric determine the remaining two complex structures.
	\end{proof}

	\subsection{The moment maps in Biquard's construction}
	\label{subsec:orbit-endpoint}
	\label{subsec:singular-metrics}

	Use $B_{\g}$ to identify $\kk$ with its dual and put $\langle\xi,\eta\rangle\coloneqq-B_{\g}(\xi,\eta)$ for all $\xi,\eta\in\kk$. Set $\tau\coloneqq(0,-a_2,-a_3)$ and let $\sigma=(\sigma_1,\sigma_2,\sigma_3)$ be a triple in $\kk\cap\g_a$ with $[\sigma_j,\sigma_k]=-2\sigma_i$ for cyclic $(i,j,k)$. The zero triple is allowed. Biquard \cite[Sections~1.1--1.3]{Biquard98} considers solutions $T^{\mathrm B}$ of Nahm's equations on the negative half-line. In terms of
	\[
		T_0(t)\coloneqq-T_0^{\mathrm B}(-t),\qquad
		T_i(t)\coloneqq T_i^{\mathrm B}(-t),\quad i=1,2,3,
	\]
	these are the solutions of \eqref{eq:global-nahm} on $[0,\infty)$ whose difference from the model
	\[
		T_0=0,\qquad T_i=\tau_i+\frac{\sigma_i}{2(t+1)},\quad i=1,2,3,
	\]
	is $O(t^{-1-\varepsilon})$ and has covariant derivative $O(t^{-2-\varepsilon})$ with respect to the model, where $\varepsilon>0$ is fixed and sufficiently small. The moduli space is the quotient by the compact gauge transformations $p$ with $p(0)=1$ preserving these conditions. Allowing arbitrary values at zero gives an action of $K$ on this quotient.

	The equality $Z_G(-a)=Z_G(\tau_1,\tau_2,\tau_3)$ is the regularity condition of \cite[Section~3.2]{Biquard98} at the zero twistor parameter. Evaluation at zero therefore gives a $K$-equivariant biholomorphism \cite[Theorem~4\textup{(b)}\textup{(1)},\textup{(3)}]{Biquard98}, \cite[Corollaire~4.5]{Biquard96}
	\begin{equation}\label{eq:orbit-endpoint}
		[T]\longmapsto -T_2(0)-iT_3(0)\in\Ad_G\bigl(a-(\sigma_2+i\sigma_3)/2\bigr)
	\end{equation}
	from the moduli space in its first complex structure. To fix the other two complex structures, put
	\[
		(S_0,S_1,S_2,S_3)\coloneqq(T_0,-T_1,T_2,T_3).
	\]
	The equations become $S_i'+[S_0,S_i]+[S_j,S_k]=0$. We use left quaternionic multiplication on the four components of a variation of $S$ and the $L^2$ metric induced by $\langle\cdot,\cdot\rangle$. Since $S(t)$ differs from $T^{\mathrm B}(-t)$ by the signs $(-1,-1,1,1)$, these are the metric and the first complex structure of \cite[(3) and~(4)]{Biquard98}, while the last two complex structures differ from his by a sign. We give the orbit in \eqref{eq:orbit-endpoint} the hyperk\"ahler structure obtained by transport.

	The following computation is that of Dancer--Kirwan--R\"oser \cite[Lemma~4.13]{DKR}, in our conventions.

	\begin{lemma}\label{lem:nahm-endpoint}
		The three moment maps for the action of $K$ in the above construction are given by
		\[
			[S]\longmapsto \bigl(T_1(0),-T_2(0),-T_3(0)\bigr).
		\]
	\end{lemma}

	\begin{proof}
		Fix $\xi\in\kk$ and choose a smooth, compactly supported function $u:[0,\infty)\longrightarrow\kk$ satisfying $u(0)=\xi$. The infinitesimal gauge transformation
		\[
			V_u\coloneqq\bigl(-u'-[S_0,u],[u,S_1],[u,S_2],[u,S_3]\bigr)
		\]
		represents the fundamental vector field of $\xi$ at $[S]$. Let $Y=(Y_0,Y_1,Y_2,Y_3)$ be a horizontal lift of a tangent vector at $[S]$. Denote the three $L^2$ K\"ahler forms on the space of fields by $\omega_i^{L^2}$. The $i$-th reduced form takes the value $\omega_i^{L^2}(V_u,Y)$ on the two tangent vectors, since $V_u$ differs from its horizontal projection by a vector tangent to the orbit of the based gauge group. Integrating by parts, we obtain
		\[
		\begin{aligned}
			\omega_i^{L^2}(V_u,Y)
			&=\langle\xi,Y_i(0)\rangle\\
			&\quad+\int_0^\infty
			\langle u,Y_i'+[Y_0,S_i]+[S_0,Y_i]+[Y_j,S_k]+[S_j,Y_k]\rangle\,dt\\
			&=\langle\xi,Y_i(0)\rangle,
		\end{aligned}
		\]
		by the linearization of Nahm's equations. This is the differential of $[S]\mapsto B_{\g}(-S_i(0),\xi)$ applied to the tangent vector represented by $Y$, and $(-S_1,-S_2,-S_3)=(T_1,-T_2,-T_3)$.
	\end{proof}

	\subsection{Uniqueness in temporal gauge}
	\label{subsec:temporal-uniqueness}

	By \eqref{eq:orbit-endpoint}, the complex initial value determines the gauge class of a solution in Biquard's moduli space. In Section~\ref{subsec:orbit-reduction}, we obtain a solution with the same complex initial value by passage to a limit. The following lemma compares the two without a choice of gauge at infinity.

	\begin{lemma}\label{lem:temporal-uniqueness}
		Let $(T_1,T_2,T_3)$ and $(\widehat T_1,\widehat T_2,\widehat T_3)$ be solutions of $T_i'=[T_j,T_k]$ in $\kk$ on $[0,\infty)$ for cyclic $(i,j,k)$. If
		\[
			T_2(0)+iT_3(0)=\widehat T_2(0)+i\widehat T_3(0)
			\quad\text{and}\quad
			\lim_{t\to\infty}T_1(t)=\lim_{t\to\infty}\widehat T_1(t)=0,
		\]
		the two solutions coincide.
	\end{lemma}

	\begin{proof}
		Fix a faithful finite-dimensional algebraic representation of $G$ and a $K$-invariant Hermitian inner product on the representation space. Put $A\coloneqq-iT_1$ and $B\coloneqq T_2+iT_3$, and define $\widehat A$ and $\widehat B$ similarly. In terms of the Hermitian adjoint $*$, the equations give
		\[
			A=A^*,\qquad B'=[B,A],\qquad A'=-\tfrac12[B,B^*].
		\]
		Let $C$ solve $C'=CA-\widehat A C$ with $C(0)=1$. The difference $CB-\widehat B C$ satisfies the same linear equation with initial value zero, so that $CB=\widehat B C$.

		On the space of endomorphisms with its Hilbert--Schmidt inner product, set
		\[
			M(Q)\coloneqq QA-\widehat A Q\quad\text{and}\quad
			P(Q)\coloneqq QB-\widehat B Q.
		\]
		Then $M$ is self-adjoint, $C'=M(C)$, and $P(C)=0$. Since right multiplication reverses the order of composition, we have
		\[
			[P,P^\dagger](Q)=-Q[B,B^*]+[\widehat B,\widehat B^*]Q=2M'(Q).
		\]
		The calculation leading to \eqref{eq:frame-log-convexity} uses only the equations for $f'$ and $M'$ and the adjoint identities. With $f=C$, $c=0$, and $N=0$, it shows that $\log\|C\|^2$ is convex, as $P(C)=0$ and $M$ is self-adjoint. This function is defined on the entire half-line, since $C$ is invertible.

		The derivative of $\log\|C\|^2$ vanishes at zero, since $\g$ acts by traceless endomorphisms, and tends to zero at infinity by the bound
		\[
			\left|\frac{d}{dt}\log\|C\|^2\right|
			\leq 2\|C'\|/\|C\|\leq 2(\|A\|+\|\widehat A\|).
		\]
		By convexity, $\|C\|$ is constant. Equality in the Cauchy--Schwarz inequality in \eqref{eq:frame-log-convexity} implies that $C'=M(C)$ is a scalar multiple of $C$. The scalar is real, as $M$ is self-adjoint, and vanishes because the norm is constant. Thus $C=1$, so that $A=\widehat A$ and $B=\widehat B$.
	\end{proof}

	\subsection{The moment maps on the torus quotient}
	\label{subsec:orbit-reduction}

	For $x\in X$ with $\boldsymbol\mu_{T_K}(x)=(0,a)$, set $z\coloneqq\mu_G(x)$. The residual action of $K$ on the torus quotient has moment map $[x]\mapsto\boldsymbol\mu_K(x)$. Indeed, for $\xi\in\kk$, the fundamental field on the leaf through $x$ is tangent to the moment level and to the locus of fixed stabilizer type, and lifts the one on the quotient. Contracting \eqref{eq:piece-forms} with it gives the moment identity.

	To compare this moment map with that of Lemma~\ref{lem:nahm-endpoint}, we realize $\boldsymbol\mu_K(x)$ as the initial value of a solution of Nahm's equations. More precisely, we claim that there is a solution $Y=(Y_1,Y_2,Y_3)$ of Nahm's equations on $[0,\infty)$ in temporal gauge satisfying
	\begin{equation}\label{eq:orbit-initial-triple}
		\bigl(Y_1(0),-Y_2(0),-Y_3(0)\bigr)=\boldsymbol\mu_K(x),
		\qquad\lim_{t\to\infty}Y_1(t)=0.
	\end{equation}
	In particular, $-Y_2(0)-iY_3(0)=z$. We may assume that $G$ is simply connected, since the moment triples of $x$ are those of a lift to the affinization for the simply connected cover.

	Approximate $x$ by points $x_j\in T^*(G/U)_{\reg}$. By Proposition~\ref{prop:extended-sections} and \eqref{eq:leaf-moment-section}, the moment polynomials of the sections $\sigma_{\reg}(x_j)$ converge coefficientwise to those of $s_x$. Lemma~\ref{lem:limit-nahm-data} and Corollary~\ref{cor:limit-expansion} give a temporal solution $T$ with limiting triple $\tau$ and residue $\Sigma$. The value of $\tau$ is read off from \eqref{eq:global-cartan-pencil}, as the limiting Cartan polynomial is $a+\theta(a)\zeta^2$. For some $c\in K$, the limiting left moment polynomial is $-\Ad_c B_\zeta^T(0)$. Its coefficients with respect to $2i\zeta$, $1+\zeta^2$, and $i(1-\zeta^2)$ are
	\[
		\Ad_c T_1(0),\qquad -\Ad_c T_2(0),\qquad -\Ad_c T_3(0),
	\]
	respectively. Comparing with \eqref{eq:leaf-moment-section} gives \eqref{eq:orbit-initial-triple} for $Y=\Ad_c T$.

	The centralizer of $a+\theta(a)\zeta^2$ is $G_a$ for $\zeta$ sufficiently close to zero, as $\alpha(\theta(a))=-\overline{\alpha(a)}$ for every root $\alpha$. The orbit calculation in the proof of Lemma~\ref{lem:rotation-nilpotent-orbit}, applied at the identity, therefore gives
	\begin{equation}\label{eq:orbit-residue}
		\Ad_G(z)=\Ad_G(a-\Sigma_2-i\Sigma_3).
	\end{equation}
	The residue in this formula is that of $T$, before conjugation by $c$.

	\subsection{Comparison of the metrics}
	\label{subsec:metric-comparison}

	The following proposition proves Theorem~\ref{intro:torus}\textup{(ii)}.

	\begin{proposition}\label{prop:singular-metrics}
		Let $\mathcal O\subset\chi^{-1}(\chi(a))$ be an adjoint orbit. There exists a triple $\sigma$ as in Section~\ref{subsec:orbit-endpoint} for which
		\[
			\mathcal O=\Ad_G\bigl(a-(\sigma_2+i\sigma_3)/2\bigr).
		\]
		The map in Theorem~\ref{intro:torus}\textup{(i)} restricts to a hyperk\"ahler isometry from the corresponding stratum of $X\slll{(0,a)}T_K$ onto $\mathcal O$ equipped with Biquard's hyperk\"ahler structure for $(\tau,\sigma)$.
	\end{proposition}

	\begin{proof}
		Choose a point $z\in\mathcal O$ and let $\Sigma$ be the residue in \eqref{eq:orbit-residue} for a representative of the corresponding point of the torus quotient. Set $\sigma=2\Sigma$. Then $[\sigma_j,\sigma_k]=-2\sigma_i$ by \eqref{eq:limiting-residue}, and $\mathcal O=\Ad_G(a-(\sigma_2+i\sigma_3)/2)$. We use this $\sigma$ for all points of $\mathcal O$.

		Given any point of $\mathcal O$, put the corresponding solution of Biquard in temporal gauge by a compact gauge transformation equal to $1$ at zero. This changes neither the initial values of the last three fields nor the norm of $T_1$. Hence $T_1$ tends to zero, and the complex initial value is that of the solution in \eqref{eq:orbit-initial-triple} for this point. The two initial triples agree by Lemma~\ref{lem:temporal-uniqueness}, and so do the moment maps by Lemma~\ref{lem:nahm-endpoint}. The assertion now follows from Lemma~\ref{lem:orbit-comparison}.
	\end{proof}

	The second paragraph of the proof applies to every $\sigma$ with $\mathcal O=\Ad_G(a-(\sigma_2+i\sigma_3)/2)$, so Biquard's structure on $\mathcal O$ does not depend on this choice.

	If $a$ is regular, then $\g_a=\tfr$, so $\sigma=0$ and the only orbit is $\Ad_G(a)$. Kronheimer's construction \cite{KronheimerOrbits} differs from the one above only in that $T_0$ and the differences $T_i-\tau_i$ are required to decay exponentially, and evaluation at zero again identifies the quotient with $\Ad_G(a)$ \cite[(4.2) and~(6.6)]{AB}. The proofs of Lemma~\ref{lem:nahm-endpoint} and Proposition~\ref{prop:singular-metrics} apply to it without change. The reduced metric on $\Ad_G(a)$ is therefore also Kronheimer's.

	\section{Hyperk\"ahler implosion}
	\label{sec:implosion}

	We prove Theorem~\ref{intro:implosion} in Section~\ref{subsec:diagonal} and Theorem~\ref{intro:abelian} in Section~\ref{subsec:abelian}. Section~\ref{subsec:weyl-reductions} describes the effect of the Gelfand--Graev transformations on the torus reductions of $M_{\mathrm{hkimpl}}$ and on the fibres of the natural map $M_{\mathrm{hkimpl}}/T_K\longrightarrow M/K$.

	\subsection{The diagonal action}
	\label{subsec:diagonal}

	Let $M$ be a hyperk\"ahler manifold with a tri-Hamiltonian $K$-action and equivariant moment map $\boldsymbol\mu_M:M\longrightarrow\kk^3$. Recall from Section~\ref{subsec:intro-main-results} that the hyperk\"ahler implosion of $M$ is
	\[
		M_{\mathrm{hkimpl}}\coloneqq
		\{(m,x)\in M\times X:\boldsymbol\mu_M(m)+\boldsymbol\mu_K(x)=0\}/K.
	\]
	For all $w\in W$, the Gelfand--Graev transformation $\gamma_w$ commutes with the $K$-action and intertwines the actions of $t$ and $w(t)$ for all $t\in T_K$. We first extend \eqref{eq:weyl-moment} to the three components of each moment map. On a symplectic leaf $L$, $\gamma_w$ restricts to a hyperk\"ahler isometry $L\longrightarrow\gamma_w(L)$ by Theorem~\ref{intro:global}. It intertwines the infinitesimal actions of $\xi$ and $w\xi$ for all $\xi\in\tfr_K$ and preserves $E_X$. By \eqref{eq:moment-euler} on $\gamma_w(L)$ and on $L$,
	\[
		B_{\g}(\mu_{T_K,j}(\gamma_w(x)),w\xi)
		=\tfrac12\omega_{j,L}(\xi_L(x),E_X(x))
		=B_{\g}(\mu_{T_K,j}(x),\xi)
	\]
	for all $x\in L$ and $j\in\{1,2,3\}$. The same calculation applies to $\xi\in\kk$, with $\xi$ in place of $w\xi$. By $W$-invariance of $B_{\g}|_{\tfr\times\tfr}$, we obtain
	\begin{equation}\label{eq:weyl-three-moments}
		\boldsymbol\mu_K\circ\gamma_w=\boldsymbol\mu_K\quad\text{and}\quad
		\boldsymbol\mu_{T_K}\circ\gamma_w=w\circ\boldsymbol\mu_{T_K}.
	\end{equation}
	By the first identity, the $K$-equivariant map $\operatorname{id}_M\times\gamma_w$ preserves the zero level of the diagonal moment map and induces
	\[
		\gamma_w^M:M_{\mathrm{hkimpl}}\longrightarrow M_{\mathrm{hkimpl}},\qquad
		[m,x]\longmapsto[m,\gamma_w(x)].
	\]
	We call the resulting action of $W$ on $M_{\mathrm{hkimpl}}$ the \emph{Gelfand--Graev action on the hyperk\"ahler implosion of $M$}. It satisfies
	\[
		\gamma_w^M(t\cdot[m,x])=w(t)\cdot\gamma_w^M([m,x])
	\]
	for all $t\in T_K$, $w\in W$, and $[m,x]\in M_{\mathrm{hkimpl}}$, by \eqref{eq:weyl-torus}.

	\begin{proof}[Proof of Theorem~\ref{intro:implosion}]
		Take $N=M$, $C=K$, $\rho(k)=(k,1)$ for all $k\in K$, and $\boldsymbol\lambda=0$ in Theorem~\ref{thm:product}. The pieces \eqref{eq:piece} are precisely those in the statement. The action of $T_K\rtimes W$ preserves the diagonal stabilizers and permutes the symplectic leaves of $X$. For each frame, pullback by any of these transformations preserves the invariant germs of Theorem~\ref{thm:product} and their brackets by Proposition~\ref{prop:poisson}. The induced transformations are therefore automorphisms in the sense of \cite[Definition~3.1.11]{MayrandThesis}.

		The connected group $T_K$ preserves each piece. For $\xi\in\tfr_K$ its fundamental field lifts to $(0,\xi_X)$ along the diagonal level. Contracting \eqref{eq:piece-forms} with this lift gives
		\[
			\pi_S^*\iota_{\xi_S}\omega_{j,S}
			=d\bigl(B_{\g}(\mu_{T_K,j},\xi)\circ\pr_X\circ\iota_S\bigr),
		\]
		where $\pr_X$ denotes projection to the second factor. As $\pi_S$ is a submersion and $\boldsymbol\mu_{T_K}$ is $K$-invariant, the functions $B_{\g}(\mu_{T_K,j},\xi)$ descend to the moment maps on $S$. Their $W$-equivariance is the second identity in \eqref{eq:weyl-three-moments}.
	\end{proof}

	The Gelfand--Graev action is natural in $M$. Let $f:M\longrightarrow M'$ be a $K$-equivariant hyperk\"ahler isomorphism. The difference $\boldsymbol\mu_{M'}\circ f-\boldsymbol\mu_M$ is locally constant with values in $(\kk^K)^3$, which is zero as $\kk$ is semisimple. Thus $f\times\operatorname{id}_X$ induces an isomorphism
	\[
		f_{\mathrm{hkimpl}}:M_{\mathrm{hkimpl}}\longrightarrow M'_{\mathrm{hkimpl}},\qquad
		[m,x]\longmapsto[f(m),x]
	\]
	of stratified hyperk\"ahler spaces, by the description of the strata and invariant holomorphic germs in Theorem~\ref{thm:product} and of the brackets in Proposition~\ref{prop:poisson}. We have $f_{\mathrm{hkimpl}}\circ\gamma_w^M=\gamma_w^{M'}\circ f_{\mathrm{hkimpl}}$ for all $w\in W$.

	\subsection{Torus reductions of the implosion}
	\label{subsec:abelian}

	Fix $a\in\tfr$ and equip $\chi^{-1}(\chi(a))$ with the stratified hyperk\"ahler structure transported by Theorem~\ref{intro:torus}\textup{(i)}. By Section~\ref{subsec:orbit-reduction}, its $K$-moment map $\boldsymbol\mu_{\chi^{-1}(\chi(a))}$ takes $\mu_G(x)$ to $\boldsymbol\mu_K(x)$ for all $x\in X$ with $\boldsymbol\mu_{T_K}(x)=(0,a)$. It is continuous by Theorem~\ref{intro:torus}\textup{(i)}.

	\begin{corollary}\label{cor:joint}
		There is a canonical homeomorphism
		\[
			M_{\mathrm{hkimpl}}\slll{(0,a)}T_K
			\longrightarrow
			\bigl(M\times\chi^{-1}(\chi(a))\bigr)\slll{0} K,\qquad
			[[m,x]]\longmapsto[m,\mu_G(x)].
		\]
		These spaces carry a common stratified hyperk\"ahler structure obtained by simultaneous reduction. If $a$ is regular, the orbit factor on the right carries Kronheimer's metric. At $a=0$, the right-hand side contains $M\slll{0} K$ as the closed subspace over the zero orbit of the nilpotent cone.
	\end{corollary}

	\begin{proof}
		Consider the common level
		\[
			\{(m,x)\in M\times X:\boldsymbol\mu_M(m)+\boldsymbol\mu_K(x)=0,\
				\boldsymbol\mu_{T_K}(x)=(0,a)\}.
		\]
		Its quotient by $K$ is the torus moment level in $M_{\mathrm{hkimpl}}$ by Theorem~\ref{intro:implosion}, and its quotient by $T_K$ is the zero level on $M\times\chi^{-1}(\chi(a))$ by Theorem~\ref{intro:torus}\textup{(i)}. Both identifications are homeomorphisms, since quotient maps by compact groups are closed. Taking the remaining quotient on each side gives the quotient by $K\times T_K$, and hence the displayed homeomorphism. The hyperk\"ahler structure on the common quotient is that of Theorem~\ref{thm:product} for $C=K\times T_K$, acting on $M$ through the first projection, at the central value $(0,(0,a))$.

		The regular case follows from Theorem~\ref{intro:torus}\textup{(ii)} and the end of Section~\ref{subsec:metric-comparison}. At $a=0$ the orbit $\{0\}$ is represented by the vertex of $X$, where all components of $\boldsymbol\mu_K$ vanish. The corresponding part of the product level is the closed $K$-invariant subset $\boldsymbol\mu_M^{-1}(0)\times\{0\}$, with quotient $M\slll{0}K$.
	\end{proof}

	This structure can also be obtained by reducing in stages, in either order.

	\begin{proposition}\label{prop:stages}
		For all $a\in\tfr$, the common structure in Corollary~\ref{cor:joint} is obtained from each side by reduction in stages. More precisely, the following statements hold in every frame.
		\begin{enumerate}[label=\textup{(\roman*)}]
			\item The strata are the connected components of the orbit-type pieces of $S\slll{(0,a)}T_K$, where $S$ ranges over the strata of $M_{\mathrm{hkimpl}}$, with the reduced hyperk\"ahler structures. A function is holomorphic if and only if it is locally the restriction of a $T_K$-invariant holomorphic function on an open subset of $M_{\mathrm{hkimpl}}$.
			\item The strata are the connected components of the orbit-type pieces of $(M\times\mathcal O)\slll{0}K$, where $\mathcal O$ ranges over the adjoint orbits in $\chi^{-1}(\chi(a))$ with Biquard's hyperk\"ahler structures. A function is holomorphic if and only if it is locally the restriction of a $K$-invariant holomorphic function on an open subset of $M\times\chi^{-1}(\chi(a))$.
		\end{enumerate}
		If $a$ is regular, \textup{(ii)} is the usual structure on the hyperk\"ahler reduction of the manifold $M\times\Ad_G(a)$.
	\end{proposition}

	\begin{proof}
		Put $Y=M\times X$, let $(C_1,C_2)$ be $(T_K,K)$ in case~\textup{(i)} and $(K,T_K)$ in case~\textup{(ii)}, and write $C=C_1\times C_2$. Let $Q$ be the reduction of $Y$ by $C_2$ at the corresponding value. We first identify $Q$ as a stratified hyperk\"ahler space. In case~\textup{(i)}, we have $Q=M_{\mathrm{hkimpl}}$. In case~\textup{(ii)}, $T_K$ acts trivially on $M$. The chart in Lemma~\ref{lem:local-model} can therefore be taken to be the product of a chart of $M$ and a local model for $X$, and the quotient map is the product of the identity and that for $X$. Hence $Q=M\times(X\slll{(0,a)}T_K)$ as a stratified hyperk\"ahler space, and Theorem~\ref{intro:torus} identifies it with $M\times\chi^{-1}(\chi(a))$. In both cases, the moment map for $C_1$ on $Y$ is $C_2$-invariant and descends to the one on each stratum of $Q$, by Theorem~\ref{intro:implosion} and Section~\ref{subsec:orbit-reduction}, respectively.

		We now compare the strata. For $p$ in the joint level, let $\Gamma_p\subset C$ be its stabilizer. The stabilizer of $p$ in $C_2$ is $\Gamma_p\cap C_2$, and that of $C_2p$ in $C_1$ is the projection $\pr_1(\Gamma_p)$. The conjugacy class of $\Gamma_p$ in $C$ determines those of these two groups. Conversely, fix a symplectic leaf $L$ of $X$ and let $E$ be a $C$-invariant subset of the joint level in $M\times L$ on which the classes of the two groups are constant. We claim that the class of $\Gamma_p$ is locally constant on $E$. By the slice theorem, every point of $E$ close to $p$ has a translate $p'$ with $\Gamma_{p'}\subset\Gamma_p$. The groups $\Gamma_{p'}\cap C_2\subset\Gamma_p\cap C_2$ are conjugate compact Lie groups, so they have the same dimension and number of components, and are equal. Similarly, $\pr_1(\Gamma_{p'})=\pr_1(\Gamma_p)$, and hence $\Gamma_{p'}=\Gamma_p$.

		Let $R$ be a stratum for $C$. Since $C_1$ is connected and quotient maps by compact groups are open, the inverse image of $R$ in $Q$ is connected. It is therefore contained in one stratum $S$ of $Q$, and $R$ in one connected component of an orbit-type piece of the reduction of $S$ by $C_1$. By the claim, this component is contained in a stratum for $C$, which is $R$. The inverse image of $R$ in $M\times L$ is an embedded submanifold, and its projection to $R$ is a surjective submersion for both smooth structures on $R$, which thus coincide. By \eqref{eq:piece-forms}, applied once for $C$ and twice in stages, both triples of forms on $R$ pull back to the restrictions of the forms on $M\times L$. The two hyperk\"ahler structures are therefore equal.

		It remains to compare the sheaves and the Poisson brackets. Fix a frame. By Theorem~\ref{thm:product} for $C$, a holomorphic function on the joint quotient lifts locally to a $C$-invariant holomorphic function on an open subset of $Y$, which induces a $C_1$-invariant holomorphic function on an open subset of $Q$ by the same theorem for $C_2$.

		Conversely, let $h$ be a $C_1$-invariant holomorphic function on a neighbourhood of $C_1[p]$ in $Q$, where $p$ belongs to the joint level. Let $Z_2\subset Y$ be the reduced zero set of the complex moment map for $C_2$ shifted by its value. By Section~\ref{subsec:sheaf} for $C_2$, for each $y\in Cp$ there is a unique $C_2$-invariant holomorphic germ on $Z_2$ along $C_2y$ inducing $h$. By uniqueness, these germs agree on overlaps and define a $C_2$-invariant holomorphic function $\widetilde h$ on a $C$-invariant neighbourhood of the compact orbit $Cp$ in $Z_2$. We claim that $\widetilde h$ is also $C_1$-invariant near $Cp$. For $\xi\in\Lie(C_1)$, the derivative of $\widetilde h$ along the action of $\xi$ is holomorphic and $C_2$-invariant, as $C_1$ and $C_2$ commute, and it induces the zero function on $Q$, as $h$ is $C_1$-invariant. By uniqueness again, it vanishes near $Cp$. As $C_1$ is connected, $\widetilde h$ is $C$-invariant on a smaller $C$-invariant neighbourhood of $Cp$. By Section~\ref{subsec:sheaf} for $C$, its restriction to the reduced zero set of the shifted complex moment map for $C$ descends to a holomorphic germ on the joint quotient, which is the one induced by $h$. The two sheaves are therefore equal, and so are the Poisson brackets by the uniqueness in Proposition~\ref{prop:poisson}.

		If $a$ is regular, then $\chi^{-1}(\chi(a))=\Ad_G(a)$ is a single stratum, and \textup{(ii)} is the description in Theorem~\ref{thm:product} for $K$ acting on the hyperk\"ahler manifold $M\times\Ad_G(a)$, with $X$ replaced by a point.
	\end{proof}

	Corollary~\ref{cor:joint} and Proposition~\ref{prop:stages} together prove Theorem~\ref{intro:abelian}.

	\subsection{The Gelfand--Graev action and torus reduction}
	\label{subsec:weyl-reductions}

	For $\boldsymbol b\in\tfr_K^3$, equip $M_{\mathrm{hkimpl}}\slll{\boldsymbol b}T_K$ with the stratified hyperk\"ahler structure on the simultaneous reduction of $M\times X$ by $K\times T_K$ at $(0,\boldsymbol b)$. This is the structure of Corollary~\ref{cor:joint} if $\boldsymbol b=(0,a)$. By Theorem~\ref{intro:implosion}, the transformation $\gamma_w^M$ takes $\boldsymbol\mu_{M_{\mathrm{hkimpl}}}^{-1}(\boldsymbol b)$ to $\boldsymbol\mu_{M_{\mathrm{hkimpl}}}^{-1}(w\boldsymbol b)$ and maps $T_K$-orbits to $T_K$-orbits.

	\begin{proposition}\label{prop:weyl-implosion-reduction}
		For all $\boldsymbol b\in\tfr_K^3$ and $w\in W$, the map
		\[
			M_{\mathrm{hkimpl}}\slll{\boldsymbol b}T_K
			\longrightarrow M_{\mathrm{hkimpl}}\slll{w\boldsymbol b}T_K,\qquad
			[[m,x]]\longmapsto[[m,\gamma_w(x)]]
		\]
		is an isomorphism of stratified hyperk\"ahler spaces. This isomorphism depends only on $\boldsymbol b$ and $w\boldsymbol b$. If $\boldsymbol b=(0,a)$, it corresponds under the homeomorphisms of Corollary~\ref{cor:joint} to the identity on $(M\times\chi^{-1}(\chi(a)))\slll{0}K$.
	\end{proposition}

	\begin{proof}
		The map $\operatorname{id}_M\times\gamma_w$ is equivariant with respect to the automorphism $(k,t)\mapsto(k,w(t))$ of $K\times T_K$, and carries stabilizers to stabilizers accordingly. By \eqref{eq:weyl-three-moments}, it maps the simultaneous level at $(0,\boldsymbol b)$ onto that at $(0,w\boldsymbol b)$. The induced homeomorphism therefore maps strata to strata, by a hyperk\"ahler isometry on each stratum by \eqref{eq:piece-forms}. In each frame it identifies the invariant holomorphic germs and their Poisson brackets by Theorem~\ref{thm:product} and Proposition~\ref{prop:poisson}.

		If $w\boldsymbol b=w'\boldsymbol b$ and $\boldsymbol\mu_{T_K}(x)=\boldsymbol b$, then $\gamma_w(x)$ and $\gamma_{w'}(x)$ have the same two moment triples by \eqref{eq:weyl-three-moments}. Lemma~\ref{lem:moment-triples} gives $[[m,\gamma_w(x)]]=[[m,\gamma_{w'}(x)]]$. Finally, let $\boldsymbol b=(0,a)$. The two Kostant varieties coincide, since $\chi(wa)=\chi(a)$, and their $K$-moment maps agree, since $\mu_G\circ\gamma_w=\mu_G$ and $\boldsymbol\mu_K\circ\gamma_w=\boldsymbol\mu_K$. The homeomorphisms of Corollary~\ref{cor:joint} take $[[m,x]]$ and $[[m,\gamma_w(x)]]$ to the same point $[m,\mu_G(x)]$.
	\end{proof}

	The projection $M\times X\longrightarrow M$ induces a continuous map
	\[
		M_{\mathrm{hkimpl}}/T_K\longrightarrow M/K,\qquad [[m,x]]\longmapsto [m].
	\]
	The Gelfand--Graev action of $W$ on $M_{\mathrm{hkimpl}}$ descends to an action on $M_{\mathrm{hkimpl}}/T_K$ preserving each fibre of this map.

	\begin{corollary}\label{cor:weyl-fibres}
		Each non-empty fibre of $M_{\mathrm{hkimpl}}/T_K\longrightarrow M/K$ is a single $W$-orbit. The stabilizer of $[[m,x]]$ in $W$ is the stabilizer of $\boldsymbol\mu_{T_K}(x)$.
	\end{corollary}

	\begin{proof}
		Two points of a fibre have representatives $(m,x)$ and $(m,x')$, so that $\boldsymbol\mu_K(x)=\boldsymbol\mu_K(x')=-\boldsymbol\mu_M(m)$. For $y\in X$, write $p_{G,y}$ and $p_{T,y}$ for the two moment polynomials in \eqref{eq:leaf-moment-section}, evaluated at a lift of $y$ if $G$ is not simply connected. Then $p_{G,x}=p_{G,x'}$, and \eqref{eq:simultaneous-moment-map} gives
		\[
			\chi(p_{T,x}(\zeta))=\chi(p_{G,x}(\zeta))
			=\chi(p_{G,x'}(\zeta))=\chi(p_{T,x'}(\zeta))
		\]
		for all $\zeta\in\C$. As $\chi|_{\tfr}$ is the quotient by $W$, for each $\zeta$ there is $w\in W$ with $p_{T,x'}(\zeta)=wp_{T,x}(\zeta)$. Since $W$ is finite, one $w$ works for infinitely many $\zeta$, and hence $p_{T,x'}=wp_{T,x}$. Comparing coefficients gives $\boldsymbol\mu_{T_K}(x')=w\boldsymbol\mu_{T_K}(x)$. Thus $x'$ and $\gamma_w(x)$ have the same two moment triples and belong to the same $T_K$-orbit by Lemma~\ref{lem:moment-triples}. This proves transitivity. The stabilizer assertion follows from equivariance of the moment map and Proposition~\ref{prop:weyl-implosion-reduction} with $\boldsymbol b=\boldsymbol\mu_{T_K}(x)$.
	\end{proof}

    \section*{AI declaration}
    We used Claude (Anthropic) and ChatGPT (OpenAI) to assist with certain parts of this paper.

\end{document}